\documentclass[a4paper,reqno]{amsart}
\usepackage[a4paper,textwidth=155mm,textheight=240mm,centering]{geometry}
\usepackage[T1]{fontenc}
\usepackage[english]{babel}
\usepackage{amsmath,amssymb,amsthm,mathtools}
\usepackage{xcolor}
\usepackage{tikz}
\usetikzlibrary{arrows.meta}
\usepackage[linktocpage=true,colorlinks=true,linkcolor=blue,citecolor=red,urlcolor=green]{hyperref}
\theoremstyle{definition}
\newtheorem{definition}{Definition}[section]
\newtheorem{convention}[definition]{Convention}
\newtheorem{remark}[definition]{Remark}
\newtheorem{example}[definition]{Example}
\newtheorem{notation}[definition]{Notation}
\theoremstyle{plain}
\newtheorem{theorem}[definition]{Theorem}
\newtheorem{maintheorem}{Theorem}

\newtheorem{proposition}[definition]{Proposition}
\newtheorem{lemma}[definition]{Lemma}
\newtheorem{corollary}[definition]{Corollary}
\newtheorem{introcorollary}[maintheorem]{Corollary}
\numberwithin{equation}{section}

\title{A ribbon dioperadic approach to double~Poisson~pseudoalgebras}
\author{Zhuyang Li}
\address{School of Mathematics, Sichuan University,
Chengdu 610064, China}
\email{lzyscdx2020@163.com}
\hypersetup{pdftitle={A ribbon dioperadic approach to double Poisson pseudoalgebras},pdfauthor={Zhuyang Li}}
\makeatletter
\newcommand{\localheading}[1]{%
  \begingroup
  \let\@tocwrite\@gobbletwo
  \subsubsection*{#1}\leavevmode
  \endgroup\ignorespaces}
\makeatother
\begin{document}
\begin{abstract}
Motivated by the operadic approach to Poisson vertex algebras, we describe double Poisson vertex algebras in terms of the graded Lie algebra obtained by applying Yeung's totalization construction to a ribbon dioperad. 
A single Maurer--Cartan element encodes both the product and the double \(\lambda\)-bracket. 
Dioperads encode operations with several inputs and outputs, while a ribbon structure divides the inputs into blocks and specifies a cyclic order on these blocks and the outputs.

More generally, let \(H\) be a cocommutative Hopf algebra over \(\mathbb C\). For an associative algebra \(V\) in graded left \(H\)-modules, the spaces of polylinear maps with diagonal \(H\)-actions on the input blocks and values in \(H^{\otimes m}\otimes_H V^{\otimes m}\) form a ribbon dioperad. 
For an associative \(H\)-pseudoalgebra \(V\), the spaces of polylinear maps with each input carrying its own \(H\)-action and values in \(H^{\otimes n}\otimes_H V^{\otimes m}\) form an ordinary dioperad, whose pullback along the functor forgetting the cyclic order is a ribbon dioperad. In both settings, the resulting graded Lie algebras provide Maurer--Cartan descriptions of double Poisson structures and their homotopy analogues. They may be viewed as counterparts of the graded Lie algebra of higher cyclic Hochschild cochains.

\end{abstract}


\pagestyle{plain}
\maketitle
\tableofcontents

\section{Introduction}\label{sec:introduction}

Bakalov, De Sole, Heluani and Kac~\cite{BDSHK19} gave an operadic description of Poisson vertex algebras. In their approach, both the product and the \(\lambda\)-bracket are encoded by a single Maurer--Cartan element of the graded Lie superalgebra associated to the classical operad.

Let \(V\) be a double Poisson vertex algebra in the sense of De Sole, Kac and Valeri~\cite{DSKV15}. Its two binary operations, the associative product and the double \(\lambda\)-bracket, take values in \(V\) and \((V\otimes V)[\lambda]\), respectively. The double Jacobi identity already involves compositions with three outputs, which motivates replacing the classical operad by a ribbon dioperad.

In this paper, we adapt Yeung's theory of ribbon dioperads~\cite{Yeung22b} to give a Maurer--Cartan description of double Poisson structures and their homotopy analogues. Yeung's construction associates a graded Lie algebra to the corresponding ribbon dioperad. Our main task is to realize this construction for associative algebras in graded left \(H\)-modules and for associative \(H\)-pseudoalgebras. The resulting necklace Lie algebras provide the framework for the Maurer--Cartan descriptions developed below.

Let us first consider the case \(H=\mathbb C\). For a graded vector space \(V\), consider multilinear maps
\[
P:V^{\otimes r_1}\otimes\cdots\otimes V^{\otimes r_m}
\longrightarrow V^{\otimes m},
\qquad m\geq1,\quad r_i\geq0.
\]
We regard $P$ as an operation with \(m\) outputs and \(r_1+\cdots+r_m\) inputs.
The inputs and outputs of $P$ are arranged in a common cyclic order. Once a first output is chosen, \(r_i\) counts the inputs between the \(i\)-th output and the next. We call \(\mathbf{r}=(r_1,\ldots,r_m)\) the \textit{profile} of the operation. For instance, the multiplication and the double bracket have profiles \((2)\) and \((1,1)\), respectively.

Two multilinear maps can be partially composed by inserting one of the \(m\) outputs of an operation into an input of another.
As the profile \((r_1,\ldots,r_m)\) varies, the spaces of such multilinear maps above form the endomorphism ribbon dioperad $\mathcal{E}_\mathbb{C}(V)$ of \(V\) under partial composition. 
Applying Yeung's construction~\cite[Theorem~4.14]{Yeung22b} to the \((1,0)\)-twist of this ribbon dioperad gives a graded Lie algebra. Its underlying graded vector space is the space of cyclic invariants in the higher (cohomological) Hochschild complex of \(V\).
The terminology is motivated by the higher cyclic Hochschild cochains studied by Kontsevich, Takeda and Vlassopoulos~\cite{KTV25}; we use the shorter name \textit{higher cyclic cochains} for elements of this Lie algebra and call its bracket the \textit{necklace bracket}. 

Now let \(V\) be a double Poisson vertex algebra so that \(H=\mathbb C[\partial]\), with \(\partial\) primitive. By sesquilinearity, the double \(\lambda\)-bracket can be regarded as an \(H^{\otimes2}\)-linear map
\[
V^{\boxtimes2}\longrightarrow (V\otimes V)[\lambda]
\simeq H^{\otimes2}\otimes_H V^{\otimes2}.
\]
More generally, let \(V\) be a graded left module over a cocommutative Hopf algebra \(H\)  over \(\mathbb C\), concentrated in degree zero.
For each profile \(\mathbf r=(r_1,\ldots,r_m)\), we consider the space of polylinear maps in the sense of Bakalov, D'Andrea and Kac~\cite{BDK01}
\[
\mathcal E_H(V)(m,\mathbf r)
=
\operatorname{Hom}_{H^{\otimes m}}\bigl(
V^{\otimes r_1}\boxtimes\cdots\boxtimes V^{\otimes r_m},
H^{\otimes m}\otimes_H V^{\otimes m}
\bigr),
\]
where \(\boxtimes\) denotes the external tensor product and \(H\) acts diagonally on each \(V^{\otimes r_i}\).

It is here that the ribbon structure becomes essential. The cyclic order determines the blocks of inputs on which the individual copies of \(H\) act. Even for fixed numbers of inputs and outputs, the space of polylinear maps may depend on the profile.\footnote{For instance, let \(H=\mathbb C[\partial]\) and let \(V=H\) be the left regular module. Then \(\mathcal E_H(V)(2,(2,0))=0\) by Lemma~\ref{lem:hopf-empty-block}, whereas \(\mathcal E_H(V)(2,(1,1))\ne0\).} 
Thus the profile dependence is essential to the ribbon dioperad structure of \(\mathcal E_H(V)\). 
The difficulty of partial composition for polylinear maps is that the balancing relation in \(H^{\otimes m}\otimes_H V^{\otimes m}\) involves all \(m\) outputs. 
In Section~\ref{sec:hopf-ribbon-dioperad} we construct these partial compositions and prove their associativity.

Applying Yeung's construction to the \((1,0)\)-twist of \(\mathcal E_H(V)\), we obtain the graded space of higher cyclic cochains
\[
\mathfrak{hc}_H(V)=\mathfrak g(\mathcal{E}_H(V))
=
\prod_{\substack{m\geq 1\\ n\geq 0}}
\left(
\bigoplus_{r_1+\cdots+r_m=n}
\mathcal E_H(V)(m,\mathbf r)\otimes\mathbb C e_n
\right)^{C_m},
\]
where the cyclic group \(C_m\) acts by cyclic rotation (both the input blocks and the outputs) with the Koszul signs prescribed by the (1,0)-twist.
The generators \(e_n\) have degree \(n-1\). This shift places double Poisson structures in degree one, so that they are Maurer--Cartan elements.
For \(P=(P_{\mathbf r})\otimes e_n\) and \(Q=(Q_{\mathbf r'})\otimes e_{n'}\) in the \((m,n)\)- and \((m',n')\)-components of \(\mathfrak{hc}_H(V)\), respectively, the \textit{necklace product} is given by
\[
P\circ_{\mathrm{nec}}Q
=
\sum_{\sigma\in C_{m+m'-1}}
\sigma\cdot
\left(
\sum_{\substack{|\mathbf r|=n\\|\mathbf r'|=n'}}
\sum_{j=1}^{r_m}
(P_{\mathbf r}\otimes e_n)
\,{}_{m{:}j}\circ_1
(Q_{\mathbf r'}\otimes e_{n'})
\right).
\]
Here \(|\mathbf r|=r_1+\cdots+r_m\), and \({}_{m{:}j}\circ_1\) denotes the partial composition corresponding to the insertion of the first output of the second operation into the \(j\)-th input of the $m$-th (the last) block of the first. 

A cochain is called \textit{noncurved} if its component of profile \((0)\) vanishes, and \textit{positive} if it is supported on profiles \((r_1,\ldots,r_m)\) with \(r_i>0\) for all \(i\).
We denote by \(\mathfrak{hc}_H^{\mathrm{nc}}(V)\) and \(\mathfrak{hc}_H^+(V)\) the subspaces of noncurved and positive cochains, respectively.

\begin{maintheorem}[Theorem~\ref{thm:hopf-ribbon-dioperad}, Corollaries~\ref{cor:hopf-higher-cyclic-cochains} and~\ref{cor:hopf-positive-noncurved}]\label{main:hopf-cochains}
\leavevmode\par\nobreak
\noindent\textup{(i)} With the cyclic rotations and partial compositions of Section~\ref{sec:hopf-ribbon-dioperad}, \(\mathcal E_H(V)\) forms a unital ribbon dioperad. The graded commutator of the necklace product makes \(\mathfrak{hc}_H(V)\) a graded Lie algebra.

\noindent\textup{(ii)} The graded subspaces \(\mathfrak{hc}_H^{\mathrm{nc}}(V)\) and \(\mathfrak{hc}_H^+(V)\) are closed under the necklace product and hence are graded Lie subalgebras of \(\mathfrak{hc}_H(V)\). 
If \(H\) is infinite-dimensional, these two graded subspaces are equal.
\end{maintheorem}

When \(H=\mathbb C\), \(\mathcal E_H(V)\) reduces to the endomorphism ribbon dioperad of \(V\). Leray and Vallette~\cite[Corollary~2.43]{LV25} showed that curved pre-Calabi--Yau structures are equivalent to curved homotopy double Poisson gebra structures. In the noncurved case, the category of homotopy double Poisson gebras is equivalent to the subcategory of pre-Calabi--Yau algebras whose structure maps vanish whenever an input block is empty~\cite[Proposition~3.4]{LV25}.
Motivated by this description, we define a \textit{\(2\)-pre-Calabi--Yau structure over \(H\)} on \(V\) to be a Maurer--Cartan element of \(\mathfrak{hc}_H^{\mathrm{nc}}(V)\). 
If this element belongs to \(\mathfrak{hc}_H^+(V)\), 
we call the structure a \textit{homotopy double Poisson structure over \(H\)}. 
Thus the two notions coincide whenever \(H\) is infinite-dimensional~(Theorem~\ref{main:hopf-cochains}\textup{(ii)}). This includes \(H=\mathbb C[\partial]\) and \(H=\mathbb C[\mathbb Z]\). 
In other words, a "(multiplicative) 2-pre-Calabi--Yau vertex algebra" is the same as a "(multiplicative) homotopy double Poisson vertex algebra".

Let \(m_{r_1,\ldots,r_m}\) be the structure maps of a homotopy double Poisson structure over \(H\) on \(V\).
Among these we distinguish the operations \(m_n\) with one output and the operations \(B_m\coloneqq m_{1,\ldots,1}\) with one input in each block. The two families have a common differential \(m_1=B_1\). 
In arity two, \(m_2\) and \(B_2\) have the same profiles as the multiplication and the double bracket with which we began.

A higher cyclic cochain is called \textit{diagonal} if it is supported on profiles of the form \((1,\ldots,1)\). 
We show in Proposition~\ref{prop:diagonal-projection} that the projection onto diagonal cochains
\[
\pi\colon\mathfrak{hc}_H^+(V)\longrightarrow\mathfrak{hc}_H^{\Delta}(V)
\]
 preserves the necklace product and is a split epimorphism of graded Lie algebras.
Denote by \(d^n=\mathsf s m_n(\mathsf s^{-1})^{\otimes n}\) and \(B^m=\mathsf s B_m(\mathsf s^{-1})^{\otimes m}\) the suspensions of \(m_n\) and \(B_m\), respectively. The one-output and diagonal components of the given homotopy double Poisson structure
\[
d=\sum_{n\geq1}d^n,\qquad B=\sum_{m\geq1}B^m
\]
are themselves Maurer--Cartan elements. 
More specifically, the \(m_n\) define an \(A_\infty\)-algebra structure on \(V\) in graded left \(H\)-modules, and  the \(B_m\) satisfy the higher double Jacobi identities.

Conversely, suppose now that two such Maurer--Cartan elements \(d\) and \(B\) are given separately, with \(d^1=B^1\). 
It is natural to consider when these two families define a homotopy double Poisson structure over \(H\) with all other structure maps equal to zero. By Corollary~\ref{cor:twist-diagonal-extension}\textup{(ii)}, the resulting cochain \(d+B-d^1\) is a Maurer--Cartan element if and only if
\[
[d^n,B^m]_{\mathrm{nec}}=0,\qquad n,m\geq2.
\]

For an associative algebra \((V,\mu)\) in graded left \(H\)-modules, take \(m_2=\mu^{\mathrm{op}}\) and \(m_n=0\) for \(n\geq3\). Then \(d+B-d^1=d^2+B\), and the above relations are precisely the Leibniz rules for the \(B_m\), \(m\geq2\). In the following theorem, we keep the multiplication fixed and allow the differential \(B_1\) to vary.

\begin{maintheorem}[Theorem~\ref{thm:hopf-leibniz-kernel} and Corollary~\ref{cor:hopf-double-pinfty}]\label{main:double-pinfty}
Let \((V,\mu)\) be an associative algebra in graded left \(H\)-modules. For each \(m\geq1\), let \(B_m\colon V^{\boxtimes m}\to H^{\otimes m}\otimes_H V^{\otimes m}\) be an \(H^{\otimes m}\)-linear map of degree \(2-m\). Suppose that the maps \(B_m\) are cyclically skew-symmetric, i.e.
\(
(\sigma\otimes_H\sigma)B_m\sigma^{-1}
=\operatorname{sgn}(\sigma)B_m,
\text{ for } \sigma\in C_m.
\)

Then the suspension \(d^2+B\) is a Maurer--Cartan element of \(\mathfrak{hc}_H(V)\) if and only if the unsuspended maps \(B_m\) satisfy the Leibniz rules and the higher double Jacobi identities.
\end{maintheorem}

Let \(d^2+B\) be a Maurer--Cartan element of \(\mathfrak{hc}_H(V)\). In particular, \((V,B_1,\mu)\) is a differential graded algebra. Following the terminology of Pridham~\cite[Definition~2.11 and Remark~2.12]{Pri}, we call the family \((B_m)_{m\geq2}\) a \textit{\(0\)-shifted double Poisson structure over \(H\)} on \((V,B_1,\mu)\). If, in addition, the skew-symmetry condition holds for every \(\sigma\in S_m\), as required by Schedler~\cite[Definition~4.1]{Sch09}, the family \((B_m)_{m\geq1}\) defines a \textit{double \(P_\infty\) structure over \(H\)} on \((V,\mu)\).

Suppose now that \(V\) is concentrated in degree zero. 
For \(m\geq1\), let \(\operatorname{DLie}_H^m(V)\) denote the space of cyclically skew-symmetric \(m\)-fold polylinear maps on \(V\), placed in degree \(m-1\). 
Taking suspension gives an isomorphism of graded vector spaces
\[
\operatorname{DLie}_H(V)
\coloneqq\bigoplus_{m\geq1}\operatorname{DLie}_H^m(V)
\xrightarrow{\sim}\mathfrak{hc}_H^{\Delta}(V),
\qquad P_m\longmapsto P^m=P_m\otimes e_m.
\]
We equip \(\operatorname{DLie}_H(V)\) with the necklace bracket induced by this isomorphism.

Let \((V,\mu)\) be an associative algebra in left \(H\)-modules. Denote by \(\operatorname{DP}_H^m(V)\) the subspace of \(\operatorname{DLie}_H^m(V)\) consisting of the maps satisfying the Leibniz rule. By Theorem~\ref{thm:hopf-leibniz-kernel}, suspension restricts to an isomorphism of graded Lie algebras
\[
\operatorname{DP}_H^{\geq1}(V)
\coloneqq\bigoplus_{m\geq1}\operatorname{DP}_H^m(V)
\xrightarrow{\sim}
\mathfrak{hc}_H^{\Delta}(V)
\cap\ker[d^2,-]_{\mathrm{nec}}.
\]

Since Maurer--Cartan elements have total degree one, every Maurer--Cartan element of \(\operatorname{DP}_H^{\geq1}(V)\) belongs to \(\operatorname{DP}_H^2(V)\). Moreover, a positive cochain of degree one in \(\mathfrak{hc}_H(V)\) has exactly two inputs and hence can be supported only on the profiles \((2)\) and \((1,1)\). Theorems~\ref{main:hopf-cochains} and~\ref{main:double-pinfty} now give the following corollary.

\begin{introcorollary}[see Proposition~\ref{prop:hopf-binary-mc}, Theorem~\ref{thm:hopf-leibniz-kernel} and Corollary~\ref{cor:hopf-double-poisson}]\label{main:double-poisson}
The double Poisson brackets over \(H\) on \((V,\mu)\) are precisely the Maurer--Cartan elements of \(\operatorname{DP}_H^{\geq1}(V)\). The assignment \(B_2\mapsto d^2+B^2\) induces a bijection between these elements and the Maurer--Cartan elements of \(\mathfrak{hc}_H^+(V)\) whose one-output component is \(d^2\).

If \(H\) is infinite-dimensional, the same bijection holds with \(\mathfrak{hc}_H(V)\) in place of \(\mathfrak{hc}_H^+(V)\).

In particular, for \(H=\mathbb C[\partial]\), double Poisson vertex algebra structures on a unital associative differential algebra \((V,\mu,\partial)\) are in bijection with Maurer--Cartan elements of \(\operatorname{DP}_{\mathbb C[\partial]}^{\geq1}(V)\).
\end{introcorollary}

For \(H=\mathbb C\), Corollary~\ref{main:double-poisson} gives a Maurer--Cartan description of double Poisson brackets in the sense of Van den Bergh~\cite{VdB08}. For \(H=\mathbb C[\mathbb Z]\), a double Poisson bracket over \(H\) on a unital associative algebra \(V\) with an automorphism of infinite order gives a local double multiplicative Poisson vertex algebra in the sense of Fairon and Valeri~\cite{FV23} (see~\cite[Example~3.10]{TZ26}). The case \(H=\mathbb C[\partial_1,\ldots,\partial_d]\otimes\mathbb C[\mathbb Z^r]\) leads to the additive-multiplicative double Poisson vertex algebras studied in~\cite{Li26}.

Theorem~\ref{main:double-pinfty} has an analogue for graded associative \(H\)-pseudoalgebras, whose multiplication is itself a polylinear map \(\mu\colon V^{\boxtimes2}\to H^{\otimes2}\otimes_H V\). 
For this purpose, we consider the graded space of polylinear maps associated with a graded left $H$-module $V$
\[
\mathcal{CE}_H(V)(m,n)
=\operatorname{Hom}_{H^{\otimes n}}\bigl(V^{\boxtimes n},H^{\otimes n}\otimes_H V^{\otimes m}\bigr).
\]
Here each copy of \(H\) acts on a single input. The graded spaces \(\mathcal{CE}_H(V)(m,n)\) form a graded dioperad (Theorem~\ref{thm:polylinear-dioperad}). Its pullback \(U^*\mathcal{CE}_H(V)\) along the functor \(U\) forgetting the cyclic order is a ribbon dioperad, which agrees with \(\mathcal E_H(V)\) on diagonal profiles (Corollary~\ref{cor:dioperad-diagonal-comparison}).
The resulting graded Lie algebra is \(\mathfrak{hc}_{H,ps}(V)\coloneqq\mathfrak g(U^*\mathcal{CE}_H(V))\). Its Maurer--Cartan elements describe, in particular, homotopy double Poisson $H$-pseudoalgebra structures.

Now let $V$ be a graded associative $H$-pseudoalgebra. In this paper, a \textit{double Poisson \(H\)-pseudoalgebra} has such a pseudoproduct (Definition~\ref{def:double-poisson-pseudoalgebra}). By contrast, in the terminology of Tan and Zheng~\cite[Definition~3.8]{TZ26}, the underlying multiplication is an \(H\)-linear map \(V^{\otimes2}\to V\).
Suppose that the skew-symmetry identity in Theorem~\ref{main:double-pinfty} holds for every \(\sigma\in S_m\) in each arity \(m\). Then the Maurer--Cartan equation in \(\mathfrak{hc}_{H,ps}(V)\) characterizes double \(P_\infty\) \(H\)-pseudoalgebra structures on \((V,\mu)\) (Proposition~\ref{prop:pseudo-pinfty-mc}). 
For \(H=\mathbb C[\partial]\), we identify \(\mathcal{CE}_H(V)\) with the dioperad of conformal operations on \(V\) (Proposition~\ref{prop:conformal-composition}). 
The one-output operations constitute the operad \(\operatorname{Chom}_V\) of~\cite{BDSHK19}.

We conclude with two applications of the extension of the necklace bracket to arity zero. Let \(V\) be a unital associative algebra in graded left \(H\)-modules and consider the space of local functionals
\[
\mathcal F(V):=V/\bigl([V,V]_{\mathrm{gr}}+(\ker\varepsilon)V\bigr),
\]
where \(\varepsilon\) is the counit of \(H\). As in Definition~\ref{def:hopf-m-fold-bracket}, equip \({\operatorname{DP}_H^{\geq1}(V)=\bigoplus_{m\geq1}\operatorname{DP}_H^m(V)}\) with the total grading \({\deg P_m=|P_m|+m-1}\), and denote its arity completion by \(\widehat{\operatorname{DP}}_H^{\geq1}(V)\). By Theorem~\ref{thm:hopf-all-arity-graded-lie}, the necklace bracket extends to a graded Lie bracket~on
\[
\widehat{\operatorname{DP}}_H(V)\coloneqq\mathcal F(V)[1]\oplus\widehat{\operatorname{DP}}_H^{\geq1}(V).
\]

For \(H=\mathbb C\), we have \(\mathcal F(V)=V/[V,V]_{\mathrm{gr}}\). Pridham~\cite[Remark~2.12]{Pri} observed that a \(0\)-shifted double Poisson structure on a differential graded algebra \(V\) induces an \(L_\infty\)-algebra structure on this quotient. To obtain the corresponding result over \(H\), we apply Voronov's higher derived bracket construction~\cite{Vor05} to \(\widehat{\operatorname{DP}}_H(V)\). Consequently, a \(0\)-shifted double Poisson structure over \(H\) on a unital differential graded algebra \((V,B_1,\mu)\) in left \(H\)-modules induces an \(L_\infty\)-algebra structure on the space of local functionals \(\mathcal F(V)\); see Corollary~\ref{cor:local-functionals-linfty} for the precise statement and the higher brackets. When \(H=\mathbb C[\partial]\) and \(V\) is concentrated in degree zero, this construction recovers the Lie bracket of De Sole, Kac and Valeri~\cite[Theorem~3.6]{DSKV15} on \(V/([V,V]+\partial V)\).

For the second application, let \(B\) be a double Poisson bracket over \(H\) on \(V\). Since \(B\) is a Maurer--Cartan element of \(\widehat{\operatorname{DP}}_H(V)\), the operator \(d_B=[B,-]_{\mathrm{nec}}\) is a differential. One can define the double Poisson cohomology of \((V,B)\) over \(H\) by
\[
H^k(V,B)\coloneqq H^{k-1}\bigl(\widehat{\operatorname{DP}}_H(V),d_B\bigr).
\]
For a systematic treatment of the cohomology of double Poisson algebras and double Poisson vertex algebras, see the memoir of Fairon and Valeri~\cite{FV26}.

\textbf{Related work.} Operations with several inputs and outputs arranged in a common cyclic order occur in the definition of \(V_\infty\)-algebras due to Tradler and Zeinalian~\cite[Definition~3.1]{TZ07}. Ward~\cite[\S9.18]{War19} described these algebras in terms of planar dioperads. Leray and Vallette~\cite[Corollary~3.10]{LV25} showed that the category of genus-zero \(V_\infty\)-algebras is equivalent to that of noncurved pre-Calabi--Yau algebras.

Every double Poisson bracket on an associative algebra determines a \(2\)-pre-Calabi--Yau structure~\cite{IKV21} (see also~\cite[Corollary~2.51]{Yeung22a}). Iyudu and Kontsevich~\cite[\S4]{IK20} explained this construction in terms of higher cyclic Hochschild cochains. Fern\'andez and Herscovich~\cite[Theorem~6.3]{FH21} established a bijection between double \(P_\infty\) structures on a graded associative algebra and a distinguished class of pre-Calabi--Yau structures. In the notation of Theorem~\ref{main:double-pinfty}, every double \(P_\infty\) structure \((B_m)_{m\geq1}\) over \(H\) gives rise to the \(2\)-pre-Calabi--Yau structure \(d^2+\sum_{m\geq1}B^m\) over \(H\).

Schedler~\cite[Theorem~2.8(i)]{Sch09} identified double Lie brackets on a vector space \(V\) with skew solutions of the associative Yang--Baxter equation in \(\operatorname{End}(V^{\otimes 2})\). In our notation, these are precisely the Maurer--Cartan elements of \(\operatorname{DLie}_{\mathbb C}(V)\) when \(V\) is concentrated in degree zero (Corollary~\ref{cor:diagonal-binary-mc}).

The two kinds of multiplication considered in this paper already occur in the literature on Poisson \(H\)-pseudoalgebras. Bakalov and Wang~\cite{BW25} use an ordinary \(H\)-linear multiplication, whereas Liu and Zheng~\cite{LZ23} use a pseudoproduct. For an approach to double Poisson structures over \(H\) via double \(H\)-pseudoderivations, see also Tan and Zheng~\cite{TZ26}.

Bozec, Fairon and Moreau~\cite[Lemma~4.5]{BFM25} showed that a double Poisson bracket on an associative algebra extends uniquely to a double Poisson vertex algebra structure on its jet algebra. The difference analogue of double Poisson vertex algebras was studied independently by Casati and Wang~\cite{CW22} and by Fairon and Valeri~\cite{FV23}. In the commutative setting, Yang and Casati~\cite{YC26} suggested considering Poisson vertex algebras involving both derivations and shifts. The corresponding additive-multiplicative double Poisson vertex algebras are studied in~\cite{Li26}.

Zheng and Tan~\cite[Corollary~3.1]{ZT27} gave a Maurer--Cartan description of double Poisson vertex algebra structures on a fixed unital associative differential algebra. An analogous description for associative differential-difference algebras is given in~\cite[Corollary~6.29]{Li26}.
In Corollary~\ref{main:double-poisson}, the multiplication and the double bracket are encoded by a single Maurer--Cartan element \(d^2+B^2\) of \(\mathfrak{hc}_H(V)\). The component of the Maurer--Cartan equation with two outputs is \({[d^2,B^2]_{\mathrm{nec}}=0}\), which expresses the Leibniz rule imposed in the definition of \(\operatorname{DP}_H^2(V)\).

\textbf{Organization of the paper.} In Section~\ref{sec:ribbon-dioperads} we recall the definition of a ribbon dioperad and give a criterion for constructing one from basic partial compositions. We use this criterion in Section~\ref{sec:hopf-ribbon-dioperad} to construct \(\mathcal E_H(V)\). In Section~\ref{sec:hopf-mc} we introduce higher cyclic cochains over \(H\) and complete the proof of Theorem~\ref{main:hopf-cochains}. Section~\ref{sec:diagonal-cyclic-cochains} is devoted to diagonal higher cyclic cochains. In Section~\ref{sec:twisting-diagonal-cochains} we study pre-Calabi--Yau extensions of curved \(A_\infty\)-algebras and characterize the diagonal extensions of associative algebras, proving Theorem~\ref{main:double-pinfty} and Corollary~\ref{main:double-poisson}. Section~\ref{sec:associative-pseudoalgebras} deals with associative \(H\)-pseudoalgebras and conformal operations. Appendix~\ref{sec:local-functionals} treats local functionals and double Poisson cohomology.

\section*{Notation and conventions}

We work in the category of \(\mathbb Z\)-graded complex vector spaces with degree-preserving linear maps. For graded vector spaces \(U\) and \(W\), write \(\operatorname{Hom}_{\mathbb C}(U,W)\) for the graded vector space of linear maps from \(U\) to \(W\), where
\[
\operatorname{Hom}_{\mathbb C}(U,W)=\bigoplus_{d\in\mathbb Z}\operatorname{Hom}_{\mathbb C}(U,W)^d,\qquad \operatorname{Hom}_{\mathbb C}(U,W)^d=\prod_{i\in\mathbb Z}\operatorname{Hom}_{\mathbb C}(U^i,W^{i+d}).
\]
The degree of a homogeneous element or map \(x\) is denoted by \(|x|\). In formulas involving signs, elements and maps are understood to be homogeneous.

For a graded vector space \(V\) and \(d\in\mathbb Z\), the shift \(V[d]\) is given by \(V[d]^i=V^{i+d}\). The identity on the underlying vector space induces the suspension map \(\mathsf s\colon V\to V[1]\) of degree \(-1\). Its inverse \(\mathsf s^{-1}\colon V[1]\to V\) has degree \(1\).

Tensor products are taken over \(\mathbb C\) unless otherwise indicated. The empty tensor product is \(\mathbb C\). Let \(V_1,\ldots,V_m\) be graded vector spaces. For \(v_i\in V_i\), write
\[
v_{[i,j]}=v_i\otimes\cdots\otimes v_j
\quad(1\leq i\leq j\leq m),\qquad
v_{[m]}=v_{[1,m]}.
\]
For \(i>j\), set \(v_{[i,j]}=1\). In particular, \(v_{[0]}=1\).

For graded vector spaces \(U,W\), define the symmetry \(\beta_{U,W}\colon U\otimes W\to W\otimes U\) by
\[
\beta_{U,W}(x\otimes y)=(-1)^{|x||y|}y\otimes x,
\qquad x\in U,\quad y\in W.
\]
For homogeneous linear maps \(f\colon U\to U'\) and \(g\colon W\to W'\), we use the convention
\[
(f\otimes g)(x\otimes y)=(-1)^{|g||x|}f(x)\otimes g(y).
\]
Thus \(\beta_{U',W'}(f\otimes g)=(-1)^{|f||g|}(g\otimes f)\beta_{U,W}\).

For a graded vector space \(V\) and \(m\geq1\), the symmetry induces the following left action of the symmetric group \(S_m\) on \(V^{\otimes m}\). For \(\tau\in S_m\) and \(v_1,\ldots,v_m\in V\),
\[
\tau\cdot(v_1\otimes\cdots\otimes v_m)
=\varepsilon\,v_{\tau^{-1}(1)}\otimes\cdots\otimes v_{\tau^{-1}(m)}.
\]
The sign \(\varepsilon=\prod_{i<j,\,\tau(i)>\tau(j)}(-1)^{|v_i||v_j|}\) is the \textit{Koszul sign} of \(\tau\) on \(v_1,\ldots,v_m\). All permutations of tensor factors are understood to include this sign. In particular, the cycle \(\sigma_m=(1\,2\,\cdots\,m)\) moves the last factor to the front with sign \((-1)^{|v_m|\sum_{i=1}^{m-1}|v_i|}\).

\section{Ribbon dioperads}\label{sec:ribbon-dioperads}

We follow Getzler and Kapranov~\cite{GK98} in describing graphs in terms of flags and restrict attention to corollas with at least one output. 
Choosing a first output of a ribbon corolla determines a profile. In~\S\S\ref{subsec:ribbon-collections}--\ref{subsec:partial-compositions} we describe Yeung's ribbon dioperads~\cite[\S3]{Yeung22b} in terms of profiles and partial compositions.

By cyclic equivariance, all partial compositions are determined by those in which the first output of one operation is inserted into the last input block of another (\S\ref{subsec:basic-substitutions}). These basic partial compositions enter both the construction of \(\mathcal E_H(V)\) in~\S\ref{sec:hopf-ribbon-dioperad} and the formula for the product on cyclic invariants in~\S\ref{subsec:cyclic-operations}. For the \((1,0)\)-twist of a ribbon dioperad \(\mathcal P\), the graded commutator of this product is the necklace bracket on \(\mathfrak g(\mathcal P)\) (\S\ref{subsec:input-suspension}).

\subsection{Ribbon collections}\label{subsec:ribbon-collections}
Let us start from definition of ribbon dioperad in terms of ribbon trees and then pass to the definition in terms of profiles and partial compositions.
\begin{definition}[oriented ribbon tree]\label{def:oriented-ribbon-tree}
Consider a quadruple \(T=(I,O,\sigma,\iota)\), where \(I\) and \(O\) are disjoint finite sets of \textit{in-flags} and \textit{out-flags}, respectively, \(\sigma\) is a permutation of \(I\sqcup O\), and \(\iota\) is an involution of \(I\sqcup O\). The elements of \(I\sqcup O\) are called \textit{flags} (or \textit{half-edges}).

The orbits of \(\sigma\) are called \textit{vertices}. Denote by \([f]_\sigma\) the vertex containing a flag \(f\). For each vertex \(v\), the permutation \(\sigma\) induces a cyclic order on \(v\) in which the successor of each flag \(f\in v\) is \(\sigma(f)\).

The two-element orbits of \(\iota\) are called \textit{internal edges}, and the fixed points of \(\iota\) are called \textit{legs}. The endpoints of an internal edge \(\{f,g\}\) are \([f]_\sigma\) and \([g]_\sigma\). Denote by \(V(T)\) and \(E(T)\) the sets of vertices and internal edges, respectively.

The quadruple \(T\) is called an \textit{oriented ribbon tree} if the following conditions hold.
\begin{enumerate}
\renewcommand{\theenumi}{\roman{enumi}}
\item Each vertex contains at least one out-flag.
\item Each internal edge contains one in-flag and one out-flag.
\item The undirected graph with vertex set \(V(T)\) and edge set \(E(T)\) is a tree.
\end{enumerate}
The partition of the flags into in-flags and out-flags induces an orientation on the internal edges. The \textit{source} and \textit{target} maps \(s,t:E(T)\to V(T)\) are given by \(s(e)=[o]_\sigma\) and \(t(e)=[i]_\sigma\) for each internal edge \(e=\{i,o\}\) with \(i\in I\) and \(o\in O\).
\end{definition}

An oriented ribbon tree with a single vertex is called a \textit{ribbon corolla}. It has the form \(C=(I_C,O_C,\sigma_C,\operatorname{id}_{I_C\sqcup O_C})\), where \(\sigma_C\) is a permutation of \(I_C\sqcup O_C\) with a single orbit.
The in-flags and out-flags of \(C\) are called its \textit{inputs} and \textit{outputs}, respectively. By Definition~\ref{def:oriented-ribbon-tree}(i), \(O_C\neq\varnothing\), whereas \(I_C\) may be empty.

Let \(T=(I,O,\sigma,\iota)\) and \(T'=(I',O',\sigma',\iota')\) be oriented ribbon trees. An \textit{isomorphism} \(h\colon T\to T'\) is a bijection \(h\colon I\sqcup O\to I'\sqcup O'\) satisfying
\[
h(I)=I',\qquad h(O)=O',\qquad h\sigma=\sigma'h,\qquad h\iota=\iota'h.
\]
An isomorphism of ribbon corollas \(h\colon C\to D\) is a cyclic order-preserving bijection \(h\colon I_C\sqcup O_C\to I_D\sqcup O_D\) carrying inputs to inputs and outputs to outputs.

\begin{definition}[ribbon collection]\label{def:ribbon-collection-corollas}
A \textit{ribbon collection} \(\mathcal P\) assigns to each ribbon corolla \(C\) a graded vector space \(\mathcal P(C)\) and to each isomorphism of ribbon corollas \(h\colon C\to D\) a degree-zero linear isomorphism \(\mathcal P(h)\colon\mathcal P(C)\xrightarrow{\sim}\mathcal P(D)\). These assignments satisfy
\[
\mathcal P(\mathrm{id}_C)=\mathrm{id}_{\mathcal P(C)},
\qquad
\mathcal P(k\circ h)=\mathcal P(k)\circ\mathcal P(h)
\]
for all isomorphisms of ribbon corollas \(h\colon C\to D\) and \(k\colon D\to E\).
\end{definition}

Let \(C\) be a ribbon corolla and \(L_C\) a finite set. A \textit{labelling} of \(C\) by \(L_C\) is a bijection \(\ell_C\colon I_C\sqcup O_C\to L_C\). The elements of \(\ell_C(I_C)\) and \(\ell_C(O_C)\) are called \textit{input labels} and \textit{output labels}, respectively. The permutation \(\ell_C\sigma_C\ell_C^{-1}\) induces a cyclic order on \(L_C\).

For \(C\) and \(D\) two labelled ribbon corollas, a \textit{relabelling} \(h\colon C\to D\) is an isomorphism of the underlying ribbon corollas. The induced bijection between their sets of labels is \(\ell_Dh\ell_C^{-1}\colon L_C\to L_D\).

Let \(C\) be a ribbon corolla with \(m\) outputs and let \(O_m=\{o_1,\ldots,o_m\}\) with cyclic order \((o_1,\ldots,o_m)\). Choosing a first output of \(C\) amounts to choosing a cyclic order-preserving bijection \(\ell_O\colon O_C\to O_m\). Write \(u_i=\ell_O^{-1}(o_i)\) and set \(u_{m+1}=u_1\).

For \(1\leq i\leq m\), let \(r_i\) be the number of inputs between \(u_i\) and \(u_{i+1}\) in cyclic order. The sequence
\[
\bigl(\sigma_C(u_i),\ldots,\sigma_C^{r_i}(u_i)\bigr)
\]
is called the \textit{\(i\)-th input block} of \(C\). It is empty if \(r_i=0\).

The tuple \(\mathbf r=(r_1,\ldots,r_m)\in\mathbb Z_{\geq0}^m\) is called the \textit{profile} of \(C\) with respect to the chosen first output. Its \textit{length} is \(m\). 
Write \(i{:}j\) for the position of the \(j\)-th input in the \(i\)-th block and put \(I_{\mathbf r}=\{x_{i{:}j}\mid 1\leq i\leq m,\ 1\leq j\leq r_i\}\). Extend \(\ell_O\) to a labelling \(\ell_C\colon I_C\sqcup O_C\to O_m\sqcup I_{\mathbf r}\) by
\[
\ell_C(\sigma_C^j(u_i))=x_{i{:}j},
\qquad 1\leq i\leq m,\quad 1\leq j\leq r_i.
\]
The resulting labelling is called the \textit{standard labelling} of \(C\) associated with the chosen first output.

For each profile \(\mathbf r=(r_1,\ldots,r_m)\), let \(C_{\mathbf r}\) be the \textit{standard corolla} with input set \(I_{\mathbf r}\), output set \(O_m\) and cyclic order
\[
(o_1,x_{1{:}1},\ldots,x_{1{:}r_1}
 \mid\cdots\mid
 o_m,x_{m{:}1},\ldots,x_{m{:}r_m}).
\]
Here a vertical bar precedes each output label after \(o_1\). 
The standard labelling of \(C\) defines an isomorphism \(\ell_C\colon C\xrightarrow{\sim}C_{\mathbf r}\).

The cyclic group \(C_m=\langle\sigma_m\rangle\) acts on profiles of length \(m\) by \(\sigma_m\cdot\mathbf r=(r_m,r_1,\ldots,r_{m-1})\).

With \(u_m\) as its first output, \(C\) has profile \(\sigma_m\cdot\mathbf r\). Denote the resulting standard labelling by \(\ell'_C\). The isomorphism
\[
\rho_{\mathbf r}\coloneqq\ell'_C\ell_C^{-1}\colon C_{\mathbf r}\xrightarrow{\sim}C_{\sigma_m\cdot\mathbf r}
\]
is given by \(o_i\mapsto o_{\sigma_m(i)}\) and \(x_{i{:}j}\mapsto x_{\sigma_m(i){:}j}\).

\begin{definition}[Ribbon collections in terms of profiles]\label{def:ribbon-collection}
A \textit{ribbon collection} \(\mathcal P\) consists of graded vector spaces \(\mathcal P(m,\mathbf r)\), indexed by \(m\geq1\) and \(\mathbf r\in\mathbb Z_{\geq0}^m\), together with degree-zero linear isomorphisms
\[
\sigma_m\colon\mathcal P(m,\mathbf r)\xrightarrow{\sim}
\mathcal P(m,\sigma_m\cdot\mathbf r),
\]
called \textit{rotations}, such that \(\sigma_m^m=\mathrm{id}_{\mathcal P(m,\mathbf r)}\), where \(\sigma_m^m\) denotes the composite of \(m\) successive rotations starting at \(\mathcal P(m,\mathbf r)\).

An element of \(\mathcal P(m,\mathbf r)\) is called an \textit{operation of profile} \(\mathbf r\).
\end{definition}

Let \(C\) be a ribbon corolla with \(m\) outputs. For each \(u\in O_C\), denote by \(\mathbf r_u\) the profile of \(C\) with first output \(u\) and by \(\ell_{C,u}\colon C\xrightarrow{\sim}C_{\mathbf r_u}\) the corresponding standard labelling. Let \(p_C\colon O_C\to O_C\) be the permutation sending each output to its predecessor in the cyclic order on \(O_C\). Then
\[
\mathbf r_{p_C(u)}=\sigma_m\cdot\mathbf r_u,
\qquad
\ell_{C,p_C(u)}=\rho_{\mathbf r_u}\circ\ell_{C,u}.
\]

\begin{proposition}\label{prop:ribbon-collection-profiles}
Definitions~\ref{def:ribbon-collection-corollas} and~\ref{def:ribbon-collection} give equivalent descriptions of a ribbon collection.

Let \(\mathcal P\) be a ribbon collection in the sense of Definition~\ref{def:ribbon-collection}. For each ribbon corolla \(C\) with \(m\) outputs, set
\[
\widetilde{\mathcal P}(C)=
\left\{
(a_u)_{u\in O_C}\in
\prod_{u\in O_C}\mathcal P(m,\mathbf r_u)
\;\middle|\;
a_{p_C(u)}=\sigma_m a_u
\text{ for all }u\in O_C
\right\}.
\]
For each isomorphism of ribbon corollas \(h\colon C\to D\), define
\[
\widetilde{\mathcal P}(h)\colon
\widetilde{\mathcal P}(C)\longrightarrow
\widetilde{\mathcal P}(D),
\qquad
(a_u)_{u\in O_C}\longmapsto
(a_{h^{-1}(v)})_{v\in O_D}.
\]
These assignments define a ribbon collection in the sense of Definition~\ref{def:ribbon-collection-corollas}. For each \(u\in O_C\), the projection
\[
\operatorname{ev}_u\colon
\widetilde{\mathcal P}(C)\longrightarrow
\mathcal P(m,\mathbf r_u),
\qquad
(a_v)_{v\in O_C}\longmapsto a_u
\]
is a degree-zero linear isomorphism.
\end{proposition}

\begin{proof}
Let \(\mathcal Q\) be a ribbon collection in the sense of Definition~\ref{def:ribbon-collection-corollas}. Set
\[
\mathcal P(m,\mathbf r)=\mathcal Q(C_{\mathbf r}),
\qquad
\sigma_m=\mathcal Q(\rho_{\mathbf r}).
\]
The composite of \(m\) successive rotations of the standard ribbon corollas is the identity on \(C_{\mathbf r}\). Hence \(\sigma_m^m=\mathrm{id}_{\mathcal P(m,\mathbf r)}\) by functoriality.

Conversely, let \(\mathcal P\) be a ribbon collection in the sense of Definition~\ref{def:ribbon-collection}. Each isomorphism of ribbon corollas \(h\colon C\to D\) satisfies \(\mathbf r_{h(u)}=\mathbf r_u\) for \(u\in O_C\) and \(h\circ p_C=p_D\circ h\). Hence reindexing by \(h\) preserves the compatibility conditions and is functorial.

Since \(p_C\) is an \(m\)-cycle and \(\sigma_m^m=\mathrm{id}\), the inverse of \(\operatorname{ev}_u\) is given by
\[
\bigl(\operatorname{ev}_u^{-1}(a)\bigr)_{p_C^k(u)}=\sigma_m^k a,\qquad 0\leq k<m.
\]

For the standard ribbon corolla \(C_{\mathbf r}\), the projection \(\operatorname{ev}_{o_1}\) identifies \(\widetilde{\mathcal P}(C_{\mathbf r})\) with \(\mathcal P(m,\mathbf r)\). Under these identifications, \(\widetilde{\mathcal P}(\rho_{\mathbf r})\) agrees with the original rotation, since
\[
\operatorname{ev}_{o_1}
\bigl(\widetilde{\mathcal P}(\rho_{\mathbf r})(a)\bigr)
=a_{o_m}
=\sigma_m a_{o_1}.
\]

Finally, suppose that \(\mathcal P\) is obtained from \(\mathcal Q\) by restriction to the standard ribbon corollas. Define
\[
\eta_C\colon\mathcal Q(C)\longrightarrow
\widetilde{\mathcal P}(C),
\qquad
x\longmapsto
\bigl(\mathcal Q(\ell_{C,u})(x)\bigr)_{u\in O_C}.
\]
The identity \(\ell_{C,p_C(u)}=\rho_{\mathbf r_u}\circ\ell_{C,u}\) shows that \(\eta_C\) is well defined. For any \(u\in O_C\), \(\eta_C=\operatorname{ev}_u^{-1}\circ\mathcal Q(\ell_{C,u})\), so \(\eta_C\) is an isomorphism. For each isomorphism of ribbon corollas \(h\colon C\to D\), the standard labellings satisfy \(\ell_{D,h(u)}\circ h=\ell_{C,u}\). Hence
\[
\widetilde{\mathcal P}(h)\circ\eta_C
=\eta_D\circ\mathcal Q(h).
\]
Thus the maps \(\eta_C\) form a natural isomorphism between \(\mathcal Q\) and \(\widetilde{\mathcal P}\).
\end{proof}

\subsection{Partial compositions and ribbon dioperads}\label{subsec:partial-compositions}

Let \(T=(I,O,\sigma,\iota)\) be an oriented ribbon tree and let \(e=\{x,y\}\) be an internal edge with \(x\in I\) and \(y\in O\). Since \(T\) is a tree, \(x\) and \(y\) belong to distinct cycles of \(\sigma\). Write these cycles as \((x,A)\) and \((y,B)\), respectively, where \(A\) and \(B\) are sequences of flags.

Let \(\sigma_e\) be the permutation of \((I\sqcup O)\setminus e\) obtained from \(\sigma\) by replacing the cycles \((x,A)\) and \((y,B)\) with the single cycle \((A,B)\) and leaving the other cycles unchanged. The \textit{contraction} of \(e\) is defined by
\[
T/e=
\bigl(
I\setminus\{x\},
O\setminus\{y\},
\sigma_e,
\iota|_{(I\sqcup O)\setminus e}
\bigr).
\]
The contraction merges \(s(e)\) and \(t(e)\) into a single vertex containing all the out-flags of \(t(e)\). Thus \(T/e\) is again an oriented ribbon tree.

Let \(C\) and \(D\) be corollas with disjoint sets of flags, and let \(x\in I_C\) and \(y\in O_D\). Joining \(y\) to \(x\) gives the oriented ribbon tree
\[
T=(I_C\sqcup I_D,\,
O_C\sqcup O_D,\,
\sigma_C\sqcup\sigma_D,\,
(x\,y)),
\]
where \((x\,y)\) is the transposition interchanging \(x\) and \(y\). The \textit{partial composition} of \(C\) and \(D\) at \(x\) and \(y\) is the corolla
\[
C\,{}_x\circ_y D=T/e,
\qquad e=\{x,y\}.
\]
If \(C\) and \(D\) have \(m\) and \(m'\) outputs, respectively, then \(C\,{}_x\circ_y D\) has \(m+m'-1\) outputs.

\begin{definition}\label{def:ribbon-dioperad}
A \textit{ribbon dioperad} is a ribbon collection \(\mathcal P\) equipped with degree-zero linear maps
\[
{}_x\circ_y\colon\mathcal P(C)\otimes\mathcal P(D)
\longrightarrow\mathcal P(C\,{}_x\circ_y D),
\qquad P\otimes Q\longmapsto P\,{}_x\circ_y Q,
\]
called \textit{partial compositions}, or simply \textit{insertions}, for all corollas \(C,D\) with disjoint sets of flags and all \(x\in I_C\), \(y\in O_D\). These maps satisfy the following two conditions.\\
(C')\textit{Cyclic equivariance.} Let \(h\colon C\to C'\) and \(g\colon D\to D'\) be isomorphisms of corollas, where \(C'\) and \(D'\) have disjoint sets of flags. The restriction of \(h\sqcup g\) to the remaining flags induces an isomorphism
\[
\overline{h\sqcup g}\colon C\,{}_x\circ_y D
\longrightarrow C'\,{}_{h(x)}\circ_{g(y)}D'.
\]
For \(P\in\mathcal P(C)\) and \(Q\in\mathcal P(D)\),
\[
\mathcal P(\overline{h\sqcup g})(P\,{}_x\circ_y Q)
=\mathcal P(h)(P)\,{}_{h(x)}\circ_{g(y)}\mathcal P(g)(Q).
\]
(A')\textit{Associativity.} Let \(C,D,E\) be corollas with pairwise disjoint sets of flags, and let \(P\in\mathcal P(C)\), \(Q\in\mathcal P(D)\) and \(R\in\mathcal P(E)\). The partial compositions satisfy the following identities.

\noindent\textup{(A'1)} \textit{Nested partial compositions.} For \(x\in I_C\), \(y\in O_D\), \(u\in I_D\) and \(v\in O_E\),
\[
(P\,{}_x\circ_y Q)\,{}_u\circ_v R
=P\,{}_x\circ_y(Q\,{}_u\circ_v R).
\]

\noindent\textup{(A'2)} \textit{Partial compositions at distinct inputs.} For distinct \(x,u\in I_C\) and \(y\in O_D\), \(v\in O_E\),
\[
(P\,{}_x\circ_y Q)\,{}_u\circ_v R
=(-1)^{|Q||R|}(P\,{}_u\circ_v R)\,{}_x\circ_y Q.
\]

\noindent\textup{(A'3)} \textit{Partial compositions at distinct outputs.} For \(x\in I_C\), \(u\in I_D\) and distinct \(y,v\in O_E\),
\[
P\,{}_x\circ_y(Q\,{}_u\circ_v R)
=(-1)^{|P||Q|}Q\,{}_u\circ_v(P\,{}_x\circ_y R).
\]

In each identity, the cyclic order on the remaining flags is independent of the order of contraction.
\end{definition}

Let \(C\) and \(D\) be corollas with disjoint sets of flags. For \(x\in I_C\) and \(y\in O_D\), set \(S=C\,{}_x\circ_y D\).
Let \(\ell_C\) and \(\ell_D\) be labellings of \(C\) and \(D\) by disjoint finite sets \(L_C\) and \(L_D\), respectively. The \textit{induced labelling} of \(S\) is the restriction of \(\ell_C\sqcup\ell_D\) to the flags of \(S\). Its set of labels is
\[
(L_C\setminus\{\ell_C(x)\})
\sqcup
(L_D\setminus\{\ell_D(y)\}).
\]
Write the cyclic order on \(L_D\) as \((\ell_D(y),F)\), where \(F\) is the sequence of the remaining labels. The cyclic order on the labels of the composite $S$ is obtained from that on \(L_C\) by replacing \(\ell_C(x)\) with \(F\).

For a corolla with \(m\geq1\) outputs, the indices of the outputs and their input blocks are read modulo \(m\), with representatives in \(\{1,\ldots,m\}\).
Choose first outputs of \(C\) and \(D\), and take the first output of \(C\) as the first output of \(S\). Denote the corresponding standard labellings by \(\ell_C,\ell_D,\ell_S\), with primes on the labels of \(D\). If \(\ell_C(x)=x_{i{:}j}\) and \(\ell_D(y)=o'_k\), the cyclic order on \(S\) in the induced labelling is obtained by the substitution
\[
(A,x_{i{:}j},B),\quad(o'_k,F)
\quad\longmapsto\quad(A,F,B),
\]
where \(A\) and \(B\) are sequences of labels and \(A\) begins with \(o_1\). To obtain the standard labelling \(\ell_S\), number the outputs consecutively starting at \(o_1\) and the inputs within each block in cyclic order.

Let \(\mathbf r=(r_1,\ldots,r_m)\) and \(\mathbf r'=(r'_1,\ldots,r'_{m'})\) be the profiles of \(C\) and \(D\), respectively. Denote the profile of \(S\) by \(\mathbf r\,{}_{i{:}j}\circ_k\mathbf r'\). It is obtained from \(\mathbf r\) by replacing \(r_i\) with
\begin{equation}\label{eq:substituted-profile}
\begin{cases}
(r_k'+j-1,r_{k+1}',\ldots,r_{k+m'-2}',
r_{k+m'-1}'+r_i-j),&m'\geq2,\\[3pt]
r_i+r_1'-1,&m'=1.
\end{cases}
\end{equation}
The sequence \(r'_{k+1},\ldots,r'_{k+m'-2}\) is empty when \(m'=2\).

For a ribbon dioperad \(\mathcal P\), transport the partial compositions along the standard labellings to define
\begin{gather}
{}_{i{:}j}\circ_k\colon\mathcal P(m,\mathbf r)\otimes\mathcal P(m',\mathbf r')\longrightarrow\mathcal P(m+m'-1,\mathbf r\,{}_{i{:}j}\circ_k\mathbf r'),\label{eq:partial-substitution}\\
\mathcal P(\ell_C)(P)\,{}_{i{:}j}\circ_k\mathcal P(\ell_D)(Q)=\mathcal P(\ell_S)(P\,{}_x\circ_y Q).\label{eq:partial-substitution-labelling}
\end{gather}
Here \(P\in\mathcal P(C)\) and \(Q\in\mathcal P(D)\). Let \(C',D'\) be corollas with disjoint sets of flags and choose standard labellings \(\ell_{C'},\ell_{D'}\) of profiles \(\mathbf r,\mathbf r'\), respectively. Then \({h=\ell_{C'}^{-1}\ell_C\colon C\to C'}\) and \({g=\ell_{D'}^{-1}\ell_D\colon D\to D'}\) are isomorphisms of corollas. The induced isomorphism \(\overline{h\sqcup g}\) preserves the first output of the composite and hence its standard labelling. By equivariance, the map~\eqref{eq:partial-substitution} depends only on the two profiles and the positions \(i{:}j\) and \(k\).\\
(C)\textit{Cyclic equivariance.} Let \(P\in\mathcal P(m,\mathbf r)\), \(Q\in\mathcal P(m',\mathbf r')\) and \(M=m+m'-1\).
Choosing the output labelled \(o'_{m'}\) as the first output of \(D\) changes the label of \(y\) from \(o'_k\) to \(o'_{k+1}\) and leaves the first output of \(S\) unchanged. Hence
\begin{equation*}\tag{C1}\label{eq:ribbon-C1}
P\,{}_{i{:}j}\circ_{k+1}(\sigma_{m'}\cdot Q)
=P\,{}_{i{:}j}\circ_k Q.
\end{equation*}

Under the labelling of \(S\) induced by the original labellings of \(C\) and \(D\), the output labels occur in the order
\[
(o_1,\ldots,o_i,\,
o'_{k+1},\ldots,o'_{k+m'-1},\,
o_{i+1},\ldots,o_m).
\]
Choosing the output labelled \(o_m\) as the first output of \(C\) makes it the first output of \(S\) as well.
If \(i<m\), \(o_m\) comes last in the order displayed above, so
\begin{equation*}\tag{C2}\label{eq:ribbon-C2}
(\sigma_m\cdot P)\,{}_{(i+1){:}j}\circ_k Q
=\sigma_M\cdot(P\,{}_{i{:}j}\circ_k Q).
\end{equation*}
If \(i=m\), the remaining \(m'-1\) output labels of \(D\) follow \(o_m\), so
\begin{equation*}\tag{C3}\label{eq:ribbon-C3}
(\sigma_m\cdot P)\,{}_{1{:}j}\circ_k Q
=\sigma_M^{m'}\cdot(P\,{}_{m{:}j}\circ_k Q).
\end{equation*}
(A)\textit{Associativity.} Let \(P\in\mathcal P(m,\mathbf r)\), \(Q\in\mathcal P(m',\mathbf r')\) and \(R\in\mathcal P(m'',\mathbf r'')\). Put \(M=m+m'+m''-2\). The labels of the corollas of \(P,Q,R\) are unprimed, primed and double-primed, respectively. 
In terms of the partial compositions~\eqref{eq:partial-substitution}, the second associativity  identity (A'2) in Definition~\ref{def:ribbon-dioperad} splits into two cases, according as the two inputs belong to distinct input blocks or to the same block. 
The three associativity identities thus take the following four forms.

\begin{figure}[htbp]
\ExplSyntaxOn
\int_new:N \l__rib_r_int
\int_new:N \l__rib_y_int
\int_new:N \l__rib_b_int
% Keep the affine key on [6,249]. Outside it, approach 0 and 255 smoothly.
\cs_set:Npn \__rib_channel:n #1
  {
    \fp_eval:n { round(
      \fp_compare:nTF { (#1) < 6 }
        { 36 / (12-(#1)) }
        { \fp_compare:nTF { (#1) > 249 } { 255-36/((#1)-243) } { (#1) } }
    ,0) }
  }
\cs_set_protected:Npn \ribbonblock #1#2
  {
    \tl_set:ce { l__rib_#1_tl } {#2}
    \tl_set_eq:Nc \l_tmpa_tl { l__rib_#1_tl }
    \regex_count:nVN { r } \l_tmpa_tl \l__rib_r_int
    \regex_count:nVN { y } \l_tmpa_tl \l__rib_y_int
    \regex_count:nVN { b } \l_tmpa_tl \l__rib_b_int
    \use:e { \exp_not:N \definecolor {#1}{RGB}
      {
        \__rib_channel:n {209+10*\l__rib_r_int-21*\l__rib_y_int-150*\l__rib_b_int},
        \__rib_channel:n {132-26*\l__rib_r_int+42*\l__rib_y_int-7*\l__rib_b_int},
        \__rib_channel:n {34+6*\l__rib_r_int-19*\l__rib_y_int+144*\l__rib_b_int}
      } }
  }
\ExplSyntaxOff
% Initial corollas, in cyclic order from their marked output.
% (1,3) and (2,1)
\ribbonblock{blockgreen}{{0}{yb}}
\ribbonblock{blockred}{{r}{r}{r}{r}}
\ribbonblock{blockblue}{{0}{0}{b}}
\ribbonblock{blockyellow}{{0}{y}}
% (1,1,1)
\ribbonblock{diagthreefirst}{{0}{rryb}}
\ribbonblock{diagthreesecond}{{0}{rryb}}
\ribbonblock{diagthreeend}{{0}{rrry}}
\newcommand{\pinfirstoutput}[1]{%
  \node[circle,fill=black,draw=white,line width=.45pt,inner sep=0pt,
    outer sep=0pt,minimum size=4.7pt] at (#1) {};}
% Only the ends of the internal edges and selected free legs are labelled.
\newcommand{\blockarc}[4]{%
  \draw[line width=1.3pt,#1] (#2:#4) arc[start angle=#2,end angle=#3,radius=#4cm];}
\newcommand{\twooutputs}[5]{%
  \node at (0,0) {\(#1\)};
  \blockarc{#2}{#4}{#5}{.45}
  \blockarc{#3}{#5}{#4+360}{.45}}
\newcommand{\freeinputs}[1]{%
  \foreach \a in {#1}{\draw[<-] (\a:.45) -- (\a:.81);}}
\newcommand{\freeoutputs}[1]{%
  \foreach \a in {#1}{\draw[->] (\a:.45) -- (\a:.81);}}
\newcommand{\outervertex}{%
  \twooutputs{P}{blockgreen}{blockred}{30}{150}
  \freeinputs{90,210,330}\freeoutputs{150}
  \draw[->] (30:.45) -- (30:.81) node[above right] {\(o_1\)};
  \pinfirstoutput{30:.45}
  \coordinate (Pin) at (270:.45);}
\newcommand{\innervertex}{%
  \node at (0,0) {\(R\)};
  \blockarc{diagthreefirst}{90}{210}{.45}
  \blockarc{diagthreesecond}{210}{330}{.45}
  \blockarc{diagthreeend}{330}{450}{.45}
  \freeinputs{150,270,30}\freeoutputs{210,330}
  \coordinate (Rout) at (90:.45);}
\newcommand{\twoIncomingEdges}[2]{%
  \begin{scope}[shift={(-.95,0)}]
    \twooutputs{Q}{blockblue}{blockyellow}{90}{306}
    \freeinputs{162,234,18}\freeoutputs{306}
    \coordinate (Qout) at (90:.45);
  \end{scope}
  \begin{scope}[shift={(.95,0)}]
    \innervertex
  \end{scope}
  \draw[->] (Qout) .. controls (-.95,.97) and (-.95,1.68) .. (Pleft)
    node[pos=.21,left=2pt] {\(o'_1\)} node[pos=.76,left=3pt] {\(x_{#1}\)};
  \draw[->] (Rout) .. controls (.95,.97) and (.95,1.68) .. (Pright)
    node[pos=.21,right=2pt] {\(o''_1\)} node[pos=.76,right=3pt] {\(x_{#2}\)};
  \pinfirstoutput{Qout} \pinfirstoutput{Rout}}

\centering
\resizebox{\linewidth}{!}{%
\begin{tikzpicture}[>=stealth,semithick,every node/.style={font=\small,inner sep=1.5pt}]
  % (A1): the first output of R goes to Q, and the first of Q to P.
  \begin{scope}[shift={(0,3.10)}]
    \outervertex
  \end{scope}
  \begin{scope}[shift={(0,1.55)}]
    \twooutputs{Q}{blockblue}{blockyellow}{90}{339}
    \freeinputs{174,32}\freeoutputs{339}
    \coordinate (Qout) at (90:.45);
    \coordinate (Qin) at (270:.45);
  \end{scope}
  \begin{scope}
    \innervertex
  \end{scope}
  \draw[->] (Qout) -- (Pin)
    node[midway,left=2pt] {\(o'_1\)} node[midway,right=2pt] {\(x_{2{:}2}\)};
  \draw[->] (Rout) -- (Qin)
    node[midway,left=2pt] {\(o''_1\)} node[midway,right=2pt] {\(x'_{1{:}2}\)};
  \pinfirstoutput{Qout} \pinfirstoutput{Rout}
  \node at (0,-1.18) {\eqref{eq:ribbon-A1}};

  % (A2a): the receiving inputs are separated by the second output.
  \begin{scope}[shift={(3.26,.28)}]
    \begin{scope}[shift={(0,2.28)}]
      \twooutputs{P}{blockgreen}{blockred}{150}{270}
      \draw[->] (150:.45) -- (150:.81) node[above left] {\(o_1\)};
      \draw[->] (270:.45) -- (270:.81) node[below] {\(o_2\)};
      \freeinputs{30,90}
      \pinfirstoutput{150:.45}
      \coordinate (Pleft) at (210:.45);
      \coordinate (Pright) at (330:.45);
    \end{scope}
    \twoIncomingEdges{1{:}1}{2{:}1}
    \node at (0,-1.46) {\eqref{eq:ribbon-A2a}};
  \end{scope}

  % (A2b): both inputs lie on the second arc, on either side of x_{2{:}2}.
  \begin{scope}[shift={(7.20,.28)}]
    \begin{scope}[shift={(0,2.28)}]
      \twooutputs{P}{blockgreen}{blockred}{30}{150}
      \draw[->] (30:.45) -- (30:.81) node[above right] {\(o_1\)};
      \freeinputs{90}
      \draw[->] (150:.45) -- (150:.81) node[above left] {\(o_2\)};
      \draw[<-] (270:.45) -- (270:.81) node[below] {\(x_{2{:}2}\)};
      \pinfirstoutput{30:.45}
      \coordinate (Pleft) at (210:.45);
      \coordinate (Pright) at (330:.45);
    \end{scope}
    \twoIncomingEdges{2{:}1}{2{:}3}
    \node at (0,-1.46) {\eqref{eq:ribbon-A2b}};
  \end{scope}

  % (A3): the first and third outputs of R go to Q and P, respectively.
  \begin{scope}[shift={(11.45,.28)}]
    \begin{scope}[shift={(-1.06,2.28)}]
      \twooutputs{Q}{blockblue}{blockyellow}{5}{195}
      \freeinputs{65,130}\freeoutputs{195}
      \draw[->] (5:.45) -- (5:.81) node[above right] {\(o'_1\)};
      \pinfirstoutput{5:.45}
      \coordinate (Qin) at (270:.45);
    \end{scope}
    \begin{scope}[shift={(1.06,2.28)}]
      \outervertex
    \end{scope}
    \node at (0,0) {\(R\)};
    \blockarc{diagthreefirst}{130}{270}{.45}
    \blockarc{diagthreesecond}{270}{410}{.45}
    \blockarc{diagthreeend}{50}{130}{.45}
    \freeinputs{200,320,90}\freeoutputs{270}
    \draw[->] (130:.45) .. controls (-.90,.76) and (-1.06,1.13) .. (Qin)
      node[pos=.21,left=4.5pt] {\(o''_1\)} node[pos=.76,left=2.5pt] {\(x'_{2{:}1}\)};
    \draw[->] (50:.45) .. controls (.90,.76) and (1.06,1.13) .. (Pin)
      node[pos=.21,right=4.5pt] {\(o''_3\)} node[pos=.76,right=2.5pt] {\(x_{2{:}2}\)};
    \pinfirstoutput{130:.45}
    \node at (0,-1.46) {\eqref{eq:ribbon-A3}};
  \end{scope}
\end{tikzpicture}%
}
\caption{Associativity of partial compositions. The profiles of \(P,Q,R\) are \((1,3)\), \((2,1)\) and \((1,1,1)\), respectively. Read each corolla counterclockwise from the first output, marked by a black dot. The colored arcs indicate the input blocks. The TikZ code was prepared with the assistance of Codex (OpenAI).}
\label{fig:associativity}
\end{figure}
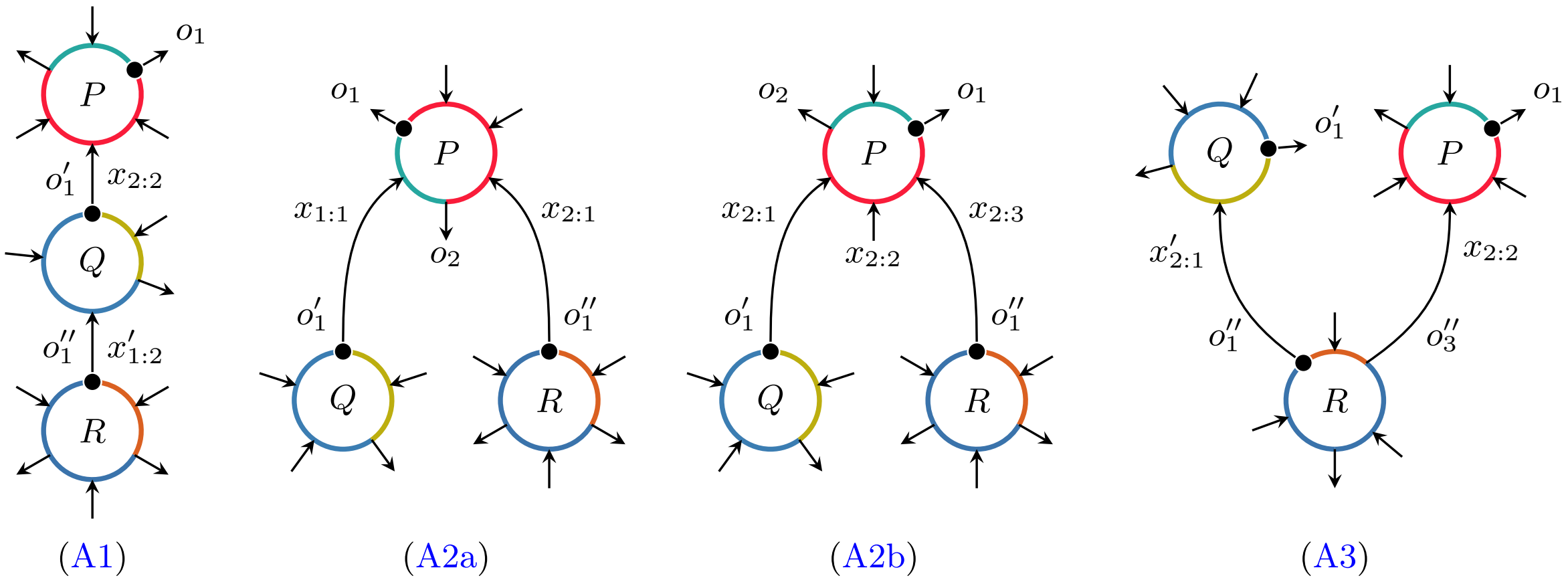

\noindent\textup{(A1)} \textit{Nested partial compositions.} Let \(1\leq i\leq m\), \(1\leq k\leq m'\), \(1\leq j_1\leq r_i\) and \(1\leq j_2\leq r'_k\). Join \(o'_1\) to \(x_{i{:}j_1}\) and \(o''_1\) to \(x'_{k{:}j_2}\) (Figure~\ref{fig:associativity}).
In \(P\,{}_{i{:}j_1}\circ_1 Q\), the input labelled \(x'_{k{:}j_2}\) belongs to the \((i+k-1)\)-st block. If \(k=1\), the first \(j_1-1\) inputs of the \(i\)-th block of \(P\) precede the first input block of \(Q\), so that \(x'_{1{:}j_2}\) occupies position \(i{:}(j_1+j_2-1)\). If \(k>1\), then \(x'_{k{:}j_2}\) is still the \(j_2\)-th input following \(o'_k\).
Contracting the two edges in either order gives
\begin{equation*}\tag{A1}\label{eq:ribbon-A1}
(P\,{}_{i{:}j_1}\circ_1 Q)\,{}_{(i+k-1){:}(j_2+\delta_{k1}(j_1-1))}\circ_1 R
=P\,{}_{i{:}j_1}\circ_1(Q\,{}_{k{:}j_2}\circ_1 R),
\end{equation*}
where \(\delta_{k1}\) denotes the Kronecker delta.

\noindent\textup{(A2a)} \textit{Partial compositions into distinct input blocks.} Let \(1\leq i<k\leq m\), \(1\leq j_1\leq r_i\) and \(1\leq j_2\leq r_k\). Join \(o'_1\) to \(x_{i{:}j_1}\) and \(o''_1\) to \(x_{k{:}j_2}\) (Figure~\ref{fig:associativity}).
In \(P\,{}_{i{:}j_1}\circ_1 Q\), the \(m'-1\) remaining outputs of \(Q\) occur between \(o_i\) and \(o_k\). Thus \(x_{k{:}j_2}\) occupies position \((k+m'-1){:}j_2\). In \(P\,{}_{k{:}j_2}\circ_1 R\), the \(i\)-th input block of \(P\) is unchanged.
The two orders of contraction differ by the interchange of \(Q\) and \(R\). Hence
\begin{equation*}\tag{A2a}\label{eq:ribbon-A2a}
(P\,{}_{i{:}j_1}\circ_1 Q)\,{}_{(k+m'-1){:}j_2}\circ_1 R
=(-1)^{|Q||R|}(P\,{}_{k{:}j_2}\circ_1 R)\,{}_{i{:}j_1}\circ_1 Q.
\end{equation*}

\noindent\textup{(A2b)} \textit{Partial compositions into the same input block.} Let \(1\leq j_1<j_2\leq r_m\). Join \(o'_1\) to \(x_{m{:}j_1}\) and \(o''_1\) to \(x_{m{:}j_2}\) (Figure~\ref{fig:associativity}).
In \(P\,{}_{m{:}j_1}\circ_1 Q\), let \(j_2'\) be the position of \(x_{m{:}j_2}\) in the last input block.

If \(m'\geq2\), the \(r'_{m'}\) inputs of the last block of \(Q\) and the \(j_2-j_1-1\) inputs of \(P\) between \(x_{m{:}j_1}\) and \(x_{m{:}j_2}\) precede \(x_{m{:}j_2}\) in this block. Thus \(j_2'=j_2-j_1+r'_{m'}\). If \(m'=1\), the single input block of \(Q\) replaces \(x_{m{:}j_1}\) in the last block of \(P\), so that \(j_2'=j_2+r'_1-1\).

In \(P\,{}_{m{:}j_2}\circ_1 R\), the input \(x_{m{:}j_1}\) still occupies position \(m{:}j_1\). Hence
\begin{equation*}\tag{A2b}\label{eq:ribbon-A2b}
(P\,{}_{m{:}j_1}\circ_1 Q)\,{}_{(m+m'-1){:}j_2'}\circ_1 R
=(-1)^{|Q||R|}(P\,{}_{m{:}j_2}\circ_1 R)\,{}_{m{:}j_1}\circ_1 Q.
\end{equation*}

\noindent\textup{(A3)} \textit{Partial compositions at distinct outputs.} Let \(1\leq j_1\leq r_m\), \(1\leq j_2\leq r'_{m'}\) and \(2\leq j\leq m''\). Join \(o''_1\) to \(x'_{m'{:}j_2}\) and \(o''_j\) to \(x_{m{:}j_1}\) (Figure~\ref{fig:associativity}).
In \(Q\,{}_{m'{:}j_2}\circ_1 R\), the output \(o''_j\) occupies position \(m'+j-1\). In \(P\,{}_{m{:}j_1}\circ_j R\), the output \(o''_1\) occupies position \(m+m''-j+1\).

After contraction of the remaining edge, the two composites have first outputs \(o_1\) and \(o'_1\), respectively. In the second composite, the last \(m+m''-j\) outputs are
\[
o_1,\ldots,o_m,o''_{j+1},\ldots,o''_{m''}.
\]
The rotation \(\sigma_M^{m+m''-j}\) therefore restores the output order of the first composite.
The interchange of \(P\) and \(Q\) contributes the sign \((-1)^{|P||Q|}\). Hence
\begin{equation*}\tag{A3}\label{eq:ribbon-A3}
P\,{}_{m{:}j_1}\circ_{m'+j-1}(Q\,{}_{m'{:}j_2}\circ_1 R)
=(-1)^{|P||Q|}\sigma_M^{m+m''-j}\cdot
\bigl(Q\,{}_{m'{:}j_2}\circ_{m+m''-j+1}(P\,{}_{m{:}j_1}\circ_j R)\bigr).
\end{equation*}

\begin{definition}[Ribbon dioperads in terms of profiles]\label{def:ribbon-dioperad-profiles}
A \textit{ribbon dioperad} is a ribbon collection \(\mathcal P\) in the sense of Definition~\ref{def:ribbon-collection} equipped with degree-zero partial compositions of the form~\eqref{eq:partial-substitution} satisfying the cyclic equivariance identities~\eqref{eq:ribbon-C1}--\eqref{eq:ribbon-C3} and the associativity identities~\eqref{eq:ribbon-A1}--\eqref{eq:ribbon-A3}.
\end{definition}

\begin{proposition}\label{prop:ribbon-dioperad-profiles}
Under the correspondence of Proposition~\ref{prop:ribbon-collection-profiles}, Definitions~\ref{def:ribbon-dioperad} and~\ref{def:ribbon-dioperad-profiles} give equivalent descriptions of a ribbon dioperad.
\end{proposition}

\begin{proof}
One direction follows from the preceding discussion. Conversely, let \(\mathcal P\) be a ribbon dioperad in the sense of Definition~\ref{def:ribbon-dioperad-profiles} and let \(\widetilde{\mathcal P}\) be the ribbon collection of Proposition~\ref{prop:ribbon-collection-profiles}. Choose first outputs \(u\) of \(C\) and \(v\) of \(D\), and take \(u\) as the first output of \(S=C\,{}_x\circ_y D\).

For \(P\in\widetilde{\mathcal P}(C)\) and \(Q\in\widetilde{\mathcal P}(D)\), define \(P\,{}_x\circ_y Q\in\widetilde{\mathcal P}(S)\) by
\[
\operatorname{ev}_u(P\,{}_x\circ_y Q)
=\operatorname{ev}_u(P)\,{}_{i{:}j}\circ_k\operatorname{ev}_v(Q),
\]
where \(x\) and \(y\) have labels \(x_{i{:}j}\) and \(o'_k\), respectively. This determines \(P\,{}_x\circ_y Q\) uniquely by Proposition~\ref{prop:ribbon-collection-profiles}.

By~\eqref{eq:ribbon-C1}, the right-hand side is independent of the choice of \(v\). Changing the first output \(u\) rotates both sides by the same power of \(\sigma_{m+m'-1}\), by~\eqref{eq:ribbon-C2} and~\eqref{eq:ribbon-C3}. Equivariance follows by transporting the standard labellings along isomorphisms of corollas.

In the first two associativity identities of Definition~\ref{def:ribbon-dioperad}, \eqref{eq:ribbon-C1} allows us to label the inserted outputs of \(D\) and \(E\) by \(o'_1\) and \(o''_1\), respectively. The first identity then takes the form~\eqref{eq:ribbon-A1}. For the second, we may interchange \(Q\) and \(R\) so that \(i<k\) if the inputs lie in distinct blocks and \(j_1<j_2\) if they lie in the same block. In the former case we obtain~\eqref{eq:ribbon-A2a}.

If both inputs lie in the \(i\)-th block of \(P\), the rotation \(\sigma_m^{m-i}\) moves that block to the last position. By the equivariance identity~\eqref{eq:ribbon-C2}, both composites then rotate by \(\sigma_{m+m'+m''-2}^{m-i}\). Thus the identity~\eqref{eq:ribbon-A2b} applies to any input block.

To apply~\eqref{eq:ribbon-A3}, we may assume by~\eqref{eq:ribbon-C2} and~\eqref{eq:ribbon-C3} that the chosen inputs of \(P\) and \(Q\) lie in their respective last input blocks. By~\eqref{eq:ribbon-C1}, we may also take \(o''_1\) to be the output of \(R\) inserted into \(Q\). The rotation on the right-hand side of~\eqref{eq:ribbon-A3} brings \(o_1\) to the first position, so that both composites have the same standard labelling.
\end{proof}

\begin{remark}\label{rem:yeung-definition}
Yeung \cite[\S3]{Yeung22b} defines a ribbon dioperad in a symmetric monoidal category \(\mathcal C\) as a strong symmetric monoidal functor \(\mathcal P\colon\mathcal G_6\to\mathcal C\), where \(\mathcal G_6\) is the category of oriented ribbon multi-corollas and forest contractions.

He also outlines a combinatorial definition in terms of profiles and partial compositions~\cite[Remark~3.28]{Yeung22b}. For operations with at least one output, his rotation of profiles is \(\sigma_m^{-1}\) in our notation. The identities~\eqref{eq:ribbon-C1}--\eqref{eq:ribbon-C3} and~\eqref{eq:ribbon-A1}--\eqref{eq:ribbon-A3} express, in terms of profiles, the naturality and associativity conditions of \cite[Proposition~3.16]{Yeung22b}, respectively.
\end{remark}

Let \(\mathcal P\) be a ribbon dioperad. The components \(\mathcal P(1,(r))\), \(r\geq0\), form a nonsymmetric operad under the partial compositions \({}_{1{:}j}\circ_1\). Its associativity identities are~\eqref{eq:ribbon-A1} and~\eqref{eq:ribbon-A2b} with \(m=m'=m''=1\). This operad need not be unital.

A \textit{unit} of \(\mathcal P\) is an element \(\mathbf 1\in\mathcal P(1,(1))^0\) such that for every \(P\in\mathcal P(m,\mathbf r)\),
\[
P\,{}_{m{:}j}\circ_1\mathbf 1=P\quad(1\leq j\leq r_m),
\qquad
\mathbf 1\,{}_{1{:}1}\circ_1 P=P.
\]
A ribbon dioperad admitting a unit is called \textit{unital}.

For \(1\leq i\leq m\), the rotation \(\sigma_m^{m-i}\) moves the \(i\)-th input block of \(P\) to the last position. Hence, by the first unit identity and~\eqref{eq:ribbon-C2},
\[
P\,{}_{i{:}j}\circ_1\mathbf 1=P\qquad(1\leq j\leq r_i).
\]
Similarly, by~\eqref{eq:ribbon-C1} and the second unit identity,
\[
\mathbf 1\,{}_{1{:}1}\circ_k P
=\mathbf 1\,{}_{1{:}1}\circ_1(\sigma_m^{1-k}\cdot P)
=\sigma_m^{1-k}\cdot P
\qquad(1\leq k\leq m).
\]

\subsection{Basic partial compositions}\label{subsec:basic-substitutions}

The \textit{basic partial compositions} of a ribbon dioperad are the maps in~\eqref{eq:partial-substitution} with \(i=m\) and \(k=1\). By~\eqref{eq:ribbon-C1} and~\eqref{eq:ribbon-C2}, they determine all the other partial compositions.

Conversely, let \(\mathcal P\) be a ribbon collection. For each pair of profiles \(\mathbf r=(r_1,\ldots,r_m)\) and \(\mathbf r'=(r'_1,\ldots,r'_{m'})\), fix degree-zero linear maps
\[
{}_{m{:}j}\circ_1\colon
\mathcal P(m,\mathbf r)\otimes\mathcal P(m',\mathbf r')
\longrightarrow
\mathcal P(m+m'-1,\mathbf r\,{}_{m{:}j}\circ_1\mathbf r'),
\qquad 1\leq j\leq r_m.
\]
Let \(P\in\mathcal P(m,\mathbf r)\) and \(Q\in\mathcal P(m',\mathbf r')\), and put \(M=m+m'-1\). For \(1\leq i\leq m\), \(1\leq j\leq r_i\) and \(1\leq k\leq m'\), define the partial compositions by
\begin{equation}\label{eq:recover-substitution}
P\,{}_{i{:}j}\circ_k Q
\coloneqq
\sigma_M^{i-m}\cdot
\bigl(
(\sigma_m^{m-i}\cdot P)
\,{}_{m{:}j}\circ_1
(\sigma_{m'}^{1-k}\cdot Q)
\bigr).
\end{equation}

\begin{remark}[Cyclic relabelling]\label{rem:change-first-output}
By Proposition~\ref{prop:ribbon-collection-profiles}, replacing \(P\) by \(\sigma_m^k\cdot P\) amounts to the cyclic relabelling \(o_s\mapsto o_{s+k}\) and \(x_{s{:}t}\mapsto x_{s+k{:}t}\). For \(P\,{}_{i{:}j}\circ_{k'}Q\), the rotations \(\sigma_m^{m-i}\) and \(\sigma_{m'}^{1-k'}\) in~\eqref{eq:recover-substitution} send \(x_{i{:}j}\) to \(x_{m{:}j}\) and \(o'_{k'}\) to \(o'_1\), respectively. In particular, the position \(j\) of the chosen input within its block is unchanged.
\end{remark}

\begin{proposition}\label{prop:basic-substitutions}
Formula~\eqref{eq:recover-substitution} defines the unique extension of the basic partial compositions to a family of maps of the form~\eqref{eq:partial-substitution} satisfying the cyclic equivariance identities~\eqref{eq:ribbon-C1}--\eqref{eq:ribbon-C3}.

These maps define a ribbon dioperad structure on \(\mathcal P\) if and only if they satisfy the associativity identities~\eqref{eq:ribbon-A1}--\eqref{eq:ribbon-A3}.
\end{proposition}

\begin{proof}
In any extension satisfying~\eqref{eq:ribbon-C1}--\eqref{eq:ribbon-C3}, repeated application of~\eqref{eq:ribbon-C1} and~\eqref{eq:ribbon-C2} yields~\eqref{eq:recover-substitution}. This proves uniqueness.

For existence, observe first that~\eqref{eq:recover-substitution} agrees with the basic partial compositions when \(i=m\) and \(k=1\). By~\eqref{eq:substituted-profile}, the basic partial composition on the right-hand side of~\eqref{eq:recover-substitution} has profile \(\sigma_M^{m-i}\cdot(\mathbf r\,{}_{i{:}j}\circ_k\mathbf r')\). Hence \(P\,{}_{i{:}j}\circ_k Q\) has profile \(\mathbf r\,{}_{i{:}j}\circ_k\mathbf r'\).

Identities~\eqref{eq:ribbon-C1} and~\eqref{eq:ribbon-C2} follow directly from~\eqref{eq:recover-substitution}, using \(\sigma_{m'}^{1-m'}=\sigma_{m'}\) when \(k=m'\). For~\eqref{eq:ribbon-C3}, we have
\[
(\sigma_m\cdot P)\,{}_{1{:}j}\circ_k Q
=\sigma_M^{1-m}\cdot
\bigl(P\,{}_{m{:}j}\circ_1
(\sigma_{m'}^{1-k}\cdot Q)\bigr)
=\sigma_M^{m'}\cdot(P\,{}_{m{:}j}\circ_k Q),
\]
where \(\sigma_m^m=\mathrm{id}\) and \(\sigma_M^{1-m}=\sigma_M^{m'}\) by Definition~\ref{def:ribbon-collection} and \(1-m=m'-M\).

By Definition~\ref{def:ribbon-dioperad-profiles}, the partial compositions~\eqref{eq:recover-substitution} therefore define a ribbon dioperad structure if and only if they satisfy~\eqref{eq:ribbon-A1}--\eqref{eq:ribbon-A3}.
\end{proof}

\begin{lemma}\label{lem:associativity-reduction}
In verifying the associativity identities~\eqref{eq:ribbon-A1} and~\eqref{eq:ribbon-A2a} for the partial compositions~\eqref{eq:recover-substitution}, it suffices to take \(i=m\) and \(k=m\), respectively.
\end{lemma}

\begin{proof}
In~\eqref{eq:ribbon-A1}, rotating \(P\) by \(m-i\) places the chosen input in its last block. By~\eqref{eq:ribbon-C2}, both composites are then rotated by \(m-i\).

In~\eqref{eq:ribbon-A2a}, rotating \(P\) by \(m-k\) moves the two inputs to \((i+m-k){:}j_1\) and \(m{:}j_2\), respectively. Again by~\eqref{eq:ribbon-C2}, both composites are rotated by \(m-k\). In either case the rotation is invertible.
\end{proof}

\begin{example}[The endomorphism ribbon dioperad]\label{ex:endomorphism-ribbon-dioperad}
Let \(V\) be a graded vector space. For a profile \(\mathbf r=(r_1,\ldots,r_m)\), write \(V^{\otimes\mathbf r}=V^{\otimes r_1}\otimes\cdots\otimes V^{\otimes r_m}\). The \textit{endomorphism ribbon dioperad} of \(V\) \cite[Example~3.23]{Yeung22b} has components
\[
\operatorname{End}^{\mathrm{rd}}_V(m,\mathbf r)
=\operatorname{Hom}_{\mathbb C}(V^{\otimes\mathbf r},V^{\otimes m}).
\]
The rotation is given by \(\sigma_m\cdot P=\sigma_m P\sigma_m^{-1}\), where \(\sigma_m^{-1}\colon V^{\otimes(\sigma_m\cdot\mathbf r)}\to V^{\otimes\mathbf r}\) moves the first input block to the end and \(\sigma_m\colon V^{\otimes m}\to V^{\otimes m}\) moves the last output to the front.
Let \(P\in\operatorname{End}^{\mathrm{rd}}_V(m,\mathbf r)\), \(Q\in\operatorname{End}^{\mathrm{rd}}_V(m',\mathbf r')\) and \(1\leq j\leq r_m\). Write \(V^{\otimes\mathbf r}=U\otimes V\otimes W\), where the displayed copy of \(V\) corresponds to the input \(x_{m{:}j}\). For \(\mathbf u\in U\), \(\mathbf v\in V^{\otimes\mathbf r'}\) and \(\mathbf w\in W\), write \(Q(\mathbf v)=\sum q_1^v\otimes q^v_{[2,m']}\) with \(q_1^v\in V\) and \(q^v_{[2,m']}\in V^{\otimes(m'-1)}\). Define the basic partial composition by
\[
(P\,{}_{m{:}j}\circ_1 Q)(\mathbf u,\mathbf v,\mathbf w)
=\sum(-1)^{|Q||\mathbf u|+|q^v_{[2,m']}||\mathbf w|}
P(\mathbf u,q_1^v,\mathbf w)\otimes q^v_{[2,m']}.
\]
The first sign comes from moving \(Q\) past \(\mathbf u\), and the second from moving \(\mathbf w\) past the remaining \(m'-1\) outputs of \(Q\). Formula~\eqref{eq:recover-substitution} determines the other partial compositions.
The identities~\eqref{eq:ribbon-A1}--\eqref{eq:ribbon-A3} follow from associativity of composition and the Koszul sign rule, with the rotation in~\eqref{eq:ribbon-A3} accounting for the change of first output. By Proposition~\ref{prop:basic-substitutions}, these partial compositions define a ribbon dioperad. Its unit is \(\mathrm{id}_V\).
\end{example}

\subsection{The Lie bracket on cyclic invariants}\label{subsec:cyclic-operations}

Kaufmann, Ward and Z\'u\~niga \cite{KWZ15} associate a Lie bracket to a dioperad by summing over all partial compositions. For ribbon dioperads, we describe Yeung's construction \cite[\S4]{Yeung22b} in terms of profiles.

Let \(\mathcal P\) be a ribbon dioperad. For \(m\geq1\) and \(n\geq0\), set
\[
\mathcal P(m,n)
=\bigoplus_{|\mathbf r|=n}\mathcal P(m,\mathbf r),
\qquad |\mathbf r|=r_1+\cdots+r_m
\quad(\mathbf r\in\mathbb Z_{\geq0}^m).
\]
Only finitely many profiles \(\mathbf r\) of length \(m\) satisfy \(|\mathbf r|=n\). Since \(|\sigma_m\cdot\mathbf r|=|\mathbf r|\), the rotations in Definition~\ref{def:ribbon-collection} induce an action of \(C_m\) on \(\mathcal P(m,n)\).

For a graded \(C_m\)-module \(W\), write \(W^{C_m}\) for its invariants and \(W_{C_m}\) for its coinvariants. Denote the class of \(w\in W\) by \([w]\). The \textit{norm map}
\begin{equation}\label{eq:norm}
\operatorname{Nm}\colon W_{C_m}\xrightarrow{\sim} W^{C_m},
\qquad [w]\longmapsto\sum_{k=0}^{m-1}\sigma_m^k\cdot w
\end{equation}
is an isomorphism with inverse \(w\mapsto m^{-1}[w]\).

The \textit{total space} of \(\mathcal P\) is the graded vector space
\[
\operatorname{Tot}(\mathcal P)
\coloneqq\prod_{m\geq1,\ n\geq0}\mathcal P(m,n)^{C_m}.
\]
Here and below, products of graded vector spaces are taken degreewise.

The product of the norm maps~\eqref{eq:norm} is an isomorphism
\[
\operatorname{Nm}\colon
\prod_{m\geq1,\ n\geq0}\mathcal P(m,n)_{C_m}
\xrightarrow{\sim}
\operatorname{Tot}(\mathcal P).
\]

For \(P\in\mathcal P(m,\mathbf r)\) and \(Q\in\mathcal P(m',\mathbf r')\), set
\begin{equation}\label{eq:coinvariant-product}
[P]\circ[Q]
\coloneqq
\sum_{i=1}^m\sum_{j=1}^{r_i}\sum_{k=1}^{m'}
[P\,{}_{i{:}j}\circ_k Q].
\end{equation}
By~\eqref{eq:ribbon-C1}, replacing \(Q\) by \(\sigma_{m'}\cdot Q\) cyclically permutes the summands in the sum over \(k\). By~\eqref{eq:ribbon-C2} and~\eqref{eq:ribbon-C3}, replacing \(P\) by \(\sigma_m\cdot P\) cyclically permutes the input blocks and rotates the composites. These rotations act trivially on coinvariants. Thus~\eqref{eq:coinvariant-product} depends only on the classes of \(P\) and \(Q\).

For \(n\geq1\) and \(n'\geq0\), \eqref{eq:coinvariant-product} extends by linearity to a degree-zero map
\[
\circ\colon
\mathcal P(m,n)_{C_m}\otimes\mathcal P(m',n')_{C_{m'}}
\longrightarrow
\mathcal P(m+m'-1,n+n'-1)_{C_{m+m'-1}}.
\]
For \(n=0\), the sum is empty.

For \(x=(x^{m;n})\) and \(y=(y^{m';n'})\) in \(\prod_{m\geq1,\ n\geq0}\mathcal P(m,n)_{C_m}\), define
\begin{equation}\label{eq:componentwise-product}
(x\circ y)^{M;N}
\coloneqq
\sum x^{m;n}\circ y^{m';n'},
\end{equation}
where the sum runs over all \(m,m',n\geq1\) and \(n'\geq0\) satisfying \(m+m'=M+1\) and \(n+n'=N+1\). For each \(M\geq1\) and \(N\geq0\), the sum \eqref{eq:componentwise-product} is finite.

On \(\operatorname{Tot}(\mathcal P)\), define the product \(\circ\) by
\begin{equation}\label{eq:tot-product}
\operatorname{Nm}(x)\circ\operatorname{Nm}(y)
\coloneqq\operatorname{Nm}(x\circ y).
\end{equation}
Since the norm map preserves the numbers of inputs and outputs, the formula~\eqref{eq:componentwise-product} holds for this product as well.

A degree-zero bilinear product \(\circ\) on a graded vector space \(L\) is \textit{graded Lie-admissible} if its graded commutator \([x,y]\coloneqq x\circ y-(-1)^{|x||y|}y\circ x\) is a graded Lie bracket on \(L\).

\begin{lemma}[{\cite[Lemma~4.2]{Yeung22b}}]\label{lem:graded-lie-admissibility-criterion}
Let \(L\) be a graded vector space equipped with a degree-zero bilinear product \(\circ\). Suppose that there exist degree-zero trilinear maps \(A,B\colon L^{\otimes 3}\to L\) such that, for homogeneous \(x,y,z\in L\),
\begin{gather*}
(x\circ y)\circ z-x\circ(y\circ z)=A(x,y,z)-B(x,y,z),\\
A(x,y,z)=(-1)^{|y||z|}A(x,z,y),\qquad
B(x,y,z)=(-1)^{|x||y|}B(y,x,z).
\end{gather*}
Then \(\circ\) is graded Lie-admissible.
\end{lemma}

\begin{proof}
For homogeneous \(x,y,z\in L\), expanding the graded commutators and using the graded symmetry of \(B\) in its first two arguments, we obtain, after cyclic reindexing,
\[
\sum_{\mathrm{cyc}}(-1)^{|x||z|}[[x,y],z]=\sum_{\mathrm{cyc}}(-1)^{|x||z|}\bigl(A(x,y,z)-(-1)^{|y||z|}A(x,z,y)\bigr)=0,
\]
where the last equality follows from the graded symmetry of \(A\) in its last two arguments.
\end{proof}

For Lie-admissibility in the case of properads, see~\cite{MV09}.

Let \(P\in\mathcal P(m,\mathbf r)\), \(Q\in\mathcal P(m',\mathbf r')\) and \(R\in\mathcal P(m'',\mathbf r'')\). To apply Lemma~\ref{lem:graded-lie-admissibility-criterion} to the product on coinvariants, we consider the following two sums.

\noindent\textup{(i)} \textit{Partial compositions at distinct inputs.} In the expansion of \(([P]\circ[Q])\circ[R]\), consider the terms in which an output of \(Q\) and an output of \(R\) are inserted into distinct inputs of \(P\). Set
\[
A([P],[Q],[R])
\coloneqq
\sum [(P\,{}_{i_1{:}j_1}\circ_{k_1} Q)\,{}_{i_2{:}j_2}\circ_{k_2} R].
\]
The sum runs over all choices of inputs and outputs subject to the following restriction: If \(x_{i_1{:}j_1}\) is the \(p\)-th input of \(P\), then \(i_2{:}j_2\) ranges over the positions of the first \(p-1\) and the last \(|\mathbf r|-p\) inputs of \(P\,{}_{i_1{:}j_1}\circ_{k_1} Q\); these are precisely the remaining inputs of \(P\).

\noindent\textup{(ii)} \textit{Partial compositions at distinct outputs.} In the expansion of \([P]\circ([Q]\circ[R])\), consider the terms in which two distinct outputs of \(R\) are inserted into an input of \(P\) and an input of \(Q\), respectively. Set
\[
B([P],[Q],[R])
\coloneqq
\sum [P\,{}_{i_2{:}j_2}\circ_{k_2}(Q\,{}_{i_1{:}j_1}\circ_{k_1} R)].
\]
The sum runs over all choices of inputs and outputs with \(i_1<k_2<i_1+m''\), so that the \(k_2\)-th output of \(Q\,{}_{i_1{:}j_1}\circ_{k_1} R\) is one of the remaining outputs of \(R\).

By~\eqref{eq:ribbon-C1}--\eqref{eq:ribbon-C3}, rotating any of \(P,Q,R\) permutes the summands in each sum up to rotations of the composites. Hence both sums depend only on the coinvariant classes of \(P,Q,R\). For each \(M\geq1\) and \(N\geq0\), only triples of components with a total of \(M+2\) outputs and \(N+2\) inputs contribute to the component with \(M\) outputs and \(N\) inputs. Thus \(A\) and \(B\) extend componentwise to degree-zero trilinear maps on \(\prod_{m\geq1,\ n\geq0}\mathcal P(m,n)_{C_m}\).

The following proposition describes the binary operations of \cite[Theorems~4.14 and~4.16]{Yeung22b} on the components with at least one output. On invariants, only the basic partial compositions are needed.

\begin{proposition}\label{prop:cyclic-product}
The products \(\circ\) on \(\prod_{m\geq1,\ n\geq0}\mathcal P(m,n)_{C_m}\) and \(\operatorname{Tot}(\mathcal P)\) are graded Lie-admissible. For \(P=(P_{\mathbf r})\in\mathcal P(m,n)^{C_m}\) and \(Q=(Q_{\mathbf r'})\in\mathcal P(m',n')^{C_{m'}}\) with \(n\geq1\),
\begin{equation}\label{eq:invariant-product}
P\circ Q
=
\sum_{k=0}^{M-1}\sigma_M^k\cdot
\left(
\sum_{\mathbf r,\mathbf r'}
\sum_{j=1}^{r_m}
P_{\mathbf r}\,{}_{m{:}j}\circ_1 Q_{\mathbf r'}
\right),
\end{equation}
where \(M=m+m'-1\), \(|\mathbf r|=n\) and \(|\mathbf r'|=n'\).
\end{proposition}

\begin{proof}
Let \(x,y,z\) be homogeneous elements of the product of coinvariants. Expand the associator \((x\circ y)\circ z-x\circ(y\circ z)\) componentwise by~\eqref{eq:coinvariant-product} and~\eqref{eq:componentwise-product}. Since rotations of the composites act trivially on coinvariants, we may choose the first outputs as in the proof of Proposition~\ref{prop:ribbon-dioperad-profiles}. The nested partial compositions cancel in pairs by~\eqref{eq:ribbon-A1}, so that
\[
(x\circ y)\circ z-x\circ(y\circ z)=A(x,y,z)-B(x,y,z).
\]
By~\eqref{eq:ribbon-A2a}--\eqref{eq:ribbon-A2b}, \(A\) is graded symmetric in its last two arguments, and by~\eqref{eq:ribbon-A3}, \(B\) is graded symmetric in its first two arguments. Thus \(\circ\) is graded Lie-admissible on the product of coinvariants by Lemma~\ref{lem:graded-lie-admissibility-criterion} and on \(\operatorname{Tot}(\mathcal P)\) by~\eqref{eq:tot-product}.

For \(P,Q\) as in the statement, the rotation \(\sigma_M^{i-m}\) in~\eqref{eq:recover-substitution} acts trivially on coinvariants, while \(\sigma_m^{m-i}\) and \(\sigma_{m'}^{1-k}\) merely reindex the sums over profiles by cyclic invariance. Hence~\eqref{eq:coinvariant-product} gives
\[
[P]\circ[Q]=mm'\sum_{\mathbf r,\mathbf r'}\sum_{j=1}^{r_m}[P_{\mathbf r}\,{}_{m{:}j}\circ_1Q_{\mathbf r'}].
\]
Applying \(\frac1{mm'}\operatorname{Nm}\) to both sides gives~\eqref{eq:invariant-product} by~\eqref{eq:norm} and~\eqref{eq:tot-product}.
\end{proof}

For operations with one output, \(B=0\), and the associator satisfies the classical pre-Lie identity \cite{Ger63}.

\subsection{The \texorpdfstring{\((1,0)\)}{(1,0)}-twist and the necklace bracket}\label{subsec:input-suspension}

By Proposition~\ref{prop:cyclic-product}, the graded commutator of \(\circ\) on \(\operatorname{Tot}(\mathcal P)\) is a graded Lie bracket for the internal grading. 
In the necklace Lie algebra, the total degree of a homogeneous operation \(P\) with \(n\) inputs is \(|P|+n-1\).
The \((1,0)\)-twist incorporates the corresponding Koszul signs into the cyclic action and the partial compositions.

Let \(a,b\in\mathbb Z\). We first recall Yeung's construction of the ribbon dioperad \(\mathcal S^{a,b}\)~\cite[Example~3.21]{Yeung22b} in terms of the profiles of Proposition~\ref{prop:ribbon-dioperad-profiles}. Recall that we restrict to corollas with at least one output and adopt the cohomological grading convention.

Write \(\mathsf s^k\) for the standard basis vector of \(\mathbb C[k]\), of degree \(-k\). For a profile \(\mathbf r=(r_1,\ldots,r_m)\) with \(n=|\mathbf r|\), put
\begin{equation}\label{eq:twist-generator}
\mathcal S^{a,b}(m,\mathbf r)=\mathbb C u_{\mathbf r}^{a,b},\qquad u_{\mathbf r}^{a,b}=(\mathsf s^{-b})^{\otimes m}\otimes\mathsf s^{a+b}\otimes(\mathsf s^{-a})^{\otimes n}.
\end{equation}
The first \(m\) factors correspond to the outputs, the middle factor to the vertex and the last \(n\) factors to the inputs, grouped into blocks of lengths \(r_1,\ldots,r_m\). Thus \(|u_{\mathbf r}^{a,b}|=a(n-1)+b(m-1)\).

The rotation \(\sigma_m\) moves the last output and the last input block to the first position in their respective orders. Hence
\begin{equation}\label{eq:twist-rotation}
\sigma_m\cdot u_{\mathbf r}^{a,b}=(-1)^{b(m-1)+ar_m(n-r_m)}u_{\sigma_m\cdot\mathbf r}^{a,b}.
\end{equation}
The partial compositions are induced by the contraction~\cite[(3.22)]{Yeung22b}
\begin{equation}\label{eq:twist-contraction}
\mathsf s^{a+b}\otimes\mathsf s^{-a}\otimes\mathsf s^{-b}\otimes\mathsf s^{a+b}\longmapsto\mathsf s^{a+b},
\end{equation}
where the two middle factors correspond to the input and the output to be glued.

We now specialize to \((a,b)=(1,0)\). Omitting the \(m\) factors \(\mathsf s^0\) in~\eqref{eq:twist-generator}, we write \(e_n=\mathsf s\otimes(\mathsf s^{-1})^{\otimes n}\) for the generator of \(\mathcal S^{1,0}(m,\mathbf r)\) for every profile \(\mathbf r\) with \(|\mathbf r|=n\). Then \(|e_n|=n-1\), and~\eqref{eq:twist-rotation} becomes
\begin{equation}\label{eq:input-line-rotation}
\sigma_m\cdot e_n=(-1)^{r_m(n-r_m)}e_n.
\end{equation}
For a second profile \(\mathbf r'=(r'_1,\ldots,r'_{m'})\) with \(n'=|\mathbf r'|\), the basic partial compositions are given by
\begin{equation}\label{eq:input-pairing}
e_n\,{}_{m{:}j}\circ_1 e_{n'}
=(-1)^{(r_m-j)(n'-1)}e_{n+n'-1},
\qquad 1\leq j\leq r_m.
\end{equation}
The sign arises from moving \(e_{n'}\) past the last \(r_m-j\) copies of \(\mathsf s^{-1}\) in \(e_n\). Still, formula~\eqref{eq:recover-substitution} determines the remaining partial compositions.

\eqref{eq:ribbon-A1}-\eqref{eq:ribbon-A2b} are clear. For~\eqref{eq:ribbon-A3}, take \(P,Q,R\) to be the basis elements of \(\mathcal S^{1,0}\) in their respective profiles. Note that on the left-hand side, the chosen \(\mathsf s^{-1}\) in \(Q\) pairs with the unique \(\mathsf s\) in \(R\), and the chosen \(\mathsf s^{-1}\) in \(P\) with the \(\mathsf s\) in \(Q\). On the right-hand side, the roles of \(P\) and \(Q\) are reversed, accounting for the Koszul sign \((-1)^{|P||Q|}\).

\begin{definition}[{\cite[(2.20)]{Yeung22b}}]\label{def:hadamard-product}
Let \(\mathcal P\) and \(\mathcal Q\) be ribbon dioperads. Their \textit{Hadamard product} \(\mathcal P\otimes^{\mathrm H}\mathcal Q\) is the ribbon dioperad with components
\[
(\mathcal P\otimes^{\mathrm H}\mathcal Q)(m,\mathbf r)
=\mathcal P(m,\mathbf r)\otimes\mathcal Q(m,\mathbf r)
\]
and diagonal rotations \(\sigma_m\cdot(P\otimes X)=(\sigma_m\cdot P)\otimes(\sigma_m\cdot X)\).
For \(P\in\mathcal P(m,\mathbf r)\), \(X\in\mathcal Q(m,\mathbf r)\), \(Q\in\mathcal P(m',\mathbf r')\) and \(Y\in\mathcal Q(m',\mathbf r')\), set
\begin{equation}\label{eq:hadamard-product}
(P\otimes X)\,{}_{i{:}j}\circ_k(Q\otimes Y)
=(-1)^{|X||Q|}
(P\,{}_{i{:}j}\circ_k Q)\otimes
(X\,{}_{i{:}j}\circ_k Y).
\end{equation}
The cyclic equivariance and associativity identities follow from those of \(\mathcal P\) and \(\mathcal Q\) and the Koszul sign rule.
Following Yeung~\cite[Example~3.21]{Yeung22b}, we call the Hadamard product \(\mathcal P\otimes^{\mathrm H}\mathcal S^{a,b}\) the \textit{\((a,b)\)-twist} of \(\mathcal P\).
\end{definition}
The following lemma records the signs arising from the \((1,0)\)-twist in terms of profiles. 
\begin{lemma}\label{lem:input-signs}
Let \(P\in\mathcal P(m,\mathbf r)\) and \(Q\in\mathcal P(m',\mathbf r')\) be homogeneous, with \(n=\sum_i r_i\) and \(n'=\sum_i r_i'\). In the \((1,0)\)-twist,
\begin{equation}\label{eq:input-rotation}
\sigma_m\cdot(P\otimes e_n)
=
(-1)^{r_m(n-r_m)}
(\sigma_m\cdot P)\otimes e_n,
\end{equation}
and, for \(1\leq j\leq r_m\),
\begin{equation}\label{eq:suspended-substitution}
(P\otimes e_n)\,{}_{m{:}j}\circ_1(Q\otimes e_{n'})
=
(-1)^{(n-1)|Q|+(r_m-j)(n'-1)}
(P\,{}_{m{:}j}\circ_1Q)\otimes e_{n+n'-1}.
\end{equation}
\end{lemma}

\begin{definition}\label{def:higher-cyclic-cochains}
Let \(\mathcal P\) be a ribbon dioperad. The total space of its \((1,0)\)-twist is
\begin{equation}\label{eq:cyclic-cochains}
\mathfrak g(\mathcal P)
\coloneqq
\operatorname{Tot}(\mathcal P\otimes^{\mathrm H}\mathcal S^{1,0})
=
\prod_{m\geq1,\ n\geq0}
\left(\mathcal P(m,n)\otimes\mathbb C e_n\right)^{C_m}.
\end{equation}
By~\eqref{eq:input-rotation}, the \((m,n)\)-component of \(\mathfrak g(\mathcal P)\) consists of the tensors \(P\otimes e_n\) with \(P=(P_{\mathbf r})\in\mathcal P(m,n)\) satisfying the cyclicity condition
\begin{equation}\label{eq:cyclicity}
P_{(r_m,r_1,\ldots,r_{m-1})}
=
(-1)^{r_m(n-r_m)}\sigma_m\cdot P_{\mathbf r}
\end{equation}
for every profile \(\mathbf r\) with \(|\mathbf r|=n\). We identify \(P\otimes e_n\) with \(P\). Since \(|e_n|=n-1\), a homogeneous \(P\) of \textit{internal degree} \(|P|\) has \textit{total degree} \(\deg P=|P|+n-1\).
Denote by \(\circ_{\mathrm{nec}}\) the product \(\circ\) on \(\mathfrak g(\mathcal P)\) defined by~\eqref{eq:tot-product} for the \((1,0)\)-twist of \(\mathcal P\). Adapting the terminology from~\cite[Definitions~3.7 and~3.9]{KTV25}, we call this product the \textit{necklace product} and its graded commutator \([-,-]_{\mathrm{nec}}\) the \textit{necklace bracket}.
\end{definition}

For \(m\geq1\) and \(n\geq0\), let \(\mathsf N_m\colon\mathcal P(m,n)\to\mathcal P(m,n)\) be the linear map determined by \((\mathsf N_mX)\otimes e_n=\operatorname{Nm}([X\otimes e_n])\) for \(X\in\mathcal P(m,n)\).
For a profile \(\mathbf r=(r_1,\ldots,r_m)\) with \(|\mathbf r|=n\) and \(X\in\mathcal P(m,\mathbf r)\), we have explicitly
\begin{equation}\label{eq:signed-norm}
\mathsf N_mX=\sum_{k=0}^{m-1}(-1)^{(n-1)(r_{m-k+1}+\cdots+r_m)}\sigma_m^k\cdot X,
\end{equation}
where the sign is \(1\) for \(k=0\). Indeed, \(\sigma_m^k\) moves the last \(k\) input blocks to the front. On the \(n\) copies of \(\mathsf s^{-1}\) in \(e_n\), this permutation is a composite of \(r_{m-k+1}+\cdots+r_m\) cyclic shifts by one place, each with sign \((-1)^{n-1}\).

Applying Proposition~\ref{prop:cyclic-product} to the ribbon dioperad \(\mathcal P\otimes^{\mathrm H}\mathcal S^{1,0}\), with the rotation~\eqref{eq:input-rotation} and the partial composition~\eqref{eq:suspended-substitution}, we obtain the following corollary.
\begin{corollary}\label{cor:total-bracket}
The necklace product \(\circ_{\mathrm{nec}}\) on \(\mathfrak g(\mathcal P)\) is graded Lie-admissible with respect to the total grading. In particular, the necklace bracket
\begin{equation}\label{eq:total-bracket}
[x,y]_{\mathrm{nec}}
=x\circ_{\mathrm{nec}}y
-(-1)^{\deg x\deg y}y\circ_{\mathrm{nec}}x
\end{equation}
for homogeneous \(x,y\in\mathfrak g(\mathcal P)\) defines a graded Lie bracket on \(\mathfrak g(\mathcal P)\).

Let \(P=(P_{\mathbf r})\) and \(Q=(Q_{\mathbf r'})\) be homogeneous elements of the \((m,n)\)- and \((m',n')\)-components of \(\mathfrak g(\mathcal P)\), respectively. For \(n\geq1\),
\begin{equation}\label{eq:total-product}
P\circ_{\mathrm{nec}}Q
=
(-1)^{(n-1)|Q|}
\mathsf N_M
\left(
\sum_{\mathbf r,\mathbf r'}
\sum_{j=1}^{r_m}
(-1)^{(r_m-j)(n'-1)}
P_{\mathbf r}\,{}_{m{:}j}\circ_1 Q_{\mathbf r'}
\right),
\end{equation}
where \(M=m+m'-1\), \(|\mathbf r|=n\) and \(|\mathbf r'|=n'\). For \(n=0\), \(P\circ_{\mathrm{nec}}Q=0\).
\end{corollary}

\section{The ribbon dioperad \texorpdfstring{\(\mathcal E_H(V)\)}{E H (V)}}\label{sec:hopf-ribbon-dioperad}

Throughout the paper, \(H\) denotes a cocommutative Hopf algebra over \(\mathbb C\) concentrated in degree zero. In Sections~\ref{sec:hopf-ribbon-dioperad}--\ref{sec:diagonal-cyclic-cochains}, \(V\) denotes a graded left \(H\)-module.

For a profile \(\mathbf r=(r_1,\ldots,r_m)\), the \(i\)-th copy of \(H\) in \(H^{\otimes m}\) acts diagonally on the \(i\)-th input block \(V^{\otimes r_i}\). The operations of profile \(\mathbf r\) in \(\mathcal E_H(V)\) are \(H^{\otimes m}\)-linear maps from \(V^{\otimes\mathbf r}\) to the induced module \(H^{\otimes m}\otimes_H V^{\otimes m}\) (\S\S\ref{subsec:hopf-coefficient-spaces}--\ref{subsec:hopf-polylinear-maps}).

In~\S\ref{subsec:hopf-insertion-operations} we define the partial compositions of these polylinear maps and prove their associativity in~\S\ref{subsec:hopf-iterated-insertions}. These constructions endow the spaces \(\mathcal E_H(V)\) with a ribbon dioperad structure.

Let \(\Delta\), \(\varepsilon\) and \(\mathsf S_H\) denote the coproduct, counit and antipode of \(H\), respectively. For \(m\geq1\), write the iterated coproduct in Sweedler notation as
\[
\Delta^{(m-1)}\colon H\longrightarrow H^{\otimes m},
\qquad h\longmapsto\sum h^{(1)}\otimes\cdots\otimes h^{(m)}.
\]
Here \(\Delta^{(0)}=\mathrm{id}_H\) and, by convention, \(\Delta^{(-1)}=\varepsilon\). The symbol \(\triangleright\) denotes left actions of \(H\) and its tensor powers.

Let \(\varphi\colon H^{\otimes p}\to H^{\otimes q}\) be an algebra homomorphism, and let \(U\) and \(W\) be graded left modules over \(H^{\otimes p}\) and \(H^{\otimes q}\), respectively.
\textit{Restriction} along \(\varphi\) makes \(W\) a graded left \(H^{\otimes p}\)-module, denoted by \(\operatorname{Res}_{\varphi}W\), with action
\[
h\triangleright w\coloneqq\varphi(h)\triangleright w,
\qquad h\in H^{\otimes p},\quad w\in W.
\]
\textit{Induction} along \(\varphi\) sends \(U\) to the graded left \(H^{\otimes q}\)-module
\[
\operatorname{Ind}_{\varphi}U\coloneqq H^{\otimes q}\otimes_{H^{\otimes p}}U,
\]
where the first factor carries the regular left \(H^{\otimes q}\)-action and the right \(H^{\otimes p}\)-action \(x\triangleleft h\coloneqq x\varphi(h)\).
For a homogeneous map \(f\colon U\to U'\) of graded left \(H^{\otimes p}\)-modules, the induced \(H^{\otimes q}\)-linear map is given by
\[
\begin{aligned}
\operatorname{Ind}_{\varphi}f
\coloneqq\mathrm{id}_{H^{\otimes q}}\otimes_{H^{\otimes p}}f
\colon\operatorname{Ind}_{\varphi}U
&\longrightarrow\operatorname{Ind}_{\varphi}U',\\
x\otimes_{H^{\otimes p}}u
&\longmapsto x\otimes_{H^{\otimes p}}f(u).
\end{aligned}
\]

The \textit{external tensor product} \(U\boxtimes W\) is obtained by equipping the graded vector space \(U\otimes W\) with the left \(H^{\otimes(p+q)}\)-action
\[
(h\otimes k)\triangleright(u\otimes w)
\coloneqq(h\triangleright u)\otimes(k\triangleright w),
\]
where \(h\in H^{\otimes p}\), \(k\in H^{\otimes q}\), \(u\in U\) and \(w\in W\). Let \(f\colon U\to U'\) and \(g\colon W\to W'\) be homogeneous maps of \(H^{\otimes p}\)-modules and \(H^{\otimes q}\)-modules, respectively. Their external tensor product \(f\boxtimes g\colon U\boxtimes W\to U'\boxtimes W'\) is given by \(f\otimes g\) on the underlying graded vector spaces.

Let \(m\geq1\) and let \(W_1,\ldots,W_m\) be graded left \(H\)-modules. Their tensor product in this category is \(W_1\otimes\cdots\otimes W_m\coloneqq\operatorname{Res}_{\Delta^{(m-1)}}(W_1\boxtimes\cdots\boxtimes W_m)\). For \(h\in H\) and \(w_i\in W_i\), the \textit{diagonal} \(H\)-action is given by
\[
h\triangleright w_{[m]}
=\Delta^{(m-1)}(h)\triangleright w_{[m]}
=\sum(h^{(1)}\triangleright w_1)\otimes\cdots\otimes(h^{(m)}\triangleright w_m).
\]
For homogeneous \(H\)-linear maps \(f_i\colon W_i\to W'_i\), restriction of \(f_1\boxtimes\cdots\boxtimes f_m\) along \(\Delta^{(m-1)}\) gives the \(H\)-linear map \(f_1\otimes\cdots\otimes f_m\) of degree \(\sum_i|f_i|\).

The tensor unit is \(\mathbb C\), with \(H\) acting through the counit \(\varepsilon\). For a graded left \(H\)-module \(W\), write \(W^{\boxtimes m}\) for its \(m\)-fold external tensor product and set \(W^{\boxtimes0}=\mathbb C\).

\subsection{The induced module \texorpdfstring{\(C_{m-1}^H(V)\)}{C(m-1) H (V)}}\label{subsec:hopf-coefficient-spaces}

For \(m\geq1\), the operations in \(\mathcal E_H(V)\) with \(m\) outputs take values in the graded left \(H^{\otimes m}\)-module
\begin{equation}\label{eq:hopf-coefficient-space}
C_{m-1}^H(V)
\coloneqq\operatorname{Ind}_{\Delta^{(m-1)}}(V^{\otimes m})
=H^{\otimes m}\otimes_H V^{\otimes m},
\end{equation}
where \(V^{\otimes m}\) carries the diagonal \(H\)-action. For \(m=1\), we identify \(C_0^H(V)=H\otimes_H V\) with \(V\) by \(h\otimes_H v\mapsto h\triangleright v\).
When \(V\) is a unital associative algebra in graded left \(H\)-modules, the cyclic bar construction of \(V\) has \(V^{\otimes m}\) in simplicial degree \(m-1\). With the same indexing, the spaces \(C_{m-1}^H(V)\) form a cyclic object \(C_\bullet^H(V)\) in graded vector spaces (Lemma~\ref{lem:hopf-cyclic-module}).

For any graded left \(H\)-module \(W\), the balancing relation in \(\operatorname{Ind}_{\Delta^{(m-1)}}W=H^{\otimes m}\otimes_H W\) takes the form
\begin{equation}\label{eq:hopf-balancing}
h_{[m]}\Delta^{(m-1)}(h)\otimes_H w
=h_{[m]}\otimes_H(h\triangleright w),
\qquad h,h_i\in H,\quad w\in W.
\end{equation}
In an expansion \(\sum h_{[m]}\otimes_H w\) of an element of \(H^{\otimes m}\otimes_H W\), we call \(h_{[m]}\) and \(w\) the \textit{Hopf part} and the \textit{vector part} of the corresponding summand, respectively.

For \(m\geq1\) and \(1\leq s\leq m\), let \(\iota_s\colon H^{\otimes(m-1)}\to H^{\otimes m}\) be the algebra homomorphism that inserts \(1\) in position \(s\).

Part \textup{(i)} of the following lemma holds without the assumption of cocommutativity. For \(m\geq2\), the right \(H\)-module isomorphism and its inverse are given in \cite[Lemma~2.10 and Remark~2.11]{JS06}.

\begin{lemma}\label{lem:hopf-bimodule-isomorphism}
Let \(H\) be a Hopf algebra over \(\mathbb C\) concentrated in degree zero. On \(H^{\otimes(m-1)}\otimes H\), let \(H^{\otimes(m-1)}\) act by left multiplication on the first factor and \(H\) by right multiplication on the second. Equip \(H^{\otimes m}\) with the left \(H^{\otimes(m-1)}\)-action by multiplication through \(\iota_s\) and the diagonal right \(H\)-action \(h_{[m]}\triangleleft h=h_{[m]}\Delta^{(m-1)}(h)\) for \(h_{[m]}\in H^{\otimes m}\) and \(h\in H\).

Consider the \((H^{\otimes(m-1)},H)\)-bimodule map
\[
\theta_s\colon H^{\otimes(m-1)}\otimes H\longrightarrow H^{\otimes m},
\qquad
h_{[m-1]}\otimes h_m\longmapsto\iota_s(h_{[m-1]})\Delta^{(m-1)}(h_m).
\]

\noindent\textup{(i)} The map \(\theta_m\) is an isomorphism with inverse
\[
\theta_m^{-1}(h_{[m]})=
\sum h_{[m-1]}\Delta^{(m-2)}\bigl(\mathsf S_H(h_m^{(1)})\bigr)\otimes h_m^{(2)}.
\]

\noindent\textup{(ii)} If \(H\) is cocommutative, then \(\theta_s\) is an isomorphism for every \(1\leq s\leq m\).
\end{lemma}

\begin{proof}
Since \(\iota_s\) and \(\Delta^{(m-1)}\) are algebra homomorphisms, \(\theta_s\) is a bimodule map.

\noindent\textup{(i)} For \(h_{[m]}\in H^{\otimes m}\), multiplicativity of \(\Delta^{(m-2)}\) gives
\[
(\theta_m^{-1}\circ\theta_m)(h_{[m]})=\sum h_{[m-1]}\Delta^{(m-2)}\bigl(h_m^{(1)}\mathsf S_H(h_m^{(2)})\bigr)\otimes h_m^{(3)}=h_{[m]},
\]
where the last equality follows from the antipode and counit identities. For the reverse composite, the product inside \(\Delta^{(m-2)}\) is \(\mathsf S_H(h_m^{(1)})h_m^{(2)}\), and the same argument gives \(\theta_m\circ\theta_m^{-1}=\mathrm{id}_{H^{\otimes m}}\).

\noindent\textup{(ii)} Let \(\tau\) denote the action of the cycle \((s\,\cdots\,m)\in S_m\) on \(H^{\otimes m}\). Then \(\tau\) sends \(\iota_m(h_{[m-1]})\) to \(\iota_s(h_{[m-1]})\) and fixes \(\Delta^{(m-1)}(h_m)\) by cocommutativity. Thus \(\theta_s=\tau\circ\theta_m\).
\end{proof}

For \(m=2\), the map \(\theta_2\) is the inverse Fourier transform of Bakalov, D'Andrea and Kac~\cite[\S2.3]{BDK01}.

\begin{corollary}\label{cor:hopf-coefficient-elimination}
Let \(W\) be a graded left \(H\)-module and fix integers \(m,s\) with \(1\leq s\leq m\).

\noindent\textup{(i)} The map
\begin{equation}\label{eq:hopf-coefficient-identification}
\theta_{s,W}\colon H^{\otimes(m-1)}\otimes W\longrightarrow
\operatorname{Res}_{\iota_s}\operatorname{Ind}_{\Delta^{(m-1)}}W,
\qquad
h_{[m-1]}\otimes w\longmapsto\iota_s(h_{[m-1]})\otimes_H w
\end{equation}
is an isomorphism of graded left \(H^{\otimes(m-1)}\)-modules, where \(H^{\otimes(m-1)}\) acts on the source by left multiplication on the first factor. For \(h_{[m]}\in H^{\otimes m}\) and \(w\in W\), its inverse is given by
\begin{equation}\label{eq:hopf-coefficient-elimination}
\theta_{s,W}^{-1}(h_{[m]}\otimes_H w)
=\sum
(h_{[s-1]}\otimes h_{[s+1,m]})
\Delta^{(m-2)}\bigl(\mathsf S_H(h_s^{(1)})\bigr)
\otimes(h_s^{(2)}\triangleright w).
\end{equation}

\noindent\textup{(ii)} In \(H^{\otimes m}\otimes_H W\),
\begin{equation}\label{eq:hopf-representative}
h_{[m]}\otimes_H w
=\sum\Bigl(
\bigotimes_{k=1}^{s-1}h_k\mathsf S_H(h_s^{(k)})
\otimes1\otimes
\bigotimes_{k=s+1}^{m}h_k\mathsf S_H(h_s^{(k)})
\Bigr)\otimes_H(h_s^{(s)}\triangleright w).
\end{equation}

\noindent\textup{(iii)} Every element of \(C_{m-1}^H(V)\) admits an expansion \(\sum h_{[m]}\otimes_H w\) with \(w\in V^{\otimes m}\) and \(h_s=1\) in each summand.
\end{corollary}

\begin{proof}
Under the canonical identification \(H\otimes_H W\simeq W\), \(\theta_{s,W}=\theta_s\otimes_H\mathrm{id}_W\). Hence \(\theta_{s,W}\) is an isomorphism by Lemma~\ref{lem:hopf-bimodule-isomorphism}\textup{(ii)}. With \(\tau\) as in the proof of that lemma, \(\theta_s^{-1}=\theta_m^{-1}\circ\tau^{-1}\). Since \(\tau^{-1}(h_{[m]})=h_{[s-1]}\otimes h_{[s+1,m]}\otimes h_s\), formula~\eqref{eq:hopf-coefficient-elimination} follows from Lemma~\ref{lem:hopf-bimodule-isomorphism}\textup{(i)}.
Apply \(\theta_{s,W}\) to both sides of~\eqref{eq:hopf-coefficient-elimination}. By cocommutativity, \({\Delta\mathsf S_H=(\mathsf S_H\otimes\mathsf S_H)\Delta}\), and we may permute the factors of \(\Delta^{(m-1)}(h_s)\) so that \(h_s^{(s)}\) acts on \(w\). This proves~\eqref{eq:hopf-representative}. Part~\textup{(iii)} follows by taking \(W=V^{\otimes m}\).
\end{proof}

Simultaneous cyclic permutation of the Hopf and vector factors defines a \(C_m\)-action on \(C_{m-1}^H(V)\) by
\begin{equation}\label{eq:hopf-coefficient-rotation}
\sigma_m\cdot(h_{[m]}\otimes_H p)
=(\sigma_m\cdot h_{[m]})\otimes_H(\sigma_m\cdot p).
\end{equation}
Indeed, by cocommutativity, \(\sigma_m\) fixes \(\Delta^{(m-1)}(h)\) for every \(h\in H\). It therefore commutes with the diagonal right \(H\)-action on \(H^{\otimes m}\) and the diagonal left \(H\)-action on \(V^{\otimes m}\). Hence~\eqref{eq:hopf-coefficient-rotation} respects the balancing relation~\eqref{eq:hopf-balancing}.

\subsection{Polylinear maps}\label{subsec:hopf-polylinear-maps}

For a profile \(\mathbf r=(r_1,\ldots,r_m)\), write \(V^{\otimes\mathbf r}\coloneqq V^{\otimes r_1}\boxtimes\cdots\boxtimes V^{\otimes r_m}\) for the external tensor product of the graded left \(H\)-modules \(V^{\otimes r_i}\) with their diagonal actions. This notation agrees with that of Example~\ref{ex:endomorphism-ribbon-dioperad} upon forgetting the module structure. For \(h_{[m]}\in H^{\otimes m}\) and \(\mathbf v_i\in V^{\otimes r_i}\), the left \(H^{\otimes m}\)-action on \(V^{\otimes\mathbf r}\) is given by
\begin{equation}\label{eq:hopf-input-block-action}
h_{[m]}\triangleright\mathbf v_{[m]}
=\bigotimes_{i=1}^m(h_i\triangleright\mathbf v_i)
=\bigotimes_{i=1}^m
\bigl(\Delta^{(r_i-1)}(h_i)\triangleright\mathbf v_i\bigr).
\end{equation}

For an algebra \(A\) concentrated in degree zero and graded left \(A\)-modules \(U,W\), let \(\operatorname{Hom}_A(U,W)\subseteq\operatorname{Hom}_{\mathbb C}(U,W)\) be the graded subspace of \(A\)-linear maps.

\begin{definition}\label{def:hopf-polylinear-maps}
Let \(\mathbf r\) be a profile of length \(m\). A \textit{polylinear map of profile \(\mathbf r\)} on \(V\) is an \(H^{\otimes m}\)-linear map \(P\colon V^{\otimes\mathbf r}\to C_{m-1}^H(V)\). Write
\begin{equation}\label{eq:hopf-polylinear-maps}
\mathcal E_H(V)(m,\mathbf r)
\coloneqq
\operatorname{Hom}_{H^{\otimes m}}
(V^{\otimes\mathbf r},C_{m-1}^H(V)).
\end{equation}
\end{definition}

Bakalov, D'Andrea and Kac~\cite[\S3]{BDK01} describe the pseudotensor structure of Beilinson and Drinfeld~\cite{BD04} for left \(H\)-modules. In~\eqref{eq:hopf-polylinear-maps}, we take \(L_i=V^{\otimes r_i}\) and \(M=V^{\otimes m}\) in the definition of a polylinear map in~\cite[\S3]{BDK01}.

Let \(\sigma_m\colon V^{\otimes\mathbf r}\xrightarrow{\sim}V^{\otimes(\sigma_m\cdot\mathbf r)}\) be the cyclic permutation of the input blocks. On \(C_{m-1}^H(V)\), \(\sigma_m\) is the rotation~\eqref{eq:hopf-coefficient-rotation}. For a \(\mathbb C\)-linear map \(P\colon V^{\otimes\mathbf r}\to C_{m-1}^H(V)\), set
\begin{equation}\label{eq:hopf-profile-cyclic-action}
\sigma_m\cdot P
\coloneqq\sigma_m P\sigma_m^{-1}
\colon V^{\otimes(\sigma_m\cdot\mathbf r)}
\longrightarrow C_{m-1}^H(V).
\end{equation}

\begin{lemma}\label{lem:hopf-ribbon-collection}
For each profile \(\mathbf r\) of length \(m\), \eqref{eq:hopf-profile-cyclic-action} restricts to a graded isomorphism
\[
\sigma_m\colon
\mathcal E_H(V)(m,\mathbf r)
\xrightarrow{\sim}
\mathcal E_H(V)(m,\sigma_m\cdot\mathbf r).
\]
These isomorphisms make \(\mathcal E_H(V)\) a ribbon collection.
\end{lemma}

\begin{proof}
By~\eqref{eq:hopf-coefficient-rotation} and~\eqref{eq:hopf-input-block-action}, \(\sigma_m\cdot(h_{[m]}\triangleright x)=(\sigma_m\cdot h_{[m]})\triangleright(\sigma_m\cdot x)\) for \(x\) in either \(V^{\otimes\mathbf r}\) or \(C_{m-1}^H(V)\). Hence \(\sigma_mP\sigma_m^{-1}\) is \(H^{\otimes m}\)-linear whenever \(P\) is. Both rotations in~\eqref{eq:hopf-profile-cyclic-action} preserve degrees and satisfy \(\sigma_m^m=\mathrm{id}\).
\end{proof}

\subsection{Partial compositions of polylinear maps}\label{subsec:hopf-insertion-operations}

We now construct the basic partial compositions on the ribbon collection \(\mathcal E_H(V)\) of Lemma~\ref{lem:hopf-ribbon-collection}. By Proposition~\ref{prop:basic-substitutions}, these extend uniquely to partial compositions satisfying~\eqref{eq:ribbon-C1}--\eqref{eq:ribbon-C3}.

Let \(\mathbf r=(r_1,\ldots,r_m)\) and \(\mathbf r'=(r'_1,\ldots,r'_{m'})\) be profiles and set \(M=m+m'-1\). Let \({P\in\mathcal E_H(V)(m,\mathbf r)}\) and \({Q\in\mathcal E_H(V)(m',\mathbf r')}\) be homogeneous. By~\eqref{eq:hopf-polylinear-maps}, they are respectively \(H^{\otimes m}\)-linear and \(H^{\otimes m'}\)-linear maps
\[
\begin{aligned}
P\colon V^{\otimes\mathbf r}
&=V^{\otimes r_1}\boxtimes\cdots\boxtimes V^{\otimes r_m}
\longrightarrow H^{\otimes m}\otimes_H V^{\otimes m},\\
Q\colon V^{\otimes\mathbf r'}
&=V^{\otimes r'_1}\boxtimes\cdots\boxtimes V^{\otimes r'_{m'}}
\longrightarrow H^{\otimes m'}\otimes_H V^{\otimes m'}.
\end{aligned}
\]

For \(1\leq i\leq m\) and \(1\leq j\leq r_i\), set \(V_{i{:}<j}\coloneqq V^{\otimes(j-1)}\) and \(V_{i{:}>j}\coloneqq V^{\otimes(r_i-j)}\). Fix \(1\leq j\leq r_m\). To insert the first output of \(Q\) at the input \(x_{m{:}j}\) of \(P\), write
\[
V^{\otimes\mathbf r}
=\mathbf V_{[m-1]}\boxtimes
(V_{m{:}<j}\otimes V\otimes V_{m{:}>j}),
\]
where \(\mathbf V_{[m-1]}=V^{\otimes r_1}\boxtimes\cdots\boxtimes V^{\otimes r_{m-1}}\).

Replace the factor \(V\) at \(x_{m{:}j}\) by the source \(V^{\otimes\mathbf r'}\) of \(Q\). Regard the graded left \(H\)-modules \(V_{m{:}<j}\) and \(V_{m{:}>j}\) as graded left \(H^{\otimes m'}\)-modules via the identifications
\[
V_{m{:}<j}\simeq V_{m{:}<j}\boxtimes\mathbb C^{\boxtimes(m'-1)},\qquad V_{m{:}>j}\simeq\mathbb C^{\boxtimes(m'-1)}\boxtimes V_{m{:}>j}.
\]
The basic partial composition is an \(H^{\otimes M}\)-linear map
\[
P\,{}_{m{:}j}\circ_1Q\colon V^{\otimes(\mathbf r\,{}_{m{:}j}\circ_1\mathbf r')} =\mathbf V_{[m-1]}\boxtimes (V_{m{:}<j}\otimes V^{\otimes\mathbf r'}\otimes V_{m{:}>j}) \longrightarrow H^{\otimes M}\otimes_H V^{\otimes M}.
\]

\begin{remark}\label{rem:hopf-balancing-insertion}
Let \(\mathbf v\in V^{\otimes\mathbf r'}\). In the endomorphism ribbon dioperad of Example~\ref{ex:endomorphism-ribbon-dioperad}, an operation of profile \(\mathbf r'\) takes \(\mathbf v\) to a tensor \(\sum q_1^v\otimes q^v_{[2,m']}\in V^{\otimes m'}\). In each summand, \(q_1^v\) is inserted at \(x_{m{:}j}\), and the remaining factors form the last \(m'-1\) outputs of the composite.

In \(\mathcal E_H(V)\), however, \(Q(\mathbf v)\) belongs to \(H^{\otimes m'}\otimes_H V^{\otimes m'}\). Although only the first output of \(Q\) is inserted into \(P\), the balancing relation~\eqref{eq:hopf-balancing} involves the diagonal \(H\)-action on all \(m'\) factors of \(V^{\otimes m'}\). The insertion must therefore be independent of the choice of representative of \(Q(\mathbf v)\) in \(H^{\otimes m'}\otimes V^{\otimes m'}\).
\end{remark}

Write \(1_{[m-1]}\), \(1_{m{:}<j}\) and \(1_{m{:}>j}\) for the identity maps on \(\mathbf V_{[m-1]}\), \(V_{m{:}<j}\) and \(V_{m{:}>j}\), respectively. We shall construct \(P\,{}_{m{:}j}\circ_1Q\) as the composite of the following \(H^{\otimes M}\)-linear maps.
\begin{equation}\label{eq:hopf-basic-composition-chain}
\begin{aligned}
\mathbf V_{[m-1]}\boxtimes
(V_{m{:}<j}\otimes V^{\otimes\mathbf r'}\otimes V_{m{:}>j})
&\xrightarrow{1_{[m-1]}\boxtimes(1_{m{:}<j}\otimes Q\otimes 1_{m{:}>j})}\\[4pt]
\mathbf V_{[m-1]}\boxtimes
(V_{m{:}<j}\otimes C_{m'-1}^H(V)\otimes V_{m{:}>j})
&\xrightarrow{\qquad\quad 1_{[m-1]}\boxtimes\Phi_j\qquad\quad}\\[4pt]
\mathbf V_{[m-1]}\boxtimes
\bigl(H^{\otimes m'}\otimes_H(V^{\otimes r_m}\otimes V^{\otimes(m'-1)})\bigr)
&\xrightarrow{\qquad\widetilde P\qquad} C_{M-1}^H(V).
\end{aligned}
\end{equation}
Here \(\Phi_j\) is the isomorphism constructed below using the projection formulas of Lemma~\ref{lem:hopf-projection-formulas} and the symmetry of the tensor product, and \(\widetilde P\) is the extension of \(P\) defined in~\eqref{eq:hopf-extension-map}.

\localheading{Evaluation of \(Q\)}
To construct the first arrow in~\eqref{eq:hopf-basic-composition-chain}, we express the action on the last \(m'\) input blocks of \(P\,{}_{m{:}j}\circ_1Q\) as a diagonal \(H^{\otimes m'}\)-action.

\begin{lemma}\label{lem:hopf-evaluation-source}
The \(H^{\otimes m'}\)-action prescribed by~\eqref{eq:hopf-input-block-action} on the last \(m'\) input blocks of \(P\,{}_{m{:}j}\circ_1Q\) agrees with the diagonal \(H^{\otimes m'}\)-action on
\[
V_{m{:}<j}\otimes V^{\otimes\mathbf r'}\otimes V_{m{:}>j}.
\]
\end{lemma}

\begin{proof}
For \(m'=1\), both actions are the diagonal \(H\)-action on \(V_{m{:}<j}\otimes V^{\otimes r'_1}\otimes V_{m{:}>j}\).

For \(m'\geq2\), the canonical identification
\[
V_{m{:}<j}\otimes V^{\otimes\mathbf r'}\otimes V_{m{:}>j}\simeq (V_{m{:}<j}\otimes V^{\otimes r'_1})\boxtimes\Bigl(\boxtimes_{i=2}^{m'-1}V^{\otimes r'_i}\Bigr)\boxtimes(V^{\otimes r'_{m'}}\otimes V_{m{:}>j})
\]
is \(H^{\otimes m'}\)-linear by the componentwise definition of the coproduct on \(H^{\otimes m'}\) and the counit identities. The middle factor is omitted when \(m'=2\). By~\eqref{eq:substituted-profile}, the action on the right is precisely the one prescribed by~\eqref{eq:hopf-input-block-action}.
\end{proof}

Restricting \(1_{m{:}<j}\boxtimes Q\boxtimes 1_{m{:}>j}\) along \(\Delta^{(2)}_{H^{\otimes m'}}\) gives the \(H^{\otimes m'}\)-linear map
\begin{equation}\label{eq:hopf-evaluation}
V_{m{:}<j}\otimes V^{\otimes\mathbf r'}\otimes V_{m{:}>j}
\xrightarrow{1_{m{:}<j}\otimes Q\otimes 1_{m{:}>j}}
V_{m{:}<j}\otimes C_{m'-1}^H(V)\otimes V_{m{:}>j}.
\end{equation}
By Lemma~\ref{lem:hopf-evaluation-source}, taking the external tensor product of \(1_{[m-1]}\) with~\eqref{eq:hopf-evaluation} gives the first \(H^{\otimes M}\)-linear map in~\eqref{eq:hopf-basic-composition-chain}.

\localheading{The projection formulas}
Since \(H\) is cocommutative, the iterated coproduct \(\Delta^{(d-1)}\colon H\to H^{\otimes d}\) is a Hopf algebra homomorphism for every \(d\geq1\). To construct the second arrow in~\eqref{eq:hopf-basic-composition-chain}, we apply the inverses of the projection isomorphisms of~\cite[Lemma~5.1]{FLP25} to induction along \(\Delta^{(m'-1)}\). This identifies the target of~\eqref{eq:hopf-evaluation} with
\[
H^{\otimes m'}\otimes_H
(V_{m{:}<j}\otimes V^{\otimes m'}\otimes V_{m{:}>j}).
\]

\begin{lemma}\label{lem:hopf-projection-formulas}
Let \(d\geq1\) and let \(U,W\) be graded left \(H\)-modules. Regard \(U\) and \(W\) as graded left \(H^{\otimes d}\)-modules via the identifications \(U\simeq U\boxtimes\mathbb C^{\boxtimes(d-1)}\) and \(W\simeq\mathbb C^{\boxtimes(d-1)}\boxtimes W\).

For \(h_{[d]}\in H^{\otimes d}\), \(u\in U\) and \(w\in W\), the following formulas define isomorphisms of graded left \(H^{\otimes d}\)-modules.
\begin{subequations}\label{eq:hopf-induction-projection}
\begin{gather}
\begin{aligned}
\Phi^{\mathrm L}_{U,W}\colon
&U\otimes(H^{\otimes d}\otimes_H W)
\xrightarrow{\sim}H^{\otimes d}\otimes_H(U\otimes W),\\
&u\otimes(h_{[d]}\otimes_H w)
\longmapsto
\sum(h_1^{(1)}\otimes h_{[2,d]})
\otimes_H
\bigl((\mathsf S_H(h_1^{(2)})\triangleright u)\otimes w\bigr).
\end{aligned}\label{eq:hopf-induction-projection-left}\\
\begin{aligned}
\Phi^{\mathrm R}_{U,W}\colon
&(H^{\otimes d}\otimes_H U)\otimes W
\xrightarrow{\sim}H^{\otimes d}\otimes_H(U\otimes W),\\
&(h_{[d]}\otimes_H u)\otimes w
\longmapsto
\sum(h_{[d-1]}\otimes h_d^{(1)})
\otimes_H
\bigl(u\otimes(\mathsf S_H(h_d^{(2)})\triangleright w)\bigr).
\end{aligned}\label{eq:hopf-induction-projection-right}
\end{gather}
\end{subequations}
Both sources carry the diagonal \(H^{\otimes d}\)-action, and \(U\otimes W\) carries the diagonal \(H\)-action.
\end{lemma}

\begin{proof}
For \(h\in H\), \(u\in U\) and \(w\in W\), the equalities \(\Delta^{(d-1)}(h)\triangleright u=h\triangleright u\) and \(\Delta^{(d-1)}(h)\triangleright w=h\triangleright w\) follow from the counit identities.
For \(x\in U\) or \(x\in W\), \(\Delta^{(d-1)}(h)\otimes_H x=1^{\otimes d}\otimes_H(h\triangleright x)\) by~\eqref{eq:hopf-balancing}.

Since \(\Delta_{H^{\otimes d}}\circ\Delta^{(d-1)}=(\Delta^{(d-1)}\otimes\Delta^{(d-1)})\circ\Delta\), the formulas
\[
\begin{aligned}
\Psi^{\mathrm L}(h_{[d]}\otimes_H(u\otimes w))
&=h_{[d]}\triangleright\bigl(u\otimes(1^{\otimes d}\otimes_H w)\bigr)\\
&=\sum(h_1^{(1)}\triangleright u)
\otimes\bigl((h_1^{(2)}\otimes h_{[2,d]})\otimes_H w\bigr),\\
\Psi^{\mathrm R}(h_{[d]}\otimes_H(u\otimes w))
&=h_{[d]}\triangleright\bigl((1^{\otimes d}\otimes_H u)\otimes w\bigr)
\end{aligned}
\]
respect the balancing relation~\eqref{eq:hopf-balancing} and define \(H^{\otimes d}\)-linear maps from \(H^{\otimes d}\otimes_H(U\otimes W)\) to the sources of~\eqref{eq:hopf-induction-projection-left} and~\eqref{eq:hopf-induction-projection-right}, respectively.

For \(h_{[d-1]}\in H^{\otimes(d-1)}\), the actions of \(\iota_1(h_{[d-1]})\) on \(U\) and \(\iota_d(h_{[d-1]})\) on \(W\) are both multiplication by \(\varepsilon(h_1)\cdots\varepsilon(h_{d-1})\). Thus, by~\eqref{eq:hopf-coefficient-identification} and the \(H^{\otimes d}\)-linearity of \(\Psi^{\mathrm L}\) and \(\Psi^{\mathrm R}\),
\[
\begin{aligned}
\Psi^{\mathrm L}\circ\theta_{1,U\otimes W}
&=(\mathrm{id}_U\otimes\theta_{1,W})
\circ(\beta_{H^{\otimes(d-1)},U}\otimes\mathrm{id}_W),\\
\Psi^{\mathrm R}\circ\theta_{d,U\otimes W}
&=\theta_{d,U}\otimes\mathrm{id}_W.
\end{aligned}
\]
It follows from Corollary~\ref{cor:hopf-coefficient-elimination}\textup{(i)} that both \(\Psi^{\mathrm L}\) and \(\Psi^{\mathrm R}\) are isomorphisms.

Applying \(\Psi^{\mathrm L}\) to the right-hand side of~\eqref{eq:hopf-induction-projection-left} gives
\[
\sum\bigl(h_1^{(1)}\mathsf S_H(h_1^{(3)})\triangleright u\bigr)
\otimes\bigl((h_1^{(2)}\otimes h_{[2,d]})\otimes_H w\bigr)
=u\otimes(h_{[d]}\otimes_H w),
\]
where the equality follows from cocommutativity and the antipode identity. Similarly, applying \(\Psi^{\mathrm R}\) to the right-hand side of~\eqref{eq:hopf-induction-projection-right} gives \((h_{[d]}\otimes_H u)\otimes w\) by the antipode identity. Thus \(\Phi^{\mathrm L}_{U,W}=(\Psi^{\mathrm L})^{-1}\) and \(\Phi^{\mathrm R}_{U,W}=(\Psi^{\mathrm R})^{-1}\).
\end{proof}

In~\eqref{eq:hopf-induction-projection-right}, the last Hopf factor \(h_d\) is replaced by \(h_d^{(1)}\), while \(\mathsf S_H(h_d^{(2)})\) acts on \(w\).

\begin{subequations}\label{eq:hopf-projection-j}
For \(d=m'\), Lemma~\ref{lem:hopf-projection-formulas} gives the first two arrows of the composite
\begin{equation}\label{eq:hopf-projection-j-map}
\begin{aligned}
&\Phi_j\colon\quad
V_{m{:}<j}\otimes C_{m'-1}^H(V)\otimes V_{m{:}>j}
\xrightarrow{\Phi^{\mathrm L}\otimes 1_{m{:}>j}}
\bigl(H^{\otimes m'}\otimes_H (V_{m{:}<j}\otimes V^{\otimes m'})\bigr)
\otimes V_{m{:}>j}\\[4pt]
&\xrightarrow{\ \Phi^{\mathrm R}\ }
H^{\otimes m'}\otimes_H(V_{m{:}<j}\otimes V^{\otimes m'}\otimes V_{m{:}>j})
\xrightarrow{\ \beta_{V^{\otimes(m'-1)},V_{m{:}>j}}\ }
H^{\otimes m'}\otimes_H(V^{\otimes r_m}\otimes V^{\otimes(m'-1)}).
\end{aligned}
\end{equation}
The last arrow is induced by \(\mathrm{id}_{V_{m{:}<j}\otimes V}\otimes\beta_{V^{\otimes(m'-1)},V_{m{:}>j}}\), which is \(H\)-linear by cocommutativity. Thus \(\Phi_j\) is an isomorphism of graded left \(H^{\otimes m'}\)-modules, and \(1_{[m-1]}\boxtimes\Phi_j\) gives the second arrow in~\eqref{eq:hopf-basic-composition-chain}.

Let \(a\in V_{m{:}<j}\), \(q\in C_{m'-1}^H(V)\) and \(b\in V_{m{:}>j}\) be homogeneous. For \(m'\geq2\), write \(q=\sum q^h_{[m']}\otimes_H q^v_{[m']}\), where \(q_i^h\in H\) and \(q_i^v\in V\). By~\eqref{eq:hopf-induction-projection-left} and~\eqref{eq:hopf-induction-projection-right},
\begin{equation}\label{eq:hopf-projection-j-values}
\begin{aligned}
\Phi_j(a\otimes q\otimes b)
={}&\sum(-1)^{|b||q^v_{[2,m']}|}
\bigl((q_1^h)^{(1)}\otimes q^h_{[2,m'-1]}
\otimes(q_{m'}^h)^{(1)}\bigr)\\
&\otimes_H\Bigl(
\bigl(\mathsf S_H((q_1^h)^{(2)})\triangleright a\bigr)
\otimes q_1^v\otimes
\bigl(\mathsf S_H((q_{m'}^h)^{(2)})\triangleright b\bigr)
\otimes q^v_{[2,m']}\Bigr).
\end{aligned}
\end{equation}
\end{subequations}
The second coproduct components of \(q_1^h\) and \(q_{m'}^h\) act through the antipode on \(a\) and \(b\), respectively. The sign comes from interchanging \(q^v_{[2,m']}\) and \(\mathsf S_H((q_{m'}^h)^{(2)})\triangleright b\).

For \(m'=1\), write \(q=1\otimes_H v\) with \(v\in V\). Then \(\Phi_j(a\otimes q\otimes b)=1\otimes_H(a\otimes v\otimes b)\).

\localheading{Extension of \(P\)}
In the target of \(\Phi_j\), the factors \(V^{\otimes r_m}\) and \(V^{\otimes(m'-1)}\) correspond to the last input block of \(P\) and the last \(m'-1\) outputs of \(Q\), respectively.

As in Lemma~\ref{lem:hopf-projection-formulas}, let the first \(m-1\) copies of \(H\) act on \(V^{\otimes(m'-1)}\) through the counit and the last copy diagonally. By the counit identities, \(V^{\otimes\mathbf r}\otimes V^{\otimes(m'-1)}\simeq\mathbf V_{[m-1]}\boxtimes(V^{\otimes r_m}\otimes V^{\otimes(m'-1)})\) as graded left \(H^{\otimes m}\)-modules, with the diagonal \(H^{\otimes m}\)-action on the left. For these diagonal actions, \(P\otimes\mathrm{id}_{V^{\otimes(m'-1)}}\) is \(H^{\otimes m}\)-linear of degree \(|P|\).

The last arrow in~\eqref{eq:hopf-basic-composition-chain} is induced from the \(H^{\otimes m}\)-linear composite
\begin{equation}\label{eq:hopf-extension-composite}
\mathbf V_{[m-1]}\boxtimes(V^{\otimes r_m}\otimes V^{\otimes(m'-1)})\xrightarrow{P\otimes\mathrm{id}_{V^{\otimes(m'-1)}}} C_{m-1}^H(V)\otimes V^{\otimes(m'-1)}\xrightarrow{\ \Phi^{\mathrm R}\ } H^{\otimes m}\otimes_H V^{\otimes M},
\end{equation}
where \(\Phi^{\mathrm R}\) is the isomorphism~\eqref{eq:hopf-induction-projection-right} with \(d=m\), \(U=V^{\otimes m}\) and \(W=V^{\otimes(m'-1)}\).

Let \(\rho\coloneqq\mathrm{id}_{H^{\otimes(m-1)}}\otimes\Delta^{(m'-1)}\colon H^{\otimes m}\to H^{\otimes M}\).

\begin{lemma}\label{lem:hopf-extension-identifications}
There are canonical isomorphisms of graded left \(H^{\otimes M}\)-modules
\begin{subequations}
\begin{gather}
\operatorname{Ind}_{\rho}\bigl(\mathbf V_{[m-1]}\boxtimes(V^{\otimes r_m}\otimes V^{\otimes(m'-1)})\bigr)\simeq \mathbf V_{[m-1]}\boxtimes\bigl(H^{\otimes m'}\otimes_H(V^{\otimes r_m}\otimes V^{\otimes(m'-1)})\bigr),\label{eq:hopf-extension-source}\\
\operatorname{Ind}_{\rho}(H^{\otimes m}\otimes_H V^{\otimes M})\simeq \operatorname{Ind}_{\Delta^{(M-1)}}(V^{\otimes M})=C_{M-1}^H(V).\label{eq:hopf-extension-target}
\end{gather}
\end{subequations}
\end{lemma}

\begin{proof}
Let \(h'_{[m-1]}\in H^{\otimes(m-1)}\), \(h_{[m']}\in H^{\otimes m'}\), \(\mathbf v_{[m-1]}\in\mathbf V_{[m-1]}\) and \(z\in V^{\otimes r_m}\otimes V^{\otimes(m'-1)}\). Since \(\rho(h'_{[m-1]}\otimes1)=h'_{[m-1]}\otimes1^{\otimes m'}\), balancing over \(H^{\otimes m}\) gives
\[
(h'_{[m-1]}\otimes h_{[m']})\otimes_{H^{\otimes m}}(\mathbf v_{[m-1]}\otimes z)=(1^{\otimes(m-1)}\otimes h_{[m']})\otimes_{H^{\otimes m}}\bigl((h'_{[m-1]}\triangleright\mathbf v_{[m-1]})\otimes z\bigr).
\]
The balancing relation for the last copy of \(H\) is precisely~\eqref{eq:hopf-balancing} with \(m\) replaced by \(m'\), since \(\rho(1^{\otimes(m-1)}\otimes h)=1^{\otimes(m-1)}\otimes\Delta^{(m'-1)}(h)\) for \(h\in H\). This proves~\eqref{eq:hopf-extension-source}, with inverse
\[
\mathbf v_{[m-1]}\otimes(h_{[m']}\otimes_H z)\longmapsto(1^{\otimes(m-1)}\otimes h_{[m']})\otimes_{H^{\otimes m}}(\mathbf v_{[m-1]}\otimes z).
\]

By coassociativity, \(\rho\circ\Delta^{(m-1)}=\Delta^{(M-1)}\), so~\eqref{eq:hopf-extension-target} follows from transitivity of induction. For \(h'_{[M]}\in H^{\otimes M}\), \(k_{[m]}\in H^{\otimes m}\) and \(v_{[M]}\in V^{\otimes M}\), \eqref{eq:hopf-extension-target} reads
\[
h'_{[M]}\otimes_{H^{\otimes m}}(k_{[m]}\otimes_H v_{[M]})\longmapsto h'_{[M]}\rho(k_{[m]})\otimes_H v_{[M]}.\qedhere
\]
\end{proof}

Under the identifications of Lemma~\ref{lem:hopf-extension-identifications}, the last arrow in~\eqref{eq:hopf-basic-composition-chain} is the \(H^{\otimes M}\)-linear map of degree \(|P|\) defined by
\begin{equation}\label{eq:hopf-extension-map}
\widetilde P\coloneqq\operatorname{Ind}_{\rho}\bigl(\Phi^{\mathrm R}\circ(P\otimes\mathrm{id})\bigr)\colon \mathbf V_{[m-1]}\boxtimes\bigl(H^{\otimes m'}\otimes_H(V^{\otimes r_m}\otimes V^{\otimes(m'-1)})\bigr)\longrightarrow C_{M-1}^H(V).
\end{equation}

\begin{lemma}\label{lem:hopf-extension}
Let \(P\in\mathcal E_H(V)(m,\mathbf r)\) be homogeneous. For \(\mathbf v_i\in V^{\otimes r_i}\), \(1\leq i\leq m\), write \(P(\mathbf v_{[m]})=\sum p^h_{[m]}\otimes_H p^v_{[m]}\), where \(p_i^h\in H\) and \(p_i^v\in V\) correspond to the \(i\)-th output of \(P\). For \(h_{[m']}\in H^{\otimes m'}\) and \(w\in V^{\otimes(m'-1)}\),
\begin{equation}\label{eq:hopf-extension}
\begin{aligned}
&\widetilde P\bigl(\mathbf v_{[m-1]},h_{[m']}\otimes_H(\mathbf v_m\otimes w)\bigr)\\
&\quad=\sum\bigl(p^h_{[m-1]}\otimes h_{[m']}\Delta^{(m'-1)}((p_m^h)^{(1)})\bigr)
\otimes_H\bigl(p^v_{[m]}\otimes(\mathsf S_H((p_m^h)^{(2)})\triangleright w)\bigr).
\end{aligned}
\end{equation}

By Corollary~\ref{cor:hopf-coefficient-elimination}\textup{(iii)}, we may write \(P(\mathbf v_{[m]})=\sum(p^h_{[m-1]}\otimes1)\otimes_H p^v_{[m]}\). Then
\begin{equation}\label{eq:hopf-extension-normalized}
\widetilde P\bigl(\mathbf v_{[m-1]},h_{[m']}\otimes_H(\mathbf v_m\otimes w)\bigr)
=\sum(p^h_{[m-1]}\otimes h_{[m']})\otimes_H(p^v_{[m]}\otimes w).
\end{equation}
\end{lemma}

\begin{proof}
By~\eqref{eq:hopf-extension-map} and the inverse of~\eqref{eq:hopf-extension-source}, the left-hand side of~\eqref{eq:hopf-extension} is the image under~\eqref{eq:hopf-extension-target} of
\[
(1^{\otimes(m-1)}\otimes h_{[m']})\otimes_{H^{\otimes m}}\Phi^{\mathrm R}\bigl(P(\mathbf v_{[m]})\otimes w\bigr).
\]
Expanding \(\Phi^{\mathrm R}\) by~\eqref{eq:hopf-induction-projection-right}, we find that the Hopf part of each summand is
\[
(1^{\otimes(m-1)}\otimes h_{[m']})\rho\bigl(p^h_{[m-1]}\otimes(p_m^h)^{(1)}\bigr)=p^h_{[m-1]}\otimes h_{[m']}\Delta^{(m'-1)}((p_m^h)^{(1)}).
\]
The vector part is \(p^v_{[m]}\otimes(\mathsf S_H((p_m^h)^{(2)})\triangleright w)\). Taking \(p_m^h=1\) gives~\eqref{eq:hopf-extension-normalized}.
\end{proof}

\localheading{Partial compositions}
For fixed \(m'\), only the first arrow in~\eqref{eq:hopf-basic-composition-chain} depends on \(Q\). The composite of the last two arrows inserts an arbitrary element \(q\in C_{m'-1}^H(V)\) at the input \(x_{m{:}j}\) of \(P\). Denote this \(H^{\otimes M}\)-linear map of degree \(|P|\) by
\begin{equation}\label{eq:hopf-tensor-insertion}
P\,{}_{m{:}j}\circ_1(-)\coloneqq\widetilde P\circ(1_{[m-1]}\boxtimes\Phi_j)\colon\mathbf V_{[m-1]}\boxtimes\bigl(V_{m{:}<j}\otimes C_{m'-1}^H(V)\otimes V_{m{:}>j}\bigr)\longrightarrow C_{M-1}^H(V).
\end{equation}

For \(m'\geq2\), the formula for \(P\,{}_{m{:}j}\circ_1(-)\) follows by applying~\eqref{eq:hopf-extension-normalized} to each summand in~\eqref{eq:hopf-projection-j-values}. For \(m'=1\), \(\Phi_j\) is the identity under the canonical identifications.

\begin{corollary}\label{cor:hopf-tensor-insertion}
Let \(\mathbf v_{[m-1]}\in\mathbf V_{[m-1]}\), \(a\in V_{m{:}<j}\), \(q\in C_{m'-1}^H(V)\) and \(b\in V_{m{:}>j}\) be homogeneous.

For \(m'\geq2\), fix an expansion \(q=\sum q^h_{[m']}\otimes_H q^v_{[m']}\), where \(q_i^h\in H\) and \(q_i^v\in V\). Write the Hopf and vector parts of each summand on the right-hand side of~\eqref{eq:hopf-projection-j-values} as \(h_{[m']}\) and \(\mathbf v_m\otimes w\), respectively, with \(\mathbf v_m\in V^{\otimes r_m}\), so that
\[
\begin{aligned}
h_{[m']}&=(q_1^h)^{(1)}\otimes q^h_{[2,m'-1]}\otimes(q_{m'}^h)^{(1)},\qquad w=q^v_{[2,m']},\\
\mathbf v_m&=\bigl(\mathsf S_H((q_1^h)^{(2)})\triangleright a\bigr)\otimes q_1^v\otimes\bigl(\mathsf S_H((q_{m'}^h)^{(2)})\triangleright b\bigr).
\end{aligned}
\]
By Corollary~\ref{cor:hopf-coefficient-elimination}\textup{(iii)}, we may write \(P(\mathbf v_{[m]})=\sum(p^h_{[m-1]}\otimes1)\otimes_H p^v_{[m]}\). Then
\begin{equation}\label{eq:hopf-tensor-insertion-values}
\bigl(P\,{}_{m{:}j}\circ_1(-)\bigr)(\mathbf v_{[m-1]},a,q,b)=\sum(-1)^{|b||w|}(p^h_{[m-1]}\otimes h_{[m']})\otimes_H(p^v_{[m]}\otimes w).
\end{equation}

For \(m'=1\), we have
\(
\bigl(P\,{}_{m{:}j}\circ_1(-)\bigr)(\mathbf v_{[m-1]},a,q,b)=P(\mathbf v_{[m-1]},a\otimes q\otimes b).
\)

\end{corollary}

\begin{definition}\label{def:hopf-insertions}
Let \(P\in\mathcal E_H(V)(m,\mathbf r)\) and \(Q\in\mathcal E_H(V)(m',\mathbf r')\) be homogeneous. For \(1\leq j\leq r_m\), define the basic partial composition by
\begin{equation}\label{eq:hopf-basic-map-insertion}
P\,{}_{m{:}j}\circ_1Q
\coloneqq\bigl(P\,{}_{m{:}j}\circ_1(-)\bigr)\circ
\bigl(1_{[m-1]}\boxtimes(1_{m{:}<j}\otimes Q\otimes1_{m{:}>j})\bigr).
\end{equation}
By~\eqref{eq:hopf-tensor-insertion}, the right-hand side is the composite in~\eqref{eq:hopf-basic-composition-chain}.

For \(1\leq i\leq m\), \(1\leq j\leq r_i\) and \(1\leq k\leq m'\), extend~\eqref{eq:hopf-basic-map-insertion} by the rotation formula~\eqref{eq:recover-substitution},
\begin{equation}\label{eq:hopf-indexed-map-insertion}
P\,{}_{i{:}j}\circ_kQ
\coloneqq
\sigma_M^{i-m}\cdot
\bigl(
(\sigma_m^{m-i}\cdot P)
\,{}_{m{:}j}\circ_1
(\sigma_{m'}^{1-k}\cdot Q)
\bigr),
\end{equation}
where the cyclic actions are given by~\eqref{eq:hopf-profile-cyclic-action}. Extend these operations by bilinearity.
\end{definition}

By construction, the basic partial composition~\eqref{eq:hopf-basic-map-insertion} is \(H^{\otimes M}\)-linear of degree \(|P|+|Q|\). Since the rotations preserve polylinearity and degree by Lemma~\ref{lem:hopf-ribbon-collection}, \eqref{eq:hopf-indexed-map-insertion} defines a degree-zero linear map
\[
{}_{i{:}j}\circ_k\colon
\mathcal E_H(V)(m,\mathbf r)\otimes
\mathcal E_H(V)(m',\mathbf r')
\longrightarrow
\mathcal E_H(V)(M,\mathbf r\,{}_{i{:}j}\circ_k\mathbf r').
\]

\begin{corollary}\label{cor:hopf-basic-composition-values}
Let \(P\) and \(Q\) be as in Definition~\ref{def:hopf-insertions} and fix \(1\leq j\leq r_m\). Let \(\mathbf v_{[m-1]}\in\mathbf V_{[m-1]}\), \(a\in V_{m{:}<j}\), \(b\in V_{m{:}>j}\) and \(\mathbf v'_t\in V^{\otimes r'_t}\) for \(1\leq t\leq m'\) be homogeneous.

Suppose that \(m'\geq2\). By Corollary~\ref{cor:hopf-coefficient-elimination}\textup{(iii)}, choose an expansion \(Q(\mathbf v'_{[m']})=\sum q^h_{[m']}\otimes_H q^v_{[m']}\) with \(q_{m'}^h=1\) in each summand. For \(q=Q(\mathbf v'_{[m']})\), the expressions for \(h_{[m']}\) and \(\mathbf v_m\) in Corollary~\ref{cor:hopf-tensor-insertion} reduce to
\[
h_{[m']}=(q_1^h)^{(1)}\otimes q^h_{[2,m']},\qquad
\mathbf v_m=\bigl(\mathsf S_H((q_1^h)^{(2)})\triangleright a\bigr)\otimes q_1^v\otimes b.
\]
Write \(P(\mathbf v_{[m]})=\sum(p^h_{[m-1]}\otimes1)\otimes_H p^v_{[m]}\). Then
\begin{equation}\label{eq:hopf-basic-insertion-values}
\begin{aligned}
&(P\,{}_{m{:}j}\circ_1Q)
(\mathbf v_{[m-1]},a,\mathbf v'_{[m']},b)\\
&\quad=\sum(-1)^\epsilon
(p^h_{[m-1]}\otimes(q_1^h)^{(1)}\otimes q^h_{[2,m']})
\otimes_H(p^v_{[m]}\otimes q^v_{[2,m']}),
\end{aligned}
\end{equation}
where \(\epsilon=|Q|(|\mathbf v_{[m-1]}|+|a|)+|b||q^v_{[2,m']}|\).

For \(m'=1\), we have
\begin{equation}\label{eq:hopf-single-output-insertion}
(P\,{}_{m{:}j}\circ_1Q)
(\mathbf v_{[m-1]},a,\mathbf v'_1,b)
=(-1)^{|Q|(|\mathbf v_{[m-1]}|+|a|)}
P(\mathbf v_{[m-1]},a\otimes Q(\mathbf v'_1)\otimes b).
\end{equation}
\end{corollary}

\begin{proof}
By~\eqref{eq:hopf-basic-map-insertion}, it suffices to substitute \(q=Q(\mathbf v'_{[m']})\) in Corollary~\ref{cor:hopf-tensor-insertion} and account for the sign \((-1)^{|Q|(|\mathbf v_{[m-1]}|+|a|)}\) from moving \(Q\) past \(\mathbf v_{[m-1]}\) and \(a\). For \(m'\geq2\), the second term of \(\epsilon\) comes from interchanging \(b\) and \(w=q^v_{[2,m']}\) in~\eqref{eq:hopf-tensor-insertion-values}.
\end{proof}

\begin{example}\label{ex:hopf-basic-insertion}
We illustrate formula~\eqref{eq:hopf-basic-insertion-values} by inserting the first output of a map of profile \((1,1)\) into the second input of a map of profile \((2)\).

Suppose that \(V\) is concentrated in degree zero. Let \(P\in\mathcal E_H(V)(1,(2))\) and \(Q\in\mathcal E_H(V)(2,(1,1))\), so that
\[
P\colon V^{\otimes2}\longrightarrow V,\qquad Q\colon V^{\boxtimes2}\longrightarrow H^{\otimes2}\otimes_H V^{\otimes2}
\]
are \(H\)-linear and \(H^{\otimes2}\)-linear, respectively. The composite \(P\,{}_{1{:}2}\circ_1Q\) has profile~\((2,1)\).

Let \(a,\mathbf v'_1,\mathbf v'_2\in V\) and suppose that \(Q(\mathbf v'_{[2]})=(q_1^h\otimes1)\otimes_H(q_1^v\otimes q_2^v)\) for some \(q_1^h\in H\) and \(q_1^v,q_2^v\in V\). Taking \(m=1\), \(m'=j=2\) and \(b=1\) in~\eqref{eq:hopf-basic-insertion-values}, we obtain
\[
(P\,{}_{1{:}2}\circ_1 Q)(a,\mathbf v'_{[2]})=\sum\bigl((q_1^h)^{(1)}\otimes1\bigr)\otimes_H\bigl(P(\mathsf S_H((q_1^h)^{(2)})\triangleright a,q_1^v)\otimes q_2^v\bigr).
\]

For \(H=\mathbb C[\partial]\) and \(q_1^h=\partial\), we have \(\Delta(\partial)=\partial\otimes1+1\otimes\partial\) and \(\mathsf S_H(\partial)=-\partial\). Thus
\[
(P\,{}_{1{:}2}\circ_1 Q)(a,\mathbf v'_{[2]})=(\partial\otimes1)\otimes_H(P(a,q_1^v)\otimes q_2^v)-(1\otimes1)\otimes_H(P(\partial a,q_1^v)\otimes q_2^v).
\]

For \(H=\mathbb C[S^{\pm1}]\) and \(q_1^h=S\), we have \(\Delta(S)=S\otimes S\) and \(\mathsf S_H(S)=S^{-1}\). Hence
\[
(P\,{}_{1{:}2}\circ_1 Q)(a,\mathbf v'_{[2]})=(S\otimes1)\otimes_H(P(S^{-1}a,q_1^v)\otimes q_2^v).
\]
\end{example}

In~\eqref{eq:hopf-basic-insertion-values} we chose an expansion of \(Q(\mathbf v'_{[m']})\) with \(q_{m'}^h=1\). In the proof of~\eqref{eq:ribbon-A1}, however, it is convenient to take \(q_t^h=1\) when \(R\) is inserted into the \(t\)-th input block of \(Q\). We therefore derive a formula for \(P\,{}_{i{:}j}\circ_k Q\) valid for an arbitrary expansion of \(Q(\mathbf v'_{[m']})\).

\begin{lemma}\label{lem:hopf-indexed-insertions}
Let \(P\) and \(Q\) be as in Definition~\ref{def:hopf-insertions}, with \(m'\geq2\), and fix \(1\leq i\leq m\), \(1\leq j\leq r_i\) and \(1\leq k\leq m'\). Let \(a\in V_{i{:}<j}\), \(b\in V_{i{:}>j}\), \(\mathbf v_t\in V^{\otimes r_t}\) for \(1\leq t\leq m\), \(t\ne i\), and \(\mathbf v'_t\in V^{\otimes r'_t}\) for \(1\leq t\leq m'\) be homogeneous.

Fix an expansion \(Q(\mathbf v'_{[m']})=\sum q^h_{[m']}\otimes_H q^v_{[m']}\), where \(q_t^h\in H\) and \(q_t^v\in V\). Set
\begin{equation}\label{eq:hopf-indexed-insertion-factors}
\begin{aligned}
h_{[m']}&=(q_k^h)^{(1)}\otimes\bigotimes_{t=1}^{m'-2}q_{k+t}^h\otimes(q_{k-1}^h)^{(1)},\qquad w=q^v_{[k+1,m']}\otimes q^v_{[k-1]},\\
\mathbf v_i&=(\mathsf S_H((q_k^h)^{(2)})\triangleright a)\otimes q_k^v\otimes(\mathsf S_H((q_{k-1}^h)^{(2)})\triangleright b).
\end{aligned}
\end{equation}
For \(k=1\), \(q^h_{k-1}=q^h_{m'}\), whereas \(q^v_{[k-1]}=1\) is the empty tensor. For each \(\mathbf v_i\) arising in~\eqref{eq:hopf-indexed-insertion-factors}, choose an expansion \(P(\mathbf v_{[m]})=\sum p^h_{[m]}\otimes_H p^v_{[m]}\) with \(p_i^h=1\) in every summand, as in Corollary~\ref{cor:hopf-coefficient-elimination}\textup{(iii)}. Then
\begin{equation}\label{eq:hopf-indexed-insertion-values}
\begin{aligned}
&(P\,{}_{i{:}j}\circ_kQ)(\mathbf v_{[i-1]},a,\mathbf v'_{[k,m']},\mathbf v'_{[k-1]},b,\mathbf v_{[i+1,m]})\\
&\quad=\sum(-1)^\epsilon(p^h_{[i-1]}\otimes h_{[m']}\otimes p^h_{[i+1,m]})\otimes_H(p^v_{[i]}\otimes w\otimes p^v_{[i+1,m]}),
\end{aligned}
\end{equation}
where \(\epsilon=|Q|(|\mathbf v_{[i-1]}|+|a|)+|\mathbf v'_{[k-1]}||\mathbf v'_{[k,m']}|+|q^v_{[k-1]}||q^v_{[k,m']}|+|w|\bigl(|b|+|\mathbf v_{[i+1,m]}|+|p^v_{[i+1,m]}|\bigr)\). By~\eqref{eq:substituted-profile}, the tensors of arguments in the \(i\)-th and \((i+m'-1)\)-st input blocks of the composite are \(a\otimes\mathbf v'_k\) and \(\mathbf v'_{k-1}\otimes b\), respectively.
\end{lemma}

\begin{proof}
By the cyclic action~\eqref{eq:hopf-profile-cyclic-action} and the partial composition~\eqref{eq:hopf-indexed-map-insertion},
\[
P\,{}_{i{:}j}\circ_k Q=\sigma_M^{i-m}\bigl((\sigma_m^{m-i}\cdot P)\,{}_{m{:}j}\circ_1(\sigma_{m'}^{1-k}\cdot Q)\bigr)\sigma_M^{m-i}.
\]
The last input block of \(\sigma_m^{m-i}\cdot P\) is the \(i\)-th input block of \(P\). Thus the two outer factors in the source of \(\Phi_j\) in~\eqref{eq:hopf-projection-j-map} are \(V_{i{:}<j}\) and \(V_{i{:}>j}\).

The permutation \(\sigma_M^{m-i}\) moves \(\mathbf v_{[i+1,m]}\) to the front. Since \((\mathrm{id}\otimes f)\beta=\beta(f\otimes\mathrm{id})\) for every homogeneous linear map \(f\), we may first evaluate \(\sigma_{m'}^{1-k}\cdot Q\) and apply \(\Phi_j\) in~\eqref{eq:hopf-tensor-insertion}, and then move \(\mathbf v_{[i+1,m]}\) to the front.

The map \(\sigma_{m'}^{1-k}\cdot Q\) thus acts on \((\mathbf v'_{[k,m']},\mathbf v'_{[k-1]})\) with \(\mathbf v_{[i-1]}\) and \(a\) to its left. The graded tensor product in~\eqref{eq:hopf-basic-map-insertion} contributes the term \(|Q|(|\mathbf v_{[i-1]}|+|a|)\) to \(\epsilon\). By~\eqref{eq:hopf-profile-cyclic-action} and~\eqref{eq:hopf-coefficient-rotation},
\[
(\sigma_{m'}^{1-k}\cdot Q)(\mathbf v'_{[k,m']},\mathbf v'_{[k-1]})=\sum(-1)^{|\mathbf v'_{[k-1]}||\mathbf v'_{[k,m']}|+|q^v_{[k-1]}||q^v_{[k,m']}|}(q^h_{[k,m']}\otimes q^h_{[k-1]})\otimes_H(q_k^v\otimes w).
\]
The permutations of the inputs and outputs of \(Q\) contribute the second and third terms of \(\epsilon\), respectively.

The first and last Hopf factors in this expansion are \(q_k^h\) and \(q_{k-1}^h\), respectively. Since \(\sigma_m^{m-i}\) moves \(p_i^h=1\) to the last position, Corollary~\ref{cor:hopf-tensor-insertion} applies with \(h_{[m']},\mathbf v_i\) and \(w\) as in~\eqref{eq:hopf-indexed-insertion-factors}. Rotating back by \(\sigma_M^{i-m}\) gives the Hopf and vector parts in~\eqref{eq:hopf-indexed-insertion-values}.

The rotations of \(P\) and of the composite interchange \(\mathbf v_{[i]}\) with \(\mathbf v_{[i+1,m]}\) twice and \(p^v_{[i]}\) with \(p^v_{[i+1,m]}\) twice. These contributions cancel in pairs.

It remains to account for the interchanges involving \(w\). Consider the arc of the corolla of \(P\) from \(x_{i{:}j}\) to \(o_1\) in cyclic order, excluding both endpoints. Before evaluating \(P\), move \(w\) past the inputs on this arc. After evaluation, move \(w\) back past the outputs on the same arc, so that it immediately follows \(p_i^v\). Since the \(H\)-actions preserve degrees, these interchanges contribute the last term of \(\epsilon\),
\[
|w|\bigl(\underbrace{|b|+|\mathbf v_{[i+1,m]}|}_{\text{inputs}}+\underbrace{|p^v_{[i+1,m]}|}_{\text{outputs}}\bigr).
\qedhere
\]
\end{proof}

\subsection{Associativity of partial compositions}\label{subsec:hopf-iterated-insertions}

We prove that the partial compositions defined by~\eqref{eq:hopf-basic-map-insertion} and~\eqref{eq:hopf-indexed-map-insertion} satisfy the associativity identities~\eqref{eq:ribbon-A1}--\eqref{eq:ribbon-A3}. Throughout this subsection, fix homogeneous maps \(P\in\mathcal E_H(V)(m,\mathbf r)\), \(Q\in\mathcal E_H(V)(m',\mathbf r')\) and \(R\in\mathcal E_H(V)(m'',\mathbf r'')\), with \(m,m',m''\geq1\), and set \(M=m+m'+m''-2\).

For homogeneous \(\mathbf v_i\in V^{\otimes r_i}\), \(\mathbf v'_k\in V^{\otimes r'_k}\) and \(\mathbf v''_t\in V^{\otimes r''_t}\), write
\[
\begin{gathered}
\textup{(a)}\;P(\mathbf v_{[m]})=\sum p^h_{[m]}\otimes_H p^v_{[m]},\qquad \textup{(b)}\;Q(\mathbf v'_{[m']})=\sum q^h_{[m']}\otimes_H q^v_{[m']},\\
\textup{(c)}\;R(\mathbf v''_{[m'']})=\sum r^h_{[m'']}\otimes_H r^v_{[m'']},
\end{gathered}
\]
where \(p_i^h,q_k^h,r_t^h\in H\) and \(p_i^v,q_k^v,r_t^v\in V\). Choose the expansions in \textup{(a)}--\textup{(c)} so that the vector factors are homogeneous and, in each summand,
\[
|p^v_{[m]}|=|P|+|\mathbf v_{[m]}|,\quad |q^v_{[m']}|=|Q|+|\mathbf v'_{[m']}|,\quad |r^v_{[m'']}|=|R|+|\mathbf v''_{[m'']}|.
\]
By Corollary~\ref{cor:hopf-coefficient-elimination}\textup{(iii)}, each expansion may be chosen so that the Hopf factor at any one prescribed position is \(1\) in every summand.

\begin{lemma}\label{lem:hopf-nested-insertions}
For \(1\leq i\leq m\), \(1\leq k\leq m'\), \(1\leq j_1\leq r_i\) and \(1\leq j_2\leq r'_k\), we have
\begin{equation*}\tag{\ref{eq:ribbon-A1}}
(P\,{}_{i{:}j_1}\circ_1 Q)\,{}_{(i+k-1){:}(j_2+\delta_{k1}(j_1-1))}\circ_1 R
=P\,{}_{i{:}j_1}\circ_1(Q\,{}_{k{:}j_2}\circ_1 R).
\end{equation*}
\end{lemma}

\begin{proof}
By Lemma~\ref{lem:associativity-reduction}, it suffices to take \(i=m\). Let \(u\in V^{\otimes(j_1-1)}\) and \(v\in V^{\otimes(r_m-j_1)}\) be the tensors of arguments at the inputs \(x_{m{:}t}\) with \(t<j_1\) and \(t>j_1\), respectively. Similarly, let \(u'\in V^{\otimes(j_2-1)}\) and \(v'\in V^{\otimes(r'_k-j_2)}\) be the tensors of arguments at \(x'_{k{:}t}\) with \(t<j_2\) and \(t>j_2\), respectively.

Take \(p_m^h=q_k^h=r_1^h=1\). For \(m''=1\), both composites substitute the value of \(R\) at \(x'_{k{:}j_2}\) by~\eqref{eq:hopf-indexed-map-insertion} and~\eqref{eq:hopf-single-output-insertion}.

Suppose that \(m''\geq2\). On the right of~\eqref{eq:ribbon-A1}, first insert \(o''_1\) at \(x'_{k{:}j_2}\) and then \(o'_1\) at \(x_{m{:}j_1}\). The vectors at these outputs are \(r_1^v\) in \textup{(c)} and \(q_1^v\) in \textup{(b)}, respectively. Applying~\eqref{eq:hopf-indexed-insertion-factors}--\eqref{eq:hopf-indexed-insertion-values} to \(Q\,{}_{k{:}j_2}\circ_1R\), we obtain
\[
\mathbf v'_k=u'\otimes r_1^v\otimes(\mathsf S_H((r_{m''}^h)^{(2)})\triangleright v'),\qquad h_{[m'+m''-1]}=q^h_{[k-1]}\otimes r^h_{[m''-1]}\otimes(r_{m''}^h)^{(1)}\otimes q^h_{[k+1,m']}.
\]
Here \(\mathbf v'_k\) is the \(k\)-th argument of \(Q\) in \textup{(b)}, and \(h_{[m'+m''-1]}\) is the Hopf part of the resulting summand in the evaluation of \(Q\,{}_{k{:}j_2}\circ_1R\). A second application of~\eqref{eq:hopf-indexed-insertion-factors} gives the last argument in \textup{(a)},
\[
\mathbf v_m=(\mathsf S_H(h_1^{(2)})\triangleright u)\otimes q_1^v\otimes(\mathsf S_H(h_{m'+m''-1}^{(2)})\triangleright v).
\]

On the left of~\eqref{eq:ribbon-A1}, first insert \(o'_1\) at \(x_{m{:}j_1}\). The input \(x'_{k{:}j_2}\) belongs to the \((m+k-1)\)-st input block of \(P\,{}_{m{:}j_1}\circ_1 Q\), following \(o_m\) if \(k=1\) and \(o'_k\) otherwise. For \(m'\geq2\), the \((m+k-1)\)-st Hopf factor is \(1\) by~\eqref{eq:hopf-indexed-insertion-factors}--\eqref{eq:hopf-indexed-insertion-values} since \(q_k^h=1\). For \(m'=1\), it is \(p_m^h=1\) by~\eqref{eq:hopf-single-output-insertion}. Inserting \(o''_1\) at \(x'_{k{:}j_2}\) replaces this factor by \(r^h_{[m''-1]}\otimes(r_{m''}^h)^{(1)}\).

For \(1<k<m'\), inserting \(R\) into \(Q\) leaves \(q_1^h\) and \(q_{m'}^h\) unchanged, so the actions on \(u\) and \(v\) agree in both orders of insertion. For \(k=1\), the arguments at the inputs between \(o_m\) and \(x'_{1{:}j_2}\) form \(u\otimes u'\). Both composites leave \(u\) unchanged since \(q_1^h=r_1^h=1\).

For \(k=m'\), the arguments following \(x'_{m'{:}j_2}\) in the last input block of \(P\,{}_{m{:}j_1}\circ_1Q\) form \(v'\otimes v\). The two actions in~\eqref{eq:ribbon-A1} agree since, for \(h=r_{m''}^h\),
\[
\sum h^{(1)}\otimes\bigl(\mathsf S_H(h^{(2)})\triangleright(v'\otimes v)\bigr)=\sum h^{(1)}\otimes(\mathsf S_H(h^{(3)})\triangleright v')\otimes(\mathsf S_H(h^{(2)})\triangleright v)
\]
by the anti-coalgebra property of \(\mathsf S_H\).

Thus the common Hopf and vector parts are
\[
p^h_{[m-1]}\otimes h_1^{(1)}\otimes h_{[2,m'+m''-2]}\otimes h_{m'+m''-1}^{(1)},\qquad p^v_{[m]}\otimes q^v_{[2,k]}\otimes r^v_{[2,m'']}\otimes q^v_{[k+1,m']}.
\]

We compare the Koszul signs in~\eqref{eq:ribbon-A1} for all \(m',m''\geq1\). By~\eqref{eq:hopf-indexed-map-insertion}, \eqref{eq:hopf-single-output-insertion} and~\eqref{eq:hopf-indexed-insertion-values}, in either order of insertion both \(Q\) and \(R\) move past \(\mathbf v_{[m-1]}\otimes u\), and \(R\) also moves past \(\mathbf v'_{[k-1]}\otimes u'\). Similarly, both \(q^v_{[2,m']}\) and \(r^v_{[2,m'']}\) move past \(v\), and \(r^v_{[2,m'']}\) also moves past \(v'\), \(\mathbf v'_{[k+1,m']}\) and \(q^v_{[k+1,m']}\). Thus the two Koszul signs agree.
\end{proof}

\begin{lemma}\label{lem:hopf-distinct-input-blocks}
For \(1\leq i<k\leq m\), \(1\leq j_1\leq r_i\) and \(1\leq j_2\leq r_k\), we have
\begin{equation*}\tag{\ref{eq:ribbon-A2a}}
(P\,{}_{i{:}j_1}\circ_1 Q)\,{}_{(k+m'-1){:}j_2}\circ_1 R=(-1)^{|Q||R|}(P\,{}_{k{:}j_2}\circ_1 R)\,{}_{i{:}j_1}\circ_1 Q.
\end{equation*}
\end{lemma}

\begin{proof}
By Lemma~\ref{lem:associativity-reduction}, it suffices to take \(k=m\). Choose \(p_m^h=q_{m'}^h=r_{m''}^h=1\), leaving the Hopf factor \(p_i^h\) at \(o_i\) arbitrary.

If \(m'=1\), the insertion of \(Q\) amounts to substituting \(Q(\mathbf v'_1)\) at \(x_{i{:}j_1}\) by~\eqref{eq:hopf-indexed-map-insertion} and~\eqref{eq:hopf-single-output-insertion}. Similarly, if \(m''=1\), we substitute \(R(\mathbf v''_1)\) at \(x_{m{:}j_2}\). Since the two inputs belong to distinct blocks, either substitution leaves the arguments of the other insertion unchanged. Thus the Hopf and vector parts agree in both orders.

Suppose that \(m',m''\geq2\). On the left of~\eqref{eq:ribbon-A2a}, first insert \(o'_1\) at \(x_{i{:}j_1}\). The rotation \(\sigma_m^{m-i}\) in~\eqref{eq:hopf-indexed-map-insertion} moves \(o_i\) to the last position, so that~\eqref{eq:hopf-extension} applies with last Hopf factor \(p_i^h\). After the rotation \(\sigma_{m+m'-1}^{i-m}\), the input \(x_{m{:}j_2}\) occupies position \((m+m'-1){:}j_2\) in the block following \(o_m\). Since the Hopf factor at \(o_m\) is still \(p_m^h=1\), \eqref{eq:hopf-basic-insertion-values} applies to the insertion of \(o''_1\) at \(x_{m{:}j_2}\).

On the right, inserting \(o''_1\) at \(x_{m{:}j_2}\) leaves the Hopf factor \(p_i^h\) at \(o_i\) unchanged. Thus the Hopf and vector parts in either order are
\[
\begin{aligned}
&p^h_{[i-1]}\otimes\bigl((q_1^h)^{(1)}\otimes q^h_{[2,m']}\bigr)\Delta^{(m'-1)}((p_i^h)^{(1)})\otimes p^h_{[i+1,m-1]}\otimes(r_1^h)^{(1)}\otimes r^h_{[2,m'']},\\
&p^v_{[i]}\otimes(\mathsf S_H((p_i^h)^{(2)})\triangleright q^v_{[2,m']})\otimes p^v_{[i+1,m]}\otimes r^v_{[2,m'']}.
\end{aligned}
\]

For all \(m',m''\geq1\), \(R\) moves past \(\mathbf v'_{[m']}\) on the left of~\eqref{eq:ribbon-A2a} and past \(q_1^v\) on the right. The tensor \(q^v_{[2,m']}\) moves past \(r_1^v\) on the left and past \(\mathbf v''_{[m'']}\) and \(r^v_{[2,m'']}\) on the right. All other interchanges coincide. The two Koszul signs differ by the factor \((-1)^{|Q||R|}\), since
\[
|R|(|\mathbf v'_{[m']}|+|q_1^v|)+|q^v_{[2,m']}|(|\mathbf v''_{[m'']}|+|r^v_{[m'']}|)\equiv |R|(|\mathbf v'_{[m']}|+|q^v_{[m']}|)\equiv |Q||R|\pmod 2,
\]
where the congruences follow from the degrees in \textup{(b)} and \textup{(c)}.
\end{proof}

\begin{lemma}\label{lem:hopf-same-input-block}
Let \(1\leq j_1<j_2\leq r_m\). Put \(j_2'=j_2-j_1+r'_{m'}\) for \(m'\geq2\) and \(j_2'=j_2+r'_1-1\) for \(m'=1\). Then
\begin{equation*}\tag{\ref{eq:ribbon-A2b}}
(P\,{}_{m{:}j_1}\circ_1 Q)\,{}_{(m+m'-1){:}j_2'}\circ_1 R=(-1)^{|Q||R|}(P\,{}_{m{:}j_2}\circ_1 R)\,{}_{m{:}j_1}\circ_1 Q.
\end{equation*}
\end{lemma}

\begin{proof}
Let \(u\in V^{\otimes(j_1-1)}\), \(v\in V^{\otimes(j_2-j_1-1)}\) and \(w\in V^{\otimes(r_m-j_2)}\) be the tensors of arguments at the inputs \(x_{m{:}t}\) with \(t<j_1\), \(j_1<t<j_2\) and \(t>j_2\), respectively.

Take \(p_m^h=q_{m'}^h=r_1^h=1\). By~\eqref{eq:hopf-single-output-insertion} and~\eqref{eq:hopf-indexed-insertion-factors}, the insertion of \(Q\) leaves the arguments following \(x_{m{:}j_1}\) unchanged, and that of \(R\) leaves the arguments preceding \(x_{m{:}j_2}\) unchanged. In particular, neither insertion changes \(v\).

If \(m'=1\), the insertion of \(Q\) amounts to substituting \(Q(\mathbf v'_1)\) at \(x_{m{:}j_1}\) by~\eqref{eq:hopf-single-output-insertion}. Since \(r_1^h=1\), the insertion of \(R\) leaves \(\mathbf v'_1\) unchanged on the left of~\eqref{eq:ribbon-A2b} and \(Q(\mathbf v'_1)\) unchanged on the right. The case \(m''=1\) is similar, since \(q_{m'}^h=1\).

Suppose that \(m',m''\geq2\). On the left of~\eqref{eq:ribbon-A2b}, after inserting \(o'_1\) at \(x_{m{:}j_1}\), the input \(x_{m{:}j_2}\) occupies position \((m+m'-1){:}j_2'\) in the block following \(o'_{m'}\). The Hopf factor at \(o'_{m'}\) is \(q_{m'}^h=1\) by~\eqref{eq:hopf-basic-insertion-values}.

On the right, after inserting \(o''_1\) at \(x_{m{:}j_2}\), the input \(x_{m{:}j_1}\) remains in the block following \(o_m\). The Hopf factor at \(o_m\) is \((r_1^h)^{(1)}=1\) by~\eqref{eq:hopf-indexed-insertion-factors}--\eqref{eq:hopf-indexed-insertion-values}.

The vectors at \(o'_1\) and \(o''_1\) are \(q_1^v\) in \textup{(b)} and \(r_1^v\) in \textup{(c)}, respectively. Thus, in either order of insertion, the last argument in \textup{(a)} is
\[
\mathbf v_m=(\mathsf S_H((q_1^h)^{(2)})\triangleright u)\otimes q_1^v\otimes v\otimes r_1^v\otimes(\mathsf S_H((r_{m''}^h)^{(2)})\triangleright w).
\]
By~\eqref{eq:hopf-indexed-insertion-values}, the two Hopf parts agree, with \(1\) in position \(m+m'-1\). Both vector parts are \(p^v_{[m]}\otimes q^v_{[2,m']}\otimes r^v_{[2,m'']}\).

For all \(m',m''\geq1\), both \(R\) and \(q^v_{[2,m']}\) move past \(v\) in either order of insertion. The terms involving \(|v|\) therefore agree on both sides of~\eqref{eq:ribbon-A2b}. The same calculation as in the proof of Lemma~\ref{lem:hopf-distinct-input-blocks} now gives the sign \((-1)^{|Q||R|}\).
\end{proof}

\begin{lemma}\label{lem:hopf-distinct-outputs}
For \(1\leq j_1\leq r_m\), \(1\leq j_2\leq r'_{m'}\) and \(2\leq j\leq m''\), we have
\begin{equation*}\tag{\ref{eq:ribbon-A3}}
P\,{}_{m{:}j_1}\circ_{m'+j-1}(Q\,{}_{m'{:}j_2}\circ_1R)=(-1)^{|P||Q|}\sigma_M^{m+m''-j}\cdot\bigl(Q\,{}_{m'{:}j_2}\circ_{m+m''-j+1}(P\,{}_{m{:}j_1}\circ_jR)\bigr).
\end{equation*}
\end{lemma}

\begin{proof}
Let \(u\in V^{\otimes(j_1-1)}\) and \(v\in V^{\otimes(r_m-j_1)}\) be the tensors of arguments at the inputs \(x_{m{:}t}\) with \(t<j_1\) and \(t>j_1\), respectively. Define \(u'\in V^{\otimes(j_2-1)}\) and \(v'\in V^{\otimes(r'_{m'}-j_2)}\) similarly for the input \(x'_{m'{:}j_2}\) of \(Q\).

Since \(o''_j\) and \(o''_1\) are inserted into the last input blocks of \(P\) and \(Q\), respectively, take \(p_m^h=1\) in \textup{(a)} and \(q_{m'}^h=1\) in \textup{(b)}. Then~\eqref{eq:hopf-indexed-insertion-factors}--\eqref{eq:hopf-indexed-insertion-values} apply in either order of insertion with the same expansion \textup{(c)}.

On the left of~\eqref{eq:ribbon-A3}, inserting \(o''_1\) at \(x'_{m'{:}j_2}\) places \(o''_j\) in position \(m'+j-1\). On the right, inserting \(o''_j\) at \(x_{m{:}j_1}\) places \(o''_1\) in position \(m+m''-j+1\).

The vectors at \(o''_j\) and \(o''_1\) in \textup{(c)} are \(r_j^v\) and \(r_1^v\), respectively. Applying~\eqref{eq:hopf-indexed-insertion-factors} twice on the left of~\eqref{eq:ribbon-A3} gives the last arguments in \textup{(a)} and \textup{(b)},
\[
\begin{aligned}
\mathbf v_m&=(\mathsf S_H((r_j^h)^{(2)})\triangleright u)\otimes r_j^v\otimes(\mathsf S_H((r_{j-1}^h)^{(2)})\triangleright v),\\
\mathbf v'_{m'}&=(\mathsf S_H((r_1^h)^{(2+\delta_{j2})})\triangleright u')\otimes r_1^v\otimes(\mathsf S_H((r_{m''}^h)^{(2+\delta_{j m''})})\triangleright v').
\end{aligned}
\]
For \(j=2\), the output in position \((m'+j-1)-1=m'\) of \(Q\,{}_{m'{:}j_2}\circ_1R\) is \(o'_{m'}\), with Hopf factor \((r_1^h)^{(1)}\) by~\eqref{eq:hopf-indexed-insertion-values}. Thus the actions on \(v\) and \(u'\) come from the same Hopf factor \(r_1^h\). Similarly, for \(j=m''\), the output in position \((m+m''-j+1)-1=m\) of \(P\,{}_{m{:}j_1}\circ_jR\) is \(o_m\), with Hopf factor \((r_{m''}^h)^{(1)}\). Thus the actions on \(u\) and \(v'\) come from \(r_{m''}^h\).

Reversing the order of insertion interchanges the second and third components of \(\Delta^{(2)}(r_1^h)\) when \(j=2\) and of \(\Delta^{(2)}(r_{m''}^h)\) when \(j=m''\). Both interchanges occur when \(j=m''=2\). By cocommutativity, \((2\,3)\cdot\Delta^{(2)}(h)=\Delta^{(2)}(h)\) for every \(h\in H\), so the sums agree.

Put \(h_t=(r_t^h)^{(1)}\) for \(t\in\{1,j-1,j,m''\}\) and \(h_t=r_t^h\) otherwise. By~\eqref{eq:hopf-indexed-insertion-values}, the Hopf and vector parts on the left of~\eqref{eq:ribbon-A3} are
\[
(p^h_{[m-1]}\otimes h_{[j,m'']})\otimes(q^h_{[m'-1]}\otimes h_{[j-1]}),\qquad (p^v_{[m]}\otimes r^v_{[j+1,m'']})\otimes(q^v_{[m']}\otimes r^v_{[2,j-1]}).
\]
The composite on the right of~\eqref{eq:ribbon-A3} has first output \(o'_1\) before applying \(\sigma_M^{m+m''-j}\). This permutation moves \(o_1,\ldots,o_m,o''_{j+1},\ldots,o''_{m''}\) to the front, restoring the displayed order of the Hopf and vector factors.

It remains to compare the Koszul signs. By~\eqref{eq:hopf-profile-cyclic-action}, the permutation \(\sigma_M^{-(m+m''-j)}\) moves the last \(m'+j-2\) input blocks to the front before evaluating the composite on the right of~\eqref{eq:ribbon-A3}. As in the proof of Lemma~\ref{lem:hopf-indexed-insertions}, naturality of the symmetry \(\beta\) allows us to arrange the tensor factors after evaluating \(R\) in the same order on both sides,
\[
\mathbf v_{[m]}\otimes r^v_{[j+1,m'']}\otimes\mathbf v'_{[m']}\otimes r^v_{[2,j-1]}.
\]

On both sides, \(Q\) moves past \(r^v_{[j+1,m'']}\). On the left of~\eqref{eq:ribbon-A3}, \(Q\) is evaluated before \(P\) and moves past \(\mathbf v_{[m]}\). On the right, \(P\) is evaluated first, so that \(Q\) moves past \(p^v_{[m]}\). Since \(|p^v_{[m]}|-|\mathbf v_{[m]}|=|P|\) by \textup{(a)}, the two signs differ by the factor \((-1)^{|P||Q|}\).
\end{proof}

\begin{theorem}\label{thm:hopf-ribbon-dioperad}
Let \(H\) be a cocommutative Hopf algebra over \(\mathbb C\), concentrated in degree zero, and let \(V\) be a graded left \(H\)-module. The graded vector spaces
\[
\mathcal E_H(V)(m,\mathbf r)=\operatorname{Hom}_{H^{\otimes m}}\bigl(V^{\otimes\mathbf r},H^{\otimes m}\otimes_H V^{\otimes m}\bigr),\qquad m\geq1,\quad \mathbf r\in\mathbb Z_{\geq0}^m,
\]
together with the rotations~\eqref{eq:hopf-profile-cyclic-action} and the partial compositions~\eqref{eq:hopf-basic-map-insertion}--\eqref{eq:hopf-indexed-map-insertion}, form a unital ribbon dioperad. Under the identification \(H\otimes_H V\simeq V\), its unit is \(\mathrm{id}_V\in\mathcal E_H(V)(1,(1))^0\).
\end{theorem}

\begin{proof}
By Lemma~\ref{lem:hopf-ribbon-collection}, \(\mathcal E_H(V)\) is a ribbon collection. The partial compositions obtained from the basic ones by~\eqref{eq:recover-substitution} are cyclically equivariant by Proposition~\ref{prop:basic-substitutions} and associative by Lemmas~\ref{lem:hopf-nested-insertions}--\ref{lem:hopf-distinct-outputs}. Thus \(\mathcal E_H(V)\) is a ribbon dioperad.

Let \(P\in\mathcal E_H(V)(m,\mathbf r)\). By~\eqref{eq:hopf-single-output-insertion}, \(P\,{}_{m{:}j}\circ_1\mathrm{id}_V=P\) for \(1\leq j\leq r_m\), and \(\mathrm{id}_V\,{}_{1{:}1}\circ_1P=P\) when \(m=1\). For \(m\geq2\), take \(p_m^h=1\) in \textup{(a)}. Applying~\eqref{eq:hopf-basic-insertion-values} with outer map \(\mathrm{id}_V\) and \(a=b=1\) gives the left unit identity since
\[
\sum(p_1^h)^{(1)}\varepsilon\bigl(\mathsf S_H((p_1^h)^{(2)})\bigr)=p_1^h.
\]
\end{proof}

For \(H=\mathbb C\), the canonical isomorphism \(C_{m-1}^{\mathbb C}(V)\simeq V^{\otimes m}\) induces
\[
\mathcal E_{\mathbb C}(V)(m,\mathbf r)\simeq\operatorname{Hom}_{\mathbb C}(V^{\otimes\mathbf r},V^{\otimes m})=\operatorname{End}^{\mathrm{rd}}_V(m,\mathbf r).
\]
Under this identification, the cyclic action~\eqref{eq:hopf-profile-cyclic-action} agrees with that of Example~\ref{ex:endomorphism-ribbon-dioperad}. Taking all Hopf factors equal to \(1\) in~\eqref{eq:hopf-basic-insertion-values} gives the basic partial composition with \(\mathbf u=\mathbf v_{[m-1]}\otimes a\), \(\mathbf v=\mathbf v'_{[m']}\) and \(\mathbf w=b\). Formula~\eqref{eq:hopf-single-output-insertion} gives the case \(m'=1\). Thus \(\mathcal E_{\mathbb C}(V)\simeq\operatorname{End}^{\mathrm{rd}}_V\) as unital ribbon dioperads.

\section{Higher cyclic cochains and the Maurer--Cartan equation}\label{sec:hopf-mc}

Applying the construction of~\S\ref{subsec:input-suspension} to the ribbon dioperad \(\mathcal E_H(V)\) of~\S\ref{sec:hopf-ribbon-dioperad}, we obtain the graded Lie algebra \(\mathfrak{hc}_H(V)\) of higher cyclic cochains (\S\ref{subsec:hopf-completed-cyclic-cochains}). Its Maurer--Cartan elements define curved \(2\)-pre-Calabi--Yau structures over \(H\) on \(V\) (\S\ref{subsec:hopf-curvature}).

In~\S\ref{subsec:hopf-positive-cochains} we introduce \(2\)-pre-Calabi--Yau structures and homotopy double Poisson structures over \(H\) by imposing conditions on the support of Maurer--Cartan elements. The two notions coincide when \(H\) is infinite-dimensional (Theorem~\ref{main:hopf-cochains}). In~\S\ref{subsec:hopf-special-cases} we specialize to double Poisson and double \(P_\infty\) structures over \(H\).

\subsection{Higher cyclic cochains and the necklace bracket}\label{subsec:hopf-completed-cyclic-cochains}
Let $V$ be a graded left \(H\)-module. 
In the notation of Definition~\ref{def:higher-cyclic-cochains}, set
\[
\mathfrak{hc}_H(V)\coloneqq\mathfrak g(\mathcal E_H(V))=\prod_{m\geq1,\ n\geq0}\left(\bigoplus_{|\mathbf r|=n}\mathcal E_H(V)(m,\mathbf r)\otimes\mathbb C e_n\right)^{C_m}.
\]
The elements of \(\mathfrak{hc}_H(V)\) are called \textit{higher cyclic (Hochschild) cochains of \(V\) over \(H\)}. A homogeneous cochain \(P\) of internal degree \(|P|\) in the \((m,n)\)-component has total degree \(\deg P=|P|+n-1\).

Applying Corollary~\ref{cor:total-bracket} to the ribbon dioperad \(\mathcal E_H(V)\) of Theorem~\ref{thm:hopf-ribbon-dioperad} gives the following result.

\begin{corollary}\label{cor:hopf-higher-cyclic-cochains}
The necklace bracket \([-,-]_{\mathrm{nec}}\) of~\eqref{eq:total-bracket} makes \(\mathfrak{hc}_H(V)\) a graded Lie algebra with respect to the total grading.
\end{corollary}

The total grading on \(\mathfrak{hc}_H(V)\) can be realized by suspending each input and the target of a polylinear map. For a profile \(\mathbf r=(r_1,\ldots,r_m)\), put \(n=|\mathbf r|\). The (de)suspension maps induce an isomorphism of graded vector spaces
\begin{equation}\label{eq:hopf-suspended-maps}
\begin{aligned}
(\mathcal E_H(V)\otimes^{\mathrm H}\mathcal S^{1,0})(m,\mathbf r)
&\xrightarrow{\sim}
\operatorname{Hom}_{H^{\otimes m}}
\bigl((V[1])^{\otimes\mathbf r},C_{m-1}^H(V)[1]\bigr),\\
P_{\mathbf r}\otimes e_n
&\longmapsto
P^{\mathbf r}\coloneqq
\mathsf s P_{\mathbf r}(\mathsf s^{-1})^{\otimes n}.
\end{aligned}
\end{equation}
Here \(V[1]\) and \(C_{m-1}^H(V)[1]\) inherit the \(H\)-action on \(V\) and the \(H^{\otimes m}\)-action on \(C_{m-1}^H(V)\), respectively. For homogeneous \(P_{\mathbf r}\), we have \(|P^{\mathbf r}|=|P_{\mathbf r}|+n-1=|P_{\mathbf r}\otimes e_n|\).

Let \(\sigma_m\colon(V[1])^{\otimes\mathbf r}\xrightarrow{\sim}(V[1])^{\otimes(\sigma_m\cdot\mathbf r)}\) be the cyclic permutation of the input blocks. On \(C_{m-1}^H(V)[1]\), the rotation~\eqref{eq:hopf-coefficient-rotation} induces the action \(\sigma_m(\mathsf s z)=\mathsf s(\sigma_m z)\) for \(z\in C_{m-1}^H(V)\). As in~\eqref{eq:hopf-profile-cyclic-action}, set
\[
\sigma_m\cdot P^{\mathbf r}\coloneqq\sigma_m P^{\mathbf r}\sigma_m^{-1}\colon(V[1])^{\otimes(\sigma_m\cdot\mathbf r)}\longrightarrow C_{m-1}^H(V)[1].
\]

Fix \(P_{\mathbf r}\in\mathcal E_H(V)(m,\mathbf r)\), \(m'\geq1\) and \(1\leq j\leq r_m\). Put \(p=r_1+\cdots+r_{m-1}+j=n-r_m+j\), so that \(x_{m{:}j}\) is the \(p\)-th input of \(P_{\mathbf r}\). With the action on the source as in~\eqref{eq:hopf-tensor-insertion}, define the suspended \(H^{\otimes(m+m'-1)}\)-linear map
\begin{equation}\label{eq:hopf-suspended-tensor-insertion}
\begin{aligned}
P^{\mathbf r}\,{}_{m{:}j}\circ_1(-)&\colon (V[1])^{\otimes(p-1)}\otimes C_{m'-1}^H(V)[1]\otimes(V[1])^{\otimes(n-p)}\longrightarrow C_{m+m'-2}^H(V)[1],\\
P^{\mathbf r}\,{}_{m{:}j}\circ_1(-)&\coloneqq\mathsf s\bigl(P_{\mathbf r}\,{}_{m{:}j}\circ_1(-)\bigr)\bigl((\mathsf s^{-1})^{\otimes(p-1)}\otimes\mathsf s^{-1}\otimes(\mathsf s^{-1})^{\otimes(n-p)}\bigr).
\end{aligned}
\end{equation}

For a second profile \(\mathbf r'=(r'_1,\ldots,r'_{m'})\), let \(Q_{\mathbf r'}\in\mathcal E_H(V)(m',\mathbf r')\) and denote its suspension by \(Q^{\mathbf r'}\). Define the basic partial composition by
\begin{equation}\label{eq:hopf-suspended-map-insertion}
P^{\mathbf r}\,{}_{m{:}j}\circ_1Q^{\mathbf r'}\coloneqq\bigl(P^{\mathbf r}\,{}_{m{:}j}\circ_1(-)\bigr)\circ\bigl(\mathrm{id}_{V[1]}^{\otimes(p-1)}\otimes Q^{\mathbf r'}\otimes\mathrm{id}_{V[1]}^{\otimes(n-p)}\bigr).
\end{equation}
Again, the rotation formula~\eqref{eq:recover-substitution} determines the remaining partial compositions.

\begin{proposition}\label{prop:hopf-input-suspension}
The isomorphisms~\eqref{eq:hopf-suspended-maps} are compatible with the cyclic actions and partial compositions.

More precisely, let \(P_{\mathbf r}\in\mathcal E_H(V)(m,\mathbf r)\) and \(Q_{\mathbf r'}\in\mathcal E_H(V)(m',\mathbf r')\) be homogeneous, with \(n=|\mathbf r|\) and \(n'=|\mathbf r'|\). Then
\begin{equation}\label{eq:hopf-suspended-rotation}
\sigma_m P^{\mathbf r}\sigma_m^{-1}=(-1)^{r_m(n-r_m)}\mathsf s(\sigma_m\cdot P_{\mathbf r})(\mathsf s^{-1})^{\otimes n},
\end{equation}
and, for \(1\leq j\leq r_m\),
\begin{equation}\label{eq:hopf-suspended-substitution}
P^{\mathbf r}\,{}_{m{:}j}\circ_1Q^{\mathbf r'}=(-1)^{(n-1)|Q_{\mathbf r'}|+(r_m-j)(n'-1)}\mathsf s(P_{\mathbf r}\,{}_{m{:}j}\circ_1Q_{\mathbf r'})(\mathsf s^{-1})^{\otimes(n+n'-1)}.
\end{equation}
\end{proposition}

\begin{proof}
By Lemma~\ref{lem:input-signs} and the rotation formula~\eqref{eq:recover-substitution}, it suffices to prove~\eqref{eq:hopf-suspended-rotation} and~\eqref{eq:hopf-suspended-substitution}.

Since \(\sigma_m(\mathsf s z)=\mathsf s(\sigma_m z)\) for \(z\in C_{m-1}^H(V)\), the sign in~\eqref{eq:hopf-suspended-rotation} comes only from the cyclic permutation of the input blocks. This permutation moves the last \(r_m\) copies of \(\mathsf s^{-1}\) past the first \(n-r_m\) copies, giving the sign \((-1)^{r_m(n-r_m)}\).

For~\eqref{eq:hopf-suspended-substitution}, put \(p=n-r_m+j\). By~\eqref{eq:hopf-suspended-tensor-insertion}, \eqref{eq:hopf-suspended-map-insertion} and the Koszul sign rule,
\[
\begin{aligned}
P^{\mathbf r}\,{}_{m{:}j}\circ_1Q^{\mathbf r'}&=(-1)^{(n-p)|Q^{\mathbf r'}|}\mathsf s\bigl(P_{\mathbf r}\,{}_{m{:}j}\circ_1(-)\bigr)\bigl((\mathsf s^{-1})^{\otimes(p-1)}\otimes \mathsf s^{-1}Q^{\mathbf r'}\otimes(\mathsf s^{-1})^{\otimes(n-p)}\bigr)\\
&=(-1)^{(n-p)|Q^{\mathbf r'}|}(-1)^{(p-1)|Q_{\mathbf r'}|}\mathsf s(P_{\mathbf r}\,{}_{m{:}j}\circ_1Q_{\mathbf r'})(\mathsf s^{-1})^{\otimes(n+n'-1)}.
\end{aligned}
\]
In the second equality we used \(\mathsf s^{-1}Q^{\mathbf r'}=Q_{\mathbf r'}(\mathsf s^{-1})^{\otimes n'}\) and the definition of the basic partial composition in~\eqref{eq:hopf-basic-map-insertion}. Since \(|Q^{\mathbf r'}|=|Q_{\mathbf r'}|+n'-1\) and \(n-p=r_m-j\), the two signs combine to give~\eqref{eq:hopf-suspended-substitution}.
\end{proof}

By Proposition~\ref{prop:hopf-input-suspension}, suspension induces an isomorphism of graded Lie algebras
\begin{equation}\label{eq:hopf-suspended-cyclic-cochains}
\mathfrak{hc}_H(V)\cong\prod_{m\geq1}\left(\prod_{\mathbf r\in\mathbb Z_{\geq0}^m}\operatorname{Hom}_{H^{\otimes m}}\bigl((V[1])^{\otimes\mathbf r},C_{m-1}^H(V)[1]\bigr)\right)^{C_m}.
\end{equation}
Under~\eqref{eq:hopf-suspended-cyclic-cochains}, a higher cyclic cochain \(P\) is represented by a family of \(H^{\otimes m}\)-linear maps
\[
P^{\mathbf r}\colon(V[1])^{\otimes\mathbf r}\longrightarrow C_{m-1}^H(V)[1],\qquad \mathbf r\in\mathbb Z_{\geq0}^m,\quad m\geq1,
\]
satisfying the cyclicity condition \(P^{\sigma_m\cdot\mathbf r}=\sigma_m P^{\mathbf r}\sigma_m^{-1}\).

\begin{notation}\label{not:hopf-cochain-components}
Write \(P^{m;n}=(P^{\mathbf r})_{|\mathbf r|=n}\) for the component of \(P\) with \(m\) outputs and \(n\) inputs, and \(P^m\coloneqq(P^{m;n})_{n\geq0}\) for its component with \(m\) outputs. A cochain \(P\) is \textit{supported} on a set of profiles if \(P^{\mathbf r}=0\) for every profile \(\mathbf r\) outside this set.
\end{notation}

Let \(P,Q\in\mathfrak{hc}_H(V)\). The component of their necklace product with \(M\geq1\) outputs and \(N\geq0\) inputs is given by
\begin{equation}\label{eq:hopf-completed-product}
(P\circ_{\mathrm{nec}}Q)^{M;N}=\smashoperator{\sum_{\substack{m+m'=M+1\\n+n'=N+1}}}P^{m;n}\circ_{\mathrm{nec}}Q^{m';n'}=\smashoperator[l]{\sum_{\substack{m+m'=M+1\\n+n'=N+1}}}\sum_{k=0}^{M-1}\sigma_M^k\cdot\Bigl(\sum_{\substack{|\mathbf r|=n\\|\mathbf r'|=n'}}\sum_{j=1}^{r_m}P^{\mathbf r}\,{}_{m{:}j}\circ_1 Q^{\mathbf r'}\Bigr),
\end{equation}
where \(m,m',n\geq1\), \(n'\geq0\) and \(\mathbf r,\mathbf r'\) range over profiles of lengths \(m,m'\), respectively. The first equality is the convolution formula~\eqref{eq:componentwise-product}. The second follows from~\eqref{eq:invariant-product} with the basic partial compositions~\eqref{eq:hopf-suspended-map-insertion}.

Suppose  that \(Q\) is supported on profiles of length one, then only the terms with \(m'=1\) and \(m=M\) contribute to~\eqref{eq:hopf-completed-product}. For \(1\leq i\leq M\), the rotation \(\sigma_M^{i-M}\) sends the last input block to the \(i\)-th block. By~\eqref{eq:recover-substitution} and the cyclicity of \(P\), we obtain, after reindexing the profiles,
\[
\sigma_M^{i-M}\cdot\Biggl(\sum_{|\mathbf r|=n}\sum_{j=1}^{r_M}P^{\mathbf r}\,{}_{M{:}j}\circ_1 Q^{(n')}\Biggr)=\sum_{|\mathbf r|=n}\sum_{j=1}^{r_i}P^{\mathbf r}\,{}_{i{:}j}\circ_1 Q^{(n')}.
\]
As \(i\) runs from \(1\) to \(M\), the rotations \(\sigma_M^{i-M}\) run through \(C_M\). Thus~\eqref{eq:hopf-completed-product} becomes
\begin{equation}\label{eq:hopf-one-output-product}
(P\circ_{\mathrm{nec}}Q)^{M;N}=\sum_{n+n'=N+1}\sum_{|\mathbf r|=n}\sum_{i=1}^M\sum_{j=1}^{r_i}P^{\mathbf r}\,{}_{i{:}j}\circ_1 Q^{(n')},
\end{equation}
where \(n\geq1\), \(n'\geq0\) and \(\mathbf r\) ranges over profiles of length \(M\).

Under the identification \(C_0^H(V)[1]\simeq V[1]\), the identity map \(\mathrm{id}_{V[1]}\) defines a cochain of degree zero supported on the profile \((1)\).

\begin{lemma}\label{lem:hopf-identity-bracket}
For \(P\in\mathfrak{hc}_H(V)\), \(m\geq1\) and \(n\geq0\), we have
\begin{equation}\label{eq:hopf-identity-bracket}
[\mathrm{id}_{V[1]},P]_{\mathrm{nec}}^{m;n}=(m-n)P^{m;n}.
\end{equation}
\end{lemma}

\begin{proof}
By Theorem~\ref{thm:hopf-ribbon-dioperad} and Proposition~\ref{prop:hopf-input-suspension}, \(\mathrm{id}_{V[1]}\) is the unit for the partial compositions. Hence~\eqref{eq:hopf-completed-product} and~\eqref{eq:hopf-one-output-product} give, respectively,
\[
\begin{aligned}
(\mathrm{id}_{V[1]}\circ_{\mathrm{nec}}P)^{m;n}&=\sum_{k=0}^{m-1}\sigma_m^k\cdot P^{m;n}=mP^{m;n},\\
(P\circ_{\mathrm{nec}}\mathrm{id}_{V[1]})^{m;n}&=\sum_{|\mathbf r|=n}\sum_{i=1}^m r_iP^{\mathbf r}=nP^{m;n},
\end{aligned}
\]
where the last equalities follow from the cyclic invariance of \(P^{m;n}\) and the identity \(\sum_{i=1}^m r_i=n\), respectively.
\end{proof}

\begin{remark}\label{rem:hopf-cochains-over-C}
For \(H=\mathbb C\), the factor with \(p\) outputs in~\eqref{eq:hopf-suspended-cyclic-cochains} is the space in~\cite[(7.6)]{Yeung22b} for \(A=V\) and the \((1,0)\)-twist, written in cohomological grading. For the necklace bracket on higher cyclic cochains, see Kontsevich, Takeda and Vlassopoulos~\cite[\S3.1 and Definition~3.9]{KTV25} with \(d=2\).
\end{remark}

\subsection{The Maurer--Cartan equation and curvature}\label{subsec:hopf-curvature}

Equip the graded Lie algebra \(\mathfrak{hc}_H(V)\) of Corollary~\ref{cor:hopf-higher-cyclic-cochains} with zero differential.

\begin{definition}[{cf.~\cite[Definition~2.41]{LV25}}]\label{def:hopf-cyclic-mc}
A \textit{curved \(2\)-pre-Calabi--Yau structure over \(H\)} on a graded left \(H\)-module \(V\) is a Maurer--Cartan element of \(\mathfrak{hc}_H(V)\), i.e.\ an element \(\alpha\in\mathfrak{hc}_H(V)^1\) satisfying
\begin{equation}\label{eq:hopf-cyclic-mc}
\frac12[\alpha,\alpha]_{\mathrm{nec}}=\alpha\circ_{\mathrm{nec}}\alpha=0.
\end{equation}
\end{definition}

Let \(\alpha\) be a curved \(2\)-pre-Calabi--Yau structure over \(H\) on \(V\). By~\eqref{eq:hopf-suspended-maps}, each component \(\alpha^{\mathbf r}\) is the suspension of a polylinear map \(\alpha_{\mathbf r}\) of internal degree \(2-|\mathbf r|\).

Write \(d\coloneqq\alpha^1=(d^n)_{n\geq0}\) for the one-output component of \(\alpha\), where
\[
d^n\coloneqq\alpha^{1;n}=\alpha^{(n)}=\mathsf s\,m_n(\mathsf s^{-1})^{\otimes n}\colon(V[1])^{\otimes n}\longrightarrow V[1],\qquad n\geq0,
\]
and \(m_n\coloneqq\alpha_{(n)}\colon V^{\otimes n}\to V\) is \(H\)-linear of degree \(2-n\).

For \(n=0\), the source of \(m_0\) is the trivial \(H\)-module \(\mathbb C\). Recall that for any graded left \(H\)-module \(W\), evaluation at \(1\) identifies \(\operatorname{Hom}_H(\mathbb C,W)\) with \(W^H\coloneqq\{w\in W\mid h\triangleright w=\varepsilon(h)w\text{ for all }h\in H\}\). The element \(m_0(1)\in(V^H)^2\), also denoted by \(m_0\), is the \textit{curvature} of \(\alpha\). Thus \(d^0(1)=\mathsf s m_0\).

\begin{proposition}\label{prop:hopf-one-output-mc}
The one-output component of a curved \(2\)-pre-Calabi--Yau structure over \(H\) determines a curved \(A_\infty\)-algebra structure on \(V\) in graded left \(H\)-modules. More precisely, the suspended maps \(d^n\) satisfy
\begin{equation}\label{eq:hopf-suspended-ainfty}
\sum_{i+j+k=N}d^{i+1+k}\bigl(\mathrm{id}_{V[1]}^{\otimes i}\otimes d^j\otimes\mathrm{id}_{V[1]}^{\otimes k}\bigr)=0,\qquad N\geq0,
\end{equation}
where \(i,j,k\geq0\). Equivalently, the maps \(m_n\) satisfy
\begin{gather}
\sum_{i+j+k=N}(-1)^{ij+k}m_{i+1+k}\bigl(\mathrm{id}_V^{\otimes i}\otimes m_j\otimes\mathrm{id}_V^{\otimes k}\bigr)=0,\qquad N\geq0.\label{eq:hopf-unsuspended-ainfty}\\
\intertext{In particular, for \(N=0,1\), we obtain}
m_1(m_0)=0,\qquad m_1(m_1(a))=m_2(m_0,a)-m_2(a,m_0),\qquad a\in V.\label{eq:hopf-low-curvature}
\end{gather}
\end{proposition}

\begin{proof}
For \(M=1\), we have \(m=m'=1\), and \(C_1\) is trivial. Thus~\eqref{eq:hopf-completed-product} and~\eqref{eq:hopf-cyclic-mc}~give
\[
0=(\alpha\circ_{\mathrm{nec}}\alpha)^{1;N}=\sum_{n+n'=N+1}\sum_{\ell=1}^{n}d^n\,{}_{1{:}\ell}\circ_1d^{n'}=\sum_{i+j+k=N}d^{i+1+k}\,{}_{1{:}i+1}\circ_1d^j,
\]
where \(i=\ell-1\), \(j=n'\) and \(k=n-\ell\). This is~\eqref{eq:hopf-suspended-ainfty} by Corollary~\ref{cor:hopf-tensor-insertion} and~\eqref{eq:hopf-suspended-tensor-insertion}--\eqref{eq:hopf-suspended-map-insertion} in this case. Since \(|m_j|=2-j\), the exponent in~\eqref{eq:hopf-suspended-substitution} is \((i+k)(2-j)+k(j-1)\equiv ij+k{\pmod 2}\). Hence~\eqref{eq:hopf-suspended-ainfty} is the suspension of~\eqref{eq:hopf-unsuspended-ainfty} by~\eqref{eq:hopf-single-output-insertion}.
\end{proof}

Getzler and Jones~\cite[\S1]{GJ90} write the suspended identities~\eqref{eq:hopf-suspended-ainfty} with \(b_j\) in place of \(d^j\). In~\eqref{eq:hopf-unsuspended-ainfty} we follow the sign convention of Dotsenko, Shadrin and Vallette~\cite[\S4.1]{DSV23}, using cohomological grading.

The curvature also enters the Maurer--Cartan equations with several outputs. Write \(\alpha=d^0+\beta\), where \(d^0\) is supported on the profile \((0)\). Since \(d^0\) has no inputs, \(d^0\circ_{\mathrm{nec}}\alpha=0\), and~\eqref{eq:hopf-cyclic-mc} reduces to
\begin{equation}\label{eq:hopf-mc-curvature}
\beta\circ_{\mathrm{nec}}\beta+\beta\circ_{\mathrm{nec}}d^0=0.
\end{equation}
For \(\mathbf r=(r_1,\ldots,r_m)\), formula~\eqref{eq:hopf-one-output-product} gives
\[
(\beta\circ_{\mathrm{nec}}d^0)^{\mathbf r}=\sum_{i=1}^m\sum_{j=1}^{r_i+1}\beta^{(r_1,\ldots,r_i+1,\ldots,r_m)}\,{}_{i{:}j}\circ_1d^0.
\]
In particular, if \(r_i=0\), the summand with index \(i\) arises by inserting \(d^0\) into the sole input of the \(i\)-th block.

\subsection{Pre-Calabi--Yau structures over Hopf algebras}\label{subsec:hopf-positive-cochains}

The vanishing of the curvature excludes the profile \((0)\), but a profile with several outputs may still have empty input blocks.

\begin{convention}\label{conv:hopf-positive-cochains}
A higher cyclic cochain \(P\in\mathfrak{hc}_H(V)\) is \textit{noncurved} if \(P^{(0)}=0\), and \textit{positive} if it is supported on profiles with no empty input blocks.
\end{convention}

Write \(\mathfrak{hc}_H^{\mathrm{nc}}(V)\) and \(\mathfrak{hc}_H^+(V)\) for the graded subspaces of noncurved and positive higher cyclic cochains, respectively. Then
\begin{equation}\label{eq:hopf-positive-inclusions}
\mathfrak{hc}_H^+(V)\subseteq\mathfrak{hc}_H^{\mathrm{nc}}(V)\subseteq\mathfrak{hc}_H(V).
\end{equation}
Both subspaces are closed under the necklace product and hence are graded Lie subalgebras. Indeed, for \(P,Q\in\mathfrak{hc}_H(V)\), only the term with \(m=m'=n=1\) and \(n'=0\) contributes to the component of profile \((0)\) in~\eqref{eq:hopf-completed-product}. Thus
\[
(P\circ_{\mathrm{nec}}Q)^{(0)}=P^{(1)}\,{}_{1{:}1}\circ_1 Q^{(0)}=P^{(1)}\circ Q^{(0)},
\]
which vanishes if \(Q\) is noncurved. By~\eqref{eq:substituted-profile}, the profile \(\mathbf r\,{}_{m{:}j}\circ_1\mathbf r'\) has positive entries whenever both \(\mathbf r\) and \(\mathbf r'\) do. Since cyclic rotations preserve this property, \eqref{eq:hopf-completed-product} implies that the necklace product of two positive cochains is positive.

\begin{definition}[{cf.~\cite[Definition~3.1 and Proposition~3.4]{LV25}}]\label{def:hopf-pre-calabi-yau}
A \textit{\(2\)-pre-Calabi--Yau structure over \(H\)} on a graded left \(H\)-module \(V\) is a curved \(2\)-pre-Calabi--Yau structure \(\alpha\) with vanishing curvature, i.e.\ a Maurer--Cartan element of \(\mathfrak{hc}_H^{\mathrm{nc}}(V)\). If \(\alpha\in\mathfrak{hc}_H^+(V)\), we call it a \textit{homotopy double Poisson structure over \(H\)}.
\end{definition}

Let \(\alpha\) be a \(2\)-pre-Calabi--Yau structure over \(H\) on \(V\). For each profile \(\mathbf r=(r_1,\ldots,r_m)\), write
\[
m_{r_1,\ldots,r_m}\coloneqq\alpha_{\mathbf r}\colon V^{\otimes r_1}\boxtimes\cdots\boxtimes V^{\otimes r_m}\longrightarrow C_{m-1}^H(V)
\]
for its \(H^{\otimes m}\)-linear structure map of internal degree \(2-|\mathbf r|\).
For homogeneous elements \(a,b,c\in V\), we write, for instance, \(m_{2,0,1}(a,b\mid 1\mid c)\) for \(\alpha_{(2,0,1)}((a\otimes b)\otimes 1\otimes c)\). Here the vertical bars separate consecutive input blocks.

Since \(m_0=0\), Proposition~\ref{prop:hopf-one-output-mc} implies that the one-output structure maps \(m_n\), \(n\geq1\), define an \(A_\infty\)-algebra structure on \(V\) in graded left \(H\)-modules. In particular, \(m_1^2=0\). For \(H=\mathbb C\), see Yeung~\cite[Definition~7.4]{Yeung22b} with \(n=2\) and \((V,m_1)\) as the underlying complex.

\begin{remark}\label{rem:hopf-shifted-structures}
Replacing the \((1,0)\)-twist of \(\mathcal E_H(V)\) by its \((a,b)\)-twist in the definition of \(\mathfrak{hc}_H(V)\) gives shifted variants of both structures in Definition~\ref{def:hopf-pre-calabi-yau}. With the grading of \(\mathcal S^{a,b}\) in~\eqref{eq:twist-generator}, the structure maps have degree
\[
|m_{r_1,\ldots,r_m}|=1-a(|\mathbf r|-1)-b(m-1).
\]
In particular, for \(a=1\), the one-output maps \(m_n\) have degree \(2-n\) for every \(b\). For \(H=\mathbb C\), the \((1,2-n)\)-twist is the one used by Yeung~\cite[Definition~7.4]{Yeung22b} to define \(n\)-pre-Calabi--Yau algebras.
\end{remark}

For the left regular action of \(H\) on itself, the invariant subspace \(H^H\) is the space of left integrals in \(H\).

\begin{example}\label{ex:hopf-noncurved-not-positive}
A \(2\)-pre-Calabi--Yau structure over \(H\) need not be positive. Let \(H=\mathbb C[C_2]\), where \(C_2=\langle g\rangle\), and let \(e=(1+g)/2\) be its normalized integral (cf.~\cite[Remark~6.5.2]{EGNO15}). Take \(V=\mathbb C x\oplus\mathbb C y\) in degree zero with \(g\triangleright x=-x\) and \(g\triangleright y=y\). Set
\[
m_{0,2}(1\mid x,x)=m_{2,0}(x,x\mid1)=(e\otimes e)\otimes_H(y\otimes y),
\]
with all other values on basis tensors equal to zero. By~\eqref{eq:hopf-coefficient-elimination}, the common value corresponds to \(e\otimes y\otimes y\ne0\).

Since \(ge=e\) and \(g\triangleright(x\otimes x)=x\otimes x\), both maps are \(H^{\otimes2}\)-linear. Cyclic rotation interchanges them, and all their partial compositions vanish since both maps vanish whenever an argument is \(y\). Their suspensions therefore define a noncurved Maurer--Cartan element \(\alpha\) which is not positive.
\end{example}

By Sweedler's theorem~\cite{Swe69} (see also~\cite{Lom04}), \(H^H=0\) if and only if \(H\) is infinite-dimensional. The following lemma describes the effect of this condition on polylinear maps with an empty input block.

\begin{lemma}\label{lem:hopf-empty-block}
Suppose that \(H^H=0\). For every profile \(\mathbf r=(r_1,\ldots,r_m)\) with \(m\geq2\) and \(r_i=0\) for some \(i\), we have \(\mathcal E_H(V)(m,\mathbf r)=0\).
\end{lemma}

\begin{proof}
By Lemma~\ref{lem:hopf-ribbon-collection}, we may assume that \(r_1=0\). Let \(P_{\mathbf r}\in\mathcal E_H(V)(m,\mathbf r)\) and \(\mathbf v\in V^{\otimes\mathbf r}\). Write \(\theta_{m,V^{\otimes m}}^{-1}\bigl(P_{\mathbf r}(\mathbf v)\bigr)=\sum_j a_j\otimes w_j\), where \(a_j\in H\) and the \(w_j\in H^{\otimes(m-2)}\otimes V^{\otimes m}\) are linearly independent. By Corollary~\ref{cor:hopf-coefficient-elimination}\textup{(i)}, the \(H^{\otimes m}\)-linearity of \(P_{\mathbf r}\) and~\eqref{eq:hopf-input-block-action}, we have, for every \(h\in H\),
\[
\sum_j ha_j\otimes w_j=\theta_{m,V^{\otimes m}}^{-1}\bigl(P_{\mathbf r}((h\otimes1^{\otimes(m-1)})\triangleright\mathbf v)\bigr)=\varepsilon(h)\sum_j a_j\otimes w_j.
\]
Thus \(ha_j=\varepsilon(h)a_j\) for every \(j\), whence \(a_j\in H^H=0\). It follows that \(P_{\mathbf r}=0\).
\end{proof}

Since \((0)\) is the only profile of length one with an empty input block, the following corollary is immediate from Lemma~\ref{lem:hopf-empty-block}.

\begin{corollary}\label{cor:hopf-positive-noncurved}
If \(H^H=0\), then
\[
\mathfrak{hc}_H^{\mathrm{nc}}(V)=\mathfrak{hc}_H^+(V).
\]
In particular, every \(2\)-pre-Calabi--Yau structure over \(H\) on \(V\) is a homotopy double Poisson structure over \(H\).
\end{corollary}

\begin{example}\label{ex:hopf-differential-difference}
Let
\[
H=\mathbb C[\partial_1,\ldots,\partial_d]\otimes\mathbb C[\mathbb Z^r],\qquad d,r\geq0,\quad d+r\geq1,
\]
where the \(\partial_i\) are primitive and \(S_1,\ldots,S_r\) are the standard generators of \(\mathbb Z^r\). Let \(\alpha\) be a \(2\)-pre-Calabi--Yau structure over \(H\) on a graded left \(H\)-module \(V\). Since \(H\) is infinite-dimensional, \(H^H=0\), so \(\alpha\) is positive by Corollary~\ref{cor:hopf-positive-noncurved}.

We illustrate how the \(H^{\otimes m}\)-linearity of the structure maps is expressed in formal variables when an input block contains more than one input. To each of the first \(m-1\) input blocks of \(m_{r_1,\ldots,r_m}\) we associate two families of variables
\[
\boldsymbol\lambda_k=(\lambda_{k,1},\ldots,\lambda_{k,d}),\qquad
\boldsymbol z_k=(z_{k,1},\ldots,z_{k,r}),\qquad 1\leq k<m.
\]
Following \cite[\S6.1]{Li26}, identify the \(k\)-th factor of \(H^{\otimes(m-1)}\) with \(\mathbb C[\boldsymbol\lambda_k,\boldsymbol z_k^{\pm1}]\) by \(\partial_i\mapsto-\lambda_{k,i}\) and \(S_j\mapsto z_{k,j}^{-1}\). Under the identification~\eqref{eq:hopf-coefficient-identification} with \(s=m\) and \(W=V^{\otimes m}\), the structure maps of \(\alpha\) take the form
\[
m_{r_1,\ldots,r_m}\colon V^{\otimes|\mathbf r|}\longrightarrow V^{\otimes m}[\boldsymbol\lambda_1,\ldots,\boldsymbol\lambda_{m-1},\boldsymbol z_1^{\pm1},\ldots,\boldsymbol z_{m-1}^{\pm1}].
\]

With two outputs and three inputs, positivity allows only the profiles \((2,1)\) and \((1,2)\). The structure map \(m_{2,1}\) has degree \(-1\) and determines \(m_{1,2}\) by cyclicity.

For \(H=\mathbb C[\partial]\), the element \(\partial\otimes1\) acts diagonally on the first input block of \(m_{2,1}\) and by multiplication by \(-\lambda\) on the target \(V^{\otimes2}[\lambda]\). By the balancing relation~\eqref{eq:hopf-balancing}, \(1\otimes\partial=\Delta(\partial)-\partial\otimes1\) acts on the target as \(\partial+\lambda\). Thus, for \(a,b,c\in V\), the \(H^{\otimes2}\)-linearity of \(m_{2,1}\) gives
\[
\begin{aligned}
m_{2,1}(\partial a,b\mid c)+m_{2,1}(a,\partial b\mid c)&=-\lambda m_{2,1}(a,b\mid c),\\
m_{2,1}(a,b\mid\partial c)&=(\partial+\lambda)m_{2,1}(a,b\mid c).
\end{aligned}
\]

For \(H=\mathbb C[S^{\pm1}]\), the elements \(S\otimes1\) and \(1\otimes S=(S^{-1}\otimes1)\Delta(S)\) act on \(V^{\otimes2}[z^{\pm1}]\) as \(z^{-1}\) and \(zS\), respectively. Hence
\[
m_{2,1}(Sa,Sb\mid c)=z^{-1}m_{2,1}(a,b\mid c),\qquad m_{2,1}(a,b\mid Sc)=zS\,m_{2,1}(a,b\mid c).
\]
Both pairs of identities hold for \(H=\mathbb C[\partial,S^{\pm1}]\), with \(\partial\) and \(S\) acting diagonally on \(V^{\otimes2}\).
\end{example}

\begin{remark}\label{rem:hopf-three-inputs}
Let \(\alpha\) be a homotopy double Poisson structure over \(H\) on \(V\). By positivity, the only possible profiles with three inputs are \((3)\), \((2,1)\), \((1,2)\) and \((1,1,1)\). By~\eqref{eq:hopf-completed-product}, the components of the Maurer--Cartan equation~\eqref{eq:hopf-cyclic-mc} with three inputs and one, two and three outputs, respectively, are
\[
\begin{aligned}
\tfrac12[d^2,d^2]_{\mathrm{nec}}&=-[d^1,d^3]_{\mathrm{nec}},\\
{}[d^2,\alpha^{2;2}]_{\mathrm{nec}}&=-[d^1,\alpha^{2;3}]_{\mathrm{nec}},\\
\tfrac12[\alpha^{2;2},\alpha^{2;2}]_{\mathrm{nec}}&=-[d^1,\alpha^{3;3}]_{\mathrm{nec}}.
\end{aligned}
\]
Write \(B(v,a)=m_{1,1}(v\mid a)\). The first identity is the \(A_\infty\)-relation~\eqref{eq:hopf-suspended-ainfty} for \(N=3\) and expresses associativity of \(m_2\) up to the homotopy determined by \(m_3\). The third expresses the double Jacobi identity for \(B\) up to the homotopy determined by \(m_{1,1,1}\). For the explicit form of this identity, see Remark~\ref{rem:diagonal-jacobi-homotopy} with \(B_1=m_1\), \(B_2=m_{1,1}\) and \(B_3=m_{1,1,1}\).

To interpret the second identity, suppose that \(m_2=\mu^{\mathrm{op}}=\mu\beta_{V,V}\) for an associative algebra \((V,\mu)\) in graded left \(H\)-modules. Write \(ab=\mu(a,b)\). By cyclicity, \(m_{1,2}=\sigma_2\cdot m_{2,1}\).

Under the identification \(C_1^H(V)\simeq H\otimes V^{\otimes2}\) of~\eqref{eq:hopf-coefficient-identification} with \(s=2\), the differential \(d_C\) induced by \(m_1\) is given by \(d_C(h\otimes x\otimes y)=h\otimes\bigl(m_1(x)\otimes y+(-1)^{|x|}x\otimes m_1(y)\bigr)\).
Let \(\triangleright\) and \(\triangleleft\) denote the outer actions of \(V\) on \(C_1^H(V)\) by left multiplication on the first copy of \(V\) and right multiplication on the second, respectively.

Let \(d_{V^{\otimes3}}\) be the tensor product differential induced by \(m_1\). Removing the suspensions in the component of profile \((1,2)\) of the second identity gives
\[
\bigl([d^2,\alpha^{2;2}]_{\mathrm{nec}}\bigr)_{(1,2)}=-d_Cm_{1,2}-m_{1,2}d_{V^{\otimes3}}.
\]
Evaluating at \((v\mid b,a)\) for homogeneous \(v,a,b\in V\) and using~\eqref{eq:hopf-leibniz-defect} with \(m=2\) and \(P_2=B\), we obtain
\[
\begin{aligned}
&B(v,ab)-B(v,a)\triangleleft b-(-1)^{|a||v|}a\triangleright B(v,b)=-(-1)^{|a||b|}\bigl(d_Cm_{1,2}(v\mid b,a)\\
&\quad{}+m_{1,2}(m_1(v)\mid b,a)+(-1)^{|v|}m_{1,2}(v\mid m_1(b),a)+(-1)^{|v|+|b|}m_{1,2}(v\mid b,m_1(a))\bigr).
\end{aligned}
\]
Thus \(m_{1,2}\) determines a homotopy for the double Leibniz rule.
\end{remark}

\subsection{Special cases of homotopy double Poisson structures}\label{subsec:hopf-special-cases}

We first describe the Maurer--Cartan elements of \(\mathfrak{hc}_H(V)\) when \(V\) is concentrated in degree zero. Returning to the graded case, we fix an associative multiplication \(\mu\) on \(V\) and consider homotopy double Poisson structures over \(H\) for which \(m_2=\mu^{\mathrm{op}}\) and all other nonzero structure maps have one input in each block.

\begin{proposition}\label{prop:hopf-binary-mc}
Let \(V\) be a left \(H\)-module concentrated in degree zero.

\noindent\textup{(i)} Every cochain \(\alpha\in\mathfrak{hc}_H(V)^1\) satisfies \(\alpha^{m;n}=0\) for \(n\ne2\). In particular, \(\alpha\) is noncurved. It is a Maurer--Cartan element if and only if
\begin{equation}\label{eq:hopf-binary-mc}
\frac12\sum_{m+m'=M+1}[\alpha^{m;2},\alpha^{m';2}]_{\mathrm{nec}}=0,\qquad M\geq1,
\end{equation}
where \(m,m'\geq1\).

\noindent\textup{(ii)} The Maurer--Cartan elements of \(\mathfrak{hc}_H^+(V)\) are precisely the sums \(d^2+B^2\) of degree-one cochains supported on the profiles \((2)\) and \((1,1)\), respectively, satisfying
\begin{equation}\label{eq:hopf-positive-mc}
[d^2,d^2]_{\mathrm{nec}}=0,\qquad [d^2,B^2]_{\mathrm{nec}}=0,\qquad [B^2,B^2]_{\mathrm{nec}}=0.
\end{equation}
The corresponding structure maps are
\[
m_2\colon V^{\otimes2}\longrightarrow V,\qquad m_{1,1}\colon V^{\boxtimes2}\longrightarrow C_1^H(V).
\]

\noindent\textup{(iii)} If \(H^H=0\), every Maurer--Cartan element of \(\mathfrak{hc}_H(V)\) is of the form described in~\textup{(ii)}.
\end{proposition}

\begin{proof}
\textup{(i)} Since \(V\) is concentrated in degree zero,~\eqref{eq:hopf-suspended-maps} gives \({1=|\alpha^{\mathbf r}|=|\mathbf r|-1}\) whenever \(\alpha^{\mathbf r}\ne0\). Thus \(|\mathbf r|=2\), and~\eqref{eq:hopf-binary-mc} follows from~\eqref{eq:hopf-completed-product} with \(n=n'=2\).

\noindent\textup{(ii)} By \textup{(i)}, a positive cochain of degree one is supported on the profiles \((2)\) and \((1,1)\). Thus \(\alpha=d^2+B^2\), where \(d^2=\alpha^{(2)}\) and \(B^2=\alpha^{(1,1)}\). Hence
\[
\tfrac12[\alpha,\alpha]_{\mathrm{nec}}=\underbrace{\tfrac12[d^2,d^2]_{\mathrm{nec}}}_{M=1}+\underbrace{[d^2,B^2]_{\mathrm{nec}}}_{M=2}+\underbrace{\tfrac12[B^2,B^2]_{\mathrm{nec}}}_{M=3}.
\]

\noindent\textup{(iii)} This follows from~\textup{(i)} and Corollary~\ref{cor:hopf-positive-noncurved}.
\end{proof}

Let now \((V,\mu)\) be an associative algebra in graded left \(H\)-modules.

\begin{definition}\label{def:hopf-double-poisson}
A \textit{double Poisson structure over \(H\)} on \((V,\mu)\) is a homotopy double Poisson structure over \(H\) on \(V\) supported on the profiles \((2)\) and \((1,1)\), with \(m_2=\mu^{\mathrm{op}}\). The \(H^{\otimes2}\)-linear map \(B\coloneqq m_{1,1}\colon V^{\boxtimes2}\to C_1^H(V)\) of internal degree zero is called a \textit{double Poisson bracket over \(H\)} on \((V,\mu)\).
\end{definition}

The corresponding Maurer--Cartan element is \({d^2+B^2}\), where \(d^2\) and \(B^2\) are the suspensions of \(\mu^{\mathrm{op}}\) and \(B\), respectively. As we shall see in Corollary~\ref{cor:hopf-double-poisson}\textup{(i)}, double Poisson brackets over \(H\) are characterized by skew-symmetry, the double Leibniz rule and the double Jacobi identity.

We now allow a differential on \(V\) and, for each \(m\geq2\), a structure map with one input in each of \(m\) blocks.
To formulate the skew-symmetry condition in Definition~\ref{def:hopf-double-pinfty}\textup{(ii)}, recall that, by cocommutativity, the \(C_m\)-action~\eqref{eq:hopf-coefficient-rotation} on \(C_{m-1}^H(V)\) extends to \(S_m\) by
\begin{equation}\label{eq:hopf-coefficient-permutation}
\sigma\cdot(h_{[m]}\otimes_H v_{[m]})=(\sigma\cdot h_{[m]})\otimes_H(\sigma\cdot v_{[m]}),\qquad \sigma\in S_m.
\end{equation}

\begin{definition}\label{def:hopf-double-pinfty}
\textup{(i)} Let \((V,B_1,\mu)\) be a differential graded algebra in left \(H\)-modules. A \textit{\(0\)-shifted double Poisson structure over \(H\)} on \((V,B_1,\mu)\) is a family of \(H^{\otimes m}\)-linear maps
\[
B_m\colon V^{\boxtimes m}\longrightarrow C_{m-1}^H(V),\qquad |B_m|=2-m,\quad m\geq2,
\]
for which the assignments \(m_1=B_1\), \(m_2=\mu^{\mathrm{op}}\) and \(m_{1,\ldots,1}=B_m\) for \(m\geq2\), with all other structure maps zero, define a homotopy double Poisson structure over \(H\) on \(V\).

By~\eqref{eq:hopf-suspended-rotation}, the maps \(B_m\) are cyclically skew-symmetric, i.e.\ \(\sigma_m\cdot B_m=(-1)^{m-1}B_m\).

\noindent\textup{(ii)} A \textit{double \(P_\infty\) structure over \(H\)} on \((V,\mu)\) consists of a differential \(B_1\) as in~\textup{(i)} and a \(0\)-shifted double Poisson structure over \(H\) on \((V,B_1,\mu)\) whose maps \(B_m\) satisfy
\begin{equation}\label{eq:hopf-pinfty-skew}
(\sigma\otimes_H\sigma)B_m\sigma^{-1}=\operatorname{sgn}(\sigma)B_m,\qquad \sigma\in S_m.
\end{equation}
\end{definition}

Identifying \(S_{m-1}\) with the subgroup of \(S_m\) fixing \(m\), we have \(S_m=\bigsqcup_{\tau\in S_{m-1}}\tau C_m\). Since \(B_m\) is cyclically skew-symmetric, it suffices to impose~\eqref{eq:hopf-pinfty-skew} for \(\sigma\in S_{m-1}\).

 For earlier work on \(n\)-shifted double Poisson structures in the binary case, see~\cite[\S5.1]{BCER12}.

As we shall see in Corollary~\ref{cor:hopf-double-pinfty}\textup{(i)}, each \(B_m\) in Definition~\ref{def:hopf-double-pinfty}\textup{(i)} satisfies the Leibniz rule in its last argument and hence is an \(m\)-fold bracket in the sense of Definition~\ref{def:hopf-m-fold-bracket}.

\section{Diagonal higher cyclic cochains}\label{sec:diagonal-cyclic-cochains}

For a homotopy double Poisson structure over \(H\), a nonzero structure map with \(m\) outputs has at least \(m\) inputs, since no input block can be empty (\S\ref{subsec:hopf-positive-cochains}). When there are exactly \(m\) inputs, each block contains one, and the corresponding structure map is \(B_m\coloneqq m_{1,\ldots,1}\), which is of "diagonal" type. 

To determine the identities satisfied by the \(B_m\) alone, we consider the projection onto diagonal cochains. In~\S\ref{subsec:diagonal-insertions} we show that this projection preserves the necklace product. In~\S\ref{subsec:diagonal-bracket} we express the necklace product, the bracket and the Maurer--Cartan equation in terms of cyclically skew-symmetric polylinear maps on \(V\).

\subsection{The necklace product and projection onto diagonal cochains}\label{subsec:diagonal-insertions}
Continue with the setting of section~\ref{sec:hopf-mc}. 
\begin{convention}\label{conv:diagonal-profiles}
  A profile \(\mathbf r=(r_1,\ldots,r_m)\) is called \textit{diagonal} if \(r_1=\cdots=r_m=1\). A higher cyclic cochain is said to be \textit{diagonal} if it is supported on diagonal profiles.
\end{convention}
 By~\eqref{eq:hopf-suspended-cyclic-cochains}, the graded subspace \(\mathfrak{hc}_H^{\Delta}(V)\) of \(\mathfrak{hc}_H^+(V)\) consisting of diagonal cochains is given by
\begin{equation}\label{eq:diagonal-suspended-cochains}
\mathfrak{hc}_H^{\Delta}(V)=\prod_{m\geq1}\operatorname{Hom}_{H^{\otimes m}}\bigl((V[1])^{\boxtimes m},C_{m-1}^H(V)[1]\bigr)^{C_m}.
\end{equation}
\emergencystretch=5em\relax Thus the \(m\)-output component of \(P\in\mathfrak{hc}_H^{\Delta}(V)\) is a single map \({P^m=P^{(1,\ldots,1)}}\) satisfying \({\sigma_m P^m\sigma_m^{-1}=P^m}\).\par\emergencystretch=1.5em\relax

\begin{notation}\label{not:diagonal-partial-composition}
Since each input block contains a single input, we write \({}_i\circ_k\) for \({}_{i{:}1}\circ_k\) on diagonal profiles throughout Sections~\ref{sec:diagonal-cyclic-cochains}--\ref{sec:twisting-diagonal-cochains} and Appendix~\ref{sec:local-functionals}.
\end{notation}

Let \(P,Q\in\mathfrak{hc}_H^{\Delta}(V)\) and \(m,m'\geq1\). By~\eqref{eq:substituted-profile}, every partial composition \({P^m\,{}_i\circ_k Q^{m'}}\) has the diagonal profile of length \(M=m+m'-1\). The basic partial composition~\eqref{eq:hopf-suspended-map-insertion} takes the form
\begin{equation}\label{eq:diagonal-suspended-basic}
P^m\,{}_m\circ_1Q^{m'}=\bigl(P^m\,{}_m\circ_1(-)\bigr)\circ\bigl(\mathrm{id}_{V[1]}^{\otimes(m-1)}\otimes Q^{m'}\bigr).
\end{equation}
By the cyclic invariance of \(P^m\) and \(Q^{m'}\), the rotation formula~\eqref{eq:recover-substitution} reduces to
\begin{equation}\label{eq:diagonal-suspended-rotation}
P^m\,{}_i\circ_kQ^{m'}=\sigma_M^{i-m}\cdot(P^m\,{}_m\circ_1Q^{m'}),\qquad 1\leq i\leq m,\quad 1\leq k\leq m'.
\end{equation}

The following proposition is an immediate consequence of the necklace product formula~\eqref{eq:hopf-completed-product} restricted to diagonal profiles.

\begin{proposition}\label{prop:diagonal-lie-subalgebra}
The space \(\mathfrak{hc}_H^{\Delta}(V)\) is closed under the necklace product and hence is a graded Lie subalgebra of \(\mathfrak{hc}_H^+(V)\). For \(P,Q\in\mathfrak{hc}_H^{\Delta}(V)\) and \(M\geq1\),
\begin{equation}\label{eq:diagonal-suspended-product}
(P\circ_{\mathrm{nec}}Q)^M=\sum_{m+m'=M+1}P^m\circ_{\mathrm{nec}}Q^{m'}=\sum_{m+m'=M+1}\sum_{k=0}^{M-1}\sigma_M^k\cdot(P^m\,{}_m\circ_1Q^{m'}),
\end{equation}
where \(m,m'\geq1\).
\end{proposition}

Let \(P\in\mathfrak{hc}_H^+(V)\). Since every input block contains at least one input, \(P^{m;n}=0\) for \(n<m\), and \(P^{m;m}\) is supported on the single profile \((1,\ldots,1)\).

\begin{remark}\label{rem:diagonal-centralizer}
By~\eqref{eq:hopf-identity-bracket}, a higher cyclic cochain \(P\) satisfies \([\mathrm{id}_{V[1]},P]_{\mathrm{nec}}=0\) if and only if \(P^{m;n}=0\) whenever \(m\ne n\). Hence
\begin{equation}\label{eq:diagonal-centralizer}
\mathfrak{hc}_H^{\Delta}(V)=\bigl\{P\in\mathfrak{hc}_H^+(V)\mid [\mathrm{id}_{V[1]},P]_{\mathrm{nec}}=0\bigr\}.
\end{equation}

The positivity assumption is essential. Indeed, the noncurved Maurer--Cartan element \(\alpha\) of Example~\ref{ex:hopf-noncurved-not-positive} has precisely two nonzero components, of profiles \((0,2)\) and \((2,0)\). Thus \([\mathrm{id}_{V[1]},\alpha]_{\mathrm{nec}}=0\), although \(\alpha\) is not diagonal.
\end{remark}

Denote by \(\pi\) the projection onto diagonal cochains,
\begin{equation}\label{eq:diagonal-projection}
\pi\colon\mathfrak{hc}_H^+(V)\longrightarrow\mathfrak{hc}_H^{\Delta}(V),\qquad P\longmapsto P_{\Delta}\coloneqq(P^{m;m})_{m\geq1}.
\end{equation}

\begin{proposition}\label{prop:diagonal-projection}
The projection \(\pi\) preserves the necklace product and is a split epimorphism of graded Lie algebras. A section is given by the inclusion \({\mathfrak{hc}_H^{\Delta}(V)\hookrightarrow\mathfrak{hc}_H^+(V)}\).
\end{proposition}

\begin{proof}
Let \(P,Q\in\mathfrak{hc}_H^+(V)\). Each term \(P^{m;n}\circ_{\mathrm{nec}}Q^{m';n'}\) in~\eqref{eq:hopf-completed-product} has \(M=m+m'-1\) outputs and \(N=n+n'-1\) inputs, so that
\[
N-M=(n-m)+(n'-m').
\]
For a nonzero term, both summands are nonnegative by positivity. Hence \(N=M\) if and only if \(n=m\) and \(n'=m'\). Thus \(\pi\) preserves the necklace product and hence the necklace bracket. The inclusion \(\mathfrak{hc}_H^\Delta(V)\hookrightarrow\mathfrak{hc}_H^+(V)\) preserves the bracket by Proposition~\ref{prop:diagonal-lie-subalgebra} and is a section of \(\pi\) by~\eqref{eq:diagonal-projection}.
\end{proof}

\begin{remark}\label{rem:diagonal-projection-properad}
The projection~\eqref{eq:diagonal-projection} retains precisely those components for which the outputs and inputs of the standard corolla alternate in the cyclic order \({(o_1,x_{1{:}1}\mid\cdots\mid o_m,x_{m{:}1})}\). The pairs \((o_i,x_{i{:}1})\) are taken up to cyclic permutation, as in the labelling of the stairways in~\cite[\S5.1]{Ler20} and~\cite[Lemma~1.32]{LV25}.

For the description of homotopy double Poisson structures in terms of the Koszul dual coproperad of \(\mathrm{DPois}\), see Leray and Vallette~\cite[\S\S1.3--1.4]{LV25}.
\end{remark}

The following is an immediate consequence of Proposition~\ref{prop:diagonal-projection} and Corollary~\ref{cor:hopf-positive-noncurved}.

\begin{corollary}\label{cor:diagonal-mc}
If \(\alpha\) is a Maurer--Cartan element of \(\mathfrak{hc}_H^+(V)\), then its diagonal component \(\pi(\alpha)\) is a Maurer--Cartan element of \(\mathfrak{hc}_H^{\Delta}(V)\). If \(H^H=0\), the same conclusion holds for every Maurer--Cartan element \(\alpha\) of \(\mathfrak{hc}_H^{\mathrm{nc}}(V)\).
\end{corollary}

\begin{example}\label{ex:diagonal-double-pinfty}
For a double \(P_\infty\) structure over \(H\) as in Definition~\ref{def:hopf-double-pinfty}\textup{(ii)}, the associated Maurer--Cartan element is \(d^2+B\), where \(d^2\) is the suspension of \(\mu^{\mathrm{op}}\) and \(B=(B^m)_{m\geq1}\) consists of the suspensions of the maps \(B_m\). Since \(d^2\) has profile \((2)\), we have \({\pi(d^2+B)=B}\). Thus \(B\) is a Maurer--Cartan element by Corollary~\ref{cor:diagonal-mc}.
\end{example}

For any diagonal higher cyclic cochain \(B=(B^m)_{m\geq1}\) of degree one, the Maurer--Cartan equation \(B\circ_{\mathrm{nec}}B=0\) reads
\begin{equation}\label{eq:diagonal-suspended-mc}
\sum_{m+m'=M+1}\sum_{k=0}^{M-1}\sigma_M^k\cdot(B^m\,{}_m\circ_1B^{m'})=0,\qquad M\geq1,
\end{equation}
where \(m,m'\geq1\). For \(M=1,2,3\), respectively, we obtain
\begin{equation}\label{eq:diagonal-low-mc}
(B^1)^2=0,\qquad [B^1,B^2]_{\mathrm{nec}}=0,\qquad [B^2,B^2]_{\mathrm{nec}}+2[B^1,B^3]_{\mathrm{nec}}=0.
\end{equation}

\subsection{Cyclically skew-symmetric polylinear maps}\label{subsec:diagonal-bracket}

We now express the necklace product~\eqref{eq:diagonal-suspended-product} and the Maurer--Cartan equation~\eqref{eq:diagonal-suspended-mc} in terms of the underlying polylinear maps on \(V\).

For \(m\geq1\), consider the graded space of \(m\)-fold polylinear maps on \(V\),
\begin{equation}\label{eq:diagonal-polylinear-maps}
\mathcal E_H^m(V)\coloneqq\mathcal E_H(V)(m,(1,\ldots,1))=\operatorname{Hom}_{H^{\otimes m}}\bigl(V^{\boxtimes m},H^{\otimes m}\otimes_H V^{\otimes m}\bigr).
\end{equation}
By~\eqref{eq:hopf-suspended-rotation}, the suspension \(P^m=\mathsf s P_m(\mathsf s^{-1})^{\otimes m}\) of a polylinear map \(P_m\in\mathcal E_H^m(V)\) is \(C_m\)-invariant if and only if
\begin{equation}\label{eq:diagonal-cyclicity}
\sigma_m\cdot P_m=(-1)^{m-1}P_m.
\end{equation}

\begin{definition}\label{def:diagonal-dlie}
An \(m\)-fold polylinear map \(P_m\in\mathcal E_H^m(V)\) is \textit{cyclically skew-symmetric} if it satisfies~\eqref{eq:diagonal-cyclicity}. Denote the graded subspace of such maps by \(\operatorname{DLie}_H^m(V)\).

Equip \(\operatorname{DLie}_H(V)\coloneqq\bigoplus_{m\geq1}\operatorname{DLie}_H^m(V)\) with the total grading \(\deg P_m\coloneqq|P^m|=|P_m|+m-1\) for homogeneous \(P_m\in\operatorname{DLie}_H^m(V)\). Its \textit{arity completion} is given by
\begin{equation}\label{eq:diagonal-arity-completion}
\widehat{\operatorname{DLie}}_H(V)^q\coloneqq\prod_{m\geq1}\bigl(\operatorname{DLie}_H^m(V)\bigr)^{q-m+1},\qquad q\in\mathbb Z.
\end{equation}
If \(V\) is concentrated in degree zero, each \(\operatorname{DLie}_H^m(V)\) lies in total degree \(m-1\), so that \(\widehat{\operatorname{DLie}}_H(V)=\operatorname{DLie}_H(V)\).
\end{definition}

By~\eqref{eq:hopf-suspended-maps} and~\eqref{eq:diagonal-cyclicity}, suspension induces an isomorphism of graded vector spaces
\begin{equation}\label{eq:diagonal-suspension}
\widehat{\operatorname{DLie}}_H(V)\xrightarrow{\sim}\mathfrak{hc}_H^{\Delta}(V),\qquad (P_m)_{m\geq1}\longmapsto(P^m)_{m\geq1}.
\end{equation}
We call the inverse of~\eqref{eq:diagonal-suspension} the \textit{d\'ecalage isomorphism}. The induced necklace product and bracket on \(\widehat{\operatorname{DLie}}_H(V)\) are again denoted by \(\circ_{\mathrm{nec}}\) and \([-,-]_{\mathrm{nec}}\), respectively.

Partial composition preserves diagonal profiles but need not preserve cyclic skew-symmetry. For \(m,m'\geq1\), put \(M=m+m'-1\). The partial compositions \({}_i\circ_k\) of \(\mathcal E_H(V)\) (Notation~\ref{not:diagonal-partial-composition}) restrict to
\begin{equation}\label{eq:diagonal-partial-substitution}
{}_i\circ_k\colon\mathcal E_H^m(V)\otimes\mathcal E_H^{m'}(V)\longrightarrow\mathcal E_H^M(V),\qquad 1\leq i\leq m,\quad 1\leq k\leq m'.
\end{equation}
The basic partial composition \({}_m\circ_1\) determines all the others by~\eqref{eq:hopf-indexed-map-insertion}. In particular, for \(P_m\in\operatorname{DLie}_H^m(V)\) and \(Q_{m'}\in\operatorname{DLie}_H^{m'}(V)\), cyclic skew-symmetry~\eqref{eq:diagonal-cyclicity} gives
\[
P_m\,{}_i\circ_k Q_{m'}=(-1)^{(m-i)(m-1)+(k-1)(m'-1)}\sigma_M^{i-m}\cdot(P_m\,{}_m\circ_1 Q_{m'}).
\]

\begin{lemma}\label{lem:diagonal-basic-insertion}
Let \(P_m\in\mathcal E_H^m(V)\), \(Q_{m'}\in\mathcal E_H^{m'}(V)\) and \(v_1,\ldots,v_M\in V\) be homogeneous. By Corollary~\ref{cor:hopf-coefficient-elimination}\textup{(iii)}, write
\[
Q_{m'}(v_{[m,M]})=\sum(q^h_{[m'-1]}\otimes1)\otimes_H q^v_{[m']},\qquad P_m(v_{[m-1]},q_1^v)=\sum(p^h_{[m-1]}\otimes1)\otimes_H p^v_{[m]},
\]
where the second expansion is chosen for each summand in the first. Then
\begin{equation}\label{eq:diagonal-basic-insertion}
(P_m\,{}_m\circ_1Q_{m'})(v_{[M]})=(-1)^{|Q_{m'}||v_{[m-1]}|}\sum(p^h_{[m-1]}\otimes q^h_{[m'-1]}\otimes1)\otimes_H(p^v_{[m]}\otimes q^v_{[2,m']}).
\end{equation}
\end{lemma}

\begin{proof}
Since \(x_{m{:}1}\) is the only input in the last block of \(P_m\), we have \(V_{m{:}<1}=V_{m{:}>1}=\mathbb C\). For \(m'\geq2\), setting \(a=b=1\) in~\eqref{eq:hopf-basic-insertion-values} gives~\eqref{eq:diagonal-basic-insertion} by the counit identity \(\sum(q_1^h)^{(1)}\varepsilon\bigl(\mathsf S_H((q_1^h)^{(2)})\bigr)=q_1^h\). For \(m'=1\), the same substitution in~\eqref{eq:hopf-single-output-insertion} gives~\eqref{eq:diagonal-basic-insertion}.
\end{proof}

On the diagonal profile of length \(M\), the operator \(\mathsf N_M\) in~\eqref{eq:signed-norm} takes the form
\begin{equation}\label{eq:diagonal-signed-norm}
\mathsf N_M=\sum_{k=0}^{M-1}(-1)^{k(M-1)}\sigma_M^k.
\end{equation}
Since \(\sigma_M\mathsf N_M=(-1)^{M-1}\mathsf N_M\), the operator \(\mathsf N_M\) maps \(\mathcal E_H^M(V)\) into \(\operatorname{DLie}_H^M(V)\).

For homogeneous \(P_m\in\mathcal E_H^m(V)\) and \(Q_{m'}\in\mathcal E_H^{m'}(V)\), formulas~\eqref{eq:hopf-suspended-rotation} and~\eqref{eq:hopf-suspended-substitution} give
\[
\sum_{k=0}^{M-1}\sigma_M^k\cdot(P^m\,{}_m\circ_1Q^{m'})=(-1)^{(m-1)|Q_{m'}|}\mathsf s\bigl(\mathsf N_M(P_m\,{}_m\circ_1Q_{m'})\bigr)(\mathsf s^{-1})^{\otimes M}.
\]
Substituting into~\eqref{eq:diagonal-suspended-product}, we obtain the following specialization of Corollary~\ref{cor:total-bracket}.
\begin{proposition}\label{prop:diagonal-unsuspended-product}
Let \(P=(P_m)_{m\geq1}\) and \(Q=(Q_{m'})_{m'\geq1}\) be homogeneous elements of \(\widehat{\operatorname{DLie}}_H(V)\). For \(M\geq1\), the necklace product is given by
\begin{equation}\label{eq:diagonal-total-product}
\begin{aligned}
(P\circ_{\mathrm{nec}}Q)_M&=\sum_{m+m'=M+1}(-1)^{(m-1)|Q_{m'}|}\mathsf N_M(P_m\,{}_m\circ_1Q_{m'})\\
&=\sum_{\substack{m+m'=M+1\\0\leq k<M}}(-1)^{(m-1)|Q_{m'}|+k(M-1)}\sigma_M^k\cdot(P_m\,{}_m\circ_1Q_{m'}),
\end{aligned}
\end{equation}
where \(m,m'\geq1\). The necklace bracket is
\begin{equation}\label{eq:diagonal-total-bracket}
[P,Q]_{\mathrm{nec}}=P\circ_{\mathrm{nec}}Q-(-1)^{\deg P\deg Q}Q\circ_{\mathrm{nec}}P.
\end{equation}
Both operations restrict to \(\operatorname{DLie}_H(V)\).
\end{proposition}

Equip \(\widehat{\operatorname{DLie}}_H(V)\) and its graded Lie subalgebra \(\operatorname{DLie}_H(V)\) with zero differential. The following is an immediate consequence of Proposition~\ref{prop:diagonal-unsuspended-product}.

\begin{corollary}\label{cor:diagonal-homotopy-mc}
Let \((B_m)_{m\geq1}\in\widehat{\operatorname{DLie}}_H(V)\) have total degree one, so that \(|B_m|=2-m\). Then \((B_m)_{m\geq1}\) is a Maurer--Cartan element if and only if
\begin{equation}\label{eq:diagonal-mc}
\sum_{m+m'=M+1}\sum_{k=0}^{M-1}(-1)^{(m-1)(2-m')+k(M-1)}\sigma_M^k\cdot(B_m\,{}_m\circ_1B_{m'})=0,
\end{equation}
for every \(M\geq1\), where \(m,m'\geq1\).
\end{corollary}

\begin{definition}\label{def:cyclic-homotopy-double-lie}
A \textit{homotopy double Lie algebra structure over \(H\)} on a graded left \(H\)-module \(V\) is a family of cyclically skew-symmetric polylinear maps \(B_m\colon V^{\boxtimes m}\to C_{m-1}^H(V)\), \(|B_m|=2-m\), \(m\geq1\), satisfying the higher double Jacobi identities~\eqref{eq:diagonal-mc}.
\end{definition}
\begin{remark}\label{rem:diagonal-dlie-infty}
In Definition~\ref{def:cyclic-homotopy-double-lie}, the maps \(B_m\) are required to be skew-symmetric only under \(C_m\). Over \(\mathbb C\), Qin and Wang~\cite[Definition~5.1]{QW26} use the term \textit{cyclic homotopy double Lie algebra} for this choice of symmetry, reserving the term \textit{homotopy double Lie algebra} for skew-symmetry under \(S_m\).

For a description of \(\mathrm{DLie}_\infty\), see Leray~\cite[Proposition~5.7]{Ler20}. The infinitesimal decomposition of the dual stairways is given in~\cite[p.~12]{LV25}.
\end{remark}

\begin{remark}
By Corollary~\ref{cor:diagonal-homotopy-mc}, the suspension isomorphism~\eqref{eq:diagonal-suspension} identifies these structures with the Maurer--Cartan elements of \(\mathfrak{hc}_H^{\Delta}(V)\).
In particular, by Corollary~\ref{cor:diagonal-mc}, the maps \(B_m=m_{1,\ldots,1}\) of any homotopy double Poisson structure over \(H\) on \(V\) define a homotopy double Lie algebra structure over \(H\) on \(V\).

\end{remark}

\begin{remark}\label{rem:diagonal-jacobi-homotopy}
Let \((B_m)_{m\geq1}\) be a homotopy double Lie algebra structure over \(H\) on \(V\). The cases \(M=1\) and \(M=2\) of~\eqref{eq:diagonal-mc} say that \(B_1^2=0\) and that \(B_2\) is a chain map, respectively. Let \(d_{V^{\otimes3}}\) and \(d_C\) be the differentials induced by \(B_1\) on \(V^{\otimes3}\) and \(C_2^H(V)=H^{\otimes3}\otimes_H V^{\otimes3}\), respectively.

Since \(\sigma_3\cdot B_3=B_3\), equation~\eqref{eq:diagonal-mc} for \(M=3\) gives
\[
\mathsf N_3(B_2\,{}_2\circ_1B_2)=-\mathsf N_3(B_1\,{}_1\circ_1B_3+B_3\,{}_3\circ_1B_1)=-d_CB_3-B_3d_{V^{\otimes3}}.
\]
For homogeneous \(a,b,c\in V\), write \(B_2(a,B_2(b,c))\coloneqq(B_2\,{}_2\circ_1B_2)(a,b,c)\), with the partial composition given by~\eqref{eq:diagonal-basic-insertion}. Explicitly,
\[
\thinmuskip=1mu \medmuskip=2mu
\begin{gathered}
B_2(a,B_2(b,c))+(-1)^{|a|(|b|+|c|)}\sigma_3\cdot B_2(b,B_2(c,a))+(-1)^{|c|(|a|+|b|)}\sigma_3^2\cdot B_2(c,B_2(a,b))\\
=-d_CB_3(a,b,c)-B_3(B_1(a),b,c)-(-1)^{|a|}B_3(a,B_1(b),c)-(-1)^{|a|+|b|}B_3(a,b,B_1(c)),
\end{gathered}
\]
where \(\sigma_3\) acts on \(C_2^H(V)\) by~\eqref{eq:hopf-coefficient-rotation}. Thus \(B_3\) determines a homotopy for the double Jacobi identity of \(B_2\).
\end{remark}

For \(P_m\in\operatorname{DLie}_H^m(V)\) and \(Q_{m'}\in\operatorname{DLie}_H^{m'}(V)\) of internal degree zero, put \({M=m+m'-1}\). Formula~\eqref{eq:diagonal-total-product} reduces to
\begin{equation}\label{eq:diagonal-degree-zero-bracket}
P_m\circ_{\mathrm{nec}}Q_{m'}=\mathsf N_M(P_m\,{}_m\circ_1Q_{m'})=\sum_{k=0}^{M-1}(-1)^{k(M-1)}\sigma_M^k\cdot(P_m\,{}_m\circ_1Q_{m'}).
\end{equation}

\begin{corollary}\label{cor:diagonal-binary-mc}
A map \(B\in\operatorname{DLie}_H^2(V)\) of internal degree zero is a Maurer--Cartan element of \(\widehat{\operatorname{DLie}}_H(V)\) if and only if
\begin{equation}\label{eq:diagonal-binary-mc}
\sum_{k=0}^2\sigma_3^k\cdot(B\,{}_2\circ_1B)=0.
\end{equation}
If \(V\) is concentrated in degree zero, every Maurer--Cartan element of \(\widehat{\operatorname{DLie}}_H(V)\) is of this form.
\end{corollary}

\begin{definition}\label{def:hopf-double-lie}
A \textit{double Lie bracket over \(H\)} on a graded left \(H\)-module \(V\) is a cyclically skew-symmetric polylinear map \(B\colon V^{\boxtimes2}\to C_1^H(V)\) of internal degree zero satisfying the double Jacobi identity~\eqref{eq:diagonal-binary-mc}. The pair \((V,B)\) is called a \textit{double Lie algebra over \(H\)}.
\end{definition}

\begin{remark}\label{rem:degree-zero-double-lie}
Suppose that \(V\) is concentrated in degree zero. For \(H=\mathbb C\), Definition~\ref{def:hopf-double-lie} gives the usual notion of a double Lie algebra~\cite{Sch09,GK18}. When \(V\) is finite-dimensional, \eqref{eq:diagonal-degree-zero-bracket} is the \(\square\)-product of Xu and Bai~\cite[(1)]{XB26}, with \(p=m-1\) and \(q=m'-1\). Its graded commutator is their Lie bracket~\cite[(6)]{XB26}. For an associative differential-difference algebra \(V\), the change of variables in Example~\ref{ex:hopf-differential-difference} identifies the necklace product~\eqref{eq:diagonal-degree-zero-bracket} and its graded commutator with those in~\cite[(6.25a) and~(6.26)]{Li26}, respectively.
\end{remark}

\begin{example}\label{ex:diagonal-binary-composition}
We illustrate the effect of cyclic rotation on the Hopf factors in the necklace product.
Let \(H\) be any cocommutative Hopf algebra. Suppose that \(V\) is concentrated in degree zero and let \(P_2,Q_2\in\operatorname{DLie}_H^2(V)\).

Consider the summand \(\sigma_3\cdot(P_2\,{}_2\circ_1Q_2)\) in~\eqref{eq:diagonal-degree-zero-bracket}. For \(v_1,v_2,v_3\in V\), write
\[
Q_2(v_3,v_1)=\sum(q_1^h\otimes1)\otimes_H q^v_{[2]},\qquad P_2(v_2,q_1^v)=\sum(p_1^h\otimes1)\otimes_H p^v_{[2]},
\]
where the second expansion is chosen for each summand in the first. Since \({\sigma_3^{-1}\cdot v_{[3]}=v_2\otimes v_3\otimes v_1}\), formulas~\eqref{eq:diagonal-basic-insertion} and~\eqref{eq:hopf-profile-cyclic-action} give
\[
\begin{aligned}
(P_2\,{}_2\circ_1Q_2)(v_2,v_3,v_1)&=\sum(p_1^h\otimes q_1^h\otimes1)\otimes_H(p^v_{[2]}\otimes q_2^v),\\
\bigl(\sigma_3\cdot(P_2\,{}_2\circ_1Q_2)\bigr)(v_{[3]})&=\sum(1\otimes p_1^h\otimes q_1^h)\otimes_H(q_2^v\otimes p^v_{[2]}).
\end{aligned}
\]

The rotation \(\sigma_3\) moves \(q_1^h\) to the last position in the Hopf part. By~\eqref{eq:hopf-representative} with \(s=3\), we can again choose an expansion in which the last Hopf factor of each summand is \(1\). For instance, take \(H=\mathbb C[S^{\pm1}]\) and consider a summand with \(q_1^h=S\). Since \(\Delta^{(2)}(S)=S^{\otimes3}\) and \(\mathsf S_H(S)=S^{-1}\),
\[
(1\otimes p_1^h\otimes S)\otimes_H(q_2^v\otimes p^v_{[2]})=(S^{-1}\otimes p_1^h S^{-1}\otimes1)\otimes_H(Sq_2^v\otimes Sp_1^v\otimes Sp_2^v).
\]
\end{example}
\section{Pre-Calabi--Yau extensions and double Poisson structures}\label{sec:twisting-diagonal-cochains}

Let \(V\) be a curved \(A_\infty\)-algebra in graded left \(H\)-modules and let \(d\) be the corresponding one-output Maurer--Cartan element of \(\mathfrak{hc}_H(V)\). In~\S\ref{subsec:twisting-mc} we describe the extensions of this structure to curved \mbox{\(2\)-pre-Calabi--Yau} structures over \(H\) on \(V\).

In~\S\ref{subsec:twisting-diagonal} we consider those extensions \(d+P\) for which \(P^m\) is diagonal for every \(m\geq2\). 
We describe these extensions in terms of the twisted differential \({\delta_d=[d,-]_{\mathrm{nec}}}\) and, in the noncurved case,  the compatibility conditions between an \(A_\infty\)-algebra structure and a homotopy double Lie algebra structure~on~\(V\).

For associative algebras, these compatibility conditions reduce to the Leibniz rules. This leads to the proofs of Theorem~\ref{main:double-pinfty} and Corollary~\ref{main:double-poisson} in~\S\ref{subsec:twist-leibniz}. In particular, for \({H=\mathbb C[\partial]}\), the associative multiplication and the double \(\lambda\)\nobreakdash-bracket of a double Poisson vertex algebra are encoded by a single \mbox{Maurer--Cartan} element \({d^2+B^2}\) of \(\mathfrak{hc}_{\mathbb C[\partial]}(V)\).

\subsection{Pre-Calabi--Yau extensions of curved \texorpdfstring{\(A_\infty\)}{A-infinity}-algebras}\label{subsec:twisting-mc}

Let \(\mathcal P\) be a ribbon dioperad and let \(\mathfrak g=\mathfrak g(\mathcal P)\) be the graded Lie algebra of~\eqref{eq:cyclic-cochains}, equipped with the necklace bracket and zero differential. We first describe the Maurer--Cartan elements of \(\mathfrak g\) with a prescribed one-output component.

A Maurer--Cartan element \(\alpha\in\mathfrak g^1\) defines the \textit{twisted differential}
\begin{equation}\label{eq:twisted-differential}
\delta_\alpha\coloneqq[\alpha,-]_{\mathrm{nec}}\colon\mathfrak g\longrightarrow\mathfrak g.
\end{equation}
It is a derivation of degree one, and \({\delta_\alpha^2=\tfrac12[[\alpha,\alpha]_{\mathrm{nec}},-]_{\mathrm{nec}}=0}\) by the graded Jacobi identity. For \(P\in\mathfrak g^1\), the Maurer--Cartan equation for \(\alpha+P\) reads
\begin{equation}\label{eq:twisted-mc}
\delta_\alpha P+\tfrac12[P,P]_{\mathrm{nec}}=0.
\end{equation}

For \(m\geq1\), put \({\mathfrak g(m)\coloneqq\prod_{n\geq0}(\mathcal P(m,n)\otimes\mathbb C e_n)^{C_m}}\), so that \(\mathfrak g=\prod_{m\geq1}\mathfrak g(m)\). As in \S\ref{subsec:hopf-completed-cyclic-cochains}, write \(P^m=(P^{m;n})_{n\geq0}\) for the component of \(P\in\mathfrak g\) with \(m\) outputs, where \(P^{m;n}\) has \(n\) inputs.

A partial composition of operations with \(m\) and \(m'\) outputs has \(m+m'-1\) outputs. Hence
\begin{equation}\label{eq:twist-output-bracket}
[\mathfrak g(m),\mathfrak g(m')]_{\mathrm{nec}}\subseteq\mathfrak g(m+m'-1).
\end{equation}
In particular, the projection \(\mathfrak g\to\mathfrak g(1)\), \(P\mapsto P^1\), is a homomorphism of graded Lie algebras.

The graded Lie algebra \(\mathfrak g\) is complete with respect to the filtration by the number of outputs, \(F^r\mathfrak g\coloneqq\prod_{m\geq r+1}\mathfrak g(m)\), \(r\geq0\). By~\eqref{eq:twist-output-bracket}, we have \({[F^r\mathfrak g,F^q\mathfrak g]_{\mathrm{nec}}\subseteq F^{r+q}\mathfrak g}\). Thus \(\delta_\alpha\) preserves this filtration, and \((F^1\mathfrak g,\delta_\alpha)\) is a complete pronilpotent differential graded Lie algebra, where \(F^1\mathfrak g=\ker(\mathfrak g\to\mathfrak g(1))\).

As in Convention~\ref{conv:hopf-positive-cochains}, an element \(P\in\mathfrak g\) is called \textit{noncurved} if \(P^{(0)}=0\), and \textit{positive} if it is supported on profiles with no empty input blocks. Denote the corresponding graded subspaces by \(\mathfrak g^{\mathrm{nc}}\) and \(\mathfrak g^+\), respectively. By~\eqref{eq:substituted-profile} and~\eqref{eq:total-product}, the same argument as in~\S\ref{subsec:hopf-positive-cochains} shows that both are graded Lie subalgebras of \(\mathfrak g\). With the induced filtrations, we have \(F^1\mathfrak g^+\subseteq F^1\mathfrak g^{\mathrm{nc}}=F^1\mathfrak g\).

\begin{lemma}\label{lem:twist-one-output-extension}
Let \(d\) be a Maurer--Cartan element of \(\mathfrak g(1)\). Then \(\delta_d\) preserves each \(\mathfrak g(m)\). In particular, \((\delta_d P)^m=\delta_d(P^m)\) for every \(P\in\mathfrak g\).

\noindent\textup{(i)} The assignment \(P\mapsto d+P\) induces a bijection between the Maurer--Cartan elements of \((F^1\mathfrak g,\delta_d)\) and the Maurer--Cartan elements of \(\mathfrak g\) whose one-output component is \(d\).

For \(P\in(F^1\mathfrak g)^1\), the Maurer--Cartan equation for \(d+P\) is equivalent to
\begin{equation}\label{eq:twisted-mc-by-outputs}
\delta_d(P^M)+\frac12\sum_{\substack{m+m'=M+1\\m,m'\geq2}}[P^m,P^{m'}]_{\mathrm{nec}}=0,\qquad M\geq2.
\end{equation}

\noindent\textup{(ii)} Suppose that \(d\) is noncurved. Then every Maurer--Cartan element of \(\mathfrak g\) with one-output component \(d\) is noncurved. Moreover, \(\delta_d\) preserves \(\mathfrak g^+\), and the bijection in~\textup{(i)} restricts to a bijection between the Maurer--Cartan elements of \((F^1\mathfrak g^+,\delta_d)\) and the Maurer--Cartan elements of \(\mathfrak g^+\) with one-output component \(d\).
\end{lemma}

\begin{proof}
Since \(d\in\mathfrak g(1)\), \eqref{eq:twist-output-bracket} gives \(\delta_d\mathfrak g(m)\subseteq\mathfrak g(m)\). Every element of \(\mathfrak g^1\) with one-output component \(d\) is uniquely of the form \(d+P\) with \(P\in(F^1\mathfrak g)^1\). Part~\textup{(i)} follows from~\eqref{eq:twisted-mc}, whose component with \(M\) outputs is~\eqref{eq:twisted-mc-by-outputs}.

For \(P\in F^1\mathfrak g\), we have \((d+P)^{(0)}=d^{(0)}\). If \(d^{(0)}=0\), then \(d\) is positive since it has only one output. Hence \(\delta_d\) preserves \(\mathfrak g^+\), and \(d+P\) is positive if and only if \(P\) is positive.
\end{proof}

\begin{remark}\label{rem:twist-components}
Let \(d\) be as in Lemma~\ref{lem:twist-one-output-extension} and write \(d=\sum_{n\geq0}d^n\), where \(d^n\) is the component with \(n\) inputs. By~\eqref{eq:componentwise-product}, the restriction of \(\delta_d\) to \(\mathfrak g(m)\) is given by
\begin{equation}\label{eq:twist-ainfty-components}
(\delta_d P)^{m;N}=\sum_{n+n'=N+1}[d^n,P^{m;n'}]_{\mathrm{nec}},\qquad P\in\mathfrak g(m),\quad N\geq0,
\end{equation}
where \(n,n'\geq0\). Since \(d^0\) has no inputs, the contribution of \(d^0\) for homogeneous \(P\) is
\begin{equation}\label{eq:twist-zero-input}
[d^0,P^{m;N+1}]_{\mathrm{nec}}=(-1)^{\deg P+1}P^{m;N+1}\circ_{\mathrm{nec}}d^0.
\end{equation}
The product on the right is the sum over all insertions of \(d^0\) into the \(N+1\) inputs of \(P^{m;N+1}\).
\end{remark}

We now take \(\mathcal P=\mathcal E_H(V)\), so that \(\mathfrak g=\mathfrak{hc}_H(V)\).

\begin{convention}[pre-Calabi--Yau extension]\label{conv:twist-pre-calabi-yau-extension}
Let \(V\) be a curved \(A_\infty\)-algebra in graded left \(H\)-modules, with structure maps \(m_n\colon V^{\otimes n}\to V\) of degree \(2-n\), \(n\geq0\).
Adapting the terminology of Merkulov~\cite[\S2.4]{Mer26}, we call a curved \(2\)-pre-Calabi--Yau structure \(\beta\) over \(H\) on \(V\) a \textit{curved pre-Calabi--Yau extension} of \(V\) if its one-output structure maps are the given \(m_n\), i.e.\ \(\beta_{(n)}=m_n\) for every \(n\geq0\).
If \(m_0=0\), we simply call \(\beta\) a \textit{pre-Calabi--Yau extension} of \(V\). To distinguish, a positive pre-Calabi--Yau extension is called a \textit{homotopy double Poisson extension} (cf.~Definition~\ref{def:hopf-pre-calabi-yau}).
\end{convention}

For such a $V$, by~\eqref{eq:hopf-one-output-product} and~\eqref{eq:hopf-suspended-ainfty}, the suspensions of the structure maps \(m_n\) determine a Maurer--Cartan element of \(\mathfrak{hc}_H(V)(1)\) given by
\begin{equation}\label{eq:twist-ainfty}
d=\sum_{n\geq0}d^n,\qquad d^n=\mathsf s\,m_n(\mathsf s^{-1})^{\otimes n}.
\end{equation}
Thus a curved \(2\)-pre-Calabi--Yau structure \(\beta\) over \(H\) on \(V\) is a curved pre-Calabi--Yau extension of \(V\) if and only if \(\beta^1=d\).

\begin{corollary}\label{cor:twist-ainfty-extension}
Let \(d\) be as in~\eqref{eq:twist-ainfty}.

\noindent\textup{(i)} The assignment \(P\mapsto d+P\) induces a bijection between the Maurer--Cartan elements of \((F^1\mathfrak{hc}_H(V),\delta_d)\) and the curved pre-Calabi--Yau extensions of the given curved \(A_\infty\)-algebra structure on \(V\).

\noindent\textup{(ii)} If \(d^0=0\), the Maurer--Cartan elements of \((F^1\mathfrak{hc}_H(V),\delta_d)\) and \((F^1\mathfrak{hc}_H^+(V),\delta_d)\) correspond to the pre-Calabi--Yau extensions and the homotopy double Poisson extensions, respectively, of the given \(A_\infty\)-algebra structure on \(V\).
\end{corollary}

The two-output component \(P^2\) of any curved pre-Calabi--Yau extension \(d+P\) is a \(\delta_d\)-cocycle by~\eqref{eq:twisted-mc-by-outputs}.

For a homotopy double Poisson extension, we have \(d^0=0\) and \(P^{2;n'}=0\) for \(n'<2\). By~\eqref{eq:twist-ainfty-components}, the components of \(\delta_d(P^2)=0\) with two and three inputs are
\begin{equation}\label{eq:twist-two-output-low}
[d^1,P^{2;2}]_{\mathrm{nec}}=0,\qquad [d^2,P^{2;2}]_{\mathrm{nec}}=-[d^1,P^{2;3}]_{\mathrm{nec}}.
\end{equation}

When \(m_2=\mu^{\mathrm{op}}\) for an associative multiplication \(\mu\), the second identity says that \(m_{1,1}\) satisfies the double Leibniz rule up to the homotopy determined by \(m_{1,2}\) (Remark~\ref{rem:hopf-three-inputs}).

If \(P^2\) is diagonal, then \(P^2=P^{2;2}\). Since \([d^n,P^2]_{\mathrm{nec}}\) has \(n+1\) inputs, the summands of \(\delta_d(P^2)\) vanish separately. In particular, \([d^2,P^{2;2}]_{\mathrm{nec}}=0\).

\subsection{Diagonal extensions of curved \texorpdfstring{\(A_\infty\)}{A-infinity}-algebras}\label{subsec:twisting-diagonal}
We now consider those curved pre-Calabi--Yau extensions \(d+P\) of a curved \(A_\infty\)-algebra structure \(d\) on \(V\) for which \(P^m\) is diagonal for every \(m\geq2\).
\begin{convention}\label{conv:twist-diagonal-extension}
Let \(V\) be a curved \(A_\infty\)-algebra in graded left \(H\)-modules. A \textit{diagonal extension} of \(V\) is a curved pre-Calabi--Yau extension \(\beta\) of \(V\) in the sense of Convention~\ref{conv:twist-pre-calabi-yau-extension} such that \(\beta^m\) is supported on the profile \((1,\ldots,1)\) for every \(m\geq2\).
\end{convention}

By Corollary~\ref{cor:twist-ainfty-extension}\textup{(i)}, the assignment \(P\mapsto d+P\) induces a bijection between the diagonal Maurer--Cartan elements of \({(F^1\mathfrak{hc}_H(V),\delta_d)}\) and the diagonal extensions of \(V\).

We first determine, for an arbitrary ribbon dioperad, when the twisted differential of a diagonal element is again diagonal.

Let \(\mathcal P\) be a ribbon dioperad and put \(\mathfrak g=\mathfrak g(\mathcal P)\). Denote by \(\mathfrak g_{\Delta}\) the graded subspace of \(\mathfrak g\) supported on diagonal profiles. Extending the notation of~\eqref{eq:diagonal-projection}, we write \(X_{\Delta}\) for the diagonal component of \(X\in\mathfrak g\). For instance, \(X^{2;2}\) may have a component of profile \((0,2)\), which does not contribute to \(X_{\Delta}\). 

By~\eqref{eq:substituted-profile}, partial compositions preserve diagonal profiles, as do cyclic rotations. Since the necklace product~\eqref{eq:total-product} is a signed sum of cyclic translates of partial compositions, \(\mathfrak g_{\Delta}\) is a graded Lie subalgebra of \(\mathfrak g\).

For \(m\geq1\), write \({\boldsymbol\delta_m=(1,\ldots,1)}\) for the diagonal profile of length \(m\) and put
\[
\mathfrak g(m)_{\Delta}\coloneqq\mathfrak g(m)\cap\mathfrak g_{\Delta}=\bigl(\mathcal P(m,\boldsymbol\delta_m)\otimes\mathbb C e_m\bigr)^{C_m}.
\]
Then \({\mathfrak g_{\Delta}=\prod_{m\geq1}\mathfrak g(m)_{\Delta}}\) is complete with respect to the induced filtration \({F^r\mathfrak g_{\Delta}=\prod_{m\geq r+1}\mathfrak g(m)_{\Delta}}\), \(r\geq0\).

For a Maurer--Cartan element \(\alpha\) of \(\mathfrak g\), the twisted differential \(\delta_\alpha\) need not preserve \(\mathfrak g_{\Delta}\) (see Remark~\ref{rem:twist-diagonal-stability}). If, however, \(P\in\mathfrak g_{\Delta}^1\) and \(\alpha+P\) is a Maurer--Cartan element, then~\eqref{eq:twisted-mc} gives \(\delta_\alpha P=-\tfrac12[P,P]_{\mathrm{nec}}\in\mathfrak g_{\Delta}\).

\begin{lemma}\label{lem:twisted-diagonal-subalgebra}
Let \(\alpha\) be a Maurer--Cartan element of \(\mathfrak g\).

\noindent\textup{(i)} The graded subspace
\begin{equation}\label{eq:twisted-diagonal-subalgebra}
\mathfrak g_{\Delta}(\alpha)\coloneqq\{P\in\mathfrak g_{\Delta}\mid \delta_\alpha P\in\mathfrak g_{\Delta}\}
\end{equation}
is the largest differential graded Lie subalgebra of \((\mathfrak g,\delta_\alpha)\) contained in \(\mathfrak g_{\Delta}\). Moreover,
\begin{equation}\label{eq:twisted-diagonal-centralizer}
\mathfrak g_{\Delta}(\alpha)=\mathfrak g_{\Delta}\cap\ker[\alpha-\alpha_{\Delta},-]_{\mathrm{nec}},\qquad \delta_\alpha|_{\mathfrak g_{\Delta}(\alpha)}=[\alpha_{\Delta},-]_{\mathrm{nec}}.
\end{equation}
The induced filtration \({F^r\mathfrak g_{\Delta}(\alpha)=F^r\mathfrak g\cap\mathfrak g_{\Delta}(\alpha)}\) is complete. In particular, \(F^1\mathfrak g_{\Delta}(\alpha)\) is a complete pronilpotent differential graded Lie algebra.

\noindent\textup{(ii)} Suppose that \(\alpha=d\in\mathfrak g(1)\) and write \(d=\sum_{n\geq0}d^n\).  For \(P\in\mathfrak g_{\Delta}\), we have
\begin{equation}\label{eq:twist-diagonal-inputs}
(\delta_d P)^{m;m+n-1}=[d^n,P^m]_{\mathrm{nec}},\qquad m\geq1,\quad n\geq0.
\end{equation}
In particular, for every \(r\geq0\),
\begin{equation}\label{eq:twist-ainfty-diagonal}
F^r\mathfrak g_{\Delta}(d)=\prod_{m\geq r+1}\biggl(\mathfrak g(m)_{\Delta}\cap\bigcap_{n\geq0,\,n\ne1}\ker[d^n,-]_{\mathrm{nec}}\biggr).
\end{equation}
The differential on each factor is \([d^1,-]_{\mathrm{nec}}\).

For \({P\in(F^1\mathfrak g_{\Delta})^1}\), the Maurer--Cartan equation for \(d+P\) is equivalent to
\begin{equation}\label{eq:twist-fixed-compatibility}
[d^n,P]_{\mathrm{nec}}=0\quad(n\geq0,\ n\ne1),\qquad [d^1,P]_{\mathrm{nec}}+\tfrac12[P,P]_{\mathrm{nec}}=0.
\end{equation}
\end{lemma}

\begin{proof}
\textup{(i)} Since \(\delta_\alpha\) is a square-zero derivation and \(\mathfrak g_{\Delta}\) is a graded Lie subalgebra, the subspace~\eqref{eq:twisted-diagonal-subalgebra} is closed under \(\delta_\alpha\) and the necklace bracket. It contains every \(\delta_\alpha\)-stable subspace of \(\mathfrak g_{\Delta}\).

For \({\mathbf r=(r_1,\ldots,r_m)}\) and \(m'\geq2\), the partial compositions of profiles in~\eqref{eq:substituted-profile} satisfy
\[
\begin{aligned}
\boldsymbol\delta_{m'}\,{}_{m'{:}1}\circ_1\mathbf r&=(\underbrace{1,\ldots,1}_{m'-1},r_1,\ldots,r_m),\\
\mathbf r\,{}_{m{:}j}\circ_1\boldsymbol\delta_{m'}&=(r_1,\ldots,r_{m-1},j,\underbrace{1,\ldots,1}_{m'-2},r_m-j+1),\qquad 1\leq j\leq r_m.
\end{aligned}
\]
For \(m'=1\), both compositions, whenever defined, have profile \(\mathbf r\). Thus in either order the composite is diagonal if and only if \(\mathbf r\) is diagonal. Since cyclic rotations preserve this property,~\eqref{eq:total-product} gives
\begin{equation}\label{eq:twist-diagonal-component}
\bigl([X,P]_{\mathrm{nec}}\bigr)_{\Delta}=[X_{\Delta},P]_{\mathrm{nec}},\qquad X\in\mathfrak g,\quad P\in\mathfrak g_{\Delta}.
\end{equation}
In particular, \({\delta_\alpha P-(\delta_\alpha P)_\Delta=[\alpha-\alpha_\Delta,P]_{\mathrm{nec}}}\). This proves~\eqref{eq:twisted-diagonal-centralizer}.

By~\eqref{eq:twist-output-bracket}, \({[F^r\mathfrak g,F^q\mathfrak g]_{\mathrm{nec}}\subseteq F^{r+q}\mathfrak g}\). Hence the bracket is continuous, and~\eqref{eq:twisted-diagonal-centralizer} exhibits \(\mathfrak g_{\Delta}(\alpha)\) as a closed subspace of the complete space \(\mathfrak g_{\Delta}\). The same inclusion implies that \(F^1\mathfrak g_{\Delta}(\alpha)\) is pronilpotent.

\noindent\textup{(ii)} Since \(P^m\) has \(m\) inputs, \eqref{eq:twist-diagonal-inputs} follows from Lemma~\ref{lem:twist-one-output-extension} and~\eqref{eq:twist-ainfty-components}.

For fixed \(m\), the brackets \([d^n,P^m]_{\mathrm{nec}}\), \(n\geq0\), have distinct numbers of inputs \(m+n-1\). Hence \({[d-d^1,P^m]_{\mathrm{nec}}=0}\) if and only if \({[d^n,P^m]_{\mathrm{nec}}=0}\) for every \(n\ne1\). Formula~\eqref{eq:twisted-diagonal-centralizer} now gives~\eqref{eq:twist-ainfty-diagonal} with differential \([d^1,-]_{\mathrm{nec}}\) on each factor.

Finally, since \([P,P]_{\mathrm{nec}}\) is diagonal, the Maurer--Cartan equation~\eqref{eq:twisted-mc} for \(d+P\) reduces to~\eqref{eq:twist-fixed-compatibility}.
\end{proof}

Since \(d_{\Delta}=d^1\), it follows from~\eqref{eq:twisted-diagonal-centralizer} that \([d^1,-]_{\mathrm{nec}}\) squares to zero on \(\mathfrak g_{\Delta}(d)\) even when \(d^0\ne0\).

We next express the conditions \([d^n,P]_{\mathrm{nec}}=0\) in~\eqref{eq:twist-fixed-compatibility} in terms of basic partial compositions.
%Actually, tracing the type of profiles gives the following lemma.
\begin{lemma}\label{lem:twist-higher-insertions}
Let \(m\geq1\) and \(n\geq0\). Let \(d^n\in\mathfrak g(1)^1\) be supported on the profile \((n)\) and let \({P^m\in\mathfrak g(m)_{\Delta}}\) be homogeneous. With the cyclic action and partial compositions of the \((1,0)\)-twist of \(\mathcal P\), we have
\begin{equation}\label{eq:twist-higher-insertions}
[d^n,P^m]_{\mathrm{nec}}=\sum_{k=0}^{m-1}\sigma_m^k\cdot\Biggl(\sum_{j=1}^{n}d^n\,{}_{1{:}j}\circ_1P^m-(-1)^{\deg P^m}P^m\,{}_{m{:}1}\circ_1d^n\Biggr),
\end{equation}
where the inner sum is empty for \(n=0\).

Suppose that \(m,n\geq2\). Then \({[d^n,P^m]_{\mathrm{nec}}=0}\) if and only if
\begin{equation}\label{eq:twist-endpoint-insertions}
d^n\,{}_{1{:}1}\circ_1P^m+\sigma_m^{-1}\cdot(d^n\,{}_{1{:}n}\circ_1P^m)=(-1)^{\deg P^m}P^m\,{}_{m{:}1}\circ_1d^n
\end{equation}
and, for every \(1<j<n\),
\begin{gather}
d^n\,{}_{1{:}j}\circ_1P^2+\sigma_2\cdot(d^n\,{}_{1{:}(n-j+1)}\circ_1P^2)=0\qquad(m=2),\label{eq:twist-inner-two-outputs}\\
d^n\,{}_{1{:}j}\circ_1P^m=0\qquad(m\geq3).\label{eq:twist-inner-many-outputs}
\end{gather}
\end{lemma}

\begin{proof}
The last input blocks of \(d^n\) and \(P^m\) have lengths \(n\) and \(1\), respectively. 
Formula~\eqref{eq:invariant-product} applies to \(P^m\circ_{\mathrm{nec}}d^n\) for all \(n\geq0\) and to \(d^n\circ_{\mathrm{nec}}P^m\) for \(n\geq1\). 
Since \(d^0\) has no inputs, \(d^0\circ_{\mathrm{nec}}P^m=0\). 
Taking the graded commutator gives~\eqref{eq:twist-higher-insertions}, since \(\deg d^n=1\).

Suppose that \(m,n\geq2\). By the rule for composing profiles in~\eqref{eq:substituted-profile}, the profile of \(d^n\,{}_{1{:}j}\circ_1P^m\) is \({\mathbf r_j=(j,\underbrace{1,\ldots,1}_{m-2},n-j+1)}\), whereas that of \(P^m\,{}_{m{:}1}\circ_1d^n\) is \(\mathbf r_1\).

Only \(\mathbf r_1\) and \(\mathbf r_n\) have a single entry greater than one. Since \(\mathbf r_n=\sigma_m\cdot\mathbf r_1\) and \(\mathbf r_1\) has trivial stabilizer, the component of~\eqref{eq:twist-higher-insertions} of profile \(\mathbf r_1\) vanishes precisely when~\eqref{eq:twist-endpoint-insertions} holds.

Let \(1<j<n\). For \(m=2\), we have \(\sigma_2\cdot\mathbf r_{n-j+1}=\mathbf r_j\). Thus the two terms of profile \(\mathbf r_j\) are those in~\eqref{eq:twist-inner-two-outputs}, even when \(2j=n+1\).

For \(m\geq3\), the first entry of \(\mathbf r_j\) is the unique entry greater than one whose cyclic predecessor is also greater than one. Hence no nontrivial rotation of any \(\mathbf r_i\) is equal to \(\mathbf r_j\). Thus \(d^n\,{}_{1{:}j}\circ_1P^m\) is the only term of profile \(\mathbf r_j\) in~\eqref{eq:twist-higher-insertions}. The vanishing of this component is therefore equivalent to~\eqref{eq:twist-inner-many-outputs}.

The remaining components are cyclic translates of these.
\end{proof}

We now take \(\mathcal P=\mathcal E_H(V)\), so that \(\mathfrak g=\mathfrak{hc}_H(V)\) and \(\mathfrak g_{\Delta}=\mathfrak{hc}_H^{\Delta}(V)\).

\begin{remark}\label{rem:twist-diagonal-stability}
For a Maurer--Cartan element \(\alpha\) of \(\mathfrak{hc}_H^+(V)\), the differential \(\delta_\alpha\) preserves \(\mathfrak{hc}_H^{\Delta}(V)\) if and only if \(\alpha\) is diagonal.

Indeed, if \(\delta_\alpha\) preserves the diagonal subalgebra, then~\eqref{eq:twisted-diagonal-centralizer} applied to \(\mathrm{id}_{V[1]}\) implies that \({[\alpha-\alpha_{\Delta},\mathrm{id}_{V[1]}]_{\mathrm{nec}}=0}\). By the characterization~\eqref{eq:diagonal-centralizer} of diagonal cochains among positive cochains, \(\alpha-\alpha_{\Delta}\) is diagonal and hence vanishes. The converse follows from closure under the necklace bracket.
\end{remark}

\begin{corollary}\label{cor:twist-diagonal-extension}
Let \(V\) be a curved \(A_\infty\)-algebra in graded left \(H\)-modules, with structure maps \(m_n\). Let \(d=\sum_{n\geq0}d^n\) be the corresponding Maurer--Cartan element.

\noindent\textup{(i)} The assignment \(P\mapsto d+P\) induces a bijection between the Maurer--Cartan elements of \({(F^1\mathfrak g_{\Delta}(d),\delta_d)}\) and the diagonal extensions of the given curved \(A_\infty\)-algebra structure.

\noindent\textup{(ii)} Suppose that \(d^0=0\). Then every diagonal extension is a homotopy double Poisson extension.

Let \(B=\sum_{m\geq1}B^m\in\mathfrak{hc}_H^{\Delta}(V)\) have degree one, with \(B^1=d^1\), and let \((B_m)_{m\geq1}\) be the family whose suspension is \(B\). Then \(d+B-d^1\) is a diagonal extension if and only if \((B_m)_{m\geq1}\) defines a homotopy double Lie algebra structure over \(H\) on \(V\) and
\[
[d^n,B^m]_{\mathrm{nec}}=0,\qquad n,m\geq2.
\]
Every diagonal extension \(d+P\) arises uniquely in this way, with \(B=\pi(d+P)\).
\end{corollary}

\begin{proof}
\textup{(i)} If \(P\) is a diagonal Maurer--Cartan element of \((F^1\mathfrak g,\delta_d)\), then \(\delta_dP=-\tfrac12[P,P]_{\mathrm{nec}}\) is diagonal. Hence \(P\in F^1\mathfrak g_{\Delta}(d)\) by~\eqref{eq:twisted-diagonal-subalgebra}. The assertion follows from Corollary~\ref{cor:twist-ainfty-extension}\textup{(i)} and Lemma~\ref{lem:twisted-diagonal-subalgebra}\textup{(i)}.

\noindent\textup{(ii)} Since \(d^0=0\), the cochain \(d+P\) is positive for every \(P\in(F^1\mathfrak g_{\Delta})^1\). Put \(B=\pi(d+P)=d^1+P\), so that \(B^m=P^m\) for \(m\geq2\). Since \((d^1)^2=0\) by~\eqref{eq:hopf-suspended-ainfty}, we have
\[
\tfrac12[B,B]_{\mathrm{nec}}=[d^1,P]_{\mathrm{nec}}+\tfrac12[P,P]_{\mathrm{nec}}.
\]
Thus~\eqref{eq:twist-fixed-compatibility} is equivalent to
\[
[B,B]_{\mathrm{nec}}=0,\qquad [d^n,B^m]_{\mathrm{nec}}=0\quad(n,m\geq2).
\]
By Corollary~\ref{cor:diagonal-homotopy-mc}, the first equation is equivalent to the higher double Jacobi identities for \((B_m)_{m\geq1}\). The inverse assignment is \(B\mapsto d+B-d^1\).
\end{proof}

%When the higher multiplications \(d_n\) vanish for \(n\geq3\), the compatibility conditions in Corollary~\ref{cor:twist-diagonal-extension}\textup{(ii)} reduce to \({[d^2,B^m]_{\mathrm{nec}}=0}\) for \(m\geq2\). By Lemma~\ref{lem:twist-higher-insertions}, these conditions are equivalent to~\eqref{eq:twist-endpoint-insertions} with \(n=2\) and \(P^m=B^m\). In \S\ref{subsec:twist-leibniz} we show that, for \(d_2=\mu^{\mathrm{op}}\), these identities are precisely the Leibniz rules for the maps \(B_m\).

\subsection{Diagonal extensions of associative algebras}\label{subsec:twist-leibniz}

Let \((V,\mu)\) be an associative algebra in graded left \(H\)-modules, not necessarily unital, and write \(ab=\mu(a,b)\). Since \(H\) is cocommutative, the opposite multiplication \({\mu^{\mathrm{op}}(a,b)=(-1)^{|a||b|}ba}\) is \(H\)-linear. By associativity, its suspension \(d^2\) is a Maurer--Cartan element of \(\mathfrak{hc}_H(V)\).

By Corollary~\ref{cor:twist-diagonal-extension}\textup{(i)}, the diagonal extensions of \((V,0,\mu^{\mathrm{op}})\) are parametrized by the Maurer--Cartan elements of \(F^1\mathfrak g_{\Delta}(d^2)\). As \(d^2\) has profile \((2)\), its diagonal component vanishes. Hence Lemma~\ref{lem:twisted-diagonal-subalgebra}\textup{(i)} gives
\[
\mathfrak g_{\Delta}(d^2)=\mathfrak{hc}_H^{\Delta}(V)\cap\ker \delta_{d^2},\qquad \delta_{d^2}|_{\mathfrak g_{\Delta}(d^2)}=0.
\]

For each \(m\geq1\), we characterize the maps \(P_m\in\operatorname{DLie}_H^m(V)\) whose suspensions \(P^m\) belong to \(\mathfrak g_{\Delta}(d^2)\).

Using~\eqref{eq:hopf-coefficient-identification} with \(s=m\), identify \(C_{m-1}^H(V)\) with \(H^{\otimes(m-1)}\otimes V^{\otimes m}\). The \textit{outer actions} of \(V\) leave the Hopf factors unchanged and are given on \(V^{\otimes m}\) by
\[
a\triangleright u_{[m]}=au_1\otimes u_{[2,m]},\qquad u_{[m]}\triangleleft b=u_{[m-1]}\otimes u_mb.
\]

\begin{definition}\label{def:hopf-m-fold-bracket}
A homogeneous map \(P_m\in\operatorname{DLie}_H^m(V)\) is an \textit{\(m\)-fold bracket} if it satisfies the Leibniz rule in its last argument
\begin{equation}\label{eq:hopf-last-leibniz}
P_m(v_{[m-1]},ab)=P_m(v_{[m-1]},a)\triangleleft b+(-1)^{|a|(|P_m|+|v_{[m-1]}|)}a\triangleright P_m(v_{[m-1]},b)
\end{equation}
for all homogeneous \(v_1,\ldots,v_{m-1},a,b\in V\). Denote by \(\operatorname{DP}_H^m(V)\) the graded subspace of \(\operatorname{DLie}_H^m(V)\) spanned by the \(m\)-fold brackets. 
\end{definition}
Equip \({\operatorname{DP}_H^{\geq1}(V)\coloneqq\bigoplus_{m\geq1}\operatorname{DP}_H^m(V)}\) with the total grading \({\deg P_m=|P_m|+m-1}\) inherited from \(\operatorname{DLie}_H(V)\). Its arity completion is given by
\[
\widehat{\operatorname{DP}}_H^{\geq1}(V)^q\coloneqq\prod_{m\geq1}\bigl(\operatorname{DP}_H^m(V)\bigr)^{q-m+1},\qquad q\in\mathbb Z.
\]

For example, \(\operatorname{DP}_H^1(V)\) is the space of \(H\)-linear graded derivations of \(V\).

\begin{remark}
  Suppose that \(V\) is unital and concentrated in degree zero. The \(m\)-fold brackets of Definition~\ref{def:hopf-m-fold-bracket} are the \(m\)-fold \(H\)-pseudobrackets of Tan and Zheng~\cite[Definition~3.1]{TZ26}. In the notation of~\cite[\S4.3]{TZ26}, \(\operatorname{DP}_H^m(V)=\operatorname{PB}^m(V)\) for \(m\geq1\).
For \(H=\mathbb C\) and \(H=\mathbb C[\partial]\), these are, respectively, the \(m\)-fold brackets of Van den Bergh~\cite{VdB08} and the cyclically skew-symmetric \(m\)-fold \(\lambda\)-brackets of De Sole, Kac and Valeri~\cite[Definition~3.1]{DSKV15} (see~\cite[Remarks~3.3--3.4]{TZ26}).

\end{remark}

For associative algebras over \(\mathbb C\), Yeung~\cite[proof of Theorem~2.46 and Proposition~2.49]{Yeung22a} characterizes the derivation property of a higher cyclic cochain in terms of the differential induced by the multiplication. We prove the analogous criterion over \(H\).

\begin{theorem}\label{thm:hopf-leibniz-kernel}
Let \(P=(P^m)_{m\geq1}\in\mathfrak{hc}_H^\Delta(V)\) be homogeneous, and denote its image under the d\'ecalage isomorphism by \((P_m)_{m\geq1}\). Then
\[
\delta_{d^2}P=0\quad\Longleftrightarrow\quad P_m\in\operatorname{DP}_H^m(V)\quad\text{for all }m\geq1.
\]
The necklace bracket makes \(\operatorname{DP}_H^{\geq1}(V)\) a graded Lie subalgebra of \(\operatorname{DLie}_H(V)\), and suspension~\eqref{eq:diagonal-suspension} restricts to an isomorphism of graded Lie algebras
\begin{equation}\label{eq:hopf-leibniz-kernel}
\widehat{\operatorname{DP}}_H^{\geq1}(V)\xrightarrow{\sim}\mathfrak g_{\Delta}(d^2)=\mathfrak{hc}_H^{\Delta}(V)\cap\ker \delta_{d^2}.
\end{equation}
\end{theorem}

\begin{proof}
By Lemma~\ref{lem:twist-one-output-extension}, \((\delta_{d^2}P)^m=\delta_{d^2}P^m\). Fix \(m\geq1\) and let \(\mathbf r=(1,\ldots,1,2)\) have length \(m\). By~\eqref{eq:twist-higher-insertions}, \(\delta_{d^2}P^m\) is supported on the cyclic orbit of \(\mathbf r\). By cyclic invariance, it suffices to consider its \(\mathbf r\)-component. 

Removing the suspensions by the rotation and insertion formulas~\eqref{eq:hopf-suspended-rotation} 
and~\eqref{eq:hopf-suspended-substitution},
\begin{equation}\label{eq:hopf-leibniz-insertions}
(-1)^{|P_m|+m}(\delta_{d^2}P^m)_{\mathbf r}=P_m\,{}_{m{:}1}\circ_1\mu^{\mathrm{op}}-\mu^{\mathrm{op}}\,{}_{1{:}1}\circ_1P_m+(-1)^m\sigma_m^{-1}\cdot(\mu^{\mathrm{op}}\,{}_{1{:}2}\circ_1P_m).
\end{equation}
Let \(v_1,\ldots,v_{m-1},a,b\in V\) be homogeneous.
Evaluate~\eqref{eq:hopf-leibniz-insertions} at \((v_{[m-1]},b,a)\), so that the first term on the right involves \(\mu^{\mathrm{op}}(b,a)=(-1)^{|a||b|}ab\). For the last term, write \(q=P_m(v_{[m-1]},a)=\sum(q^h_{[m-1]}\otimes1)\otimes_Hq^v_{[m]}\). 
In the resulting expansion of \(\sigma_m\cdot q\), the first Hopf factor in each summand is \(1\). Hence Corollary~\ref{cor:hopf-tensor-insertion} gives
\[
(\mu^{\mathrm{op}}\,{}_{1{:}2}\circ_1(-))(b,\sigma_m\cdot q)=(-1)^{|b||q|}\sigma_m\cdot(q\triangleleft b).
\]
By cyclic skew-symmetry~\eqref{eq:diagonal-cyclicity}, \(P_m(a,v_{[m-1]})=(-1)^{m-1+|a||v_{[m-1]}|}\sigma_m\cdot q\). Hence, by the cyclic action~\eqref{eq:hopf-profile-cyclic-action} and the definition of the basic insertion~\eqref{eq:hopf-basic-map-insertion},
\[
\begin{aligned}
&\bigl(\sigma_m^{-1}\cdot(\mu^{\mathrm{op}}\,{}_{1{:}2}\circ_1P_m)\bigr)(v_{[m-1]},b,a)\\
&\qquad=(-1)^{m-1+|b|(|v_{[m-1]}|+|P_m|+|q|)}q\triangleleft b=(-1)^{m-1+|a||b|}q\triangleleft b,
\end{aligned}
\]
where the last equality follows from \(|q|=|P_m|+|v_{[m-1]}|+|a|\). Evaluating the first two insertions in~\eqref{eq:hopf-leibniz-insertions} by Corollary~\ref{cor:hopf-basic-composition-values}, we obtain
\begin{equation}\label{eq:hopf-leibniz-defect}
\begin{aligned}
&(-1)^{|P_m|+m+|a||b|}(\delta_{d^2}P^m)_{\mathbf r}(v_{[m-1]},b,a)=P_m(v_{[m-1]},ab)\\
&\qquad{}-P_m(v_{[m-1]},a)\triangleleft b-(-1)^{|a|(|P_m|+|v_{[m-1]}|)}a\triangleright P_m(v_{[m-1]},b).
\end{aligned}
\end{equation}
The right-hand side vanishes precisely when \(P_m\) satisfies the Leibniz rule~\eqref{eq:hopf-last-leibniz}.
Thus suspension identifies \(\widehat{\operatorname{DP}}_H^{\geq1}(V)\) with \(\mathfrak g_\Delta(d^2)\). Since suspension preserves the necklace bracket, \eqref{eq:hopf-leibniz-kernel} follows from Lemma~\ref{lem:twisted-diagonal-subalgebra}\textup{(i)}. 

The subspace \(\operatorname{DP}_H^{\geq1}(V)\) is closed under the bracket since the bracket of maps of arities \(m\) and \(m'\) has arity \(m+m'-1\).
\end{proof}

Suppose now that \((V,B_1,\mu)\) is a differential graded algebra in left \(H\)-modules and let \(d=B^1+d^2\). Since \(d_{\Delta}=B^1\), Lemma~\ref{lem:twisted-diagonal-subalgebra}\textup{(i)} gives
\[
\mathfrak g_{\Delta}(d)=\mathfrak g_{\Delta}(d^2),\qquad \delta_d|_{\mathfrak g_{\Delta}(d)}=[B^1,-]_{\mathrm{nec}}.
\]
By Definition~\ref{def:hopf-double-pinfty}\textup{(i)}, the \(0\)-shifted double Poisson structures over \(H\) on \((V,B_1,\mu)\) correspond precisely to the diagonal extensions of \((V,B_1,\mu^{\mathrm{op}})\). 
By Corollary~\ref{cor:twist-diagonal-extension}\textup{(i)}, these extensions are in bijection with the Maurer--Cartan elements of \((F^1\mathfrak g_\Delta(d^2),[B^1,-]_{\mathrm{nec}})\).
Translating to \(\widehat{\operatorname{DP}}_H^{\geq1}(V)\), we obtain the following more explicit description of \(0\)-shifted double Poisson structures and double \(P_\infty\) structures over \(H\).
\begin{corollary}\label{cor:hopf-double-pinfty}
Let \((V,\mu)\) be an associative algebra in graded left \(H\)-modules. For \(m\geq1\), let \(B_m\in\mathcal E_H^m(V)\) have internal degree \(2-m\).

\noindent\textup{(i)} Suppose that \((V,B_1,\mu)\) is a differential graded algebra. Then \((B_m)_{m\geq2}\) defines a \(0\)-shifted double Poisson structure over \(H\) on \((V,B_1,\mu)\) if and only if the following conditions hold.

\textup{(a)} For every \(m\geq2\), the map \(B_m\) is cyclically skew-symmetric and satisfies the Leibniz rule
\begin{equation}\label{eq:hopf-pinfty-leibniz}
B_m(v_{[m-1]},ab)=B_m(v_{[m-1]},a)\triangleleft b+(-1)^{|a|(2-m+|v_{[m-1]}|)}a\triangleright B_m(v_{[m-1]},b)
\end{equation}
for all homogeneous \(v_1,\ldots,v_{m-1},a,b\in V\).

\textup{(b)} The family \((B_m)_{m\geq1}\) satisfies the higher double Jacobi identities
\begin{equation}\label{eq:hopf-pinfty-jacobi}
\sum_{m+m'=M+1}(-1)^{m(M+1)}\sum_{k=0}^{M-1}(-1)^{k(M-1)}\sigma_M^k\cdot(B_m\,{}_m\circ_1B_{m'})=0,\qquad M\geq2,
\end{equation}
where \(m,m'\geq1\) and \({}_m\circ_1\) is as in Notation~\ref{not:diagonal-partial-composition}.

\noindent\textup{(ii)} The family \((B_m)_{m\geq1}\) defines a double \(P_\infty\) structure over \(H\) on \((V,\mu)\) if and only if \(B_1\) is a square-zero derivation of \((V,\mu)\), each \(B_m\), \(m\geq2\), satisfies the skew-symmetry condition~\eqref{eq:hopf-pinfty-skew} for every \(\sigma\in S_m\), and~\eqref{eq:hopf-pinfty-leibniz} and~\eqref{eq:hopf-pinfty-jacobi} hold.
\end{corollary}

\begin{proof}
\textup{(i)} Let \(B^m\) be the suspension of \(B_m\) and put \(B=\sum_{m\geq1}B^m\). By~\eqref{eq:diagonal-cyclicity}, \(B\in\mathfrak{hc}_H^\Delta(V)\) if and only if the maps \(B_m\), \(m\geq2\), are cyclically skew-symmetric. Suppose that this holds.

By Corollary~\ref{cor:twist-diagonal-extension}\textup{(ii)} with \(d=B^1+d^2\), we have that \(d^2+B\) is a diagonal extension of \((V,B_1,\mu^{\mathrm{op}})\) if and only if \([d^2,B^m]_{\mathrm{nec}}=0\) for all \(m\geq2\) and the higher double Jacobi identities~\eqref{eq:diagonal-mc} hold. By Theorem~\ref{thm:hopf-leibniz-kernel}, the equations \({[d^2,B^m]_{\mathrm{nec}}=0}\), \(m\geq2\), are equivalent to~\eqref{eq:hopf-pinfty-leibniz}, since \({|B_m|=2-m}\). For \(M=1\), \eqref{eq:diagonal-mc} reads \(B_1^2=0\), which holds by assumption. For \(M\geq2\), multiplying~\eqref{eq:diagonal-mc} by \((-1)^{M+1}\) gives~\eqref{eq:hopf-pinfty-jacobi}, since \({(m-1)(2-m')+M+1\equiv m(M+1)\pmod2}\) whenever \(m+m'=M+1\).

\noindent\textup{(ii)} This follows from \textup{(i)} and Definition~\ref{def:hopf-double-pinfty}\textup{(ii)}.
\end{proof}

\begin{proof}[Proof of Theorem~\ref{main:double-pinfty}]
By associativity of \(\mu^{\mathrm{op}}\), we have \([d^2,d^2]_{\mathrm{nec}}=0\). The one-output component of the Maurer--Cartan equation for \(d^2+B\) thus reads
\[
[d^2,B^1]_{\mathrm{nec}}+B^1\circ_{\mathrm{nec}}B^1=0.
\]
These two terms have two inputs and one input, respectively, and hence vanish separately. By Theorem~\ref{thm:hopf-leibniz-kernel} and~\eqref{eq:diagonal-total-product}, the vanishing of the two terms amounts to the Leibniz rule \(B_1(ab)=B_1(a)b+(-1)^{|a|}aB_1(b)\) and the Jacobi identity \(B_1^2=0\), respectively. Thus the one-output component vanishes if and only if \((V,B_1,\mu)\) is a differential graded algebra. The assertion now follows from Definition~\ref{def:hopf-double-pinfty}\textup{(i)} and Corollary~\ref{cor:hopf-double-pinfty}\textup{(i)}.
\end{proof}

\begin{remark}\label{rem:qin-wang-pre-calabi-yau}
For \(H=\mathbb C\), the Leibniz rule~\eqref{eq:hopf-pinfty-leibniz} and the higher double Jacobi identities~\eqref{eq:hopf-pinfty-jacobi} are those of Fern\'andez and Herscovich~\cite[Definition~6.1(ii)--(iii)]{FH21}.
For finite-dimensional \(V\), see Qin and Wang~\cite{QW26} for a study of cyclic homotopy double Poisson algebras and homotopy double Poisson algebras in terms of pre-Calabi--Yau structures.
\end{remark}

\begin{corollary}\label{cor:hopf-double-poisson}
Let \((V,\mu)\) be an associative algebra in graded left \(H\)-modules, and let \(d^2\) be the suspension of \(\mu^{\mathrm{op}}\).

\noindent\textup{(i)} A map \(B\in\mathcal E_H^2(V)\) of internal degree zero is a double Poisson bracket over \(H\) on \((V,\mu)\) if and only if it is a double Lie bracket over \(H\)  satisfying the double Leibniz rule.
Explicitly, let \(B^2\) be the suspension of \(B\). Then \({d^2+B^2}\) is a Maurer--Cartan element of \(\mathfrak{hc}_H(V)\) if and only if
\begin{gather}
\sigma_2\cdot B=-B,\label{eq:hopf-double-poisson-skew}\\
B(v,ab)=B(v,a)\triangleleft b+(-1)^{|a||v|}a\triangleright B(v,b),\label{eq:hopf-double-poisson-leibniz}\\
\sum_{k=0}^{2}\sigma_3^k\cdot(B\,{}_2\circ_1B)=0\label{eq:hopf-double-poisson-jacobi}
\end{gather}
for all homogeneous \(v,a,b\in V\).

\noindent\textup{(ii)} Suppose that \(V\) is concentrated in degree zero. Then the double Poisson brackets over \(H\) on \((V,\mu)\) are precisely the Maurer--Cartan elements of \(\operatorname{DP}_H^{\geq1}(V)\). The assignment \({B\mapsto d^2+B^2}\) induces a bijection between these elements and the diagonal extensions of \((V,\mu^{\mathrm{op}})\).
\end{corollary}

\begin{proof}
\textup{(i)} Take \(B_2=B\) and \(B_m=0\) for \(m\ne2\) in Corollary~\ref{cor:hopf-double-pinfty}\textup{(i)}. Cyclic skew-symmetry and the Leibniz rule~\eqref{eq:hopf-pinfty-leibniz} reduce to~\eqref{eq:hopf-double-poisson-skew} and~\eqref{eq:hopf-double-poisson-leibniz}, respectively. The only nontrivial higher double Jacobi identity occurs for \(M=3\), giving~\eqref{eq:hopf-double-poisson-jacobi}.

\noindent\textup{(ii)} Since \(\operatorname{DP}_H^m(V)\) is concentrated in total degree \(m-1\), we have
\(
\bigl(\operatorname{DP}_H^{\geq1}(V)\bigr)^1=\bigl(\widehat{\operatorname{DP}}_H^{\geq1}(V)\bigr)^1=\operatorname{DP}_H^2(V).
\)
By Corollary~\ref{cor:diagonal-binary-mc}, the Maurer--Cartan equation for \(B\in\operatorname{DP}_H^2(V)\) is equivalent to~\eqref{eq:hopf-double-poisson-jacobi}. The first assertion now follows from \textup{(i)}. Under the isomorphism~\eqref{eq:hopf-leibniz-kernel}, these Maurer--Cartan elements correspond precisely to those of \(F^1\mathfrak g_{\Delta}(d^2)\). The second assertion follows from Corollary~\ref{cor:twist-diagonal-extension}\textup{(i)}.
\end{proof}

For \(H=\mathbb C\), the basic insertion formula~\eqref{eq:diagonal-basic-insertion} gives
\[
(B\,{}_2\circ_1B)(a,b,c)=(B\otimes\mathrm{id}_V)(a\otimes B(b,c)).
\]
Thus~\eqref{eq:hopf-double-poisson-jacobi} is Van den Bergh's double Jacobi identity~\cite[\S\S2.3, 2.7]{VdB08}.

\begin{proof}[Proof of Corollary~\ref{main:double-poisson}]
Since \(V\) is concentrated in degree zero, Proposition~\ref{prop:hopf-binary-mc}\textup{(ii)} shows that every positive Maurer--Cartan element of \(\mathfrak{hc}_H(V)\) with one-output component \(d^2\) is a diagonal extension of \((V,\mu^{\mathrm{op}})\). Conversely, every such extension is positive by Corollary~\ref{cor:twist-diagonal-extension}\textup{(ii)}. The first assertion follows from Corollary~\ref{cor:hopf-double-poisson}\textup{(ii)}. If \(H\) is infinite-dimensional, then \(H^H=0\), and positivity follows from Proposition~\ref{prop:hopf-binary-mc}\textup{(iii)}.

\emergencystretch=5em\relax Let now \(H=\mathbb C[\partial]\) and suppose that \((V,\mu,\partial)\) is a unital associative differential algebra. For \(B\in\mathcal E_H^2(V)\), write \({\{\!\{a_\lambda b\}\!\}=B_\lambda(a,b)}\) for the image of \(B(a,b)\) under the identification \({H^{\otimes2}\otimes_H V^{\otimes2}\simeq V^{\otimes2}[\lambda]}\) of Example~\ref{ex:hopf-differential-difference}. The \(H^{\otimes2}\)-linearity of \(B\) amounts to sesquilinearity, and~\eqref{eq:hopf-double-poisson-skew} and~\eqref{eq:hopf-double-poisson-leibniz} become
\[
\{\!\{a_\lambda b\}\!\}=-\sigma_2\cdot\{\!\{b_{-\lambda-\partial}a\}\!\},\qquad
\{\!\{a_\lambda bc\}\!\}=\{\!\{a_\lambda b\}\!\}\triangleleft c+b\triangleright\{\!\{a_\lambda c\}\!\}.
\]
The Leibniz rule in the first argument follows by skew-symmetry.

\emergencystretch=1.5em\relax
Put \(T=B\,{}_2\circ_1B\) and write \(T_{\lambda,\lambda'}(a,b,c)\) for the image of \(T(a,b,c)\) in \(V^{\otimes3}[\lambda,\lambda']\). Let \(\partial_i\) denote the action of \(\partial\) on the \(i\)-th tensor factor and put \({\nu=-\lambda-\lambda'-\partial_1-\partial_2-\partial_3}\). With the conventions of~\cite[\S3.1]{DSKV15} for the subscripts \(L\) and \(R\), formulas~\eqref{eq:diagonal-basic-insertion} and~\eqref{eq:hopf-profile-cyclic-action}, skew-symmetry and sesquilinearity~give
\[
\begin{aligned}
T_{\lambda,\lambda'}(a,b,c)&=\{\!\{a_\lambda\{\!\{b_{\lambda'}c\}\!\}\}\!\}_L,\\
(\sigma_3\cdot T)_{\lambda,\lambda'}(a,b,c)&=\sigma_3\cdot T_{\lambda',\nu}(b,c,a)=-\{\!\{b_{\lambda'}\{\!\{a_\lambda c\}\!\}\}\!\}_R,\\
(\sigma_3^2\cdot T)_{\lambda,\lambda'}(a,b,c)&=\sigma_3^2\cdot T_{\nu,\lambda}(c,a,b)=-\{\!\{\{\!\{a_\lambda b\}\!\}_{\lambda+\lambda'}c\}\!\}_L.
\end{aligned}
\]
For the last equality, consider a term \(u\otimes v\) in a coefficient of \(\{\!\{a_\lambda b\}\!\}\). After applying \(\sigma_3^2\), the two outputs of \(\{\!\{c_\nu u\}\!\}\) occupy the first and third positions. Hence skew-symmetry replaces \(\nu\) by
\(
-\nu-(\partial_1+\partial_3)=\lambda+\lambda'+\partial_2,
\)
with \(\partial_2\) acting on \(v\), as in~\cite[(3.7)]{DSKV15}. Thus~\eqref{eq:hopf-double-poisson-jacobi} is precisely the double Jacobi identity.

Thus \(B_\lambda\) defines a double Poisson vertex algebra structure on \((V,\mu,\partial)\) if and only if \({d^2+B^2}\) is a Maurer--Cartan element of \(\mathfrak{hc}_{\mathbb C[\partial]}(V)\). By Corollary~\ref{cor:hopf-double-poisson}\textup{(ii)}, this holds precisely when \(B\) is a Maurer--Cartan element of \(\operatorname{DP}_{\mathbb C[\partial]}^{\geq1}(V)\).
\end{proof}

\section{Higher cyclic cochains of associative \texorpdfstring{\(H\)}{H}-pseudoalgebras}\label{sec:associative-pseudoalgebras}

In~\S\ref{subsec:twist-leibniz} the multiplication \(\mu\colon V^{\otimes2}\to V\) is \(H\)-linear for the diagonal action. In a graded associative \(H\)-pseudoalgebra, the multiplication is an \(H^{\otimes2}\)-linear map \(\mu\colon V^{\boxtimes2}\to H^{\otimes2}\otimes_H V\). In~\S\S\ref{subsec:dioperads}--\ref{subsec:dioperad-pullback} we construct the dioperad \(\mathcal{CE}_H(V)\) of polylinear maps and pass to the ribbon dioperad \(U^*\mathcal{CE}_H(V)\) by pullback.

The noncurved and positive Maurer--Cartan elements of \(\mathfrak{hc}_{H,ps}(V)\) define \(2\)-pre-Calabi--Yau and homotopy double Poisson \(H\)-pseudoalgebras, respectively (\S\ref{subsec:pseudo-pre-calabi-yau}). Here the two notions need not coincide even when \(H\) is infinite-dimensional.

In~\S\ref{subsec:double-poisson-pseudoalgebras} we obtain the analogue of Theorem~\ref{main:double-pinfty} for graded associative \(H\)-pseudoalgebras. For \(H=\mathbb C[\partial]\) with \(\partial\) primitive, the identification \(\mathcal{CE}_H(V)\simeq\operatorname{Chom}_V\) gives a conformal description of the double \(P_\infty\) identities (\S\ref{subsec:conformal-operations}).

\subsection{Dioperads}\label{subsec:dioperads}

We follow Gan~\cite[\S1.1]{Gan03}, allowing graded vector spaces of arbitrary dimension. We consider operations with \(m\geq1\) outputs and \(n\geq0\) inputs, so zero-input operations are included but zero-output operations are not. A unit is included only when explicitly specified. Both symmetric groups act on the left. Thus the left action of an input permutation \(\tau\) corresponds to the right action of \(\tau^{-1}\) in Gan's notation.

\begin{notation}\label{not:dioperad-partial-compositions}
Throughout this section, \({}_i\circ_k\) denotes partial composition in a dioperad and \({}_{i{:}j}\circ_k\) partial composition in a ribbon dioperad. In particular, the latter is written \({}_{i{:}1}\circ_k\) on diagonal profiles.
\end{notation}

Set \(S_0=\{\mathrm{id}_0\}\) and \(\sigma_0=\mathrm{id}_0\).

\begin{definition}\label{def:dioperad}
A \textit{dioperad} \(\mathcal D\) consists of graded vector spaces \(\mathcal D(m,n)\) of operations with \(m\) outputs and \(n\) inputs, \(m\geq1\), \(n\geq0\), together with the following data.
\par\smallskip
\noindent\textup{(i)} Each \(\mathcal D(m,n)\) carries a degree-zero left action of \(S_m\times S_n\), with \(S_m\) permuting the outputs and \(S_n\) the inputs.
\par\smallskip
\noindent\textup{(ii)} The \textit{partial compositions} are degree-zero linear maps
\begin{equation}\label{eq:dioperad-partial-composition}
{}_i\circ_k\colon\mathcal D(m,n)\otimes\mathcal D(m',n')\longrightarrow\mathcal D(m+m'-1,n+n'-1),\qquad 1\leq i\leq n,\quad 1\leq k\leq m'.
\end{equation}
Let \(P\in\mathcal D(m,n)\), \(Q\in\mathcal D(m',n')\) and \(R\in\mathcal D(m'',n'')\) be homogeneous. 
Label the inputs of \(P\) by \(x_1,\ldots,x_n\) and its outputs by \(o_1,\ldots,o_m\), 
with primes for \(Q\) and double primes for \(R\). 
The partial composition \(P\,{}_i\circ_k Q\) substitutes \(o'_k\) into \(x_i\). 
The inputs and outputs of this composite are of the form
\[
\begin{aligned}
&(x_1,\ldots,x_{i-1},x'_1,\ldots,x'_{n'},x_{i+1},\ldots,x_n),\\
&(o'_1,\ldots,o'_{k-1},o_1,\ldots,o_m,o'_{k+1},\ldots,o'_{m'}).
\end{aligned}
\]
In the first list, the inputs of \(Q\) form a single block, possibly empty. 
In the second, the outputs of \(P\) form a single block. 
Each remaining label forms a block of length one. Compare with the ribbon dioperad case in Definition~\ref{def:ribbon-dioperad}.

Then the data (i) and (ii) are required to satisfy the following axioms:
\par\smallskip
\noindent\textup{(E)} \textit{Equivariance.} For \((\sigma,\tau)\in S_m\times S_n\) and \((\sigma',\tau')\in S_{m'}\times S_{n'}\),
\begin{equation*}\tag{D1}\label{eq:dioperad-D1}
\bigl((\sigma,\tau)\cdot P\bigr)\,{}_{\tau(i)}\circ_{\sigma'(k)}\bigl((\sigma',\tau')\cdot Q\bigr)=(\sigma'\circ_k\sigma,\tau\circ_i\tau')\cdot(P\,{}_i\circ_k Q).
\end{equation*}
Here \(\tau\circ_i\tau'\) first permutes the inputs of \(Q\) by \(\tau'\) and then the \(n\) blocks by \(\tau\). Likewise, \(\sigma'\circ_k\sigma\) first permutes the outputs of \(P\) by \(\sigma\) and then the \(m'\) blocks by \(\sigma'\).
\par\smallskip
\noindent\textup{(A)} \textit{Associativity.}

\noindent\textup{(i)} \textit{Nested partial compositions.} For \(1\leq i\leq n\), \(1\leq i'\leq n'\), \(1\leq k\leq m'\) and \(1\leq k'\leq m''\),
\begin{equation*}\tag{D2}\label{eq:dioperad-D2}
(P\,{}_i\circ_k Q)\,{}_{i+i'-1}\circ_{k'}R=P\,{}_i\circ_{k+k'-1}(Q\,{}_{i'}\circ_{k'}R).
\end{equation*}

\noindent\textup{(ii)} \textit{Partial compositions at distinct inputs.} For \(1\leq i<i'\leq n\), \(1\leq k\leq m'\) and \(1\leq k'\leq m''\),
\begin{equation*}\tag{D3}\label{eq:dioperad-D3}
(P\,{}_i\circ_k Q)\,{}_{i'+n'-1}\circ_{k'}R=(-1)^{|Q||R|}(\pi,\mathrm{id})\cdot\bigl((P\,{}_{i'}\circ_{k'}R)\,{}_i\circ_k Q\bigr),
\end{equation*}
where \(\pi\in S_{m+m'+m''-2}\) sends the position of each output label in the right-hand composite to its position in the left-hand composite.

\noindent\textup{(iii)} \textit{Partial compositions at distinct outputs.} For \(1\leq i\leq n\), \(1\leq i'\leq n'\) and \(1\leq k<k'\leq m''\),
\begin{equation*}\tag{D4}\label{eq:dioperad-D4}
P\,{}_i\circ_k(Q\,{}_{i'}\circ_{k'}R)=(-1)^{|P||Q|}(\mathrm{id},\pi)\cdot\bigl(Q\,{}_{i'}\circ_{k'+m-1}(P\,{}_i\circ_k R)\bigr),
\end{equation*}
where \(\pi\in S_{n+n'+n''-2}\) sends the position of each input label in the right-hand composite to its position in the left-hand composite.

A \textit{unit} of \(\mathcal D\) is an element \(\mathbf 1\in\mathcal D(1,1)^0\) such that for every \(P\in\mathcal D(m,n)\),
\[
P\,{}_i\circ_1\mathbf 1=P\quad(1\leq i\leq n),\qquad \mathbf 1\,{}_1\circ_k P=P\quad(1\leq k\leq m).
\]
A dioperad admitting a unit is called \textit{unital}.
\end{definition}

\subsection{The dioperad of polylinear maps}\label{subsec:dioperad-polylinear-maps}

Let \(V\) be a graded left \(H\)-module. 
We now consider polylinear maps of a different type.
For \(m\geq1\) and \(n\geq0\), set
\begin{equation}\label{eq:dioperad-polylinear-maps}
\mathcal{CE}_H(V)(m,n)\coloneqq\operatorname{Hom}_{H^{\otimes n}}\bigl(V^{\boxtimes n},H^{\otimes n}\otimes_H V^{\otimes m}\bigr).
\end{equation}
Here \(H\) acts diagonally on \(V^{\otimes m}\). If \(n\geq1\) and \(V\) is concentrated in degree zero, this is the space of polylinear maps in~\cite[(3.4)]{BDK01} with \(L_1=\cdots=L_n=V\) and \(M=V^{\otimes m}\).

Write \(W_H=\mathbb C\otimes_H W\) for the coinvariants of a graded left \(H\)-module \(W\), where \(H\) acts on \(\mathbb C\) on the right by the counit. For \(n=0\), evaluation at \(1\in\mathbb C\) gives
\begin{equation}\label{eq:dioperad-zero-inputs}
\mathcal{CE}_H(V)(m,0)\simeq\mathbb C\otimes_H V^{\otimes m}=(V^{\otimes m})_H.
\end{equation}
For \(P\in\mathcal{CE}_H(V)(m,n)\) and \((\sigma,\tau)\in S_m\times S_n\), define
\begin{equation}\label{eq:dioperad-symmetric-action}
(\sigma,\tau)\cdot P=(\tau\otimes_H\sigma)P\tau^{-1}.
\end{equation}
Here \(\tau\) permutes both the inputs and the Hopf factors, and \(\sigma\) permutes the outputs. By cocommutativity, \(\tau\otimes_H\sigma\) respects the balancing relation~\eqref{eq:hopf-balancing}. As in the proof of Lemma~\ref{lem:hopf-ribbon-collection}, \((\sigma,\tau)\cdot P\) is \(H^{\otimes n}\)-linear.

\localheading{Partial compositions}
Let \(P\in\mathcal{CE}_H(V)(m,n)\) and \(Q\in\mathcal{CE}_H(V)(m',n')\) be homogeneous, with \(n\geq1\) and \(n'\geq0\). Put \(M=m+m'-1\) and \(N=n+n'-1\). To insert \(o'_1\) into \(x_n\), consider the composite
\begin{equation}\label{eq:dioperad-composition-chain}
V^{\boxtimes N}\xrightarrow{1_{[n-1]}\boxtimes Q}V^{\boxtimes(n-1)}\boxtimes(H^{\otimes n'}\otimes_H V^{\otimes m'})\xrightarrow{\ \widetilde P\ }H^{\otimes N}\otimes_H V^{\otimes M},
\end{equation}
where \(1_{[n-1]}\) is the identity on \(V^{\boxtimes(n-1)}\). The first arrow is \(H^{\otimes N}\)-linear since \(Q\) is \(H^{\otimes n'}\)-linear. In \S\ref{subsec:hopf-insertion-operations}, \(\Phi_j\) brings the inputs on either side of \(x_{m{:}j}\) in its block into the balanced tensor product. Here each input of \(P\) carries its own copy of \(H\), so the target of the first arrow is already the source of \(\widetilde P\).

To construct \(\widetilde P\), consider the \(H^{\otimes n}\)-linear composite
\begin{equation}\label{eq:dioperad-extension-composite}
V^{\boxtimes(n-1)}\boxtimes V^{\otimes m'}\xrightarrow{P\otimes\mathrm{id}_{V^{\otimes(m'-1)}}}(H^{\otimes n}\otimes_H V^{\otimes m})\otimes V^{\otimes(m'-1)}\xrightarrow{\Phi^{\mathrm R}}H^{\otimes n}\otimes_H V^{\otimes M},
\end{equation}
where \(\Phi^{\mathrm R}\) is the isomorphism~\eqref{eq:hopf-induction-projection-right} with \(d=n\), \(U=V^{\otimes m}\) and \(W=V^{\otimes(m'-1)}\). The first arrow applies \(P\) to the first \(n\) arguments. Its \(H^{\otimes n}\)-linearity follows from the diagonal action of the last copy of \(H\) on \(V^{\otimes m'}\).

Let \(\rho=\mathrm{id}_{H^{\otimes(n-1)}}\otimes\Delta^{(n'-1)}\colon H^{\otimes n}\to H^{\otimes N}\). As in Lemma~\ref{lem:hopf-extension-identifications}, induction along \(\rho\) gives canonical isomorphisms of graded left \(H^{\otimes N}\)-modules
\begin{subequations}\label{eq:dioperad-extension-identifications}
\begin{gather}
\operatorname{Ind}_{\rho}(V^{\boxtimes(n-1)}\boxtimes V^{\otimes m'})\simeq V^{\boxtimes(n-1)}\boxtimes(H^{\otimes n'}\otimes_H V^{\otimes m'}),\label{eq:dioperad-extension-source}\\
\operatorname{Ind}_{\rho}(H^{\otimes n}\otimes_H V^{\otimes M})\simeq H^{\otimes N}\otimes_H V^{\otimes M}.\label{eq:dioperad-extension-target}
\end{gather}
\end{subequations}
The first follows from the balancing relation over \(H^{\otimes n}\). The second follows from transitivity of induction since \(\rho\circ\Delta^{(n-1)}=\Delta^{(N-1)}\). This includes \(n'=0\), when \(\rho=\mathrm{id}_{H^{\otimes(n-1)}}\otimes\varepsilon\) and \(H^{\otimes0}\otimes_H V^{\otimes m'}=(V^{\otimes m'})_H\). Under these identifications, set
\begin{equation}\label{eq:dioperad-extension-map}
\widetilde P\coloneqq\operatorname{Ind}_{\rho}\bigl(\Phi^{\mathrm R}\circ(P\otimes\mathrm{id}_{V^{\otimes(m'-1)}})\bigr).
\end{equation}

\begin{definition}\label{def:dioperad-polylinear-compositions}
The \textit{basic partial composition} of \(P\) and \(Q\) is the composite~\eqref{eq:dioperad-composition-chain},
\begin{equation}\label{eq:dioperad-basic-composition}
P\,{}_n\circ_1 Q\coloneqq\widetilde P\circ(1_{[n-1]}\boxtimes Q).
\end{equation}
For \(1\leq i\leq n\) and \(1\leq k\leq m'\), set
\begin{equation}\label{eq:dioperad-indexed-composition}
P\,{}_i\circ_k Q\coloneqq(\sigma_M^{k-1},\sigma_N^{i-n})\cdot\Bigl(\bigl((\mathrm{id},\sigma_n^{n-i})\cdot P\bigr)\,{}_n\circ_1\bigl((\sigma_{m'}^{1-k},\mathrm{id})\cdot Q\bigr)\Bigr).
\end{equation}
The map \(P\,{}_i\circ_k Q\) is \(H^{\otimes N}\)-linear of degree \(|P|+|Q|\).
\end{definition}

The rotations \(\sigma_n^{n-i}\) and \(\sigma_{m'}^{1-k}\) move \(x_i\) to the last input position and \(o'_k\) to the first output position, respectively. After the insertion, \(\sigma_M^{k-1}\) and \(\sigma_N^{i-n}\) restore the output and input orders of Definition~\ref{def:dioperad}.

\begin{lemma}\label{lem:dioperad-composition-values}
Let \(P\in\mathcal{CE}_H(V)(m,n)\) and \(Q\in\mathcal{CE}_H(V)(m',n')\) be homogeneous. Fix \(1\leq i\leq n\) and \(1\leq k\leq m'\). For homogeneous \(v_j\in V\) \((1\leq j\leq n,\ j\ne i)\) and \(v'_j\in V\) \((1\leq j\leq n')\), write
\[
Q(v'_{[n']})=\sum q^h_{[n']}\otimes_H q^v_{[m']},\qquad P(v_{[i-1]},q_k^v,v_{[i+1,n]})=\sum p^h_{[n]}\otimes_H p^v_{[m]},
\]
where the second expansion is chosen for each summand in the first. Here \(p_j^h,q_j^h\in H\) and \(p_j^v,q_j^v\in V\). In each expansion, take homogeneous summands of the same degree as the value on the left. For \(n'=0\), the first equality reads \(Q(1)=\sum1\otimes_H q^v_{[m']}\). Then
\begin{multline}\label{eq:dioperad-composition-values}
(P\,{}_i\circ_k Q)(v_{[i-1]},v'_{[n']},v_{[i+1,n]})=\sum(-1)^\epsilon\bigl(p^h_{[i-1]}\otimes q^h_{[n']}\Delta^{(n'-1)}((p_i^h)^{(1)})\otimes p^h_{[i+1,n]}\bigr)\\
{}\otimes_H\Bigl(\bigl(\mathsf S_H((p_i^h)^{(2)})\triangleright q^v_{[k-1]}\bigr)\otimes p^v_{[m]}\otimes\bigl(\mathsf S_H((p_i^h)^{(3)})\triangleright q^v_{[k+1,m']}\bigr)\Bigr),
\end{multline}
where \(\epsilon=|Q||v_{[i-1]}|+(|P|+|v_{[i-1]}|)|q^v_{[k-1]}|+|v_{[i+1,n]}||q^v_{[k+1,m']}|\).

By Corollary~\ref{cor:hopf-coefficient-elimination}\textup{(i)}, one may choose the second expansion with \(p_i^h=1\) in each summand. Then
\begin{equation}\label{eq:dioperad-composition-normalized}
  \begin{split}
    &(P\,{}_i\circ_k Q)(v_{[i-1]},v'_{[n']},v_{[i+1,n]})\\&=\sum(-1)^\epsilon(p^h_{[i-1]}\otimes q^h_{[n']}\otimes p^h_{[i+1,n]})\otimes_H(q^v_{[k-1]}\otimes p^v_{[m]}\otimes q^v_{[k+1,m']}).
  \end{split}
\end{equation}
\end{lemma}

\begin{proof}
Up to the Koszul sign of \(\sigma_{m'}^{1-k}\), the symmetric group action~\eqref{eq:dioperad-symmetric-action} and the partial composition~\eqref{eq:dioperad-indexed-composition} give
\[
p^h_{[n]}\xrightarrow{\ \sigma_n^{n-i}\ }p^h_{[i+1,n]}\otimes p^h_{[i-1]}\otimes p_i^h,\qquad q^v_{[m']}\xrightarrow{\ \sigma_{m'}^{1-k}\ }q_k^v\otimes q^v_{[k+1,m']}\otimes q^v_{[k-1]}.
\]

Now \(P\) receives \(q_k^v\) at \(x_i\). By~\eqref{eq:hopf-induction-projection-right}, \(\Phi^{\mathrm R}\) replaces \(p_i^h\) by \((p_i^h)^{(1)}\) in the Hopf part, and \(\mathsf S_H((p_i^h)^{(2)})\) acts diagonally on \(q^v_{[k+1,m']}\otimes q^v_{[k-1]}\). Under~\eqref{eq:dioperad-extension-target}, \(q^h_{[n']}\) is multiplied on the right by \(\Delta^{(n'-1)}((p_i^h)^{(1)})\). Since
\[
\sum (p_i^h)^{(1)}\otimes\Delta\bigl(\mathsf S_H((p_i^h)^{(2)})\bigr)=\sum (p_i^h)^{(1)}\otimes\mathsf S_H((p_i^h)^{(3)})\otimes\mathsf S_H((p_i^h)^{(2)}),
\]
the Hopf and vector parts before applying \((\sigma_M^{k-1},\sigma_N^{i-n})\) are
\[
\begin{aligned}
&p^h_{[i+1,n]}\otimes p^h_{[i-1]}\otimes q^h_{[n']}\Delta^{(n'-1)}((p_i^h)^{(1)}),\\
&p^v_{[m]}\otimes\bigl(\mathsf S_H((p_i^h)^{(3)})\triangleright q^v_{[k+1,m']}\bigr)\otimes\bigl(\mathsf S_H((p_i^h)^{(2)})\triangleright q^v_{[k-1]}\bigr).
\end{aligned}
\]
The rotation \(\sigma_N^{i-n}\) moves the first \(n-i\) Hopf factors to the end, and \(\sigma_M^{k-1}\) moves the last \(k-1\) vector factors to the front. This gives~\eqref{eq:dioperad-composition-values} up to sign.

By naturality of the symmetry, the sign can be computed in the original input order. First \(Q\) moves past \(v_{[i-1]}\). Then \(q^v_{[k-1]}\) moves past \(v_{[i-1]}\) and \(P\), while \(q^v_{[k+1,m']}\) moves past \(v_{[i+1,n]}\). These interchanges give the three terms of \(\epsilon\).
\end{proof}

\begin{example}\label{ex:dioperad-basic-insertion}
Let us repeat the computation of Example~\ref{ex:hopf-basic-insertion} in the dioperad \(\mathcal{CE}_H(V)\).
Suppose that \(V\) is concentrated in degree zero. Let \(P\in\mathcal{CE}_H(V)(1,2)\) and \(Q\in\mathcal{CE}_H(V)(2,2)\), so that
\[
P\colon V^{\boxtimes2}\longrightarrow H^{\otimes2}\otimes_H V,\qquad Q\colon V^{\boxtimes2}\longrightarrow H^{\otimes2}\otimes_H V^{\otimes2}
\]
are \(H^{\otimes2}\)-linear.
Let \(a,b,c\in V\) and suppose that \(Q(b,c)=(q_1^h\otimes1)\otimes_H(q_1^v\otimes q_2^v)\) for some \(q_1^h\in H\) and \(q_1^v,q_2^v\in V\). Writing \(P(a,q_1^v)=\sum(p_1^h\otimes1)\otimes_H p_1^v\), we obtain from~\eqref{eq:dioperad-composition-normalized}
\[
(P\,{}_2\circ_1Q)(a,b,c)=\sum(p_1^h\otimes q_1^h\otimes1)\otimes_H(p_1^v\otimes q_2^v).
\]
For \(H=\mathbb C[\partial]\) with \(\partial\) primitive, take \(q_1^h=\partial\). Compare with Example~\ref{ex:hopf-basic-insertion}, where the diagonal action on the first input block produces a term involving \(\partial a\). Here the first two copies of \(H\) act separately on \(a\) and \(b\), so \(\partial\) occurs in the second Hopf factor without acting on \(a\).
\end{example}

\begin{theorem}\label{thm:polylinear-dioperad}
Let \(H\) be a cocommutative Hopf algebra over \(\mathbb C\) concentrated in degree zero and let \(V\) be a graded left \(H\)-module. The spaces \(\mathcal{CE}_H(V)(m,n)\) in~\eqref{eq:dioperad-polylinear-maps}, with the actions~\eqref{eq:dioperad-symmetric-action} and the partial compositions~\eqref{eq:dioperad-basic-composition}--\eqref{eq:dioperad-indexed-composition}, form a unital dioperad. Its unit \(\mathbf 1\in\mathcal{CE}_H(V)(1,1)^0\) is given by \(\mathbf 1(v)=1\otimes_H v\).
\end{theorem}

\begin{proof}
Let \(P,Q,R\) be as in Definition~\ref{def:dioperad}, with \(\mathcal D=\mathcal{CE}_H(V)\). Write \(p^h_{[n]}\otimes_H p^v_{[m]}\), \(q^h_{[n']}\otimes_H q^v_{[m']}\) and \(r^h_{[n'']}\otimes_H r^v_{[m'']}\) for homogeneous summands in expansions of their values.

To verify the equivariance~\eqref{eq:dioperad-D1}, take \(p_i^h=1\). By~\eqref{eq:dioperad-symmetric-action}, this factor moves to position \(\tau(i)\), so~\eqref{eq:dioperad-composition-normalized} applies to both sides. 
The substitution of \(q^h_{[n']}\) for \(p_i^h\) follows the order of the input labels in Definition~\ref{def:dioperad}, 
and the substitution of \(p^v_{[m]}\) for \(q_k^v\) follows the order of the output labels. Thus the induced permutations are \(\tau\circ_i\tau'\) on the Hopf factors and \(\sigma'\circ_k\sigma\) on the vector factors. The signs agree by naturality of the symmetry.

For the nested compositions~\eqref{eq:dioperad-D2}, take \(q_{i'}^h=p_i^h=1\). In \(P\,{}_i\circ_k Q\), the input \(x'_{i'}\) has position \(i+i'-1\) and Hopf factor \(q_{i'}^h=1\). In \(Q\,{}_{i'}\circ_{k'}R\), the output \(o'_k\) has position \(k+k'-1\) and vector factor \(q_k^v\). Applying~\eqref{eq:dioperad-composition-normalized} twice on either side gives the same Hopf and vector parts
\[
\begin{aligned}
&p^h_{[i-1]}\otimes q^h_{[i'-1]}\otimes r^h_{[n'']}\otimes q^h_{[i'+1,n']}\otimes p^h_{[i+1,n]},\\
&r^v_{[k'-1]}\otimes q^v_{[k-1]}\otimes p^v_{[m]}\otimes q^v_{[k+1,m']}\otimes r^v_{[k'+1,m'']}.
\end{aligned}
\]
Both composites evaluate \(R,Q,P\) in that order, with the same Koszul sign.

In~\eqref{eq:dioperad-D3}, \(P\) receives \(q_k^v\) at \(x_i\) and \(r_{k'}^v\) at \(x_{i'}\), where \(i<i'\). Choose an expansion of this value of \(P\) with \(p_{i'}^h=1\). After the insertion of \(Q\) at \(x_i\), the Hopf factor \(p_{i'}^h=1\) occupies position \(i'+n'-1\). In the opposite order, the insertion of \(R\) at \(x_{i'}\) leaves \(p_i^h\) unchanged. Thus in either order, by~\eqref{eq:dioperad-composition-values} and~\eqref{eq:dioperad-composition-normalized}, \(q^h_{[n']}\Delta^{(n'-1)}((p_i^h)^{(1)})\) replaces \(p_i^h\) and \(r^h_{[n'']}\) replaces \(p_{i'}^h\). The vector part on the left is
\[
r^v_{[k'-1]}\otimes\bigl(\mathsf S_H((p_i^h)^{(2)})\triangleright q^v_{[k-1]}\bigr)\otimes p^v_{[m]}\otimes\bigl(\mathsf S_H((p_i^h)^{(3)})\triangleright q^v_{[k+1,m']}\bigr)\otimes r^v_{[k'+1,m'']}.
\]
On the right, the same coproduct components act on the same outputs of \(Q\). The permutation \(\pi\) in~\eqref{eq:dioperad-D3} interchanges the two blocks before \(p^v_{[m]}\) and the two after it, restoring the displayed order. Interchanging \(Q\) and \(R\) contributes \((-1)^{|Q||R|}\).

Finally, take \(p_i^h=q_{i'}^h=1\) in~\eqref{eq:dioperad-D4}. Inserting \(o''_{k'}\) into \(Q\) first leaves \(o''_k\) in position \(k\), while inserting \(o''_k\) into \(P\) first moves \(o''_{k'}\) to position \(k'+m-1\). By~\eqref{eq:dioperad-composition-normalized}, both sides replace \(r_k^v\) and \(r_{k'}^v\) by \(p^v_{[m]}\) and \(q^v_{[m']}\), respectively. On the Hopf factors the input permutation \(\pi\) acts by
\[
\begin{aligned}
&\pi\cdot\bigl(q^h_{[i'-1]}\otimes p^h_{[i-1]}\otimes r^h_{[n'']}\otimes p^h_{[i+1,n]}\otimes q^h_{[i'+1,n']}\bigr)\\
&\qquad=p^h_{[i-1]}\otimes q^h_{[i'-1]}\otimes r^h_{[n'']}\otimes q^h_{[i'+1,n']}\otimes p^h_{[i+1,n]}.
\end{aligned}
\]
After \(R\) is evaluated, \(P\) and \(Q\) act on disjoint sets of arguments, so interchanging them contributes \((-1)^{|P||Q|}\).

Both unit identities follow from~\eqref{eq:dioperad-composition-normalized}.
\end{proof}

For \(m'=1\), both \(q^v_{[k-1]}\) and \(q^v_{[k+1,m']}\) are empty tensors. If \(n'\geq1\) and \(V\) is concentrated in degree zero, the counit identities reduce~\eqref{eq:dioperad-composition-values} to the composition of polylinear maps in~\cite[(3.5)]{BDK01}, with \(Q\) in the \(i\)-th slot and the identity in the other slots.

For \(H=\mathbb C\) and \(V\) finite-dimensional, the components with \(n\geq1\) form the endomorphism dioperad of \(V\)~\cite[\S1.2]{Gan03}.

\subsection{From dioperads to ribbon dioperads}\label{subsec:dioperad-pullback}

To keep track of the input blocks under partial composition, we pass from the dioperad \(\mathcal{CE}_H(V)\) to a ribbon dioperad. Each profile \(\mathbf r=(r_1,\ldots,r_m)\) with \(|\mathbf r|=n\) indexes a copy of \(\mathcal{CE}_H(V)(m,n)\). We allow arbitrary profiles.

Choosing a first output of a \textit{roundabout} in the sense of Leray and Vallette~\cite[Definition~3.12]{LV25} determines the successive input blocks.

Let \(U\colon\mathcal G_6\to\mathcal G_3\) be the functor forgetting the cyclic order of the flags at each vertex~\cite[Definitions~3.9 and~3.11]{Yeung22b}. % Yeung constructs \(\mathcal S^{p,q}\) by pullback along \(U\)~\cite[Example~3.21]{Yeung22b}.

\begin{proposition}\label{prop:dioperad-pullback}
Let \(\mathcal D\) be a dioperad. Its pullback \(U^*\mathcal D\) is a ribbon dioperad. For \(\mathbf r=(r_1,\ldots,r_m)\) and \(n=|\mathbf r|\), its components and cyclic action are given by
\begin{gather}
(U^*\mathcal D)(m,\mathbf r)=\mathcal D(m,n),\label{eq:dioperad-pullback-components}\\
\sigma_m\cdot P=(\sigma_m,\sigma_n^{r_m})\cdot P,\qquad P\in(U^*\mathcal D)(m,\mathbf r).\label{eq:dioperad-pullback-rotation}
\end{gather}
For \(n=0\), \(\sigma_m\) acts on the outputs alone.
For \(P\in(U^*\mathcal D)(m,\mathbf r)\) and \(Q\in(U^*\mathcal D)(m',\mathbf r')\), the basic partial compositions are
\begin{equation}\label{eq:dioperad-pullback-basic}
P\,{}_{m{:}j}\circ_1 Q=P\,{}_{n-r_m+j}\circ_1 Q,\qquad 1\leq j\leq r_m.
\end{equation}
Formula~\eqref{eq:recover-substitution} determines the other partial compositions. If \(\mathcal D\) has a unit, the same element is a unit of \(U^*\mathcal D\).
\end{proposition}

\begin{proof}
Forgetting the cyclic order of the standard corolla of profile \(\mathbf r\) leaves \(m\) outputs and \(n=|\mathbf r|\) inputs, giving~\eqref{eq:dioperad-pullback-components}. Taking \(o_m\) as the first output moves it and its \(r_m\) inputs to the front, giving~\eqref{eq:dioperad-pullback-rotation}.

The input \(x_{m{:}j}\) occupies position \(n-r_m+j\). For the basic partial composition, the orders of the inputs and outputs of the composite agree with those in Definition~\ref{def:dioperad}, giving~\eqref{eq:dioperad-pullback-basic}.

By~\eqref{eq:dioperad-D1}, numbering the inputs and outputs according to their profiles gives \eqref{eq:ribbon-C1}--\eqref{eq:ribbon-C3}. Likewise, \eqref{eq:dioperad-D2} implies~\eqref{eq:ribbon-A1}, and~\eqref{eq:dioperad-D3} implies~\eqref{eq:ribbon-A2a} and~\eqref{eq:ribbon-A2b}.

To obtain~\eqref{eq:ribbon-A3}, apply~\eqref{eq:dioperad-D4} to \(Q,P,R\) with \((k,k')=(1,j)\) and read the identity from right to left. The permutation \(\pi\) accounts for the different orders of the input labels. It remains to compare the choices of first output.

Put \(M=m+m'+m''-2\). As shown in~\S\ref{subsec:partial-compositions}\textup{(iv)}, the rotation \(\sigma_M^{m+m''-j}\) changes the first output of the composite on the right of~\eqref{eq:ribbon-A3} from \(o'_1\) to \(o_1\). By~\eqref{eq:dioperad-pullback-rotation}, each output moves together with its input block. The unit is preserved under pullback.
\end{proof}

In \(U^*\mathcal{CE}_H(V)\), the component~\eqref{eq:dioperad-pullback-components} depends only on \(m\) and \(n\), whereas the rotation~\eqref{eq:dioperad-pullback-rotation} and the basic partial compositions~\eqref{eq:dioperad-pullback-basic} also depend on \(r_m\).

Note for the profile \(\mathbf r=(0,\ldots,0)\) of length \(m\), evaluation at \(1\) gives
\[
(U^*\mathcal{CE}_H(V))(m,\mathbf r)\simeq(V^{\otimes m})_H,\qquad
\mathcal E_H(V)(m,\mathbf r)\simeq\bigl(C_{m-1}^H(V)\bigr)^{H^{\otimes m}}.
\]
In particular, for \(m=1\), the two spaces are \(V_H\) and \(V^H\), respectively.

\begin{corollary}\label{cor:dioperad-diagonal-comparison}
For each diagonal profile \(\mathbf r=(1,\ldots,1)\) of length \(m\geq1\),
\begin{equation}\label{eq:dioperad-diagonal-comparison}
(U^*\mathcal{CE}_H(V))(m,\mathbf r)=\mathcal{CE}_H(V)(m,m)=\mathcal E_H^m(V).
\end{equation}
Under these identifications, the rotations, partial compositions and units of \(U^*\mathcal{CE}_H(V)\) and \(\mathcal E_H(V)\) agree on diagonal profiles.
\end{corollary}

\begin{proof}
\emergencystretch=5em\relax Since each input block contains exactly one input, all three spaces in~\eqref{eq:dioperad-diagonal-comparison} are \(\operatorname{Hom}_{H^{\otimes m}}(V^{\boxtimes m},C_{m-1}^H(V))\). The rotation in~\eqref{eq:dioperad-pullback-rotation} is given by the pair \((\sigma_m,\sigma_m)\), which acts by \(P\longmapsto(\sigma_m\otimes_H\sigma_m)P\sigma_m^{-1}\) as in~\eqref{eq:hopf-profile-cyclic-action}.\par\emergencystretch=1.5em\relax

Diagonal profiles are closed under partial composition by~\eqref{eq:substituted-profile}. By~\eqref{eq:dioperad-pullback-basic}, the basic partial composition in \(U^*\mathcal{CE}_H(V)\) is given by~\eqref{eq:dioperad-composition-normalized} with \(n=i=m\), \(n'=m'\) and \(k=1\). With the expansions of Lemma~\ref{lem:diagonal-basic-insertion}, we have \(\epsilon=|Q_{m'}||v_{[m-1]}|\), so this is precisely~\eqref{eq:diagonal-basic-insertion}.

The remaining partial compositions agree by~\eqref{eq:recover-substitution}. Under the identification \(H\otimes_H V\simeq V\), both units are \(\mathrm{id}_V\).
\end{proof}

For \(H=\mathbb C\), the two ribbon dioperads agree on all profiles. Indeed, \eqref{eq:dioperad-pullback-rotation} gives the rotation of Example~\ref{ex:endomorphism-ribbon-dioperad}, and~\eqref{eq:dioperad-composition-normalized} with \(i=n-r_m+j\) and \(k=1\) gives the basic partial composition of that example.

\subsection{Pre-Calabi--Yau and homotopy double Poisson \texorpdfstring{\(H\)}{H}-pseudoalgebras}\label{subsec:pseudo-pre-calabi-yau}
We now consider the graded Lie algebra of higher cyclic cochains and its Maurer--Cartan elements.

Let \(\mathcal D\) be a dioperad. By Proposition~\ref{prop:dioperad-pullback} and Definition~\ref{def:higher-cyclic-cochains},
\begin{equation}\label{eq:dioperad-suspended-cochains}
\mathfrak g(U^*\mathcal D)\simeq\prod_{m\geq1,\ n\geq0}\left(\bigoplus_{|\mathbf r|=n}\mathcal D(m,n)[1-n]\right)^{C_m}.
\end{equation}
Here \(\mathbf r\) ranges over profiles of length \(m\). The cyclic actions and partial compositions are taken in the \((1,0)\)-twist. Let \(\alpha=(\alpha^{\mathbf r})\in\mathfrak g(U^*\mathcal D)^1\) and write \(\alpha^{\mathbf r}=\alpha_{\mathbf r}\otimes e_n\) for \(|\mathbf r|=n\). By~\eqref{eq:cyclicity} and~\eqref{eq:dioperad-pullback-rotation}, the cyclicity condition reads
\[
\alpha_{\sigma_m\cdot\mathbf r}=(-1)^{r_m(n-r_m)}(\sigma_m,\sigma_n^{r_m})\cdot\alpha_{\mathbf r}.
\]

With zero differential, the Maurer--Cartan equation is \(\alpha\circ_{\mathrm{nec}}\alpha=0\). By Corollary~\ref{cor:total-bracket}, its \((M,N)\)-component is
\begin{equation}\label{eq:dioperad-mc-components}
\sum_{\substack{m+m'=M+1\\n+n'=N+1}}\sum_{\ell=0}^{M-1}\sigma_M^\ell\cdot\Biggl(\sum_{\substack{|\mathbf r|=n\\|\mathbf r'|=n'}}\sum_{j=1}^{r_m}\alpha^{\mathbf r}\,{}_{m{:}j}\circ_1\alpha^{\mathbf r'}\Biggr)=0,
\end{equation}
where \(m,m',n\geq1\), \(n'\geq0\) and \(\mathbf r,\mathbf r'\) range over profiles of lengths \(m,m'\), respectively.

As in \S\ref{subsec:hopf-positive-cochains}, a cochain \(P\) is \textit{noncurved} if \(P^{(0)}=0\) and \textit{positive} if \(P^{\mathbf r}=0\) whenever some \(r_i=0\). The \textit{curvature} of a Maurer--Cartan element \(\alpha\) is its unsuspended component \(\alpha_{(0)}\in\mathcal D(1,0)^2\).

Now take \(\mathcal D=\mathcal{CE}_H(V)\), and write
\[
\mathfrak{hc}_{H,ps}(V)\coloneqq\mathfrak g(U^*\mathcal{CE}_H(V)).
\]
For each profile \(\mathbf r\) in~\eqref{eq:dioperad-suspended-cochains}, the suspension \(P_{\mathbf r}\mapsto P^{\mathbf r}\coloneqq\mathsf s P_{\mathbf r}(\mathsf s^{-1})^{\otimes n}\) gives an isomorphism of graded vector spaces
\[
\mathcal{CE}_H(V)(m,n)[1-n]\simeq \operatorname{Hom}_{H^{\otimes n}}\bigl((V[1])^{\boxtimes n},(H^{\otimes n}\otimes_H V^{\otimes m})[1]\bigr).
\]
By~\eqref{eq:dioperad-zero-inputs}, the curvature lies in \((V_H)^2\). For \(\mathcal E_H(V)\), it lies in \((V^H)^2\) (\S\ref{subsec:hopf-curvature}).

\begin{definition}\label{def:pseudo-pre-calabi-yau}
A \textit{\(2\)-pre-Calabi--Yau \(H\)-pseudoalgebra} is a graded left \(H\)-module \(V\) equipped with a noncurved Maurer--Cartan element \(\alpha\) of \(\mathfrak{hc}_{H,ps}(V)\). If \(\alpha\) is positive, we call \((V,\alpha)\) a \textit{homotopy double Poisson \(H\)-pseudoalgebra}.
\end{definition}

In unsuspended form, the structure maps are \(H^{\otimes n}\)-linear maps of degree \(2-n\)
\[
m_{r_1,\ldots,r_m}\coloneqq\alpha_{\mathbf r}\colon V^{\boxtimes n}\longrightarrow H^{\otimes n}\otimes_H V^{\otimes m},\qquad n=|\mathbf r|.
\]

\begin{remark}\label{rem:pseudo-noncurved-not-positive}
A noncurved Maurer--Cartan element need not be positive even when \(H\) is infinite-dimensional (cf.~Corollary~\ref{cor:hopf-positive-noncurved}). Indeed, an empty input block imposes no invariance condition in \(U^*\mathcal{CE}_H(V)\). Let \(V=Hx\oplus Hy\) be free on two generators of degree zero. Take
\[
m_{0,2}(1\mid x,x)=m_{2,0}(x,x\mid1)=(1\otimes1)\otimes_H(y\otimes y),
\]
with all other values on generators equal to zero. As in Example~\ref{ex:hopf-noncurved-not-positive}, cyclic rotation interchanges the two maps and all their partial compositions vanish.
\end{remark}

For \(A_\infty\) \(H\)-pseudoalgebras and their Maurer--Cartan description, see Das~\cite[Definition~4.4 and Theorem~4.6]{Das24}. %Note we adopt the cohomological grading convention.
\begin{proposition}\label{prop:pseudo-ainfty-extension}
Let \(V\) be a graded left \(H\)-module.

\noindent\textup{(i)} The one-output structure maps of a \(2\)-pre-Calabi--Yau \(H\)-pseudoalgebra on \(V\) define an \(A_\infty\) \(H\)-pseudoalgebra structure on \(V\). 
Explicitly, the maps \(m_n\colon V^{\boxtimes n}\to H^{\otimes n}\otimes_H V\), \(n\geq1\), satisfy
\begin{equation}\label{eq:pseudo-ainfty}
\sum_{i+j+k=N}(-1)^{ij+k}m_{i+1+k}\,{}_{i+1}\circ_1m_j=0,\qquad N\geq1,
\end{equation}
where \(i,k\geq0\) and \(j\geq1\).

\noindent\textup{(ii)} Let \((V,(m_n)_{n\geq1})\) be an \(A_\infty\) \(H\)-pseudoalgebra and write 
\(d=(d^n)_{n\geq1}\), where \(d^n=\mathsf s m_n(\mathsf s^{-1})^{\otimes n}\). 
Let \(P\in\mathfrak{hc}_{H,ps}(V)^1\) be positive and supported on profiles with at least two outputs. Then \(d+P\) defines a homotopy double Poisson \(H\)-pseudoalgebra structure on \(V\) if and only if
\begin{equation}\label{eq:pseudo-ainfty-extension}
\delta_dP+\tfrac12[P,P]_{\mathrm{nec}}=0,
\end{equation}
where \(\delta_d=[d,-]_{\mathrm{nec}}\).
\end{proposition}

\begin{proof}
\textup{(i)} For \(M=1\), only \(m=m'=1\) contributes to~\eqref{eq:dioperad-mc-components}. The terms with \(n'=0\) vanish since the curvature is zero. Write \(i+1\) for the insertion position and set \(j=n'\), \(k=n-i-1\). By~\eqref{eq:dioperad-pullback-basic} and~\eqref{eq:suspended-substitution}, the sign of \(m_{i+1+k}\,{}_{i+1}\circ_1m_j\) is \((-1)^{(i+k)(2-j)+k(j-1)}=(-1)^{ij+k}\), as in the proof of Proposition~\ref{prop:hopf-one-output-mc}. Summing over \(i+j+k=N\) with \(j\geq1\) gives~\eqref{eq:pseudo-ainfty}.

\noindent\textup{(ii)} Since each \(d^n\) has one output, the calculation in~\textup{(i)} shows that~\eqref{eq:pseudo-ainfty} implies \([d,d]_{\mathrm{nec}}=0\). Hence the Maurer--Cartan equation for \(d+P\) reduces to~\eqref{eq:pseudo-ainfty-extension}.
\end{proof}

In particular, suppose that \(P=B^2\) is supported on the profile \((1,1)\). The brackets \([d^n,B^2]_{\mathrm{nec}}\) and \([B^2,B^2]_{\mathrm{nec}}\) lie in the \((2,n+1)\)- and \((3,3)\)-components, respectively. Thus~\eqref{eq:pseudo-ainfty-extension} is equivalent to \([d^n,B^2]_{\mathrm{nec}}=0\) for every \(n\geq1\) and \([B^2,B^2]_{\mathrm{nec}}=0\).

\subsection{Double Poisson and double \texorpdfstring{\(P_\infty\) \(H\)}{P-infinity H}-pseudoalgebras}\label{subsec:double-poisson-pseudoalgebras}

Let \(V\) be a graded left \(H\)-module. For \(\mu\in\mathcal{CE}_H(V)(1,2)^0\) and a homogeneous \(B_m\in\mathcal{CE}_H(V)(m,m)\), write \(d^2\) and \(B^m\) for the suspensions of \(\mu^{\mathrm{op}}=(\mathrm{id},\sigma_2)\cdot\mu\) and \(B_m\), respectively.

By Corollary~\ref{cor:dioperad-diagonal-comparison}, the partial compositions of the maps \(B_m\) of diagonal profile agree in \(U^*\mathcal{CE}_H(V)\) and \(\mathcal E_H(V)\). The multiplication \(\mu^{\mathrm{op}}\), however, has profile \((2)\). We now express the compatibility condition \([d^2,B^m]_{\mathrm{nec}}=0\) as a Leibniz rule. For \(m=2\), this is the double Leibniz rule.

\begin{proposition}\label{prop:pseudo-leibniz-criterion}
Let \(m\geq1\) and suppose that \(B_m\) satisfies the cyclic skew-symmetry condition
\[
(\sigma_m,\sigma_m)\cdot B_m=(-1)^{m-1}B_m.
\]
Then \([d^2,B^m]_{\mathrm{nec}}=0\) if and only if \(B_m\) satisfies the Leibniz rule
\begin{equation}\label{eq:pseudo-general-leibniz}
B_m\,{}_m\circ_1\mu=\mu\,{}_1\circ_m B_m+(\mathrm{id},\sigma_m^{-1}\times\mathrm{id}_1)\cdot(\mu\,{}_2\circ_1B_m).
\end{equation}
\end{proposition}

\begin{proof}
By~\eqref{eq:cyclicity} and~\eqref{eq:dioperad-pullback-rotation}, the cyclic skew-symmetry of \(B_m\) implies that \(B^m\) is \(C_m\)-invariant. The bracket \([d^2,B^m]_{\mathrm{nec}}\) is supported on the cyclic orbit of \(\mathbf r=(1,\ldots,1,2)\). By cyclic invariance, it suffices to consider its \(\mathbf r\)-component. 

The calculation leading to~\eqref{eq:hopf-leibniz-insertions}, with the partial compositions determined by~\eqref{eq:dioperad-pullback-basic}, yields
\[
\begin{aligned}
(-1)^{|B_m|+m}([d^2,B^m]_{\mathrm{nec}})_{\mathbf r}
={}&B_m\,{}_m\circ_1\mu^{\mathrm{op}}
-\mu^{\mathrm{op}}\,{}_1\circ_1B_m\\
&+(-1)^m(\sigma_m^{-1},\sigma_{m+1}^{-2})
\cdot(\mu^{\mathrm{op}}\,{}_2\circ_1B_m).
\end{aligned}
\]
In \(U^*\mathcal{CE}_H(V)\), the partial composition \(\mu^{\mathrm{op}}\,{}_{1{:}2}\circ_1B_m\) has profile \((2,1,\ldots,1)\). By~\eqref{eq:dioperad-pullback-rotation}, moving the first output and its two inputs to the end gives the action of \((\sigma_m^{-1},\sigma_{m+1}^{-2})\).

Let \(\tau=(m\,\,m+1)\in S_{m+1}\). Since
\[
\sigma_2\circ_1\mathrm{id}_m=\sigma_{m+1},\qquad \sigma_2\circ_2\mathrm{id}_m=\sigma_{m+1}^{-1},\qquad \tau\sigma_{m+1}^{-1}=\sigma_m^{-1}\times\mathrm{id}_1,
\]
applying \((\mathrm{id},\tau)\) and using~\eqref{eq:dioperad-D1} yields
\[
\begin{aligned}
(-1)^{|B_m|+m}(\mathrm{id},\tau)\cdot([d^2,B^m]_{\mathrm{nec}})_{\mathbf r}
&=B_m\,{}_m\circ_1\mu-(\mathrm{id},\sigma_m^{-1}\times\mathrm{id}_1)\cdot(\mu\,{}_2\circ_1B_m)\\
&\quad+(-1)^m\mu\,{}_1\circ_m\bigl((\sigma_m^{-1},\sigma_m^{-1})\cdot B_m\bigr).
\end{aligned}
\]
Here the first output of \(B_m\) becomes the \(m\)-th output under \(\sigma_m^{-1}\). By cyclic skew-symmetry, the last term is \(-\mu\,{}_1\circ_m B_m\). Thus the vanishing of the bracket is equivalent to~\eqref{eq:pseudo-general-leibniz}.
\end{proof}

A \textit{graded associative \(H\)-pseudoalgebra} is a graded left \(H\)-module \(V\) equipped with a multiplication \(\mu\in\mathcal{CE}_H(V)(1,2)^0\) satisfying \(\mu\,{}_1\circ_1\mu=\mu\,{}_2\circ_1\mu\). The multiplication is not required to be unital. When \(V\) is concentrated in degree zero, we simply call \((V,\mu)\) an \textit{associative \(H\)-pseudoalgebra}.

Since \(\mu^{\mathrm{op}}\) is also associative, \(d^2\) is a Maurer--Cartan element of \(\mathfrak{hc}_{H,ps}(V)\). Thus, for a cyclically skew-symmetric \(B_m\), Proposition~\ref{prop:pseudo-leibniz-criterion} identifies the Leibniz rule~\eqref{eq:pseudo-general-leibniz} with the cocycle condition \(\delta_{d^2}B^m=0\), where \(\delta_{d^2}=[d^2,-]_{\mathrm{nec}}\).

\begin{proposition}\label{prop:pseudo-binary-mc}
Let \(V\) be a left \(H\)-module concentrated in degree zero.

\noindent\textup{(i)} Every cochain \(\alpha\in\mathfrak{hc}_{H,ps}(V)^1\) satisfies \(\alpha^{m;n}=0\) for \(n\ne2\). In particular, \(\alpha\) is noncurved. 
It is a Maurer--Cartan element if and only if
\begin{equation}\label{eq:pseudo-binary-mc}
\frac12\sum_{m+m'=M+1}[\alpha^{m;2},\alpha^{m';2}]_{\mathrm{nec}}=0,\qquad M\geq1,
\end{equation}
where \(m,m'\geq1\).

\noindent\textup{(ii)} The positive Maurer--Cartan elements are precisely the sums \(d^2+B^2\) of degree-one cochains supported on the profiles \((2)\) and \((1,1)\), respectively, satisfying
\begin{equation}\label{eq:pseudo-positive-mc}
[d^2,d^2]_{\mathrm{nec}}=0,\qquad [d^2,B^2]_{\mathrm{nec}}=0,\qquad [B^2,B^2]_{\mathrm{nec}}=0.
\end{equation}
The corresponding structure maps are
\[
m_2\colon V^{\boxtimes2}\longrightarrow H^{\otimes2}\otimes_H V,\qquad m_{1,1}\colon V^{\boxtimes2}\longrightarrow H^{\otimes2}\otimes_H V^{\otimes2}.
\]
\end{proposition}

\begin{proof}
Since \(V\) is concentrated in degree zero, the summands in~\eqref{eq:dioperad-suspended-cochains} with \(n\) inputs are concentrated in degree \(n-1\). Hence a cochain of degree one has exactly two inputs, and~\eqref{eq:dioperad-mc-components} reduces to~\eqref{eq:pseudo-binary-mc}. Positivity leaves only the profiles \((2)\) and \((1,1)\). Separating the components with one, two and three outputs gives~\eqref{eq:pseudo-positive-mc}.
\end{proof}

For \(P\in\mathcal{CE}_H(V)(m,2)\), \(Q\in\mathcal{CE}_H(V)(m',2)\) and \(a,b,c\in V\), write
\[
P(a,Q(b,c))\coloneqq(P\,{}_2\circ_1Q)(a,b,c),\qquad P(Q(a,b),c)\coloneqq(P\,{}_1\circ_{m'}Q)(a,b,c).
\]

\begin{corollary}\label{cor:pseudo-double-poisson}
Let \(V\) be a left \(H\)-module concentrated in degree zero, and let \(\mu\in\mathcal{CE}_H(V)(1,2)\) and \(B\in\mathcal{CE}_H(V)(2,2)\). Write \(a*b=\mu(a,b)\) and \(\mu^{\mathrm{op}}(a,b)=(\sigma_2\otimes_H\mathrm{id}_V)\mu(b,a)\).

Then \(m_2=\mu^{\mathrm{op}}\) and \(m_{1,1}=B\) define a positive Maurer--Cartan element \(d^2+B^2\) of \(\mathfrak{hc}_{H,ps}(V)\) if and only if the following identities hold for all \(a,b,c\in V\).

\noindent\textup{(i)} \textit{Associativity.}
\begin{equation}\label{eq:pseudo-associativity}
(a*b)*c=a*(b*c).
\end{equation}

\noindent\textup{(ii)} \textit{Cyclic skew-symmetry.}
\begin{equation}\label{eq:pseudo-skew}
B(a,b)=-(\sigma_2\otimes_H\sigma_2)B(b,a).
\end{equation}

\noindent\textup{(iii)} \textit{Double Leibniz rule.}
\begin{equation}\label{eq:pseudo-leibniz}
B(a,b*c)=B(a,b)*c+\bigl((1\,2)\otimes_H\mathrm{id}_{V^{\otimes2}}\bigr)\bigl(b*B(a,c)\bigr).
\end{equation}

\noindent\textup{(iv)} \textit{Double Jacobi identity.}
\begin{equation}\label{eq:pseudo-jacobi}
B(a,B(b,c))+(\sigma_3\otimes_H\sigma_3)B(b,B(c,a))+(\sigma_3^2\otimes_H\sigma_3^2)B(c,B(a,b))=0.
\end{equation}
\end{corollary}

\begin{proof}
By~\eqref{eq:input-rotation} and~\eqref{eq:dioperad-pullback-rotation}, the cyclic invariance of \(B^2\) amounts to \((\sigma_2,\sigma_2)\cdot B=-B\), which is precisely~\eqref{eq:pseudo-skew} by~\eqref{eq:dioperad-symmetric-action}.

The first identity in~\eqref{eq:pseudo-positive-mc} is equivalent to the associativity of \(\mu^{\mathrm{op}}\), and hence to~\eqref{eq:pseudo-associativity}. By Proposition~\ref{prop:pseudo-leibniz-criterion} with \(m=2\), the second is the double Leibniz rule for \(B\), which gives~\eqref{eq:pseudo-leibniz} upon evaluation at \((a,b,c)\).

By Corollary~\ref{cor:dioperad-diagonal-comparison}, the third identity in~\eqref{eq:pseudo-positive-mc} is equivalent to~\eqref{eq:diagonal-binary-mc}, with \(\sigma_3\) acting by \((\sigma_3,\sigma_3)\). Evaluating at \((a,b,c)\) gives~\eqref{eq:pseudo-jacobi}.
\end{proof}

\begin{definition}\label{def:double-poisson-pseudoalgebra}
Let \((V,\mu)\) be an associative \(H\)-pseudoalgebra. A \textit{double Poisson \(H\)-pseudobracket} on \(V\) is an \(H^{\otimes2}\)-linear map
\[
B\colon V^{\boxtimes2}\longrightarrow H^{\otimes2}\otimes_H V^{\otimes2}
\]
satisfying~\eqref{eq:pseudo-skew}--\eqref{eq:pseudo-jacobi}. The triple \((V,\mu,B)\) is called a \textit{double Poisson \(H\)-pseudoalgebra}.
\end{definition}

By Proposition~\ref{prop:pseudo-binary-mc} and Corollary~\ref{cor:pseudo-double-poisson}, the assignment \(m_2=\mu^{\mathrm{op}}\), \(m_{1,1}=B\) gives a bijection between double Poisson \(H\)-pseudoalgebra structures and homotopy double Poisson \(H\)-pseudoalgebra structures on a left \(H\)-module \(V\) concentrated in degree zero.

\begin{remark}\label{rem:pseudo-leibniz-homotopy}
Let \((V,\alpha)\) be a homotopy double Poisson \(H\)-pseudoalgebra. Write \(m_2=\mu^{\mathrm{op}}\), \(a*b=\mu(a,b)\) and \(B(a,b)=m_{1,1}(a\mid b)\). By Proposition~\ref{prop:pseudo-ainfty-extension}, \(m_1\) is a differential on \(V\).

The structure map \(m_{1,2}\colon V^{\boxtimes3}\longrightarrow H^{\otimes3}\otimes_H V^{\otimes2}\) has degree \(-1\). The differential on its target induced by \(m_1\) is
\[
d_{\mathrm{out}}\coloneqq\mathrm{id}_{H^{\otimes3}}\otimes_H(m_1\otimes\mathrm{id}_V+\mathrm{id}_V\otimes m_1).
\]
For \(1\leq i<j\leq3\), write \(\tau_{ij}=(i\,j)\otimes_H\mathrm{id}_{V^{\otimes2}}\) for the transposition of the \(i\)-th and \(j\)-th Hopf factors.

As in Remark~\ref{rem:hopf-three-inputs}, the component of~\eqref{eq:dioperad-mc-components} with two outputs and three inputs reads \([d^2,\alpha^{2;2}]_{\mathrm{nec}}=-[d^1,\alpha^{2;3}]_{\mathrm{nec}}\). Consider the component of profile \((1,2)\) of this identity. After removing the suspensions, apply \((\mathrm{id},(2\,3))\) as in the proof of Proposition~\ref{prop:pseudo-leibniz-criterion}. Evaluating at homogeneous \(a,b,c\in V\), we obtain
\[
\begin{aligned}
&B(a,b*c)-B(a,b)*c-(-1)^{|a||b|}\tau_{12}\bigl(b*B(a,c)\bigr)\\
&\qquad=-(-1)^{|b||c|}\tau_{23}\Bigl(
 d_{\mathrm{out}}m_{1,2}(a\mid c,b)\\
&\qquad\quad{}+m_{1,2}(m_1(a)\mid c,b)
 +(-1)^{|a|}m_{1,2}(a\mid m_1(c),b)\\
&\qquad\quad{}+(-1)^{|a|+|c|}m_{1,2}(a\mid c,m_1(b))
\Bigr).
\end{aligned}
\]
By~\eqref{eq:dioperad-symmetric-action}, interchanging \(b\) and \(c\) contributes the sign \((-1)^{|b||c|}\) and interchanges the corresponding Hopf factors by \(\tau_{23}\). Compare Remark~\ref{rem:hopf-three-inputs}, where a single copy of \(H\) acts diagonally on the two inputs of the second block.

Thus \(m_{1,2}\) determines a homotopy for the double Leibniz rule. When \(V\) is concentrated in degree zero, \(m_{1,2}=0\) and the identity reduces to~\eqref{eq:pseudo-leibniz}.
\end{remark}

We use the same sign conventions as in Definition~\ref{def:hopf-double-pinfty}\textup{(ii)}.

\begin{definition}\label{def:double-pinfty-pseudoalgebra}
A \textit{double \(P_\infty\) \(H\)-pseudoalgebra} is a graded associative \(H\)-pseudoalgebra \((V,\mu)\) equipped with a family of \(H^{\otimes m}\)-linear maps
\[
B_m\colon V^{\boxtimes m}\longrightarrow H^{\otimes m}\otimes_H V^{\otimes m},\qquad |B_m|=2-m,\quad m\geq1,
\]
satisfying the following identities.

\noindent\textup{(i)} \textit{Skew-symmetry.}
\begin{equation}\label{eq:pseudo-pinfty-skew}
(\sigma,\sigma)\cdot B_m=\operatorname{sgn}(\sigma)B_m,\qquad \sigma\in S_m.
\end{equation}

\noindent\textup{(ii)} \textit{Leibniz rule.}
\begin{equation}\label{eq:pseudo-pinfty-leibniz}
B_m\,{}_m\circ_1\mu=\mu\,{}_1\circ_m B_m+(\mathrm{id},\sigma_m^{-1}\times\mathrm{id}_1)\cdot(\mu\,{}_2\circ_1B_m).
\end{equation}

\noindent\textup{(iii)} \textit{Higher double Jacobi identities.}
\begin{equation}\label{eq:pseudo-pinfty-jacobi}
\sum_{m+m'=M+1}(-1)^{m(M+1)}\sum_{k=0}^{M-1}(-1)^{k(M-1)}(\sigma_M^k,\sigma_M^k)\cdot(B_m\,{}_m\circ_1B_{m'})=0,\quad M\geq1,
\end{equation}
where \(m,m'\geq1\).
\end{definition}

For \(H=\mathbb C\), the identities~\eqref{eq:pseudo-pinfty-skew}--\eqref{eq:pseudo-pinfty-jacobi} reduce to the conditions in Corollary~\ref{cor:hopf-double-pinfty}\textup{(ii)}.

\begin{proposition}\label{prop:pseudo-pinfty-mc}
\emergencystretch=5em\relax Let \((V,\mu)\) be a graded associative \(H\)-pseudoalgebra and let \(B_m\in\mathcal{CE}_H(V)(m,m)^{2-m}\), \(m\geq1\), be cyclically skew-symmetric, i.e.~\((\sigma_m,\sigma_m)\cdot B_m=(-1)^{m-1}B_m\). Denote by \(d^2\) and \(B^m\) the suspensions of \(\mu^{\mathrm{op}}\) and \(B_m\), respectively.\par\emergencystretch=1.5em\relax

Then \(d^2+\sum_{m\geq1}B^m\) is a Maurer--Cartan element of \(\mathfrak{hc}_{H,ps}(V)\) if and only if the maps \(B_m\) satisfy the Leibniz rules~\eqref{eq:pseudo-pinfty-leibniz} and the higher double Jacobi identities~\eqref{eq:pseudo-pinfty-jacobi}.

In particular, under the additional skew-symmetry condition~\eqref{eq:pseudo-pinfty-skew}, the Maurer--Cartan equation characterizes double \(P_\infty\) \(H\)-pseudoalgebra structures on \((V,\mu)\).
\end{proposition}

\begin{proof}
By Corollary~\ref{cor:dioperad-diagonal-comparison} and~\eqref{eq:diagonal-cyclicity}, cyclic skew-symmetry of \(B_m\) is equivalent to cyclic invariance of \(B^m\). Write \(B=\sum_{m\geq1}B^m\). Since \(\mu^{\mathrm{op}}\) is associative, \([d^2,d^2]_{\mathrm{nec}}=0\). Each \([d^2,B^m]_{\mathrm{nec}}\) has \(m\) outputs and \(m+1\) inputs, whereas \([B,B]_{\mathrm{nec}}\) is diagonal. Thus the Maurer--Cartan equation for \(d^2+B\) reduces to
\[
[d^2,B^m]_{\mathrm{nec}}=0\quad(m\geq1),\qquad [B,B]_{\mathrm{nec}}=0.
\]
The first identities are equivalent to~\eqref{eq:pseudo-pinfty-leibniz} by Proposition~\ref{prop:pseudo-leibniz-criterion}. By Corollary~\ref{cor:dioperad-diagonal-comparison}, the second equation takes the form~\eqref{eq:diagonal-mc}, with \(\sigma_M^k\) acting as \((\sigma_M^k,\sigma_M^k)\). Multiplying the \(M\)-th identity by \((-1)^{M+1}\) gives~\eqref{eq:pseudo-pinfty-jacobi}. The last assertion follows from Definition~\ref{def:double-pinfty-pseudoalgebra}.
\end{proof}

Thus a double \(P_\infty\) structure on a graded associative \(H\)-pseudoalgebra \((V,\mu)\) amounts to a homotopy double Poisson \(H\)-pseudoalgebra structure on \(V\) supported on the profile \((2)\) and the diagonal profiles, with \(m_2=\mu^{\mathrm{op}}\) and the diagonal structure maps \(B_m=m_{1,\ldots,1}\) satisfying~\eqref{eq:pseudo-pinfty-skew}.

\subsection{The dioperad of conformal operations}\label{subsec:conformal-operations}

Let \(H=\mathbb C[\partial]\), where \(\partial\) is primitive, and let \(V\) be a graded left \(H\)-module. For \(m\geq1\), denote by \(\partial_{o_j}\) the action of \(\partial\) on the \(j\)-th tensor factor of \(V^{\otimes m}\). The diagonal action of \(\partial\) on \(V^{\otimes m}\) is then \(\partial=\sum_{j=1}^m\partial_{o_j}\).

For \(n\geq1\), associate a formal variable \(\lambda_i\) to the \(i\)-th input of a polylinear map in~\eqref{eq:dioperad-polylinear-maps}. Identify \(H^{\otimes n}\) with \(\mathbb C[\lambda_1,\ldots,\lambda_n]\) by sending \(\partial\) in the \(i\)-th factor to \(-\lambda_i\). Since \(\Delta^{(n-1)}(\partial)\) corresponds to \(-(\lambda_1+\cdots+\lambda_n)\), the balancing relation~\eqref{eq:hopf-balancing} gives
\begin{equation}\label{eq:conformal-quotient}
\begin{aligned}
H^{\otimes n}\otimes_H V^{\otimes m}
&\simeq
\frac{V^{\otimes m}[\lambda_1,\ldots,\lambda_n]}{
(\partial+\lambda_1+\cdots+\lambda_n)
V^{\otimes m}[\lambda_1,\ldots,\lambda_n]}.
\end{aligned}
\end{equation}
Eliminating \(\lambda_n=-\partial-\lambda_1-\cdots-\lambda_{n-1}\) identifies this quotient with \(V^{\otimes m}[\lambda_1,\ldots,\lambda_{n-1}]\).

We adopt the terminology of Bakalov, De Sole and Kac~\cite[\S3.7]{BDK21}, who consider operations with one output.

\begin{definition}\label{def:conformal-operations}
Let \(m\geq1\) and \(n\geq0\). A \textit{conformal operation} on \(V\) with \(m\) outputs and \(n\) inputs is an element
\[
P_{\lambda_1,\ldots,\lambda_n}\in\operatorname{Hom}_{\mathbb C}\left(V^{\otimes n},\frac{V^{\otimes m}[\lambda_1,\ldots,\lambda_n]}{(\partial+\lambda_1+\cdots+\lambda_n)V^{\otimes m}[\lambda_1,\ldots,\lambda_n]}\right)
\]
satisfying the sesquilinearity conditions
\begin{equation}\label{eq:conformal-sesquilinearity}
P_{\lambda_1,\ldots,\lambda_n}(v_1,\ldots,\partial v_i,\ldots,v_n)=-\lambda_iP_{\lambda_1,\ldots,\lambda_n}(v_1,\ldots,v_n)
\end{equation}
for all \(v_1,\ldots,v_n\in V\) and \(1\leq i\leq n\). Denote the graded vector space of these operations by \(\operatorname{Chom}_V(m,n)\).
\end{definition}

For \(n=0\), the sesquilinearity conditions~\eqref{eq:conformal-sesquilinearity} are vacuous. Evaluation at \(1\in\mathbb C\) identifies \(\operatorname{Chom}_V(m,0)\) with \(V^{\otimes m}/\partial V^{\otimes m}\). By~\eqref{eq:dioperad-zero-inputs}, the same holds for \(\mathcal{CE}_H(V)(m,0)\), since \(\ker\varepsilon=(\partial)\).

For \(F\in V^{\otimes m}[\lambda_1,\ldots,\lambda_n]\), write \([F]\) for its class in the quotient in Definition~\ref{def:conformal-operations}.

\begin{proposition}\label{prop:conformal-composition}
The isomorphisms~\eqref{eq:conformal-quotient} for \(n\geq1\) and the above identifications for \(n=0\) induce an isomorphism of unital dioperads
\[
\mathcal{CE}_H(V)\xrightarrow{\sim}\operatorname{Chom}_V,
\]
where \(\mathcal{CE}_H(V)\) carries the dioperad structure of Theorem~\ref{thm:polylinear-dioperad}. We call \(\operatorname{Chom}_V\) the \textit{dioperad of conformal operations} on \(V\).

\noindent\textup{(i)} The unit is given by \(\mathbf 1_\lambda(v)=[v]\). For \(P\in\operatorname{Chom}_V(m,n)\), \((\sigma,\tau)\in S_m\times S_n\) and \(v_{[n]}\in V^{\otimes n}\),
\begin{equation}\label{eq:conformal-symmetric-action}
\bigl((\sigma,\tau)\cdot P\bigr)_{\lambda_1,\ldots,\lambda_n}(v_{[n]})=\sigma\cdot P_{\lambda_{\tau(1)},\ldots,\lambda_{\tau(n)}}(\tau^{-1}\cdot v_{[n]}).
\end{equation}

\noindent\textup{(ii)} Let \(P\in\operatorname{Chom}_V(m,n)\) and \(Q\in\operatorname{Chom}_V(m',n')\) be homogeneous. Fix \(1\leq i\leq n\) and \(1\leq k\leq m'\). Write \(\boldsymbol\lambda=(\lambda_1,\ldots,\lambda_n)\) and \(\boldsymbol\lambda'=(\lambda'_1,\ldots,\lambda'_{n'})\).

For homogeneous \(v_j\in V\) \((1\leq j\leq n,\ j\ne i)\) and \(v'_{j'}\in V\) \((1\leq j'\leq n')\), write
\[
Q_{\boldsymbol\lambda'}(v'_{[n']})=\sum[g(\boldsymbol\lambda')q^v_{[m']}],\qquad P_{\boldsymbol\lambda}(v_{[i-1]},q_k^v,v_{[i+1,n]})=\sum[f(\boldsymbol\lambda)p^v_{[m]}],
\]
where the second expansion is chosen for each summand in the first. Here \(f\in\mathbb C[\boldsymbol\lambda]\), \(g\in\mathbb C[\boldsymbol\lambda']\) and the tensor factors of \(p^v_{[m]}\) and \(q^v_{[m']}\) are homogeneous elements of \(V\). Then
\begin{equation}\label{eq:conformal-composition}
\begin{aligned}
&(P\,{}_i\circ_k Q)_{\lambda_1,\ldots,\lambda_{i-1},\boldsymbol\lambda',\lambda_{i+1},\ldots,\lambda_n}(v_{[i-1]},v'_{[n']},v_{[i+1,n]})\\
&\;=\sum(-1)^\epsilon\left[g(\boldsymbol\lambda')\left.f(\boldsymbol\lambda)\right|_{\lambda_i=\sum_{j'=1}^{n'}\lambda'_{j'}+\sum_{k'\ne k}\partial_{o'_{k'}}}(q^v_{[k-1]}\otimes p^v_{[m]}\otimes q^v_{[k+1,m']})\right],
\end{aligned}
\end{equation}
where \(\partial_{o'_{k'}}\) acts on \(q^v_{k'}\) for \(k'\ne k\) and
\[
\epsilon=|Q||v_{[i-1]}|+(|P|+|v_{[i-1]}|)|q^v_{[k-1]}|+|v_{[i+1,n]}||q^v_{[k+1,m']}|.
\]

\noindent\textup{(iii)} The spaces \(\operatorname{Chom}_V(1,n)\), \(n\geq0\), form a unital operad. Its partial compositions are given by~\eqref{eq:conformal-composition} with \(\lambda_i=\lambda'_1+\cdots+\lambda'_{n'}\) and \(\epsilon=|Q||v_{[i-1]}|\).
\end{proposition}

\begin{proof}
Under~\eqref{eq:conformal-quotient}, the generator \(\partial\) in the \(i\)-th factor of \(H^{\otimes n}\) acts by multiplication by \(-\lambda_i\). Thus~\eqref{eq:conformal-sesquilinearity} expresses precisely the \(H^{\otimes n}\)-linearity of the maps in~\eqref{eq:dioperad-polylinear-maps}. Together with the identification for \(n=0\), this gives the isomorphisms \(\mathcal{CE}_H(V)(m,n)\simeq\operatorname{Chom}_V(m,n)\).

Transport the dioperad structure of Theorem~\ref{thm:polylinear-dioperad} along these isomorphisms. The unit \(v\mapsto1\otimes_H v\) becomes \(\mathbf1_\lambda(v)=[v]\). In~\eqref{eq:dioperad-symmetric-action}, the permutation \(\tau\) sends the \(i\)-th Hopf factor to position \(\tau(i)\), hence \(\lambda_i\) to \(\lambda_{\tau(i)}\). This gives~\eqref{eq:conformal-symmetric-action}.

Take \(p_i^h=\partial\) in~\eqref{eq:dioperad-composition-values}. Since \(\partial\) is primitive, the multiplication of \(q^h_{[n']}\) by \(\Delta^{(n'-1)}(\partial)\) contributes \(-\sum_{j'=1}^{n'}\lambda'_{j'}\). For \(n'=0\), this contribution vanishes since \({\Delta^{(-1)}(\partial)=\varepsilon(\partial)=0}\). The antipode \({\mathsf S_H(\partial)=-\partial}\) acts on the remaining outputs of \(Q\), contributing \(-\sum_{k'\ne k}\partial_{o'_{k'}}\). As \(\partial\) corresponds to \(-\lambda_i\), we obtain the substitution in~\eqref{eq:conformal-composition},
\[
\lambda_i\longmapsto\sum_{j'=1}^{n'}\lambda'_{j'}+\sum_{k'\ne k}\partial_{o'_{k'}}.
\]
The operators commute, so the substitution extends to arbitrary polynomials \(f\). The Koszul sign is unchanged from~\eqref{eq:dioperad-composition-values}, and independence of the representatives follows from the same formula.

For \(m=m'=1\), the composite has one output and both \(q^v_{[k-1]}\) and \(q^v_{[k+1,m']}\) are empty tensors. Thus \textup{(iii)} follows from~\eqref{eq:conformal-composition}.
\end{proof}

The substitution and Koszul sign in \textup{(iii)} are those of~\cite[\S5.2]{BDSHK19}, with \(Q\) in the \(i\)-th slot and the identity in the remaining slots. Our left action of \(\tau\) corresponds to their right action of \(\tau^{-1}\).

For \(n'=0\), the substitution in~\eqref{eq:conformal-composition} reduces to \(\lambda_i=\sum_{k'\ne k}\partial_{o'_{k'}}\). If \(m'=1\) as well, then \(\lambda_i=0\). By~\eqref{eq:conformal-sesquilinearity}, the value of \(P\) at \(\lambda_i=0\) depends on its \(i\)-th argument only through its class in \(V/\partial V\).

Let \(V\) be a \(2\)-pre-Calabi--Yau \(H\)-pseudoalgebra as in Definition~\ref{def:pseudo-pre-calabi-yau}. For a profile \(\mathbf r=(r_1,\ldots,r_m)\) with \(n=|\mathbf r|\geq1\), eliminating \(\lambda_n\) in~\eqref{eq:conformal-quotient} identifies the structure map \(m_{r_1,\ldots,r_m}\) with a conformal operation
\[
(m_{r_1,\ldots,r_m})_{\lambda_1,\ldots,\lambda_{n-1}}\colon V^{\otimes n}\longrightarrow V^{\otimes m}[\lambda_1,\ldots,\lambda_{n-1}]
\]
of degree \(2-n\). For \(n=0\), the structure map corresponds to an element of \((V^{\otimes m}/\partial V^{\otimes m})^2\), with \(m_0=0\). For a homotopy double Poisson \(H\)-pseudoalgebra, \(m_{r_1,\ldots,r_m}=0\) whenever some \(r_i=0\).

Put \(V_i=V^{-i}\). The one-output operations \((m_n)_{\lambda_1,\ldots,\lambda_{n-1}}\), \(n\geq1\), define an \(A_\infty\)-conformal algebra in the sense of Sahoo and Das~\cite[Definition~3.2]{SD23}. Indeed, applying Proposition~\ref{prop:conformal-composition}\textup{(iii)} to~\eqref{eq:pseudo-ainfty} and multiplying by \((-1)^{N+1}\) gives~\cite[(4)]{SD23}.

\begin{example}[The profile \((2,1)\)]\label{ex:conformal-profile-21}
In Example~\ref{ex:hopf-differential-difference}, a single parameter corresponds to the diagonal \(H\)-action on the first input block. Here the two inputs \(a,b\) have separate parameters \(\lambda,\lambda'\).

Consider the structure map \((m_{2,1})_{\lambda,\lambda'}\colon V^{\otimes3}\longrightarrow V^{\otimes2}[\lambda,\lambda']\) of degree \(-1\). For \(a,b,c\in V\), the sesquilinearity conditions~\eqref{eq:conformal-sesquilinearity} read
\[
\begin{aligned}
(m_{2,1})_{\lambda,\lambda'}(\partial a,b\mid c)&=-\lambda(m_{2,1})_{\lambda,\lambda'}(a,b\mid c),\\
(m_{2,1})_{\lambda,\lambda'}(a,\partial b\mid c)&=-\lambda'(m_{2,1})_{\lambda,\lambda'}(a,b\mid c),\\
(m_{2,1})_{\lambda,\lambda'}(a,b\mid\partial c)&=(\partial+\lambda+\lambda')(m_{2,1})_{\lambda,\lambda'}(a,b\mid c).
\end{aligned}
\]
For \((c\mid a,b)\), the parameters attached to \(c,a,b\) are \(\lambda,\lambda'\) and \(-\partial-\lambda-\lambda'\), respectively. Hence cyclicity gives
\[
(m_{1,2})_{\lambda,\lambda'}(c\mid a,b)=(-1)^{|c|(|a|+|b|)}\sigma_2\cdot(m_{2,1})_{\lambda',-\partial-\lambda-\lambda'}(a,b\mid c).
\]
\end{example}

Let now \((V,\mu)\) be a graded associative \(H\)-pseudoalgebra. Eliminating the second parameter of \(\mu\) gives a linear map \(\mu_\lambda\colon V^{\otimes2}\to V[\lambda]\). By~\eqref{eq:conformal-composition}, the associativity of \(\mu\) is equivalent to the conformal associativity identity~\cite{BKV99}
\[
\mu_{\lambda+\lambda'}(\mu_\lambda(a,b),c)=\mu_\lambda(a,\mu_{\lambda'}(b,c)).
\]

\begin{proposition}\label{prop:conformal-double-pinfty}
Let \(B_m\in\operatorname{Chom}_V(m,m)^{2-m}\), \(m\geq1\). After eliminating the last parameter, write
\[
(B_m)_{\lambda_1,\ldots,\lambda_{m-1}}\colon V^{\otimes m}\longrightarrow V^{\otimes m}[\lambda_1,\ldots,\lambda_{m-1}].
\]
Then \((V,\mu,(B_m)_{m\geq1})\) is a double \(P_\infty\) \(H\)-pseudoalgebra if and only if the following identities hold for homogeneous elements of \(V\).

\noindent\textup{(i)} \textit{Skew-symmetry.} For \(\sigma\in S_m\),
\begin{equation}\label{eq:conformal-general-skew}
\sigma\cdot(B_m)_{\lambda_{\sigma(1)},\ldots,\lambda_{\sigma(m-1)}}(\sigma^{-1}\cdot v_{[m]})=\operatorname{sgn}(\sigma)(B_m)_{\lambda_1,\ldots,\lambda_{m-1}}(v_{[m]}),
\end{equation}
where \(\lambda_m=-\partial-\lambda_1-\cdots-\lambda_{m-1}\).

\noindent\textup{(ii)} \textit{Leibniz rule.} The partial compositions have \(m+1\) inputs. Eliminating \(\lambda_{m+1}\) leaves \(\lambda_1,\ldots,\lambda_m\) as independent parameters. Put \(\boldsymbol\lambda=(\lambda_1,\ldots,\lambda_{m-1})\). For the expansions
\[
(B_m)_{\boldsymbol\lambda}(v_{[m-1]},b)=\sum f(\boldsymbol\lambda)p^v_{[m]},\qquad (B_m)_{\boldsymbol\lambda}(v_{[m-1]},c)=\sum g(\boldsymbol\lambda)q^v_{[m]},
\]
the Leibniz rule~\eqref{eq:pseudo-pinfty-leibniz} takes the form
\begin{equation}\label{eq:conformal-general-leibniz}
\begin{aligned}
(B_m)_{\boldsymbol\lambda}(v_{[m-1]},\mu_{\lambda_m}(b,c))
&=\sum f(\boldsymbol\lambda)\left.\bigl(p^v_{[m-1]}\otimes\mu_{\lambda_1+\cdots+\lambda_m+x}(p_m^v,c)\bigr)\right|_{x=\sum_{j=1}^{m-1}\partial_{o'_j}}\\
&\quad+(-1)^{|b|(|v_{[m-1]}|+2-m)}\sum g(\boldsymbol\lambda)\mu_{\lambda_m}(b,q_1^v)\otimes q^v_{[2,m]}.
\end{aligned}
\end{equation}
Here \(\partial_{o'_j}\) acts on \(p_j^v\).

\noindent\textup{(iii)} \textit{Higher double Jacobi identities.} Let \(M\geq1\) and regard \(\lambda_1,\ldots,\lambda_M\) initially as independent variables. For \(0\leq k<M\), put \({(w_j,\nu_j)=(v_{\sigma_M^k(j)},\lambda_{\sigma_M^k(j)})}\) for \(1\leq j\leq M\). For \(m,m'\geq1\) with \(m+m'=M+1\), write \((B_{m'})_{\nu_m,\ldots,\nu_{M-1}}(w_{[m,M]})=\sum g(\nu_m,\ldots,\nu_{M-1})q^v_{[m']}\). The higher double Jacobi identities~\eqref{eq:pseudo-pinfty-jacobi} then read
\begin{equation}\label{eq:conformal-general-jacobi}
\sum_{\substack{m+m'=M+1\\0\leq k<M}}(-1)^\epsilon\sigma_M^k\cdot\Bigl(\sum g(\nu_m,\ldots,\nu_{M-1})(B_m)_{\nu_1,\ldots,\nu_{m-1}}(w_{[m-1]},q_1^v)\otimes q^v_{[2,m']}\Bigr)=0,
\end{equation}
where \(\epsilon=m(M+1)+k(M-1)+|v_{[k]}||v_{[k+1,M]}|+(2-m')|w_{[m-1]}|\).
Each summand in~\eqref{eq:conformal-general-jacobi} involves only \(\nu_1,\ldots,\nu_{M-1}\). For \(k=0\), these are \(\lambda_1,\ldots,\lambda_{M-1}\), whereas for \(0<k<M\) we have \(\nu_{M-k}=\lambda_M\). In each summand, substitute \(\lambda_M=-\partial-\lambda_1-\cdots-\lambda_{M-1}\) after evaluating both operations, with \(\partial\) acting diagonally on all \(M\) outputs.
\end{proposition}

\begin{proof}
Under the dioperad isomorphism of Proposition~\ref{prop:conformal-composition}, the action~\eqref{eq:conformal-symmetric-action} transforms~\eqref{eq:pseudo-pinfty-skew} into~\eqref{eq:conformal-general-skew}.

Choose representatives of the values of \(\mu\) and the \(B_m\) independent of their respective last parameters. By~\eqref{eq:conformal-composition}, the parameters of \(B_m\) remain unchanged in \(B_m\,{}_m\circ_1\mu\), whereas the first parameter of \(\mu\) in \(\mu\,{}_1\circ_m B_m\) is replaced by \(\lambda_1+\cdots+\lambda_m+\sum_{j=1}^{m-1}\partial_{o'_j}\).

In the second term on the right of~\eqref{eq:pseudo-pinfty-leibniz}, the input permutation is \(\sigma_m^{-1}\times\mathrm{id}_1\). By~\eqref{eq:conformal-symmetric-action}, its inverse \(\sigma_m\times\mathrm{id}_1\) moves \(b\) past \(v_{[m-1]}\), and the first parameter of \(\mu\) is \(\lambda_{\sigma_m^{-1}(1)}=\lambda_m\). Moving \(B_m\) past \(b\) contributes the further factor \((-1)^{(2-m)|b|}\) in~\eqref{eq:conformal-general-leibniz}.

Likewise, the substitution in~\eqref{eq:conformal-composition} leaves the parameters of \(B_m\) unchanged in \(B_m\,{}_m\circ_1B_{m'}\). Applying~\eqref{eq:conformal-symmetric-action} to the cyclic sum in~\eqref{eq:pseudo-pinfty-jacobi} gives~\eqref{eq:conformal-general-jacobi}. The first two terms of \(\epsilon\) are those of~\eqref{eq:pseudo-pinfty-jacobi}. The third comes from moving \(v_{[k]}\) past \(v_{[k+1,M]}\), and the last from moving \(B_{m'}\) past \(w_{[m-1]}\).
\end{proof}

\begin{example}[The binary case]\label{ex:conformal-binary-case}
Let \((V,\mu,(B_m)_{m\geq1})\) be a double \(P_\infty\) \(H\)-pseudoalgebra. In the notation of Proposition~\ref{prop:conformal-double-pinfty}, write \(a_\lambda b=\mu_\lambda(a,b)\) and \(\{\!\{a_\lambda b\}\!\}=(B_2)_\lambda(a,b)\) for homogeneous \(a,b\in V\). The skew-symmetry condition~\eqref{eq:conformal-general-skew} reads \(\{\!\{a_\lambda b\}\!\}=-(-1)^{|a||b|}\sigma_2\cdot\{\!\{b_{-\partial-\lambda}a\}\!\}\).

In Sweedler notation, write \(\{\!\{a_\lambda b\}\!\}=\{\!\{a_\lambda b\}\!\}'\otimes\{\!\{a_\lambda b\}\!\}''\), with summation understood coefficientwise in \(\lambda\). For homogeneous \(c\in V\), the double Leibniz rule~\eqref{eq:conformal-general-leibniz} becomes
\begin{equation}\label{eq:conformal-binary-leibniz}
\begin{aligned}
\{\!\{a_\lambda(b_{\lambda'}c)\}\!\}
&=\left.\Bigl(\{\!\{a_\lambda b\}\!\}'\otimes(\{\!\{a_\lambda b\}\!\}'')_{\lambda+\lambda'+x}c\Bigr)\right|_{x=\partial_{o'_1}}\\
&\quad+(-1)^{|a||b|}(b_{\lambda'}\{\!\{a_\lambda c\}\!\}')\otimes\{\!\{a_\lambda c\}\!\}''.
\end{aligned}
\end{equation}
Expanding the first term in powers of \(x\) gives
\[
\sum_{j\geq0}\frac{\partial^j\{\!\{a_\lambda b\}\!\}'}{j!}\otimes\partial_{\lambda'}^j\Bigl((\{\!\{a_\lambda b\}\!\}'')_{\lambda+\lambda'}c\Bigr).
\]

For \(M=3\), if \(B_1=0\) or \(B_3=0\), only the pair \((m,m')=(2,2)\) contributes to~\eqref{eq:conformal-general-jacobi}. Applying the outer bracket to the first tensor factor of the inner bracket gives the double Jacobi identity
\begin{equation}\label{eq:conformal-binary-jacobi}
\begin{aligned}
&\{\!\{a_\lambda\{\!\{b_{\lambda'}c\}\!\}'\}\!\}\otimes\{\!\{b_{\lambda'}c\}\!\}''\\
&\quad+(-1)^{|a|(|b|+|c|)}\sigma_3\cdot\left.\Bigl(\{\!\{b_{\lambda'}\{\!\{c_x a\}\!\}'\}\!\}\otimes\{\!\{c_x a\}\!\}''\Bigr)\right|_{x=-\partial-\lambda-\lambda'}\\
&\quad+(-1)^{|c|(|a|+|b|)}\sigma_3^2\cdot\left.\Bigl(\{\!\{c_x\{\!\{a_\lambda b\}\!\}'\}\!\}\otimes\{\!\{a_\lambda b\}\!\}''\Bigr)\right|_{x=-\partial-\lambda-\lambda'}=0.
\end{aligned}
\end{equation}
In the last two terms, first evaluate both brackets. Then replace each \(x^j\) by \((-\partial-\lambda-\lambda')^j\) acting on its coefficient, with \(\partial\) acting diagonally on all three outputs.

If \(V\) is concentrated in degree zero, only \(B_2\) can be nonzero. The three identities for \(B_2\) are then the conformal forms of~\eqref{eq:pseudo-skew}--\eqref{eq:pseudo-jacobi}.
\end{example}

\appendix

\section{Local functionals and double Poisson cohomology over~\texorpdfstring{\(H\)}{H}}\label{sec:local-functionals}

For an associative algebra \(A\), the quotient \(A/[A,A]\) occurs in arity zero in the graded Lie algebras of noncommutative polyvector fields~\cite[\S3.2]{VdB08} and cyclic multiderivations~\cite[Definition~2.6 and Proposition~2.8]{Pri}.

Throughout this appendix, let \((V,\mu)\) be a unital associative algebra in graded left \(H\)-modules. We extend the graded Lie algebra of Theorem~\ref{thm:hopf-leibniz-kernel} by adjoining the local functionals of \(V\) in arity zero. The construction applies to an arbitrary \((a,b)\)-twist (\S\S\ref{subsec:hopf-cyclic-modules}--\ref{subsec:hopf-arity-zero-lie-extension}). For \((a,b)=(1,0)\), the extended necklace bracket gives the \(L_\infty\)-algebra structure of Corollary~\ref{cor:local-functionals-linfty} (\S\ref{subsec:hopf-arity-zero-lie-extension}) and the differential defining double Poisson cohomology over \(H\) (\S\ref{subsec:hopf-double-poisson-cohomology}).

\subsection{Cyclic modules and local functionals}\label{subsec:hopf-cyclic-modules}

The \textit{space of local functionals} of \(V\) is the graded vector space
\[
\mathcal F(V)\coloneqq V/\bigl([V,V]_{\mathrm{gr}}+(\ker\varepsilon)V\bigr),
\]
where \([V,V]_{\mathrm{gr}}\) is the linear span of the graded commutators \(ab-(-1)^{|a||b|}ba\) for homogeneous \(a,b\in V\), and \((\ker\varepsilon)V\) is the linear span of \(h\triangleright v\) for \(h\in\ker\varepsilon\) and \(v\in V\). Write \(\int\colon V\to\mathcal F(V)\) for the quotient map.

\begin{remark}
For \(V\) concentrated in degree zero, the space of local functionals is \(V/([V,V]+\partial V)\) for \(H=\mathbb C[\partial]\)~\cite{DSKV15} and \(V/([V,V]+(S-1)V)\) for \(H=\mathbb C[\mathbb Z]\), where \(S\) generates \(\mathbb Z\)~\cite{CW22,FV23}.
\end{remark}

We now describe a cyclic object whose zeroth Hochschild homology is \(\mathcal F(V)\). Its face maps will be used to define arity-zero insertions in \S\ref{subsec:zero-insertion-operations}.

Recall from~\eqref{eq:hopf-coefficient-space} that \(C_{m-1}^H(V)=H^{\otimes m}\otimes_H V^{\otimes m}\) for \(m\geq1\). Its cyclic operator is the simultaneous cyclic permutation \(\sigma_m\) of~\eqref{eq:hopf-coefficient-rotation}.

For \(q\in C_{m-1}^H(V)\), fix an expansion \(q=\sum q^h_{[m]}\otimes_H q^v_{[m]}\), where \(q_i^h\in H\) and \(q_i^v\in V\).

For \(m\geq2\) and \(1\leq i<m\), define the face maps \(d_i\colon C_{m-1}^H(V)\to C_{m-2}^H(V)\) by
\begin{equation}\label{eq:hopf-cyclic-faces}
d_iq\coloneqq\sum\varepsilon(q_i^h)(q^h_{[i-1]}\otimes q^h_{[i+1,m]})\otimes_H(q^v_{[i-1]}\otimes q_i^vq_{i+1}^v\otimes q^v_{[i+2,m]}).
\end{equation}
The last face is \(d_m\coloneqq d_1\sigma_m\).

For \(1\leq i\leq m\), define the degeneracy map \(s_i\colon C_{m-1}^H(V)\to C_m^H(V)\) by
\begin{equation}\label{eq:hopf-cyclic-degeneracies}
s_iq\coloneqq\sum(q^h_{[i-1]}\otimes\Delta(q_i^h)\otimes q^h_{[i+1,m]})\otimes_H(q^v_{[i]}\otimes1\otimes q^v_{[i+1,m]}).
\end{equation}

\begin{lemma}\label{lem:hopf-cyclic-module}
The maps \(d_i,s_i\) and \(\sigma_m\) make \(C_\bullet^H(V)\) a cyclic object in graded vector spaces. In particular,
\begin{gather}
d_i d_j=d_{j-1}d_i\qquad(1\leq i<j\leq m,\ m\geq3),\label{eq:hopf-cyclic-face-identities}\\
d_1\sigma_m=d_m,\qquad d_i\sigma_m=\sigma_{m-1}d_{i-1}\qquad(2\leq i\leq m).\label{eq:hopf-cyclic-rotations}
\end{gather}
\end{lemma}

\begin{proof}
By \cite[Proposition~3.1(a), (d)]{JS06}, the tensor powers \(H^{\otimes m}\), with the diagonal right \(H\)-action, form a cyclic object in right \(H\)-modules. Its \(i\)-th face and degeneracy apply \(\varepsilon\) and \(\Delta\), respectively, to the \(i\)-th tensor factor, and its cyclic operator moves the last factor to the first position.

The cyclic bar construction of \(V\) in graded left \(H\)-modules has \(V^{\otimes m}\) in simplicial degree \(m-1\) (cf.~\cite[\S2.5]{Lod98}). Indeed, multiplication and the unit of \(V\) are \(H\)-linear, and the Koszul symmetry is \(H\)-linear by cocommutativity.

Taking the tensor product over \(H\) of these two cyclic objects degreewise yields \(C_\bullet^H(V)\) with the faces \(d_i\) and degeneracies \(s_i\) defined above. Its cyclic operator in degree \(m-1\) is the rotation~\eqref{eq:hopf-coefficient-rotation}.
\end{proof}

For \(m\geq2\), the Hochschild differential \(b_{\mathrm{Hoch}}\colon C_{m-1}^H(V)\to C_{m-2}^H(V)\) is
\[
b_{\mathrm{Hoch}}\coloneqq\sum_{i=1}^m(-1)^{i-1}d_i.
\]
Set \(C_{-1}^H(V)=0\) and \(b_{\mathrm{Hoch}}|_{C_0^H(V)}=0\). The face identities~\eqref{eq:hopf-cyclic-face-identities} imply \(b_{\mathrm{Hoch}}^2=0\).

\begin{proposition}\label{prop:hopf-cyclic-local-functionals}
The identification \(C_0^H(V)=H\otimes_H V\simeq V\), \(h\otimes_H v\mapsto h\triangleright v\), induces an isomorphism of graded vector spaces
\begin{equation}\label{eq:hopf-cyclic-local-functionals}
H_0(C_\bullet^H(V),b_{\mathrm{Hoch}})\xrightarrow{\sim}\mathcal F(V),\qquad [f]\longmapsto\int f.
\end{equation}
\end{proposition}

\begin{proof}
By Corollary~\ref{cor:hopf-coefficient-elimination}\textup{(iii)} with \(m=s=2\), the tensors \((h\otimes1)\otimes_H(u\otimes v)\) with \(h\in H\) and homogeneous \(u,v\in V\) span \(C_1^H(V)\). By~\eqref{eq:hopf-cyclic-faces} and \(d_2=d_1\sigma_2\),
\[
b_{\mathrm{Hoch}}\bigl((h\otimes1)\otimes_H(u\otimes v)\bigr)=\varepsilon(h)uv-(-1)^{|u||v|}h\triangleright(vu).
\]
For \(h=1\), this is the graded commutator of \(u\) and \(v\). For \(h\in\ker\varepsilon\), the boundary belongs to \((\ker\varepsilon)V\), and taking \(u=1\) yields \(-h\triangleright v\). Since \(H=\mathbb C1\oplus\ker\varepsilon\),
\[
\operatorname{im}\bigl(b_{\mathrm{Hoch}}\colon C_1^H(V)\to C_0^H(V)\bigr)=[V,V]_{\mathrm{gr}}+(\ker\varepsilon)V.\qedhere
\]
\end{proof}

\subsection{Arity-zero insertions}\label{subsec:zero-insertion-operations}

The quotient map \(\int\colon V\to\mathcal F(V)\) factors through the space of \(H\)-coinvariants
\[
\mathcal E_H^0(V)\coloneqq\mathbb C\otimes_H V\simeq V/(\ker\varepsilon)V,
\]
where \(\mathbb C\) is the trivial right \(H\)-module. For \(f\in V\), write \(\widetilde f\coloneqq1\otimes_H f\) for its image in \(\mathcal E_H^0(V)\).

Fix \(a,b\in\mathbb Z\) and put \(d=a+b\). We extend the product~\eqref{eq:tot-product} on diagonal profiles of the \((a,b)\)-twist of \(\mathcal E_H(V)\) to arity zero.

For the diagonal profile \(\mathbf r=(1,\ldots,1)\) of length \(m\geq1\), choose the generator
\[
\eta_m=(-1)^{ab\binom{m-1}{2}}u_{\mathbf r}^{a,b}
\]
of \(\mathcal S^{a,b}(m,\mathbf r)\), with \(u_{\mathbf r}^{a,b}\) as in~\eqref{eq:twist-generator}. In positive arities we use Notation~\ref{not:diagonal-partial-composition}. In the contraction~\eqref{eq:twist-contraction} defining \(\eta_m\,{}_m\circ_1\eta_{m'}\), the remaining \(m'-1\) output factors of \(\eta_{m'}\) move past the remaining \(m-1\) input factors of \(\eta_m\). The resulting sign is \((-1)^{ab(m-1)(m'-1)}\). Since \(\binom{m+m'-2}{2}=\binom{m-1}{2}+\binom{m'-1}{2}+(m-1)(m'-1)\), we obtain \(\eta_m\,{}_m\circ_1\eta_{m'}=\eta_{m+m'-1}\).

In arity zero, set \(\eta_0=\mathsf s^d\). For homogeneous \(P_m\in\mathcal E_H^m(V)\) and \(f\in V\), write \(P^m=P_m\otimes\eta_m\) and \(f^0=\widetilde f\otimes\eta_0\). Thus \(|P^m|=|P_m|+d(m-1)\) and \(|f^0|=|f|-d\). By~\eqref{eq:twist-rotation}, specialized to the diagonal profile, \(P^m\) is cyclically invariant if and only if
\begin{equation}\label{eq:hopf-shifted-diagonal-cyclicity}
\sigma_m\cdot P_m=(-1)^{d(m-1)}P_m.
\end{equation}
For homogeneous \(Q_{m'}\in\mathcal E_H^{m'}(V)\), the Hadamard product formula~\eqref{eq:hadamard-product} gives
\begin{equation}\label{eq:hopf-shifted-diagonal-composition}
P^m\,{}_m\circ_1 Q^{m'}=(-1)^{d(m-1)|Q_{m'}|}(P_m\,{}_m\circ_1 Q_{m'})\otimes\eta_{m+m'-1}.
\end{equation}

To define the insertion of \(f^0\) into \(P^m\), write \(P^m(v_{[m]})\) for \(P_m(v_{[m]})\otimes\eta_m\). Let \(m\geq2\) and let \(v_1,\ldots,v_{m-1}\in V\) be homogeneous. For \(1\leq i<m\), set
\begin{subequations}\label{eq:hopf-zero-insertions}
\begin{equation}\label{eq:hopf-zero-face-formula}
(P^m\,{}_i\circ_0 f^0)(v_{[m-1]})\coloneqq(-1)^{|f|(|\eta_m|+|v_{[i-1]}|)+d(m-i-1)}d_iP_m(v_{[i-1]},f,v_{[i,m-1]})\otimes\eta_{m-1}.
\end{equation}
Since \(d_m=d_1\sigma_m\) places the product of the last and first outputs in the first position, define the insertion into the last argument by
\begin{equation}\label{eq:hopf-zero-cyclic-boundary}
\bigl(\sigma_{m-1}\cdot(P^m\,{}_m\circ_0 f^0)\bigr)(v_{[m-1]})\coloneqq(-1)^{|f|(|\eta_m|+|v_{[m-1]}|)+d}d_mP_m(v_{[m-1]},f)\otimes\eta_{m-1}.
\end{equation}
Here \(\sigma_{m-1}\) acts on both factors of \(\mathcal E_H^{m-1}(V)\otimes\mathbb C\eta_{m-1}\). In~\eqref{eq:hopf-zero-face-formula} and~\eqref{eq:hopf-zero-cyclic-boundary}, \(f\) moves past \(\eta_m\) and the arguments preceding the insertion.

For \(m=1\), set
\begin{equation}\label{eq:hopf-unary-zero-contraction}
P^1\,{}_1\circ_0 f^0\coloneqq\widetilde{P_1(f)}\otimes\eta_0.
\end{equation}
\end{subequations}

\begin{lemma}\label{lem:hopf-zero-contraction}
For \(m\geq1\) and \(1\leq i\leq m\), the insertions~\eqref{eq:hopf-zero-insertions} induce linear maps of degree zero
\[
{}_i\circ_0\colon
(\mathcal E_H^m(V)\otimes\mathbb C\eta_m)\otimes(\mathcal E_H^0(V)\otimes\mathbb C\eta_0)
\longrightarrow\mathcal E_H^{m-1}(V)\otimes\mathbb C\eta_{m-1}.
\]
For \(m\geq2\) and \(0\leq k<m\), we have
\begin{equation}\label{eq:zero-contraction-rotation}
(\sigma_m^k\cdot P^m)\,{}_{m-1}\circ_0 f^0=
\begin{cases}
\sigma_{m-1}^k\cdot(P^m\,{}_{m-k-1}\circ_0 f^0),&0\leq k\leq m-2,\\
P^m\,{}_m\circ_0 f^0,&k=m-1.
\end{cases}
\end{equation}
\end{lemma}

\begin{proof}
For \(m=1\), the assertion follows from the \(H\)-linearity of \(P_1\). Suppose that \(m\geq2\). By~\eqref{eq:hopf-cyclic-faces} and \(d_m=d_1\sigma_m\),
\[
d_i(h_{[m]}\triangleright q)=\varepsilon(h_i)(h_{[i-1]}\otimes h_{[i+1,m]})\triangleright d_iq,\qquad 1\leq i\leq m,
\]
for \(h_{[m]}\in H^{\otimes m}\) and \(q\in C_{m-1}^H(V)\). Thus, by the \(H^{\otimes m}\)-linearity of \(P_m\) and Lemma~\ref{lem:hopf-ribbon-collection}, the insertions~\eqref{eq:hopf-zero-face-formula} and~\eqref{eq:hopf-zero-cyclic-boundary} depend only on \(\widetilde f\) and are \(H^{\otimes(m-1)}\)-linear in the remaining arguments.

To prove~\eqref{eq:zero-contraction-rotation}, let \(-1\leq k\leq m-2\) and put \(i=m-k-1\). By~\eqref{eq:hopf-cyclic-rotations}, \(\sigma_{m-1}^{-k}d_{m-1}\sigma_m^k=d_i\). Hence~\eqref{eq:hopf-profile-cyclic-action} and~\eqref{eq:hopf-zero-face-formula} give
\[
\bigl(\sigma_{m-1}^{-k}\cdot((\sigma_m^k\cdot P^m)\,{}_{m-1}\circ_0 f^0)\bigr)(v_{[m-1]})=(-1)^\epsilon d_iP_m(v_{[i-1]},f,v_{[i,m-1]})\otimes\eta_{m-1},
\]
where
\[
\epsilon=|f|(|\eta_m|+|v_{[i-1]}|)+k(|\eta_m|-|\eta_{m-1}|)=|f|(|\eta_m|+|v_{[i-1]}|)+dk.
\]
Indeed, the \(v_j\) retain their original order, and the rotations of \(\eta_m\) and \(\eta_{m-1}\) contribute the sign \((-1)^{dk}\).

For \(k\geq0\), the first case of~\eqref{eq:zero-contraction-rotation} follows from~\eqref{eq:hopf-zero-face-formula}. For \(k=-1\), we have \(i=m\), and the second case follows from~\eqref{eq:hopf-zero-cyclic-boundary} by cancelling \(\sigma_{m-1}\) and using \(\sigma_m^{-1}=\sigma_m^{m-1}\).
\end{proof}

For \(m\geq1\), write again \([X]\) for the class of \(X\) in \((\mathcal E_H^m(V)\otimes\mathbb C\eta_m)_{C_m}\) and \(\operatorname{Nm}\) for the norm map~\eqref{eq:norm}. For cyclically invariant \(P^m,Q^{m'}\), formula~\eqref{eq:invariant-product} becomes
\[
P^m\circ Q^{m'}=\operatorname{Nm}\bigl([P^m\,{}_m\circ_1 Q^{m'}]\bigr).
\]
We extend this product to the graded vector space
\[
(\mathcal E_H^0(V)\otimes\mathbb C\eta_0)\oplus\prod_{m\geq1}(\mathcal E_H^m(V)\otimes\mathbb C\eta_m)^{C_m}.
\]
For \(m\geq2\) and cyclically invariant \(P^m\), set
\begin{equation}\label{eq:hopf-shifted-zero-product}
P^m\circ f^0\coloneqq\operatorname{Nm}\bigl([P^m\,{}_{m-1}\circ_0 f^0]\bigr)=\sum_{i=1}^{m-1}P^m\,{}_i\circ_0 f^0,
\end{equation}
where the second equality follows from~\eqref{eq:zero-contraction-rotation}.
For \(m=1\), set \(P^1\circ f^0=\widetilde{P_1(f)}\otimes\eta_0\). The product vanishes whenever its first argument has arity zero.

For \(P=(P^m)_{m\geq0}\) and \(Q=(Q^{m'})_{m'\geq0}\), define for $M\ge0$,
\begin{equation}\label{eq:hopf-all-arity-necklace-product}
(P\circ Q)^M:=\sum_{m+m'=M+1}P^m\circ Q^{m'},
\end{equation}
where \(m\geq1\) and \(m'\geq0\).

To pass from \(\mathcal E_H^0(V)\) to \(\mathcal F(V)\), we express the Leibniz rule in terms of the face maps of \(C_\bullet^H(V)\).

Let \(m,m'\geq1\) and put \(M=m+m'-1\). For \(P_m\in\mathcal E_H^m(V)\), the \(H^{\otimes M}\)-linear extension in the last argument takes the form
\[
\widetilde P_m\colon V^{\boxtimes(m-1)}\boxtimes C_{m'-1}^H(V)\longrightarrow C_{M-1}^H(V).
\]
For \(m'=1\), we have \(\widetilde P_m=P_m\).

\begin{lemma}\label{lem:hopf-leibniz-faces}
Let \(P_m\in\mathcal E_H^m(V)\) be homogeneous. If \(P_m\) satisfies the Leibniz rule~\eqref{eq:hopf-last-leibniz}, then
\begin{equation}\label{eq:hopf-leibniz-faces}
\widetilde P_m(v_{[m-1]},d_1q)=d_m\widetilde P_m(v_{[m-1]},q)+d_M\widetilde P_m(v_{[m-1]},\sigma_{m'}^{-1}\cdot q)
\end{equation}
for all \(m'\geq2\), \(v_1,\ldots,v_{m-1}\in V\) and \(q\in C_{m'-1}^H(V)\). The extensions on the left and on the right are defined by~\eqref{eq:hopf-extension-map} with \(m'-1\) and \(m'\), respectively. Conversely, \eqref{eq:hopf-leibniz-faces} for \(m'=2\) implies~\eqref{eq:hopf-last-leibniz}.
\end{lemma}

\begin{proof}
Let \(v_1,\ldots,v_{m-1}\in V\) be homogeneous. By Corollary~\ref{cor:hopf-coefficient-elimination}\textup{(iii)} and linearity, it suffices to consider \({q=(1\otimes h)\otimes_H(x\otimes y\otimes w)}\), where \(h\in H^{\otimes(m'-1)}\) and \(x,y\in V\), \(w\in V^{\otimes(m'-2)}\) are homogeneous.

Using~\eqref{eq:hopf-coefficient-identification} with \(s=m\), define \({T\colon C_{m-1}^H(V)\to C_{M-2}^H(V)}\) by
\[
T\bigl((p^h_{[m-1]}\otimes1)\otimes_Hp^v_{[m]}\bigr)=(p^h_{[m-1]}\otimes h)\otimes_H(p^v_{[m]}\otimes w).
\]
By the extension formula~\eqref{eq:hopf-extension-normalized} and the face maps~\eqref{eq:hopf-cyclic-faces},
\[
\begin{aligned}
\widetilde P_m(v_{[m-1]},d_1q)&=T\bigl(P_m(v_{[m-1]},xy)\bigr),\\
d_m\widetilde P_m(v_{[m-1]},q)&=T\bigl(P_m(v_{[m-1]},x)\triangleleft y\bigr),\\
d_M\widetilde P_m(v_{[m-1]},\sigma_{m'}^{-1}\cdot q)&=(-1)^\epsilon T\bigl(x\triangleright P_m(v_{[m-1]},y)\bigr).
\end{aligned}
\]
In the last equality, \(\sigma_{m'}^{-1}\) moves \(x\) to the last position, and \(\sigma_M\) in \(d_M=d_1\sigma_M\) moves it back to the first. Hence
\[
\epsilon=|x|(|y|+|w|)+|x|(|P_m|+|v_{[m-1]}|+|y|+|w|)\equiv |x|(|P_m|+|v_{[m-1]}|)\pmod2.
\]
Thus~\eqref{eq:hopf-leibniz-faces} follows by applying \(T\) to~\eqref{eq:hopf-last-leibniz}.

Conversely, taking \(m'=2\) and \({q=(1\otimes1)\otimes_H(x\otimes y)}\), we have \(T=\mathrm{id}\), and~\eqref{eq:hopf-leibniz-faces} reduces to~\eqref{eq:hopf-last-leibniz}.
\end{proof}

For \(m\geq1\), denote by \(\operatorname{DP}_{H,d}^m(V)\) the graded subspace of \(\mathcal E_H^m(V)\) spanned by the homogeneous maps satisfying~\eqref{eq:hopf-shifted-diagonal-cyclicity} and the Leibniz rule~\eqref{eq:hopf-last-leibniz}. Set \(\operatorname{DP}_{H,d}^0(V)\coloneqq\mathcal F(V)\).

For odd \(d\), condition~\eqref{eq:hopf-shifted-diagonal-cyclicity} reduces to cyclic skew-symmetry, so that
\(\operatorname{DP}_{H,d}^m(V)=\operatorname{DP}_H^m(V)\) for \(m\geq1\).

\begin{proposition}\label{prop:hopf-zero-leibniz-closure}
Let \(P_m\in\operatorname{DP}_{H,d}^m(V)\) and \(f\in V\). For \(m\geq2\) and \(1\leq i\leq m\), the insertion \(P^m\,{}_i\circ_0 f^0\) depends only on \(\int f\).

For \(m\geq1\), the product \(\circ\) induces a linear map of degree zero
\[
\circ\colon
\bigl(\operatorname{DP}_{H,d}^m(V)\otimes\mathbb C\eta_m\bigr)\otimes\bigl(\mathcal F(V)\otimes\mathbb C\eta_0\bigr)
\longrightarrow\operatorname{DP}_{H,d}^{m-1}(V)\otimes\mathbb C\eta_{m-1}.
\]
\end{proposition}

\begin{proof}
Let \(P_m\in\operatorname{DP}_{H,d}^m(V)\) and \(v_1,\ldots,v_{m-1},f\in V\) be homogeneous. By Proposition~\ref{prop:hopf-cyclic-local-functionals}, \(\ker\int=(d_1-d_2)C_1^H(V)\). Taking \(m'=2\) and replacing \(q\) by \(q-\sigma_2\cdot q\) in~\eqref{eq:hopf-leibniz-faces}, we obtain
\begin{equation}\label{eq:hopf-zero-boundary}
P_m(v_{[m-1]},(d_1-d_2)q)=(d_m-d_{m+1})\widetilde P_m(v_{[m-1]},q-\sigma_2\cdot q).
\end{equation}

For \(m=1\), this gives \(P_1(\ker\int)\subseteq\ker\int\). Hence \(P_1\) descends to \(\mathcal F(V)\), with \(P^1\circ((\int f)\otimes\eta_0)=(\int P_1(f))\otimes\eta_0\).

Suppose that \(m\geq2\). By~\eqref{eq:hopf-zero-boundary} and the face identities~\eqref{eq:hopf-cyclic-face-identities},
\[
d_mP_m(v_{[m-1]},(d_1-d_2)q)=d_m(d_m-d_{m+1})\widetilde P_m(v_{[m-1]},q-\sigma_2\cdot q)=0.
\]
Thus \(P^m\,{}_m\circ_0 f^0\) depends only on \(\int f\) by~\eqref{eq:hopf-zero-cyclic-boundary}. The assertion for the remaining insertions follows from~\eqref{eq:zero-contraction-rotation} and the cyclic invariance of \(P^m\).

Write \(P^m\circ f^0=R_{m-1}\otimes\eta_{m-1}\). By Lemma~\ref{lem:hopf-zero-contraction} and~\eqref{eq:hopf-shifted-zero-product},
\[
|R_{m-1}|=|P_m|+|f|,\qquad \sigma_{m-1}\cdot R_{m-1}=(-1)^{d(m-2)}R_{m-1}.
\]
For \(1\leq i<m\), formula~\eqref{eq:hopf-cyclic-faces} and associativity give
\[
d_i(x\triangleright p\triangleleft y)=x\triangleright d_i p\triangleleft y,\qquad p\in C_{m-1}^H(V),
\]
for the outer actions of \S\ref{subsec:twist-leibniz}. Since the sign in~\eqref{eq:hopf-zero-face-formula} is independent of the last argument, applying~\eqref{eq:hopf-last-leibniz} to each summand of~\eqref{eq:hopf-shifted-zero-product} gives
\[
R_{m-1}(v_{[m-2]},xy)=R_{m-1}(v_{[m-2]},x)\triangleleft y+(-1)^{|x|(|R_{m-1}|+|v_{[m-2]}|)}x\triangleright R_{m-1}(v_{[m-2]},y).
\]
Hence \(R_{m-1}\in\operatorname{DP}_{H,d}^{m-1}(V)\).
\end{proof}

\subsection{The extension of the graded Lie bracket to arity zero}\label{subsec:hopf-arity-zero-lie-extension}

As in \S\ref{subsec:twist-leibniz}, we use a twisted differential to show that the graded commutator of \(\circ\) preserves the Leibniz rule in positive arities. Set \(\mathcal P=\mathcal E_H(V)\otimes^{\mathrm H}\mathcal S^{0,d-1}\) and \(\mathfrak g=\mathfrak g(\mathcal P)\).

For \(m\geq1\), put
\[
t_m\coloneqq u_{\boldsymbol\delta_m}^{0,d-1}\otimes e_m=(\mathsf s^{1-d})^{\otimes m}\otimes\mathsf s^{d-1}\otimes e_m.
\]
By~\eqref{eq:twist-rotation} and the Hadamard product formula~\eqref{eq:hadamard-product}, we have
\[
\sigma_m\cdot t_m=(-1)^{d(m-1)}t_m,\qquad t_m\,{}_m\circ_1t_{m'}=(-1)^{(d-1)(m-1)(m'-1)}t_{m+m'-1}.
\]
The sign in the second identity arises from interchanging \(e_m\) and \(u_{\boldsymbol\delta_{m'}}^{0,d-1}\).

By~\eqref{eq:hopf-shifted-diagonal-cyclicity}, \eqref{eq:hopf-shifted-diagonal-composition} and the binomial identity used in \S\ref{subsec:zero-insertion-operations} to compute \(\eta_m\,{}_m\circ_1\eta_{m'}\), the map
\[
P_m\otimes\eta_m\longmapsto(-1)^{(d-1)\binom{m-1}{2}}P_m\otimes t_m
\]
identifies the \((a,b)\)-twist of \(\mathcal E_H(V)\) with the \((1,0)\)-twist of \(\mathcal P\) on diagonal profiles. Passing to cyclic invariants, we obtain by~\eqref{eq:invariant-product} an isomorphism
\[
\Phi\colon\prod_{m\geq1}\bigl(\mathcal E_H^m(V)\otimes\mathbb C\eta_m\bigr)^{C_m}\xrightarrow{\sim}\mathfrak g_\Delta,\qquad \Phi(P\circ Q)=\Phi(P)\circ_{\mathrm{nec}}\Phi(Q).
\]
The one-output components of \(\mathcal P\) agree with those of \(\mathcal E_H(V)\). Hence the suspension \(\alpha=\mathsf s\mu^{\mathrm{op}}(\mathsf s^{-1})^{\otimes2}\) of the opposite multiplication is a Maurer--Cartan element of \(\mathfrak g\).

\begin{lemma}\label{lem:hopf-shifted-diagonal-kernel}
Under the isomorphism \(\Phi\),
\[
\mathfrak g_{\Delta}(\alpha)=\prod_{m\geq1}\bigl(\operatorname{DP}_{H,d}^m(V)\otimes\mathbb C\eta_m\bigr).
\]
In particular, the right-hand side is closed under the graded commutator of \(\circ\).
\end{lemma}

\begin{proof}
Since \(\alpha\) has profile \((2)\), Lemmas~\ref{lem:twist-one-output-extension} and~\ref{lem:twisted-diagonal-subalgebra}\textup{(i)} give
\[
\mathfrak g_\Delta(\alpha)=\mathfrak g_\Delta\cap\ker\delta_\alpha=\prod_{m\geq1}\bigl(\mathfrak g(m)_\Delta\cap\ker\delta_\alpha\bigr).
\]

Let \(P_m\in\mathcal E_H^m(V)\) be homogeneous and satisfy~\eqref{eq:hopf-shifted-diagonal-cyclicity}. By~\eqref{eq:twist-higher-insertions}, \(\delta_\alpha\Phi(P^m)\) is supported on the cyclic orbit of \(\mathbf r=(1,\ldots,1,2)\) of length \(m\).

In the calculation leading to~\eqref{eq:hopf-leibniz-insertions}, replacing \(|P_m|\) by \({|P_m|+(d-1)(m-1)}\) changes only the common sign. By~\eqref{eq:twist-rotation}, the coefficient of the rotated term becomes \({(-1)^m(-1)^{(d-1)(m-1)}=-(-1)^{d(m-1)}}\). Thus \(\delta_\alpha\Phi(P^m)=0\) if and only~if
\[
P_m\,{}_{m{:}1}\circ_1\mu^{\mathrm{op}}=\mu^{\mathrm{op}}\,{}_{1{:}1}\circ_1P_m+(-1)^{d(m-1)}\sigma_m^{-1}\cdot(\mu^{\mathrm{op}}\,{}_{1{:}2}\circ_1P_m).
\]

As in the proof of Theorem~\ref{thm:hopf-leibniz-kernel}, evaluate at \((v,y,x)\) for homogeneous \({v\in V^{\otimes(m-1)}}\) and \(x,y\in V\). In evaluating the three insertions in~\eqref{eq:hopf-leibniz-insertions}, cyclic skew-symmetry was used only for the rotated term.

By~\eqref{eq:hopf-shifted-diagonal-cyclicity}, \(P_m(x,v)=(-1)^{d(m-1)+|x||v|}\sigma_m\cdot P_m(v,x)\), whence
\[
\bigl(\sigma_m^{-1}\cdot(\mu^{\mathrm{op}}\,{}_{1{:}2}\circ_1P_m)\bigr)(v,y,x)=(-1)^{d(m-1)+|x||y|}P_m(v,x)\triangleleft y.
\]
The two factors \((-1)^{d(m-1)}\) cancel, leaving~\eqref{eq:hopf-last-leibniz} after division by \((-1)^{|x||y|}\).

Hence \(\delta_\alpha\Phi(P^m)=0\) if and only if \(P_m\in\operatorname{DP}_{H,d}^m(V)\). Closure under the graded commutator of \(\circ\) follows from Lemma~\ref{lem:twisted-diagonal-subalgebra}\textup{(i)} and the compatibility of \(\Phi\) with the necklace product.
\end{proof}

To verify the graded Jacobi identity, we first compare the two orders of insertion when at least one of the operations has arity zero.

In Lemmas~\ref{lem:hopf-mixed-zero-insertions} and~\ref{lem:hopf-zero-composition-comparison}, let \(m,m'\geq1\) and put \(M=m+m'-1\). Let \(P_m\in\mathcal E_H^m(V)\), \(Q_{m'}\in\mathcal E_H^{m'}(V)\) and \(v_1,\ldots,v_M\in V\) be homogeneous. By~\eqref{eq:diagonal-basic-insertion}, \eqref{eq:hopf-shifted-diagonal-composition} and the formula~\eqref{eq:hopf-extension-normalized} for \(\widetilde P_m\),
\begin{equation}\label{eq:hopf-twisted-basic-insertion}
(P^m\,{}_m\circ_1 Q^{m'})(v_{[M]})=(-1)^{|Q_{m'}|(|\eta_m|+|v_{[m-1]}|)}\widetilde P_m(v_{[m-1]},Q_{m'}(v_{[m,M]}))\otimes\eta_M.
\end{equation}

\begin{lemma}\label{lem:hopf-mixed-zero-insertions}
Let \(P_m\in\mathcal E_H^m(V)\), \(Q_{m'}\in\mathcal E_H^{m'}(V)\) and \(f,g\in V\) be homogeneous.

\begin{subequations}\label{eq:mixed-zero-insertion-identities}
\noindent\textup{(a)} For \(m\geq3\) and \(1\leq i<j\leq m-1\),
\begin{equation}\label{eq:mixed-zero-double-contraction}
(P^m\,{}_i\circ_0 f^0)\,{}_{j-1}\circ_0 g^0=(-1)^{|f^0||g^0|}(P^m\,{}_j\circ_0 g^0)\,{}_i\circ_0 f^0.
\end{equation}

\noindent\textup{(b)} For \(m\geq2\) and \(1\leq i<m\),
\begin{equation}\label{eq:mixed-zero-disjoint-input}
(P^m\,{}_m\circ_1 Q^{m'})\,{}_i\circ_0 f^0=(-1)^{|Q^{m'}||f^0|}(P^m\,{}_i\circ_0 f^0)\,{}_{m-1}\circ_1 Q^{m'}.
\end{equation}

\noindent\textup{(c)} For \(m'\geq3\) and \(2\leq j<m'\),
\begin{equation}\label{eq:mixed-zero-disjoint-output}
(P^m\,{}_m\circ_1 Q^{m'})\,{}_{m+j-1}\circ_0 f^0=P^m\,{}_m\circ_1(Q^{m'}\,{}_j\circ_0 f^0).
\end{equation}

\noindent\textup{(d)} Suppose that \(P_m\) satisfies the Leibniz rule~\eqref{eq:hopf-last-leibniz} and that \(Q^{m'}\) is cyclically invariant. For \(m'\geq2\),
\begin{equation}\label{eq:hopf-mixed-zero-insertion-leibniz}
P^m\,{}_m\circ_1(Q^{m'}\,{}_1\circ_0 f^0)=(P^m\,{}_m\circ_1 Q^{m'})\,{}_m\circ_0 f^0+\sigma_{M-1}\cdot\bigl((P^m\,{}_m\circ_1 Q^{m'})\,{}_M\circ_0 f^0\bigr).
\end{equation}
\end{subequations}
\end{lemma}

\begin{proof}
\textup{(a)} Put \({p=P_m(v_{[i-1]},f,v_{[i,j-2]},g,v_{[j-1,m-2]})}\). By~\eqref{eq:hopf-zero-face-formula}, the two orders of insertion give, up to signs, \({d_{j-1}d_i p\otimes\eta_{m-2}=d_id_jp\otimes\eta_{m-2}}\), where the equality follows from~\eqref{eq:hopf-cyclic-face-identities}. The exponents of the two signs differ modulo~\(2\) by \({|f||g|+d(|f|+|g|+1)\equiv |f^0||g^0|\pmod2}\).

For \textup{(b)}--\textup{(d)}, write \({R^M=P^m\,{}_m\circ_1Q^{m'}}\).

\noindent\textup{(b)} Put \({q=Q_{m'}(v_{[m-1,M-1]})}\) and write \({P^m\,{}_i\circ_0 f^0=S_{m-1}\otimes\eta_{m-1}}\). For each summand \((q^h_{[m'-1]}\otimes1)\otimes_H q^v_{[m']}\) in the expansion of \(q\) as in Lemma~\ref{lem:diagonal-basic-insertion}, expand \(P_m(v_{[i-1]},f,v_{[i,m-2]},q_1^v)\) with last Hopf factor \(1\). Since \(i<m\), the face \(d_i\) leaves this factor unchanged. Hence~\eqref{eq:hopf-extension-normalized} and~\eqref{eq:hopf-zero-face-formula} give
\[
\widetilde S_{m-1}(v_{[m-2]},q)=(-1)^\epsilon d_i\widetilde P_m(v_{[i-1]},f,v_{[i,m-2]},q),
\]
where \(\epsilon\) is the exponent in~\eqref{eq:hopf-zero-face-formula} for \(P^m\,{}_i\circ_0 f^0\).

By the insertion formula~\eqref{eq:hopf-twisted-basic-insertion}, the exponents for the two orders of insertion differ modulo~\(2\) by
\[
|Q_{m'}|(|f|+d)+d(m'-1)(|f|+1)\equiv |Q^{m'}||f^0|\pmod2.
\]

\noindent\textup{(c)}--\textup{(d)} Let \(u\in V^{\otimes(m-1)}\) and \(w_1,\ldots,w_{m'-1}\in V\) be homogeneous, and put \({w=w_{[m'-1]}}\). For \(1\leq j<m'\), set \({q_j=Q_{m'}(w_{[j-1]},f,w_{[j,m'-1]})}\). By~\eqref{eq:hopf-zero-face-formula} and~\eqref{eq:hopf-twisted-basic-insertion},
\[
\begin{aligned}
\bigl(P^m\,{}_m\circ_1(Q^{m'}\,{}_j\circ_0 f^0)\bigr)(u,w)&=(-1)^{\epsilon_j}\widetilde P_m(u,d_jq_j)\otimes\eta_{M-1},\\
(R^M\,{}_{m+j-1}\circ_0 f^0)(u,w)&=(-1)^{\epsilon_j}d_{m+j-1}\widetilde P_m(u,q_j)\otimes\eta_{M-1},
\end{aligned}
\]
where, since \({|\eta_M|=|\eta_m|+|\eta_{m'}|}\),
\[
\epsilon_j=|Q_{m'}|(|\eta_m|+|u|)+|f|(|\eta_M|+|u|+|w_{[j-1]}|)+d(m'-j-1).
\]

For \(2\leq j<m'\), formulas~\eqref{eq:hopf-extension-normalized} and~\eqref{eq:hopf-cyclic-faces} give \({\widetilde P_m(u,d_jq_j)=d_{m+j-1}\widetilde P_m(u,q_j)}\), which proves \textup{(c)}.

For \(j=1\), the Leibniz rule for \(P_m\) gives, by~\eqref{eq:hopf-leibniz-faces},
\[
\widetilde P_m(u,d_1q_1)=d_m\widetilde P_m(u,q_1)+d_M\widetilde P_m(u,\sigma_{m'}^{-1}\cdot q_1).
\]
\emergencystretch=5em\relax By the cyclic invariance of \(Q^{m'}\), \({\sigma_{m'}^{-1}\cdot q_1=(-1)^{d(m'-1)+|f||w|}Q_{m'}(w,f)}\). Since \(d(m'-2)+d(m'-1)\equiv d\pmod2\), formula~\eqref{eq:hopf-zero-cyclic-boundary} yields
\[
\bigl(\sigma_{M-1}\cdot(R^M\,{}_M\circ_0 f^0)\bigr)(u,w)=(-1)^{\epsilon_1}d_M\widetilde P_m(u,\sigma_{m'}^{-1}\cdot q_1)\otimes\eta_{M-1}.
\]
This proves \textup{(d)}.
\end{proof}

\emergencystretch=1.5em\relax
We first compute \((P^m\circ Q^{m'})\circ f^0\) with \(f^0=\widetilde f\otimes\eta_0\). In the proof of Theorem~\ref{thm:hopf-all-arity-graded-lie}, both \(P_m\) and \(Q_{m'}\) satisfy the Leibniz rule. By Lemma~\ref{lem:hopf-shifted-diagonal-kernel}, the graded commutator of \(P^m\) and \(Q^{m'}\) then belongs to \(\operatorname{DP}_{H,d}^M(V)\otimes\mathbb C\eta_M\). Proposition~\ref{prop:hopf-zero-leibniz-closure} thus allows us to pass to local functionals after antisymmetrization.

\begin{lemma}\label{lem:hopf-zero-composition-comparison}
Let \(P_m\in\operatorname{DP}_{H,d}^m(V)\), \(Q_{m'}\in\mathcal E_H^{m'}(V)\) and \(f\in V\) be homogeneous. If \(Q^{m'}\) is cyclically invariant, then
\begin{equation}\label{eq:hopf-zero-composition-comparison}
(P^m\circ Q^{m'})\circ f^0=P^m\circ(Q^{m'}\circ f^0)+(-1)^{|Q^{m'}||f^0|}(P^m\circ f^0)\circ Q^{m'}.
\end{equation}
\end{lemma}

\begin{proof}
For \(m=m'=1\), both sides of~\eqref{eq:hopf-zero-composition-comparison} equal \(\widetilde{P_1(Q_1(f))}\otimes\eta_0\) by~\eqref{eq:hopf-unary-zero-contraction}.

Suppose that \(M\geq2\) and put \(R^M=P^m\,{}_m\circ_1 Q^{m'}\). By~\eqref{eq:invariant-product}, \eqref{eq:hopf-shifted-zero-product} and~\eqref{eq:zero-contraction-rotation},
\begin{equation}\label{eq:hopf-zero-composition-expansion}
\begin{aligned}
(P^m\circ Q^{m'})\circ f^0
&=\operatorname{Nm}\left(\sum_{k=0}^{M-1}\bigl[(\sigma_M^k\cdot R^M)\,{}_{M-1}\circ_0 f^0\bigr]\right)\\
&=\operatorname{Nm}\left(\sum_{i=1}^{M}\bigl[R^M\,{}_i\circ_0 f^0\bigr]\right).
\end{aligned}
\end{equation}

For \(m\geq2\), formulas~\eqref{eq:mixed-zero-disjoint-input} and~\eqref{eq:hopf-shifted-zero-product} give
\[
\sum_{i=1}^{m-1}\bigl[R^M\,{}_i\circ_0 f^0\bigr]=(-1)^{|Q^{m'}||f^0|}\bigl[(P^m\circ f^0)\,{}_{m-1}\circ_1 Q^{m'}\bigr].
\]
For \(m=1\), the sum is empty and \((P^1\circ f^0)\circ Q^{m'}=0\).

Suppose first that \(m'\geq2\). Since \([\sigma_{M-1}\cdot X]=[X]\), \eqref{eq:hopf-mixed-zero-insertion-leibniz} gives
\[
\bigl[R^M\,{}_m\circ_0 f^0\bigr]+\bigl[R^M\,{}_M\circ_0 f^0\bigr]=\bigl[P^m\,{}_m\circ_1(Q^{m'}\,{}_1\circ_0 f^0)\bigr].
\]
Using~\eqref{eq:mixed-zero-disjoint-output} with \(j=i-m+1\) for \(m<i<M\), we obtain
\[
\begin{aligned}
\sum_{i=m}^{M}\bigl[R^M\,{}_i\circ_0 f^0\bigr]
&=\sum_{j=1}^{m'-1}\bigl[P^m\,{}_m\circ_1(Q^{m'}\,{}_j\circ_0 f^0)\bigr]\\
&=\bigl[P^m\,{}_m\circ_1(Q^{m'}\circ f^0)\bigr].
\end{aligned}
\]

For \(m'=1\), we have \(M=m\geq2\) and
\[
R^m\,{}_m\circ_0 f^0=P^m\,{}_m\circ_0(Q^1\circ f^0)=P^m\,{}_{m-1}\circ_0(Q^1\circ f^0).
\]
For the first equality, apply \(\sigma_{m-1}\) to both sides and evaluate at \(v_{[m-1]}\). By~\eqref{eq:hopf-twisted-basic-insertion} and~\eqref{eq:hopf-zero-cyclic-boundary}, the sign on the left has exponent \((|Q_1|+|f|)(|\eta_m|+|v_{[m-1]}|)+d\), which is the exponent in~\eqref{eq:hopf-zero-cyclic-boundary} for \(Q_1(f)\). The second equality follows from~\eqref{eq:zero-contraction-rotation} with \(k=m-1\), since \(P^m\) is cyclically invariant.

Applying \(\operatorname{Nm}\) and using~\eqref{eq:invariant-product} and~\eqref{eq:hopf-shifted-zero-product} proves~\eqref{eq:hopf-zero-composition-comparison}.
\end{proof}

We adjoin the local functionals in arity zero to the graded vector space of Lemma~\ref{lem:hopf-shifted-diagonal-kernel} and write
\[
\widehat{\operatorname{DP}}_{H,d}(V)\coloneqq\prod_{m\geq0}\bigl(\operatorname{DP}_{H,d}^m(V)\otimes\mathbb C\eta_m\bigr).
\]
Write \(\operatorname{DP}_{H,d}(V)\) for the direct sum of its arity components. The component of arity zero is \(\mathcal F(V)\otimes\mathbb C\eta_0\simeq\mathcal F(V)[d]\).

In positive arities, let \([-,-]\) denote the graded commutator of \(\circ\). By Proposition~\ref{prop:hopf-zero-leibniz-closure}, this bracket extends by graded skew-symmetry and the rules
\begin{equation}\label{eq:hopf-zero-bracket}
[P^m,F]=P^m\circ F,\qquad [F,G]=0,
\end{equation}
where \(m\geq1\), \(P_m\in\operatorname{DP}_{H,d}^m(V)\) and \(F,G\in\mathcal F(V)\otimes\mathbb C\eta_0\).

\begin{theorem}\label{thm:hopf-all-arity-graded-lie}
The bracket \([-,-]\) makes \(\widehat{\operatorname{DP}}_{H,d}(V)\) a graded Lie algebra. The direct sum \(\operatorname{DP}_{H,d}(V)\) is a graded Lie subalgebra.
\end{theorem}

\begin{proof}
By Lemma~\ref{lem:hopf-shifted-diagonal-kernel} and Proposition~\ref{prop:hopf-zero-leibniz-closure}, the bracket is well defined and has degree zero. Its component of arity \(M\) is a finite sum over \(m,m'\geq0\) with \(m+m'=M+1\). Hence it suffices to verify the graded Jacobi identity on homogeneous elements of fixed arities.

The graded Jacobi identity holds in positive arities by Lemma~\ref{lem:hopf-shifted-diagonal-kernel} and is trivial for three local functionals.

Let \(P_m\in\operatorname{DP}_{H,d}^m(V)\), \(Q_{m'}\in\operatorname{DP}_{H,d}^{m'}(V)\) and \(f,g\in V\) be homogeneous, with \(m,m'\geq1\). Put \(F=(\int f)\otimes\eta_0\) and \(G=(\int g)\otimes\eta_0\). Antisymmetrizing~\eqref{eq:hopf-zero-composition-comparison} in \(P^m,Q^{m'}\) with respect to the total grading and passing to local functionals by Proposition~\ref{prop:hopf-zero-leibniz-closure} gives
\[
[[P^m,Q^{m'}],F]=[P^m,[Q^{m'},F]]-(-1)^{|P^m||Q^{m'}|}[Q^{m'},[P^m,F]].
\]

Since \([F,G]=0\), it remains to prove
\begin{equation}\label{eq:hopf-two-local-functionals}
[[P^m,F],G]=(-1)^{|F||G|}[[P^m,G],F].
\end{equation}

Both sides vanish for \(m=1\). For \(m=2\), formulas~\eqref{eq:hopf-zero-face-formula} and~\eqref{eq:hopf-shifted-zero-product} give
\[
(P^2\circ F)(g)=(-1)^{d|f|}d_1P_2(f,g)\otimes\eta_1.
\]
Since \(P_2(g,f)=(-1)^{d+|f||g|}\sigma_2\cdot P_2(f,g)\) by~\eqref{eq:hopf-shifted-diagonal-cyclicity} and \(d_2=d_1\sigma_2\), the difference between the two sides of~\eqref{eq:hopf-two-local-functionals} is
\[
(-1)^{d|f|}\left(\int(d_1-d_2)P_2(f,g)\right)\otimes\eta_0=(-1)^{d|f|}\left(\int b_{\mathrm{Hoch}}P_2(f,g)\right)\otimes\eta_0=0
\]
by Proposition~\ref{prop:hopf-cyclic-local-functionals}.

For \(m\geq3\), expanding both sides of~\eqref{eq:hopf-two-local-functionals} by~\eqref{eq:hopf-shifted-zero-product} amounts to inserting \(f^0\) and \(g^0\) into two distinct inputs among the first \(m-1\) inputs of \(P^m\), in opposite orders. For each choice of these inputs, \eqref{eq:mixed-zero-double-contraction} gives precisely the sign \((-1)^{|f^0||g^0|}=(-1)^{|F||G|}\).

Finally, the bracket of two elements with only finitely many nonzero arity components has the same property.
\end{proof}

We return to the \((1,0)\)-twist, for which \(d=1\) and \(\eta_m=e_m\) for \(m\geq1\). Write \(\widehat{\operatorname{DP}}_H(V)=\widehat{\operatorname{DP}}_{H,1}(V)\) and \(\operatorname{DP}_H^0(V)=\mathcal F(V)\). We identify \(P_m\otimes\eta_m\) with \(P_m\) and \((\int f)\otimes\eta_0\) with \(\int f\), keeping the total grading. We thus have a decomposition of graded vector spaces
\[
\widehat{\operatorname{DP}}_H(V)=\mathcal F(V)[1]\oplus\widehat{\operatorname{DP}}_H^{\geq1}(V).
\]
In positive arities, the basic partial composition~\eqref{eq:hopf-shifted-diagonal-composition} and the cyclic action~\eqref{eq:input-line-rotation} on \(\eta_m\) give the necklace product~\eqref{eq:diagonal-total-product}. Denote the extended bracket by \([-,-]_{\mathrm{nec}}\).

\begin{corollary}\label{cor:local-functionals-linfty}
Let \((B_m)_{m\geq2}\) be a \(0\)-shifted double Poisson structure over \(H\) on \((V,B_1,\mu)\) in the sense of Definition~\ref{def:hopf-double-pinfty}\textup{(i)}. Then the space of local functionals \(\mathcal F(V)\) carries an \(L_\infty\)-algebra structure. The corresponding graded symmetric maps \(\ell_m\colon(\mathcal F(V)[1])^{\otimes m}\to\mathcal F(V)[1]\) of degree one are given by
\[
\ell_m(F_1,\ldots,F_m)=[\cdots[[B_m,F_1]_{\mathrm{nec}},F_2]_{\mathrm{nec}},\ldots,F_m]_{\mathrm{nec}},\qquad m\geq1.
\]
In particular, \(\ell_1(\int f)=\int B_1(f)\).
\end{corollary}

\begin{proof}
\emergencystretch=5em\relax By Corollary~\ref{cor:hopf-double-pinfty}\textup{(i)}, \(B=(B_m)_{m\geq1}\) is a Maurer--Cartan element of \(\widehat{\operatorname{DP}}_H(V)\). Let \(\operatorname{pr}_0\colon\widehat{\operatorname{DP}}_H(V)\to\mathcal F(V)[1]\) be the projection onto arity zero. By~\eqref{eq:hopf-zero-bracket}, \(\mathcal F(V)[1]\) is an abelian Lie subalgebra. The kernel of \(\operatorname{pr}_0\) is the graded Lie subalgebra \(\widehat{\operatorname{DP}}_H^{\geq1}(V)\).\par\emergencystretch=1.5em\relax

Voronov's higher derived bracket construction~\cite{Vor05} therefore gives an \(L_\infty[1]\)-algebra structure on \(\mathcal F(V)[1]\), with \(\ell_0=\operatorname{pr}_0B=0\). Since each bracket with a local functional lowers the arity by one, only \(B_m\) contributes to the projection onto arity zero after \(m\) successive brackets. The formula for \(\ell_1\) is~\eqref{eq:hopf-unary-zero-contraction} with \(P_1=B_1\), after passage to local functionals as in Proposition~\ref{prop:hopf-zero-leibniz-closure}.
\end{proof}

\begin{example}\label{ex:local-functional-derived-bracket}
Suppose that \(V\) is concentrated in degree zero and let \(B\) be a double Poisson bracket over \(H\) on \(V\). Taking \(B_2=B\) and \(B_m=0\) for \(m\ne2\) in Corollary~\ref{cor:local-functionals-linfty}, we obtain a Lie bracket on \(\mathcal F(V)\).

For \(f,g\in V\), write \(B(f,g)=\sum(p_1^h\otimes1)\otimes_H(p_1^v\otimes p_2^v)\). By the calculation for \(m=2\) in the proof of Theorem~\ref{thm:hopf-all-arity-graded-lie}, \([B,\int f]_{\mathrm{nec}}(g)=d_1B(f,g)\). Hence, by~\eqref{eq:hopf-cyclic-faces},
\[
\left\{\int f,\int g\right\}=[[B,\int f]_{\mathrm{nec}},\int g]_{\mathrm{nec}}=\int d_1B(f,g)=\int\sum\varepsilon(p_1^h)p_1^vp_2^v.
\]
This is the Lie bracket of Tan and Zheng~\cite[Proposition~3.15]{TZ26}.

For \(H=\mathbb C[\partial,S^{\pm1}]\), write \(B_{\lambda,z}(f,g)\in V^{\otimes2}[\lambda,z^{\pm1}]\) for the image of \(B(f,g)\) under the identification in Example~\ref{ex:hopf-differential-difference}. Since \(\partial\) corresponds to \(-\lambda\) and \(S\) to \(z^{-1}\), the counit is evaluation at \(\lambda=0\) and \(z=1\). Thus \(\left\{\int f,\int g\right\}=\int\mu\bigl(B_{0,1}(f,g)\bigr)\).

For \(H=\mathbb C[\partial]\), evaluation at \(\lambda=0\) gives the bracket of De Sole, Kac and Valeri~\cite[Theorem~3.6]{DSKV15}. For \(H=\mathbb C[\mathbb Z]\) and \(S\) of infinite order, evaluation at \(z=1\) gives the bracket of Fairon and Valeri~\cite[Theorem~6.2]{FV23}.
\end{example}

\subsection{Double Poisson cohomology}\label{subsec:hopf-double-poisson-cohomology}

Let \(B\) be a double Poisson bracket over \(H\) on \(V\). Then \(B\) has total degree one in \(\widehat{\operatorname{DP}}_H(V)\), and the double Jacobi identity~\eqref{eq:hopf-double-poisson-jacobi} is equivalent to \([B,B]_{\mathrm{nec}}=0\). By Theorem~\ref{thm:hopf-all-arity-graded-lie}, the map \(d_B\coloneqq[B,-]_{\mathrm{nec}}\) satisfies \(d_B^2=0\).

The differential \(d_B\) raises the arity by one and preserves the internal degree.

\begin{definition}\label{def:hopf-double-poisson-cohomology}
The \textit{double Poisson cohomology} of \((V,B)\) over \(H\) in degree \(k\) is
\[
H^k(V,B)\coloneqq H^{k-1}(\widehat{\operatorname{DP}}_H(V),d_B),\qquad k\in\mathbb Z.
\]
The space of \(k\)-cochains is
\[
\widehat{\operatorname{DP}}_H(V)^{k-1}=\prod_{m\geq0}\bigl(\operatorname{DP}_H^m(V)\bigr)^{k-m}.
\]
\end{definition}

When \(V\) is concentrated in degree zero, the cochain complex takes the form
\[
\mathcal F(V)\xrightarrow{d_B}\operatorname{DP}_H^1(V)\xrightarrow{d_B}\operatorname{DP}_H^2(V)\xrightarrow{d_B}\cdots.
\]
By Example~\ref{ex:local-functional-derived-bracket}, the first differential is given by \((d_B\int f)(g)=d_1B(f,g)\) for \(f,g\in V\).

\begin{remark}\label{rem:local-functionals-cochains}
Suppose that \(V\) is concentrated in degree zero. For \(Q\in\operatorname{DP}_H^m(V)\), \(m\geq1\), formulas~\eqref{eq:diagonal-total-bracket} and~\eqref{eq:diagonal-degree-zero-bracket} give
\[
(-1)^m d_BQ=\mathsf N_{m+1}\bigl(Q\,{}_m\circ_1B+(-1)^m B\,{}_2\circ_1Q\bigr).
\]
For \(H=\mathbb C\) and \(H=\mathbb C[\partial]\), compare the differentials in~\cite[(4.3) and~(10.53)]{FV26}, respectively. In arity zero, the differentials in~\cite[(4.2) and~(10.25)]{FV26} are the negatives of \(d_B\). For the corresponding cochain spaces without the Leibniz rule, see~\cite[\S\S4.1.4 and~10.2.4]{FV26}.

\end{remark}

\section*{Acknowledgements}

The author would like to thank Professor Xiaojun Chen for his support. The author also thanks Yong Zheng for pointing out the then unpublished joint work of Zheng and Youjun Tan~\cite{TZ26} on double Poisson structures over arbitrary cocommutative Hopf algebras. 

\section*{Funding}

This work was supported by the National Natural
Science Foundation of China (grant numbers
12271377, 12690015 and W2612040).

\section*{Declaration of generative AI and AI-assisted technologies in the manuscript preparation process}

During the preparation of this work, the author used ChatGPT and Codex (OpenAI) to assist with mathematical discussions, symbolic computations and sign checks, literature searches and reference checking, the preparation of TikZ code, and the revision of the manuscript. After using these tools, the author reviewed and edited the content as needed and takes full responsibility for the content of the published article.


\begin{thebibliography}{Yeung22b}
\hypersetup{urlcolor=black}

\bibitem[BDK01]{BDK01}
B.~Bakalov, A.~D'Andrea, and V.\,G.~Kac,
\textit{Theory of finite pseudoalgebras},
Adv. Math. \href{https://doi.org/10.1006/aima.2001.1993}{\textbf{162} (2001), no.~1, 1--140}.

\bibitem[BDSHK19]{BDSHK19}
B.~Bakalov, A.~De Sole, R.~Heluani, and V.\,G.~Kac,
\textit{An operadic approach to vertex algebra and Poisson vertex algebra cohomology},
Jpn. J. Math. \href{https://doi.org/10.1007/s11537-019-1825-3}{\textbf{14} (2019), no.~2, 249--342}.

\bibitem[BDK21]{BDK21}
B.~Bakalov, A.~De Sole, and V.\,G.~Kac,
\textit{Computation of cohomology of vertex algebras},
Jpn. J. Math. \href{https://doi.org/10.1007/s11537-020-2034-9}{\textbf{16} (2021), no.~1, 81--154}.

\bibitem[BKV99]{BKV99}
B.~Bakalov, V.\,G.~Kac, and A.\,A.~Voronov,
\textit{Cohomology of conformal algebras},
Comm. Math. Phys. \href{https://doi.org/10.1007/s002200050541}{\textbf{200} (1999), no.~3, 561--598}.

\bibitem[BW25]{BW25}
B.~Bakalov and J.~Wang,
\textit{Poisson pseudoalgebras},
J. Algebra \href{https://doi.org/10.1016/j.jalgebra.2025.04.044}{\textbf{679} (2025), 117--168}.

\bibitem[BD04]{BD04}
A.~Beilinson and V.~Drinfeld,
\textit{Chiral algebras},
Amer. Math. Soc. Colloq. Publ., \href{https://doi.org/10.1090/coll/051}{vol.~51}, Amer. Math. Soc., Providence, RI, 2004.

\bibitem[BCER12]{BCER12}
Y.~Berest, X.~Chen, F.~Eshmatov, and A.~Ramadoss,
\textit{Noncommutative Poisson structures, derived representation schemes and Calabi--Yau algebras},
Mathematical aspects of quantization, Contemp. Math., vol.~583, Amer. Math. Soc., Providence, RI, 2012, \href{https://doi.org/10.1090/conm/583/11570}{pp.~219--246}.

\bibitem[BFM25]{BFM25}
T.~Bozec, M.~Fairon, and A.~Moreau,
\textit{Functorial constructions related to double Poisson vertex algebras},
J. Lond. Math. Soc. (2) \href{https://doi.org/10.1112/jlms.70264}{\textbf{112} (2025), no.~3, Paper No.~e70264}.

\bibitem[CW22]{CW22}
M.~Casati and J.\,P.~Wang,
\textit{Hamiltonian structures for integrable nonabelian difference equations},
Comm. Math. Phys. \href{https://doi.org/10.1007/s00220-022-04348-3}{\textbf{392} (2022), no.~1, 219--278}.

\bibitem[Das24]{Das24}
A.~Das,
\textit{Higher structures for Lie \(H\)-pseudoalgebras},
\href{https://arxiv.org/abs/2403.10777v1}{arXiv:2403.10777v1}, 2024.

\bibitem[DSKV15]{DSKV15}
A.~De Sole, V.\,G.~Kac, and D.~Valeri,
\textit{Double Poisson vertex algebras and non-commutative Hamiltonian equations},
Adv. Math. \href{https://doi.org/10.1016/j.aim.2015.05.011}{\textbf{281} (2015), 1025--1099}.

\bibitem[DSV23]{DSV23}
V.~Dotsenko, S.~Shadrin, and B.~Vallette,
\textit{Maurer--Cartan methods in deformation theory: The twisting procedure},
London Mathematical Society Lecture Note Series, \href{https://doi.org/10.1017/9781108963800}{vol. 488}, Cambridge University Press, Cambridge, 2023.

\bibitem[EGNO15]{EGNO15}
P.~Etingof, S.~Gelaki, D.~Nikshych, and V.~Ostrik,
\textit{Tensor categories},
Math. Surveys Monogr., \href{https://doi.org/10.1090/surv/205}{vol.~205}, Amer. Math. Soc., Providence, RI, 2015.

\bibitem[FV23]{FV23}
M.~Fairon and D.~Valeri,
\textit{Double multiplicative Poisson vertex algebras},
Int. Math. Res. Not. IMRN \href{https://doi.org/10.1093/imrn/rnac245}{\textbf{2023} (2023), no.~17, 14991--15072}.

\bibitem[FV26]{FV26}
M.~Fairon and D.~Valeri,
\textit{Double Poisson (vertex) algebra cohomology},
\href{https://arxiv.org/abs/2509.21232v4}{arXiv:2509.21232v4}, 2026.

\bibitem[FH21]{FH21}
D.~Fern\'andez and E.~Herscovich,
\textit{Cyclic \(A_\infty\)-algebras and double Poisson algebras},
J. Noncommut. Geom. \href{https://doi.org/10.4171/JNCG/412}{\textbf{15} (2021), no.~1, 241--278}.

\bibitem[FLP25]{FLP25}
J.~Flake, R.~Laugwitz, and S.~Posur,
\textit{Frobenius monoidal functors from ambiadjunctions and their lifts to Drinfeld centers},
Adv. Math. \href{https://doi.org/10.1016/j.aim.2025.110344}{\textbf{475} (2025), Paper No.~110344}.

\bibitem[Gan03]{Gan03}
W.\,L.~Gan,
\textit{Koszul duality for dioperads},
Math. Res. Lett. \href{https://doi.org/10.4310/MRL.2003.v10.n1.a11}{\textbf{10} (2003), no.~1, 109--124}.

\bibitem[Ger63]{Ger63}
M.~Gerstenhaber,
\textit{The cohomology structure of an associative ring},
Ann. of Math. (2) \href{https://doi.org/10.2307/1970343}{\textbf{78} (1963), no.~2, 267--288}.

\bibitem[GJ90]{GJ90}
E.~Getzler and J.\,D.\,S.~Jones,
\textit{\(A_\infty\)-algebras and the cyclic bar complex},
Illinois J. Math. \href{https://doi.org/10.1215/ijm/1255988267}{\textbf{34} (1990), no.~2, 256--283}.

\bibitem[GK98]{GK98}
E.~Getzler and M.\,M.~Kapranov,
\textit{Modular operads},
Compos. Math. \href{https://doi.org/10.1023/A:1000245600345}{\textbf{110} (1998), no.~1, 65--126}.

\bibitem[GK18]{GK18}
M.\,E.~Goncharov and P.\,S.~Kolesnikov,
\textit{Simple finite-dimensional double algebras},
J. Algebra \href{https://doi.org/10.1016/j.jalgebra.2017.04.020}{\textbf{500} (2018), 425--438}.

\bibitem[IK20]{IK20}
N.~Iyudu and M.~Kontsevich,
\textit{Pre-Calabi--Yau algebras and noncommutative calculus on higher cyclic Hochschild cohomology},
\href{https://arxiv.org/abs/2011.11888v1}{arXiv:2011.11888v1}, 2020.

\bibitem[IKV21]{IKV21}
N.~Iyudu, M.~Kontsevich, and Y.~Vlassopoulos,
\textit{Pre-Calabi--Yau algebras as noncommutative Poisson structures},
J. Algebra \href{https://doi.org/10.1016/j.jalgebra.2020.08.029}{\textbf{567} (2021), 63--90}.

\bibitem[JS06]{JS06}
P.~Jara and D.~\c{S}tefan,
\textit{Hopf--cyclic homology and relative cyclic homology of Hopf--Galois extensions},
Proc. Lond. Math. Soc. (3) \href{https://doi.org/10.1017/S0024611506015772}{\textbf{93} (2006), no.~1, 138--174}.
The numbering here follows the preprint
\href{https://arxiv.org/abs/math/0307099v1}{arXiv:math/0307099v1}.

\bibitem[KWZ15]{KWZ15}
R.\,M.~Kaufmann, B.\,C.~Ward, and J.\,J.~Z\'u\~niga,
\textit{The odd origin of Gerstenhaber brackets, Batalin--Vilkovisky operators, and master equations},
J. Math. Phys. \href{https://doi.org/10.1063/1.4932962}{\textbf{56} (2015), no.~10, Paper No.~103504}.

\bibitem[KTV25]{KTV25}
M.~Kontsevich, A.~Takeda, and Y.~Vlassopoulos,
\textit{Pre-Calabi--Yau algebras and topological quantum field theories},
Eur. J. Math. \href{https://doi.org/10.1007/s40879-024-00802-9}{\textbf{11} (2025), no.~1, Paper No.~15}.

\bibitem[Ler20]{Ler20}
J.~Leray,
\textit{Protoperads II: Koszul duality},
J. \'Ec. polytech. Math. \href{https://doi.org/10.5802/jep.131}{\textbf{7} (2020), 897--941}.

\bibitem[LV25]{LV25}
J.~Leray and B.~Vallette,
\textit{Pre-Calabi--Yau algebras and homotopy double Poisson gebras},
\href{https://arxiv.org/abs/2203.05062v3}{arXiv:2203.05062v3}, 2025.

\bibitem[Li26]{Li26}
Z.~Li,
\textit{Additive-multiplicative double Poisson vertex algebras},
\href{https://arxiv.org/abs/2612.18068v1}{arXiv:2612.18068v1}, 2026.

\bibitem[LZ23]{LZ23}
L.~Liu and H.~Zheng,
\textit{Formal deformations of associative and Lie \(H\)-pseudoalgebras},
ScienceAsia \href{https://doi.org/10.2306/scienceasia1513-1874.2023.019}{\textbf{49} (2023), no.~4, 576--583}.

\bibitem[Lod98]{Lod98}
J.-L.~Loday,
\textit{Cyclic homology}, 2nd ed.,
Grundlehren der mathematischen Wissenschaften, \href{https://doi.org/10.1007/978-3-662-11389-9}{vol.~301}, Springer, Berlin, 1998.

\bibitem[Lom04]{Lom04}
C.~Lomp,
\textit{Integrals in Hopf algebras over rings},
Comm. Algebra \href{https://doi.org/10.1081/AGB-200036837}{\textbf{32} (2004), no.~12, 4687--4711}.

\bibitem[Mer26]{Mer26}
S.~Merkulov,
\textit{Pre-Calabi--Yau algebras and oriented gravity properad},
J. Pure Appl. Algebra \href{https://doi.org/10.1016/j.jpaa.2026.108400}{\textbf{230} (2026), Paper No.~108400}.
The numbering here follows the preprint
\href{https://arxiv.org/abs/2501.11158v2}{arXiv:2501.11158v2}.

\bibitem[MV09]{MV09}
S.~Merkulov and B.~Vallette,
\textit{Deformation theory of representations of prop(erad)s I},
J. Reine Angew. Math. \href{https://doi.org/10.1515/CRELLE.2009.069}{\textbf{634} (2009), 51--106}.

\bibitem[Pri25]{Pri}
J.\,P.~Pridham,
\textit{Shifted bisymplectic and double Poisson structures on non-commutative derived prestacks},
\href{https://arxiv.org/abs/2008.11698v3}{arXiv:2008.11698v3}, 2025.

\bibitem[QW26]{QW26}
Y.~Qin and K.~Wang,
\textit{From homotopy Rota--Baxter algebras to pre-Calabi--Yau and homotopy double Poisson algebras},
Comm. Math. Phys. \href{https://doi.org/10.1007/s00220-026-05666-6}{\textbf{407} (2026), Paper No.~143}.

\bibitem[SD23]{SD23}
A.~Sahoo and A.~Das,
\textit{Homotopy conformal algebras},
\href{https://arxiv.org/abs/2308.05951v2}{arXiv:2308.05951v2}, 2023.

\bibitem[Sch09]{Sch09}
T.~Schedler,
\textit{Poisson algebras and Yang--Baxter equations},
Advances in quantum computation, Contemp. Math., vol.~482, Amer. Math. Soc., Providence, RI, 2009, \href{https://doi.org/10.1090/conm/482/09415}{pp.~91--106}.

\bibitem[Swe69]{Swe69}
M.\,E.~Sweedler,
\textit{Integrals for Hopf algebras},
Ann. of Math. (2) \href{https://doi.org/10.2307/1970672}{\textbf{89} (1969), no.~2, 323--335}.

\bibitem[TZ26]{TZ26}
Y.~Tan and Y.~Zheng,
\textit{Double Poisson pseudoalgebras over cocommutative Hopf algebras},
\href{https://arxiv.org/abs/2612.16816v1}{arXiv:2612.16816v1}, 2026.

\bibitem[TZ07]{TZ07}
T.~Tradler and M.~Zeinalian,
\textit{Algebraic string operations},
K-Theory \href{https://doi.org/10.1007/s10977-007-9005-2}{\textbf{38} (2007), no.~1, 59--82}.

\bibitem[VdB08]{VdB08}
M.~Van den Bergh,
\textit{Double Poisson algebras},
Trans. Amer. Math. Soc. \href{https://doi.org/10.1090/S0002-9947-08-04518-2}{\textbf{360} (2008), no.~11, 5711--5769}.

\bibitem[Vor05]{Vor05}
T.~Voronov,
\textit{Higher derived brackets and homotopy algebras},
J. Pure Appl. Algebra \href{https://doi.org/10.1016/j.jpaa.2005.01.010}{\textbf{202} (2005), no.~1--3, 133--153}.

\bibitem[War19]{War19}
B.\,C.~Ward,
\textit{Six operations formalism for generalized operads},
Theory Appl. Categ. \href{https://www.tac.mta.ca/tac/volumes/34/6/34-06abs.html}{\textbf{34} (2019), 121--169}.

\bibitem[XB26]{XB26}
Z.~Xu and C.~Bai,
\textit{Controlling graded Lie algebras and cohomologies of double Lie algebras},
\href{https://arxiv.org/abs/2609.27420v1}{arXiv:2609.27420v1}, 2026.

\bibitem[YC26]{YC26}
P.~Yang and M.~Casati,
\textit{Multidimensional multiplicative Poisson vertex algebras},
Math. Phys. Anal. Geom. \href{https://doi.org/10.1007/s11040-026-09558-y}{\textbf{29} (2026), Paper No.~18}.

\bibitem[Yeung22a]{Yeung22a}
W.-K.~Yeung,
\textit{Pre-Calabi--Yau structures and moduli of representations},
\href{https://arxiv.org/abs/1802.05398v4}{arXiv:1802.05398v4}, 2022.

\bibitem[Yeung22b]{Yeung22b}
W.-K.~Yeung,
\textit{Ribbon dioperads and modular ribbon properads},
\href{https://arxiv.org/abs/2202.13269v1}{arXiv:2202.13269v1}, 2022.

\bibitem[ZT27]{ZT27}
Y.~Zheng and Y.~Tan,
\textit{Graded Lie algebras associated to double Poisson vertex algebras},
J. Algebra \href{https://doi.org/10.1016/j.jalgebra.2026.06.022}{\textbf{710} (2027), 386--446}.

\end{thebibliography}
\end{document}